\documentclass[a4paper,10pt]{article}
\usepackage[utf8]{inputenc}
\usepackage[T1]{fontenc}
\usepackage{lmodern}
\usepackage{amssymb,amsmath,amsthm,mathrsfs}
\usepackage[margin=2.5cm]{geometry}
\usepackage{array,tabularx,booktabs}
\usepackage{microtype}
\usepackage{needspace}
\usepackage{xcolor}
\usepackage{pgfplots}
\pgfplotsset{compat=1.18}
\usepgfplotslibrary{fillbetween}
\definecolor{citationgreen}{rgb}{0,0.38,0.15}
\definecolor{linkblue}{rgb}{0.02,0.15,0.58}
\usepackage[colorlinks,linkcolor=linkblue,citecolor=citationgreen,urlcolor=linkblue,
  pdftitle={Traveling waves of the Calogero-Moser derivative nonlinear Schrodinger equation: classification, stability and instability},
  pdfauthor={Ruoci Sun}]{hyperref}
\usepackage[table]{hypcap}
\numberwithin{equation}{section}
\newtheorem{theorem}{Theorem}[section]
\newtheorem{thm}[theorem]{Theorem}
\newtheorem{Mainthm}{Theorem}
\newtheorem{prop}[theorem]{Proposition}
\newtheorem{lem}[theorem]{Lemma}
\newtheorem{cor}[theorem]{Corollary}
\theoremstyle{definition}
\newtheorem{defi}[theorem]{Definition}
\theoremstyle{remark}
\newtheorem{rem}[theorem]{Remark}
\allowdisplaybreaks[2]
\begin{document}

\title{Traveling waves of the Calogero--Moser derivative nonlinear
Schr\"odinger equation: classification, stability and instability}
\author{Ruoci Sun}
\date{}
\maketitle

\bigskip
\textbf{Institution:} School of Mathematical Sciences,
Laboratory of Mathematics and Complex Systems, MOE, Beijing Normal
University, 100875 Beijing, China.

\medskip
\textbf{Corresponding author:} Ruoci Sun

\medskip
\textbf{Email:} \href{mailto:ruoci.sun16@bnu.edu.cn}{\texttt{ruoci.sun16@bnu.edu.cn}}

\medskip
\textbf{ORCID:} \href{https://orcid.org/0000-0002-4542-7169}{0000-0002-4542-7169}

\bigskip
\begin{abstract}
We classify traveling waves of the focusing and defocusing Calogero--Moser
derivative nonlinear Schr\"odinger equations (CMdNLS) on the real line
and study their orbital stability and instability. Without prescribing
boundary values, we prove that every bounded profile with a
square-integrable derivative has the same complex limit at both ends.
If the limit vanishes, the profile is square integrable and the only nontrivial
waves are bright solitary waves of the focusing equation.
Under the nonzero boundary condition, every nonconstant profile in this
class is chiral and differs from its limit by a rational function with
one simple pole in the lower half-plane.

We also classify measurable traveling wave profiles $\Psi$ with $|\Psi|^2-1\in H^1_{\mathrm{loc}}\cap L^2$.
Each has a smooth representative whose current $\mathrm{Im}(\overline{\Psi}\,\Psi')$
converges at both ends to the unique carrier frequency $\xi$.
The demodulated profile $e^{-i\xi x}\Psi$
is chiral with a common unimodular limit.

On the unit background at zero carrier frequency, focusing anti-dark
waves occur in pairs with identical initial densities.
For bounded chiral data $u_0$ with
$\partial_x u_0\in H^1$ and $|u_0|^2-1\in L^2$, the left-moving waves
and all defocusing dark waves are orbitally stable.
Each right-moving anti-dark wave $\mathsf{Q}(x-ct)$ is orbitally unstable.
With $\mathsf{Q}(\infty)=1$, we construct
chiral data $u_0$ such that $\|u_0-1\|_{L^2}=\|\mathsf{Q}-1\|_{L^2}$
and $\|u_0-\mathsf{Q}\|_{H^2}$ is arbitrarily small. These perturbations
remove the embedded eigenvalue of the chiral Lax operator.
On the zero background, every bright solitary wave is orbitally unstable.

We use a commutator identity for the shift group on $L^2(\mathbb{R})$,
a variational characterization of stable waves and the explicit flow formula.
\end{abstract}



\newpage
\tableofcontents
\newpage

\section{Introduction}\label{secIntroduction}

The Calogero--Moser derivative nonlinear Schr\"odinger equation
(CMdNLS) on the real line reads
\begin{equation}\label{CMdNLSintro}
 i\partial_tu+\partial_x^2u
 =\sigma u(i-\mathbb{H})\partial_x(|u|^2),
 \qquad x\in\mathbb{R},
\end{equation}
where $\sigma=1$ corresponds to the focusing equation and $\sigma=-1$
to the defocusing equation. The Hilbert transform $\mathbb{H}$ on
the real line is given by
\[
 (\mathbb{H}f)(x)=\mathrm{P.V.}\int_{\mathbb{R}}
             \frac{f(y)}{\pi(x-y)}\,\mathrm{d}y,\qquad \mathbb{H}f\in L^2,
 \qquad \forall f\in\mathscr{S}(\mathbb{R};\mathbb{C}).
\]
Here $\mathscr{S}=\mathscr{S}(\mathbb{R};\mathbb{C})$ denotes the
Schwartz space of complex-valued functions on the real line.

The intermediate nonlinear Schr\"odinger equation describes the evolution
of the envelope of weakly nonlinear internal waves in a stratified fluid
of finite depth~\cite{Pelinovsky1995,Pel--Gri1995}. After time reversal,
its formal deep-water limit is the defocusing case of~\eqref{CMdNLSintro}
(see~\cite{ABIK}).
The focusing case arises, after rescaling, in the hydrodynamic limit
of the Calogero--Sutherland model studied by Abanov, Bettelheim and
Wiegmann~\cite[formula~(40)]{ABW}.

We study traveling waves of~\eqref{CMdNLSintro}, i.e., solutions of the form
\begin{equation}\label{eqAnsatz}
 u(t,x)=e^{i\omega t}\mathbf{u}(x-ct),\qquad
 c,\omega\in\mathbb{R}.
\end{equation}
Up to scaling, the \emph{zero boundary condition} and the
\emph{nonzero boundary condition} take the respective forms
\begin{equation}\label{introBoundary}
 \lim_{|x|\to+\infty}u(t,x)=0,\qquad
 \lim_{|x|\to+\infty}|u(t,x)|=1 .
\end{equation}

Under the zero boundary condition, the argument of G\'erard and Lenzmann
\cite[Theorem~1.2, \mbox{Remarks~1.2(1)} and Proposition~4.1]{GL} classifies the nontrivial
traveling waves of the focusing equation with profiles in the
inhomogeneous Sobolev space $H^1(\mathbb{R};\mathbb{C})$.
All of them are obtained from $\sqrt{2}/(x+i)$ by scaling, translation,
phase rotation and a Galilean transformation. Each has mass
$\|\mathbf{u}\|_{L^2}^2=2\pi$. Their profiles are chiral, i.e., have
nonnegative Fourier support, if and only if $c\geq0$.

Under the nonzero boundary condition, explicit solitary waves were
obtained by Matsuno~\cite{Matsuno2000,Matsuno2023} and by Chen and
Pelinovsky~\cite{ChenPelinovsky}. For the focusing equation, taking
$N=1$ in the inverse spectral formula of~\cite{SunCMdNLSfocHZ} also
gives the anti-dark solitary waves. Do these families exhaust the nonconstant
traveling waves on the unit background with $\mathbf{u}'\in L^2$?

For the defocusing equation, X.~Chen~\cite{Chen} studied global
well-posedness in the space
$E=\{u\in L^\infty:\partial_xu,\partial_x^2u,|u|^2-1\in L^2\}$.
In the discussion following Theorem~1.1 of~\cite{Chen}
(pp.~4--5 of the preprint), he pointed out that the classification
of traveling waves in $E$ was open and that the stability problem
in $E$ was only partially understood.

Our first result answers the classification question in $E$ for
both signs of the nonlinearity. Assuming only that $\mathbf{u}$ is
bounded and $\mathbf{u}'\in L^2$, we show that the profile has a
common limit at both ends of the real line, without prescribing
a boundary condition. A zero limit implies $\mathbf{u}\in H^1$,
and a nonzero limit implies chirality.

The condition $\mathbf{u}'\in L^2$ excludes even the plane wave
profile $e^{i\xi x}$ with $\xi\ne0$. Yet multiplication by $e^{i\xi x}$
leaves the density unchanged. Can one classify the waves by imposing
a condition only on the density, without prescribing a frequency at
infinity? Our second result classifies all measurable
traveling wave profiles $\Psi$ with $|\Psi|^2-1\in H^1_{\mathrm{loc}}\cap L^2$.
We recover a single frequency at both ends of the line and reduce
the problem to the first classification by a Galilean transformation.

Does the initial density of a solitary wave determine its orbital
stability? For the focusing equation with zero carrier frequency,
each $\beta>0$ gives two anti-dark solitary waves traveling in
opposite directions with
\begin{equation}\label{introSameDensity}
 |u(0,x)|^2=1+\frac{2\beta}{x^2+\beta^2},\qquad
 |u(0,\cdot)|^2-1\in L^1\cap H^1.
\end{equation}
We choose the constant phases so that both profiles tend to $1$ as $|x|\to+\infty$.
Their chiral Lax operators~\eqref{introChiralL} coincide on their common
absolutely continuous spectral subspace. Its one-dimensional orthogonal
complement is an eigenspace for both operators. The eigenvalue is
discrete for the left-moving wave and embedded for the right-moving wave.
We prove that the wave traveling to the left is orbitally stable
under chiral perturbations, whereas the one traveling to the right
is unstable even under smooth chiral perturbations preserving
$\|u(0)-1\|_{L^2}^2$. We also prove orbital stability of all the
defocusing dark solitary waves under chiral perturbations and
orbital instability of all the focusing bright solitary waves.

\subsection{Main Results}\label{secMainResults}

We set $\mathbb{N}_+:=\mathbb{Z}\cap[1,+\infty)$ and
$\mathbb{T}:=\mathbb{R}/(2\pi\mathbb{Z})$. We define the filtered space
$L^\infty_+$ and, for each $s\in\mathbb{R}$, the Hardy--Sobolev space
$H^s_+$ by
\[
 L^\infty_+:=\{f\in L^\infty:\operatorname{supp}\widehat{f}\subset[0,+\infty)\},
 \qquad
 H^s_+:=\{f\in H^s:\operatorname{supp}\widehat{f}\subset[0,+\infty)\}.
\]
We take the Fourier transform in the sense of tempered distributions
with the convention~\eqref{eqFourierConvention}. We call functions with this
Fourier support \emph{chiral} and denote the corresponding classes by the
subscript $+$. In particular, $L^2_+=H^0_+$. Our inner products are linear
in the first variable.

To treat both boundary conditions in a common framework, we introduce
the Zhidkov spaces~\cite{Zhidkov01KdVNLS}. Following~\cite[formulas~(1.9)--(1.10)]{SunCMdNLSfocHZ},
for each $n\in\mathbb{N}_+$, we set
\begin{equation}\label{eqZhidkov}
 \mathcal{Z}^n:=\{u\in L^\infty:\partial_x u\in H^{n-1}\},
 \qquad \|u\|_{\mathcal{Z}^n}:=\|u\|_{L^\infty}+\|\partial_xu\|_{H^{n-1}},
 \qquad \mathcal{Z}^n_+:=\mathcal{Z}^n\cap L^\infty_+.
\end{equation}
Here $\mathcal{Z}^n_+$ is the Hardy--Zhidkov space. We write
$H^\infty=\bigcap_{n\geq1}H^n$ and
$\mathcal{Z}^\infty=\bigcap_{n\geq1}\mathcal{Z}^n$,
and similarly for $H^\infty_+$ and $\mathcal{Z}^\infty_+$.
For pointwise statements, we use the locally absolutely continuous
representative of each $u\in\mathcal{Z}^1$.

We have $\mathcal{Z}^n\cap L^2=H^n$. For the nonzero boundary condition,
we recall $\mathcal{M}^n$ and its metric from~\cite[formulas~(2.82)--(2.83)]{SunCMdNLSfocHZ}
and introduce the chiral subset $\mathcal{M}^n_+$. We set
\begin{equation}\label{eqDensityspace}
 \mathcal{M}^n:=\{u\in\mathcal{Z}^n:|u|^2-1\in L^2\},
 \qquad
 \mathcal{M}^n_+:=\mathcal{M}^n\cap\mathcal{Z}^n_+.
\end{equation}
We equip both sets with the metric
\begin{equation}\label{prelimMetric}
 \mathsf{d}_{\mathcal{M}^n}(u,v)
 :=\|u-v\|_{\mathcal{Z}^n}
      +\big\||u|^2-|v|^2\big\|_{L^2},\qquad
 \forall u,v\in\mathcal{M}^n.
\end{equation}
In the notation of~\cite{Chen}, $E=\mathcal{M}^2$ and
$E_+=\mathcal{M}^2_+$ as sets, and the respective metrics are equivalent.
For $u\in\mathcal{M}^1$, we have $|u|^2-1\in H^1$,
hence $|u(x)|\to1$ as $|x|\to+\infty$.

For $u\in\mathcal{Z}^1$, we have $\partial_x(|u|^2)=2\operatorname{Re}
(\overline{u}\partial_xu)\in L^2$. Since the Hilbert transform is bounded
on $L^2$, the right-hand side of~\eqref{CMdNLSintro} belongs to $L^2$
even when $|u|^2\notin L^2$.

\begin{defi}[Distributional solution]\label{defWeak}
Let $I\subseteq\mathbb{R}$ be an interval with nonempty interior
$I^\circ$. A function $u\in\mathcal{C}(I;\mathcal{Z}^1)$ is a
\emph{distributional solution}, or a \emph{weak solution},
of~\eqref{CMdNLSintro} on $I$ if the equation holds in
$\mathscr{D}'(I^\circ\times\mathbb{R};\mathbb{C})$, i.e., if for every
$\varphi\in\mathcal{C}_c^\infty(I^\circ\times\mathbb{R};\mathbb{C})$ we have
\begin{equation}\label{eqWeak}
 \int_{I^\circ}\int_{\mathbb{R}}
 \left(-iu\overline{\partial_t\varphi}
       -\partial_xu\overline{\partial_x\varphi}
       -\sigma u(i-\mathbb{H})\partial_x(|u|^2)\overline{\varphi}\right)
 \,\mathrm{d}x\,\mathrm{d}t=0.
\end{equation}
Here $\mathbb{H}$ acts on the space variable. The initial condition
$u(t_0)=u_0$ is taken in $\mathcal{Z}^1$ for any $t_0\in I$,
including either endpoint if it belongs to $I$.
Proposition~\ref{lemWeakDuhamel} and Remark~\ref{remTwoSolutionClasses}
relate this definition to the Hardy--Zhidkov flow of equation~\eqref{CMdNLSintro}.
\end{defi}

\noindent\textbf{Classification without a prescribed boundary condition.}
We impose no restriction on the Fourier support of the profile.
In both classification theorems, the time interval $I$ may have
$0$ as an endpoint.

\begin{Mainthm}[Classification of Traveling Waves]
\setlength{\abovedisplayskip}{5pt plus 1pt minus 1pt}
\setlength{\belowdisplayskip}{5pt plus 1pt minus 1pt}
\label{NCMain}
Let $\sigma\in\{1,-1\}$ and let $I\subseteq\mathbb{R}$ be an interval
such that $0\in I$ and $I^\circ\ne\varnothing$. Assume that
$u\in\mathcal{C}(I;\mathcal{Z}^1)$ is a weak solution of~\eqref{CMdNLSintro}
on $I$ in the sense of Definition~\ref{defWeak} and has the
form~\eqref{eqAnsatz}. More precisely, for some $c,\omega\in\mathbb{R}$, we have
\[
 \mathbf{u}:=u(0,\cdot)\in\mathcal{Z}^1,\qquad
 u(t,x)=e^{i\omega t}\mathbf{u}(x-ct),\quad (t,x)\in I\times\mathbb{R}.
\]
Then $u$ extends to all $t\in\mathbb{R}$ by the same formula.
There exists $\ell\in\mathbb{C}$ such that
\begin{equation}\label{eqCommonLimit}
 \lim_{x\to-\infty}\mathbf{u}(x)
 =\lim_{x\to+\infty}\mathbf{u}(x)=\ell,\qquad
 \mathbf{u}-\ell\in H^\infty,\qquad
 \mathbf{u}-\ell\in H^\infty_+\ \text{if }\ell\ne0.
\end{equation}
\smallskip
\noindent\textup{(i) Zero boundary condition.}
If $\ell=0$, then either $\mathbf{u}=0$ with arbitrary $c,\omega$, or $\sigma=1$, $\omega=c^2/4$
and there exist $\alpha\in\mathbb{T}$, $\gamma\in\mathbb{R}$ and $\beta>0$ such that
\[
 \mathbf{u}(x)= e^{i\alpha} e^{icx/2}
               \frac{\sqrt{2\beta}}{x-\gamma+i\beta},\qquad
 \mathbf{u}\in H^\infty.
\]

\smallskip
\noindent\textup{(ii) Nonzero boundary condition.}
If $b:=|\ell|>0$, then $\omega=0$. We write $\ell=be^{i\alpha}$ with
$\alpha\in\mathbb{T}$. By the scaling invariance of~\eqref{CMdNLSintro},
the normalized profile and the corresponding traveling wave are given by
\begin{equation}\label{eqUnitScaling}
 \mathsf{Q}:=b^{-1}\mathbf{u}(\cdot/b^2)\in e^{i\alpha}+H^\infty_+,\qquad
 b^{-1}u(t/b^4,x/b^2)=\mathsf{Q}\bigl(x-(c/b^2)t\bigr).
\end{equation}
The velocity of this wave is $c/b^2$ and $\mathsf{Q}(\pm\infty)=e^{i\alpha}$.
Henceforth in \textup{(ii)} we take $b=1$ and retain the phase
$e^{i\alpha}$. Then $\mathsf{Q}=\mathbf{u}\in
\bigcap_{n\geq1}\mathcal{M}^n_+$ and exactly one of the following
assertions holds.

\begin{samepage}
\begin{enumerate}
\setlength{\itemsep}{1.5pt}
\item $\mathsf{Q}=e^{i\alpha}$, with arbitrary $c\in\mathbb{R}$.
\item There exist $\gamma\in\mathbb{R}$ and $\lambda\in\mathbb{R}$ such that
\begin{equation}\label{NCParameters}
 c=2\lambda,\qquad \beta=\frac1{2\lambda(1+\sigma\lambda)}>0,
\end{equation}
and
\begin{equation}\label{NCProfile}
 \mathsf{Q}(x)=e^{i\alpha}
      \left(1-\frac{i}{\lambda(x-\gamma+i\beta)}\right),
 \qquad x\in\mathbb{R}.
\end{equation}
The admissible values of $\lambda$ satisfy
\begin{equation}\label{NCRanges}
 \begin{cases}
 \lambda\in(-\infty,-1)\cup(0,+\infty),&\sigma=1,\\
 \lambda\in(0,1),&\sigma=-1.
 \end{cases}
\end{equation}
\end{enumerate}
\end{samepage}
Conversely, all these profiles give traveling waves. For arbitrary $b>0$,
undoing~\eqref{eqUnitScaling} gives $\mathbf{u}(x)=b\mathsf{Q}(b^2x)$
with $c=2b^2\lambda$ in the nonconstant case.
For $b=1$ and $\mathsf{Q}$ as in~\eqref{NCProfile}, we have
\begin{align}
 \mathsf{Q}-e^{i\alpha}&\in H^\infty_+,
 &\mathsf{Q}(\infty):=\lim_{|x|\to+\infty}\mathsf{Q}(x)&=e^{i\alpha},
 \label{NCChirality}\\
 |\mathsf{Q}|^2-1
 &=\frac{2\sigma\beta}{(\cdot-\gamma)^2+\beta^2}\in L^1\cap H^\infty,
 &\int_{\mathbb{R}}(|\mathsf{Q}|^2-1)\,\mathrm{d}x&=2\pi\sigma.
 \label{NCDensity}
\end{align}
\end{Mainthm}

In Figures~\ref{figBrightDensity}--\ref{figDarkDensity}, we compare the
densities of three profiles from Theorem~\ref{NCMain} with $\alpha=\gamma=0$.
We plot $|\mathbf{u}(\beta x)|^2$ against $x$, measuring distance in units
of the half-width $\beta$. The dashed line marks the background density
$|\ell|^2$. By~\eqref{eqAnsatz}, we have
$|u(t,x)|^2=|\mathbf{u}(x-ct)|^2$.

% Three time-independent profiles. Each plot is computed by pgfplots.
\begingroup
\pgfplotsset{soliton density/.style={
  scale only axis, width=.76\linewidth, height=2.60cm,
  axis lines=left, axis line style={draw=black!76,thin},
  xmin=-8,xmax=8,xtick={-6,-3,0,3,6},
  tick align=outside,major tick length=2pt,
  tick label style={font=\footnotesize},
  xlabel={$x$},ylabel={$|\mathbf{u}(x)|^2$},
  xlabel style={at={(axis description cs:1.025,0)},anchor=west,inner sep=0pt},
  ylabel style={at={(axis description cs:-.059,.5)},anchor=south},
  label style={font=\small},domain=-8:8,samples=241,
  every axis plot/.append style={line join=round},
  every node near coord/.style={font=\footnotesize}}}
\tikzset{density curve/.style={draw=blue!65!black,line width=1.05pt},
  density background/.style={draw=black!62,densely dashed,line width=.50pt},
  density annotation/.style={font=\footnotesize,inner sep=1pt}}
\newcommand{\densitycaption}[1]{\par\smallskip{\small
  \textbf{Figure \thefigure.} #1\par}}
\par\smallskip
\noindent\begin{minipage}{\linewidth}
\centering
\refstepcounter{figure}\label{figBrightDensity}
\begin{tikzpicture}
\begin{axis}[soliton density,ymin=-.49,ymax=2.34,ytick={0,1,2}]
 \addplot[name path=brightcurve,draw=none] {2/(1+x^2)};
 \addplot[name path=brightbase,draw=none] {0};
 \addplot[fill=blue!9,draw=none] fill between[of=brightcurve and brightbase];
 \addplot[density background] {0};
 \addplot[density curve] {2/(1+x^2)};
 \addplot[only marks,mark=*,mark size=1.45pt,blue!65!black] coordinates {(0,2)};
 \node[density annotation,anchor=west] at (axis cs:.52,2.03) {Peak $=2$};
 \node[density annotation,anchor=east] at (axis cs:7.85,-.245) {Background $=0$};
\end{axis}
\end{tikzpicture}
\densitycaption{Bright soliton for the focusing CMdNLS equation on the zero background.
For the stationary ground state $\mathbf{u}(x)=\sqrt{2}/(x+i)$, we have $|\mathbf{u}(x)|^2=2/(1+x^2)$.}
\end{minipage}

\medskip
\noindent\begin{minipage}{\linewidth}
\centering
\refstepcounter{figure}\label{figAntiDarkDensity}
\begin{tikzpicture}
\begin{axis}[soliton density,ymin=.51,ymax=3.34,ytick={1,2,3}]
 \addplot[name path=anticurve,draw=none] {1+2/(1+x^2)};
 \addplot[name path=antibase,draw=none] {1};
 \addplot[fill=blue!9,draw=none] fill between[of=anticurve and antibase];
 \addplot[density background] {1};
 \addplot[density curve] {1+2/(1+x^2)};
 \addplot[only marks,mark=*,mark size=1.45pt,blue!65!black] coordinates {(0,3)};
 \node[density annotation,anchor=west] at (axis cs:.52,3.03) {Peak $=3$};
 \node[density annotation,anchor=east] at (axis cs:7.85,.755) {Background $=1$};
\end{axis}
\end{tikzpicture}
\densitycaption{Anti-dark soliton for the focusing CMdNLS equation on the unit background.
For $\lambda=-(1+\sqrt{3})/2$ and $\beta=1$, we have $|\mathbf{u}(x)|^2=1+2/(1+x^2)$.}
\end{minipage}

\medskip
\noindent\begin{minipage}{\linewidth}
\centering
\refstepcounter{figure}\label{figDarkDensity}
\begin{tikzpicture}
% The physical density at 2x is 1-1/(1+x^2). The vertical span
% is half that in Figures 1 and 2, as is the absolute deviation at x=0.
\begin{axis}[soliton density,ylabel={$|\mathbf{u}(2x)|^2$},
 ymin=-.17,ymax=1.245,ytick={0,.5,1},
 yticklabels={$0$,$\frac12$,$1$}]
 \addplot[name path=darkcurve,draw=none] {1-1/(1+x^2)};
 \addplot[name path=darkbase,draw=none] {1};
 \addplot[fill=blue!9,draw=none] fill between[of=darkcurve and darkbase];
 \addplot[density background] {1};
 \addplot[density curve] {1-1/(1+x^2)};
 \addplot[only marks,mark=*,mark size=1.45pt,blue!65!black] coordinates {(0,0)};
 \node[density annotation,anchor=west] at (axis cs:.52,-.015) {Minimum $=0$};
 \node[density annotation,anchor=east] at (axis cs:7.85,1.1225) {Background $=1$};
\end{axis}
\end{tikzpicture}
\densitycaption{Black soliton for the defocusing CMdNLS equation on the unit background.
For $\lambda=1/2$ and $\beta=2$, we have $|\mathbf{u}(2x)|^2=1-1/(1+x^2)$.}
\end{minipage}
\par\endgroup

\begin{rem}\label{remProfiles}
For every nonconstant profile in Theorem~\ref{NCMain},
$|\mathbf{u}|^2-|\ell|^2$ has the sign of $\sigma$.
In Figure~\ref{figBrightDensity}, $2/(1+x^2)$ is the density of a
\emph{bright} soliton on the zero background. In Figure~\ref{figAntiDarkDensity}
it is the excess over the unit background of an \emph{anti-dark} soliton.
The density of a \emph{dark} soliton lies strictly below its background
value and may vanish at the center, as in Figure~\ref{figDarkDensity}.
By~\eqref{NCDensity}, the integrals of the
excess and the deficit in the original spatial variable both equal
the mass $2\pi$ of the bright soliton.
\end{rem}

\begin{rem}\label{NCScope}
The solitary waves in Figures~\ref{figAntiDarkDensity} and~\ref{figDarkDensity}
travel with velocities $-1-\sqrt{3}$ and $1$, respectively.
Their profiles are ground states in the following sense. By
Proposition~\ref{StabGroundStates}, $\mathbf{u}-1$ minimizes the first spectral
moment~\eqref{StabFirstMomentDefinition} in $H^{1/2}_+$ at fixed
$L^2$-mass. For the focusing equation, however, $\beta=1$
in~\eqref{NCParameters} amounts to $2\lambda(1+\lambda)=1$.
The other root $\lambda=(\sqrt{3}-1)/2$ gives the same density
as in Figure~\ref{figAntiDarkDensity} and a positive velocity.
For this second profile, $\mathbf{u}-1$ is a constrained saddle
point by Proposition~\ref{StabConstrainedSaddle}.

When $\sigma=-1$, formulas~\eqref{NCParameters} and~\eqref{NCDensity}
give $\min|\mathsf{Q}|^2=1-2/\beta=(1-2\lambda)^2$. This minimum
vanishes precisely when $\lambda=1/2$. Figure~\ref{figDarkDensity}
shows the density of the corresponding \emph{black soliton}
\[
 \mathsf{Q}(x)=e^{i\alpha}\frac{x-\gamma}{x-\gamma+2i},\qquad
 \mathsf{Q}-e^{i\alpha}\in H^\infty_+.
\]
The black soliton $\tanh(x/\sqrt{2})$ of the Gross--Pitaevskii
equation has limits $-1$ and $1$ at infinity~\cite{BGSS}.
Here the two limits coincide even though $\mathsf{Q}$ has a simple
zero. In particular, the proof of Theorem~\ref{NCMain} must allow
the profile to vanish.
\end{rem}

\noindent\textbf{Classification under a condition on the density.}
For $\xi\ne0$, multiplying the profiles in
Figures~\ref{figAntiDarkDensity} and~\ref{figDarkDensity} by $e^{i\xi x}$
preserves their densities but takes them outside $\mathcal{Z}^1$.

\begin{Mainthm}[Classification under a Condition on the Density]
\label{TWDensityMain}
\setlength{\abovedisplayskip}{5pt plus 1pt minus 1pt}
\setlength{\belowdisplayskip}{5pt plus 1pt minus 1pt}
Let $\sigma\in\{1,-1\}$ and let $I\subseteq\mathbb{R}$ be an interval
such that $0\in I$ and $I^\circ\ne\varnothing$. Let
$\Psi:\mathbb{R}\to\mathbb{C}$ be measurable and assume that
\[
 q_{\Psi}:=|\Psi|^2-1\in H^1_{\mathrm{loc}}(\mathbb{R};\mathbb{R})
                    \cap L^2(\mathbb{R};\mathbb{R}).
\]
Suppose that for some $c,\omega\in\mathbb{R}$ the function
$u\in L^\infty_{\mathrm{loc}}(I^\circ\times\mathbb{R})$ given by
\[
 u(t,x)=e^{i\omega t}\Psi(x-ct),\qquad (t,x)\in I\times\mathbb{R}
\]
solves~\eqref{CMdNLSintro} in $\mathscr{D}'(I^\circ\times\mathbb{R};\mathbb{C})$,
i.e., that for every
$\varphi\in\mathcal{C}_c^\infty(I^\circ\times\mathbb{R};\mathbb{C})$ we have
\begin{equation}\label{TWWeakForm}
 \int_{I^\circ}\int_{\mathbb{R}} u(t,x)
 \left(-i\overline{\partial_t\varphi}(t,x)+\overline{\partial_x^2\varphi}(t,x)
 +\sigma\bigl((\mathbb{H}q_{\Psi})'-iq_{\Psi}'\bigr)(x-ct)\overline{\varphi}(t,x)\right)
 \,\mathrm{d}x\,\mathrm{d}t=0.
\end{equation}

Then $\Psi$ has a smooth representative, still denoted by $\Psi$, for which
$u(t,x)=e^{i\omega t}\Psi(x-ct)$ defines a classical solution for all $t\in\mathbb{R}$.
Moreover, $q_{\Psi}\in H^1$ and
$|\Psi(x)|\to1$ as $|x|\to+\infty$. There exists a unique carrier frequency
$\xi\in\mathbb{R}$ such that $\Psi'-i\xi \Psi\in L^2$, or equivalently,
$e^{-i\xi x}\Psi\in\mathcal{Z}^1$. For some $\alpha\in\mathbb{T}$, we have
\[
 e^{-i\xi x}\Psi-e^{i\alpha}\in H^\infty_+,\qquad
 \lim_{x\to-\infty}e^{-i\xi x}\Psi(x)
 =\lim_{x\to+\infty}e^{-i\xi x}\Psi(x)=e^{i\alpha}.
\]
More precisely, exactly one of the following alternatives holds.
\[
 \begin{array}{llll}
 \textup{(i)} & \Psi(x)=e^{i\alpha}e^{i\xi x}, &
              c\in\mathbb{R}, & \omega=\xi c-\xi^2,\\[2pt]
 \textup{(ii)} & \Psi(x)=e^{i\xi x}\mathsf{Q}(x), &
              c=2(\lambda+\xi), & \omega=\xi(\xi+2\lambda),
 \end{array}
\]
where, in \textup{(ii)}, $\lambda$ satisfies~\eqref{NCRanges} and $\mathsf{Q}$ is given by~\eqref{NCProfile} with
$\gamma\in\mathbb{R}$ and $\beta=[2\lambda(1+\sigma\lambda)]^{-1}>0$.
Conversely, each of these profiles gives a traveling wave.
\end{Mainthm}

The assumption on $q_{\Psi}$ alone gives $\Psi\in L^\infty_{\mathrm{loc}}$
and $(\mathbb{H}q_{\Psi})'\in L^2_{\mathrm{loc}}$ (see the proof of
Lemma~\ref{TWLocalCurrent}). Thus the integral in~\eqref{TWWeakForm}
is well defined without assuming that $\Psi\in H^1_{\mathrm{loc}}$ or $q_{\Psi}'\in L^2$.
Since $|\Psi(x)|\to1$ as $|x|\to+\infty$, we have $\Psi'\in L^2$
if and only if $\xi=0$. In case~\textup{(ii)}, changing $\xi$ at fixed
$\mathsf{Q}$ leaves the density $r=|\Psi|^2$ unchanged. The current
recovers $\xi$ even if $\Psi$ has a zero. Indeed, we have
\[
 \mathrm{Im}(\overline{\Psi}\,\Psi')-\xi
   =\tfrac c2(r-1)+\tfrac{\sigma}{2}(r^2-1)\in H^1,\qquad
 \xi=\lim_{x\to\pm\infty}\mathrm{Im}(\overline{\Psi(x)}\,\Psi'(x)).
\]
For fixed $\sigma,c,\omega$, the admissible roots of $\lambda^2=c^2/4-\omega$
determine all profiles of nonconstant modulus in the class of
Theorem~\ref{TWDensityMain} up to translation and phase rotation,
with $\xi=c/2-\lambda$ (Remark~\ref{TWNumber}).
For a fixed $\mathsf{Q}$ in case~\textup{(ii)}, exactly two choices of $\xi$
give pure traveling waves ($\omega=0$). They are $\xi=0$ and $\xi=-2\lambda$,
with velocities $2\lambda$ and $-2\lambda$, respectively
(Corollary~\ref{TWSecondtype}). Taking $\xi=-\lambda$
gives a standing wave of frequency $-\lambda^2$ with profile
$e^{-i\lambda x}\mathsf{Q}(x)\notin\mathcal{Z}^1$
(Proposition~\ref{TWGalileanprop} and Remark~\ref{TWBoostchirality}).

For fixed $\sigma$ and $\xi$, the velocity $c$ in case~\textup{(ii)} determines
$\lambda=c/2-\xi$ and hence the width $\beta$. The converse can fail
even for $\xi=0$ (Table~\ref{tabSigns}).

\noindent\textbf{Orbital stability on the unit background.}
We first take $\xi=0$. Corollary~\ref{StabCarrier} extends the results to
any fixed $\xi$ in the demodulated metrics on $e^{i\xi x}\mathcal{M}^j_+$,
$j=1,2$. Setting $\alpha=\gamma=0$ in~\eqref{NCProfile}, we write
\begin{equation}\label{ShortStabilityProfile}
 \mathsf{Q}_{\lambda}^{(\sigma)}(x)
 :=1-\frac{i}{\lambda(x+i\beta)},\qquad
 \beta=\frac{1}{2\lambda(1+\sigma\lambda)},\qquad
 V_{\lambda}^{(\sigma)}:=\mathsf{Q}_{\lambda}^{(\sigma)}-1\in H^\infty_+.
\end{equation}
Let $D:=-i\partial_x$ and let $\Pi=\Pi_{\geq 0}$ be the orthogonal
projection of $L^2$ onto $L^2_+$. For $u\in L^\infty$, we define
the Toeplitz operator $\mathbf{T}_u$ on $L^2_+$ by $\mathbf{T}_u f:=\Pi(uf)$.
For such $u$, the chiral Lax operator is
\begin{equation}\label{introChiralL}
 \mathbf{L}_{u}^{(\sigma)}
 :=D-\sigma\mathbf{T}_{u}\mathbf{T}_{\overline{u}},
 \qquad \mathrm{Dom}(\mathbf{L}_{u}^{(\sigma)})=H^1_+.
\end{equation}
For $u=\mathsf{Q}_\lambda^{(\sigma)}$, Proposition~\ref{NCChiralSpectrum}
gives a single simple eigenvalue $\lambda=c/2$ and essential spectrum
$[-\sigma,+\infty)$.
As observed by Chen and Pelinovsky~\cite[Remark~7]{ChenPelinovsky},
$\lambda$ is discrete for all dark solitary waves and for the
anti-dark solitary waves with $\lambda<-1$, and embedded for the
anti-dark solitary waves with $\lambda>0$.

For $j\in\mathbb{N}_+$ and $\varnothing\ne S\subset\mathcal{M}^j$, we set
\begin{equation}\label{StabDistanceToSet}
 \mathsf{d}_{\mathcal{M}^j}(u,S)
 :=\inf_{g\in S}\mathsf{d}_{\mathcal{M}^j}(u,g),
 \qquad \forall u\in\mathcal{M}^j,
\end{equation}
where the metric is given by~\eqref{prelimMetric}. For a profile
$\mathsf{Q}\in\mathcal{M}^j$, we take $S$ to be its orbit under phase
rotations and translations, defined by
\begin{equation}\label{ShortSolitaryOrbit}
 \mathcal{O}(\mathsf{Q})
 :=\bigl\{e^{i\alpha}\mathsf{Q}(\cdot-\gamma):
              (\alpha,\gamma)\in\mathbb{T}\times\mathbb{R}\bigr\}.
\end{equation}
For $\mathsf{Q}$ as in~\eqref{ShortStabilityProfile}, every element of
$\mathcal{O}(\mathsf{Q})$ is a traveling wave profile with velocity
$2\lambda$. In Subsection~\ref{StabAffineConservationSection}, we deduce local
well-posedness in $\mathcal{M}^2_+$ for both signs from the local theory of Akahori,
Badreddine, Ibrahim and Kishimoto~\cite[Corollary~1.2]{ABIK} and the preservation of chirality.

\begin{Mainthm}[Orbital Stability of Dark and Anti-Dark Solitary Waves]
\label{ShortStableBranches}
Let $\mathsf{Q}_{\lambda}^{(\sigma)}$
be given by~\eqref{ShortStabilityProfile}. Assume that one of the
following two conditions holds.
\[
 \begin{array}{@{}l@{\qquad}l@{\qquad}l@{}}
 \text{\normalfont (i) Defocusing equation} & \sigma=-1,\quad 0<\lambda<1
     & \text{\normalfont (dark solitary waves)},\\[3pt]
 \text{\normalfont (ii) Focusing equation} & \sigma=1,\quad \lambda<-1
     & \text{\normalfont (anti-dark solitary waves)}.
 \end{array}
\]
Then for every $j\in\{1,2\}$ and
$\varepsilon>0$, there exists $\delta=\delta(\varepsilon,j,\sigma,\lambda)>0$
such that if $u_0\in\mathcal{M}^2_+$ satisfies
\begin{equation}\label{StabSmallInitialData}
 \mathsf{d}_{\mathcal{M}^j}
   \bigl(u_0,\mathcal{O}(\mathsf{Q}_{\lambda}^{(\sigma)})\bigr)<\delta ,
\end{equation}
then the solution to~\eqref{CMdNLSintro} with $u(0)=u_0$ exists globally
in time, belongs to $\mathcal{C}(\mathbb{R};\mathcal{M}^2_+)$ and satisfies
\begin{equation}\label{StabUniformOrbit}
 \sup_{t\in\mathbb{R}}\mathsf{d}_{\mathcal{M}^j}
   \bigl(u(t),\mathcal{O}(\mathsf{Q}_{\lambda}^{(\sigma)})\bigr)
 <\varepsilon .
\end{equation}
In particular, the result holds for the black solitary wave
$\mathsf{Q}_{1/2}^{(-1)}(x)=x/(x+2i)$ shown in Figure~\ref{figDarkDensity}.
\end{Mainthm}

For $j=1$, $\delta$ is independent of $\|u_0\|_{\mathcal{Z}^2}$.
For $j=2$ we obtain stability in the metric of $\mathcal{M}^2$.
Thus, for the defocusing equation, Theorem~\ref{NCMain} answers the
classification question in $E$, while Theorem~\ref{ShortStableBranches}
treats orbital stability for data in $E_+$. Stability under arbitrary
perturbations in $E$ is left open. For data in $1+H^2_+$,
Proposition~\ref{StabAffineStable} gives $H^j$ stability up to translations alone.

Matsuno~\cite{Matsuno2001} studied the linear stability of multiple
dark solitary waves by means of squared eigenfunctions. For the defocusing equation, Chen and Pelinovsky~\cite{ChenPelinovsky}
proved nonlinear stability of the constant background under periodic
perturbations.
Theorem~\ref{ShortStableBranches} concerns nonconstant solitary waves
on the real line and allows the mass relative to the limiting
constant to vary.

For the one-dimensional Gross--Pitaevskii equation, B\'ethuel,
Gravejat, Saut and Smets~\cite[Theorems~2 and~4]{BGSS} proved
orbital stability of the black soliton by minimizing the energy
at fixed untwisted momentum. Their metric measures the uniform
difference on each fixed bounded interval. In~\eqref{prelimMetric}
the uniform norm is taken on the whole line. For data in
$\mathcal{M}^2_+$ sufficiently close to the solitary-wave orbit in
$L^\infty$, Lemma~\ref{StabRecoverPhase} yields a common limiting phase
at both ends.

\noindent\textbf{Orbital instability on the unit background.}
We return to the two anti-dark solitary waves with initial
density~\eqref{introSameDensity}. For a fixed $\beta>0$,
equation~\eqref{NCParameters} gives
\begin{equation}\label{introOpposite}
 \lambda_\pm=\frac{-1\pm\sqrt{1+2/\beta}}{2},\qquad
 \mathsf{Q}_\pm:=\mathsf{Q}_{\lambda_\pm}^{(1)}\in 1+H^\infty_+.
\end{equation}
Since $\lambda_-<-1$, the wave traveling to the left is orbitally
stable by Theorem~\ref{ShortStableBranches}. For the wave traveling
to the right, the eigenvalue $\lambda_+>0$ is embedded in the
essential spectrum $[-1,+\infty)$.

By~\eqref{NCDensity}, both waves have total density excess $2\pi$.
Their masses relative to the background, however, lie on opposite
sides of $2\pi$. Indeed, by~\eqref{NCAffineMass}, we have
\[
 \|\mathsf{Q}_{-}-1\|_{L^2}^2<2\pi<\|\mathsf{Q}_{+}-1\|_{L^2}^2 .
\]
At their respective masses, $\mathsf{Q}_{-}-1$ is a global minimizer
of the first spectral moment~\eqref{StabFirstMomentDefinition}
and $\mathsf{Q}_{+}-1$ is a saddle point
(Propositions~\ref{StabGroundStates} and~\ref{StabConstrainedSaddle}).
Does fixing the mass $\|\mathsf{Q}_{+}-1\|_{L^2}^2$ suffice to
ensure orbital stability of $\mathsf{Q}_{+}$?

\begin{samepage}
\begin{Mainthm}[Orbital Instability of Anti-Dark Solitary Waves with Positive Velocity]
\label{ShortPositiveBranchInstability}
Let $\sigma=1$ and $\lambda>0$. For any integer $m\geq2$ and any
$\delta>0$, there exists $u_0\in1+H^\infty_+$ satisfying
\begin{align}
 \|u_0-\mathsf{Q}_{\lambda}^{(1)}\|_{H^m}
 +\mathsf{d}_{\mathcal{M}^1}(u_0,\mathsf{Q}_{\lambda}^{(1)})
 &<\delta,\label{StabSmallInitialPerturbation}\\
 \|u_0-1\|_{L^2}^2
 =\|\mathsf{Q}_{\lambda}^{(1)}-1\|_{L^2}^2
 &=2\pi(1+\lambda^{-1}),\label{StabEqualInitialMass}
\end{align}
such that the maximal chiral solution $u$ of~\eqref{CMdNLSintro}
with $u(0)=u_0$ and
$u-1\in\mathcal{C}((T^-,T^+);H^2_+)\cap\mathcal{C}^1((T^-,T^+);L^2_+)$
satisfies
\begin{equation}\label{StabPositiveEscape}
 \liminf_{t\uparrow T^+}
 \inf_{g\in\mathcal{O}(\mathsf{Q}_{\lambda}^{(1)})}
                  \|u(t)-g\|_{L^\infty}
       \geq 2\max(1,\lambda).
\end{equation}
Moreover, $T^-=-T^+$ and the lower bound in~\eqref{StabPositiveEscape}
also holds as $t\downarrow T^-$ for the same solution.
In particular, there exists $T\in(0,T^+)$ such that
$\mathsf{d}_{\mathcal{M}^1}
(u(T),\mathcal{O}(\mathsf{Q}_{\lambda}^{(1)}))>1$.
\end{Mainthm}
\end{samepage}

For $0<\vartheta<1$, the initial data $u_{0,\vartheta}$ in~\eqref{StabMassPreservingCurve}
preserve the affine mass~\eqref{StabEqualInitialMass}. Their total density excess, however, satisfies
\mbox{$\int_{\mathbb{R}}(|u_{0,\vartheta}|^2-1)\,\mathrm{d}x=2\pi(1-\vartheta)$}.
Smallness in~\eqref{StabSmallInitialPerturbation} for $m=2$ implies smallness
in $\mathsf{d}_{\mathcal{M}^2}$. Thus instability holds in both metrics of
Theorem~\ref{ShortStableBranches} within the lifespan of the perturbed
solution, even if $T^+<+\infty$.

\noindent\textbf{Comparison of the focusing and defocusing equations.}
For the focusing CMdNLS equation, the two anti-dark waves
in~\eqref{introOpposite} have the same initial density, yet only the
left-moving wave is orbitally stable. For the defocusing CMdNLS
equation, the two dark waves with the same center and width $\beta>2$
have the same initial density. They travel to the right at different
speeds and are both orbitally stable (Table~\ref{tabSigns}).
At $\beta=2$, the two branches meet at the black solitary wave.

\begin{table}[!ht]
\centering
\small
\renewcommand{\arraystretch}{1.25}
\setlength{\tabcolsep}{3pt}
\begin{tabularx}{\linewidth}{@{}l*{3}{>{\centering\arraybackslash}X}@{}}
\toprule
 & \multicolumn{2}{c}{Focusing, $\sigma=1$} & Defocusing, $\sigma=-1$\\
\cmidrule(lr){2-3}\cmidrule(l){4-4}
Profile & Anti-dark & Anti-dark & Dark\\
$\lambda=c/2$ & $(-\infty,-1)$ & $(0,+\infty)$ & $(0,1)$\\
Velocity $c$ & $(-\infty,-2)$ & $(0,+\infty)$ & $(0,2)$\\
Width parameter $\beta$ & $[2\lambda(1+\lambda)]^{-1}$ & $[2\lambda(1+\lambda)]^{-1}$
 & $[2\lambda(1-\lambda)]^{-1}$\\
$|\mathsf{Q}(x)|^2-1$ &
 $2\beta/((x-\gamma)^2+\beta^2)$ & $2\beta/((x-\gamma)^2+\beta^2)$
 & $-2\beta/((x-\gamma)^2+\beta^2)$\\
$|\mathsf{Q}(\gamma)|$ & $-1-2\lambda$ & $1+2\lambda$ & $|1-2\lambda|$\\
Real zeros & None & None & One iff $\lambda=1/2$\\
$\int_{\mathbb{R}}(|\mathsf{Q}|^2-1)\,\mathrm{d}x$ & $2\pi$ & $2\pi$ & $-2\pi$\\
$\|\mathsf{Q}-\mathsf{Q}(\infty)\|_{L^2}^2$
 & $2\pi(1+1/\lambda)<2\pi$ & $2\pi(1+1/\lambda)>2\pi$ & $2\pi(1/\lambda-1)$\\
\midrule
Essential spectrum & $[-1,+\infty)$ & $[-1,+\infty)$ & $[1,+\infty)$\\
Simple eigenvalue $\lambda$ & Discrete & Embedded & Discrete\\
First moment at fixed mass & Global minimum & Saddle point & Global minimum\\
\textbf{Orbital stability} & \textbf{Stable} & \textbf{Unstable} & \textbf{Stable}\\
\bottomrule
\end{tabularx}
\caption{Solitary waves in $\mathcal{Z}^1$ on the unit background. The spectral data refer
to the chiral Lax operator~\eqref{introChiralL}. For the first spectral
moment, we take $\mathsf{Q}(\infty)=1$ and fix $\|\mathsf{Q}-1\|_{L^2}^2$
as in Propositions~\ref{StabGroundStates} and~\ref{StabConstrainedSaddle}.
The last row refers to initial data in $\mathcal{M}^2_+$ and to both
metrics $\mathsf{d}_{\mathcal{M}^j}$, $j=1,2$, in
Theorems~\ref{ShortStableBranches} and~\ref{ShortPositiveBranchInstability}.}
\label{tabSigns}
\end{table}

\Needspace{10\baselineskip}
Two profiles in~\eqref{NCProfile} with the same density share a pole.
In Subsection~\ref{NCComparisonSigns} we show that their chiral Lax
operators can differ only on the corresponding eigenline.

\begin{cor}[Solitary waves with the same density]\label{corSameDensity}
Let $\mathsf{Q}_1,\mathsf{Q}_2$ be two profiles given by~\eqref{NCProfile}
with the same $\sigma$, $\beta$ and $\gamma$, and with distinct
parameters $\lambda_1,\lambda_2$. For $z=\gamma-i\beta$, let
$k_z:=\sqrt{\beta/\pi}\,(\cdot-z)^{-1}\in H^\infty_+$. Then we have
\begin{equation}\label{spSameDensityDifference}
 \bigl(\mathbf{L}_{\mathsf{Q}_1}^{(\sigma)}
      -\mathbf{L}_{\mathsf{Q}_2}^{(\sigma)}\bigr)f
 =(\lambda_1-\lambda_2)\langle f,k_z\rangle_{L^2_+}\, k_z\in L^2_+,
 \qquad \forall f\in H^1_+ .
\end{equation}
The difference extends uniquely to a bounded rank-one operator on
$L^2_+$ of norm $|\lambda_1-\lambda_2|$.
\end{cor}

\noindent\textbf{Orbital instability on the zero background.}
By Theorem~\ref{NCMain}\textup{(i)}, only the focusing equation
admits nontrivial traveling waves in $H^1$. Unlike anti-dark waves at
zero carrier frequency, bright waves can have any width at a
prescribed velocity (Table~\ref{tabBackgrounds} in
Subsection~\ref{ZBComparison}). For $\beta>0$ and $\lambda\in\mathbb{R}$, we set
\begin{equation}\label{StabBrightProfile}
 \mathsf{Q}_{\beta}^{\mathrm{br}}(x)
 :=\frac{\sqrt{2\beta}}{x+i\beta},\quad \mathsf{Q}_{\beta}^{\mathrm{br}}\in H^\infty_+,\qquad
 \mathbf{u}_{\beta,\lambda}^{\mathrm{br}}(x)
 :=e^{i\lambda x}\mathsf{Q}_{\beta}^{\mathrm{br}}(x),\quad
 \mathbf{u}_{\beta,\lambda}^{\mathrm{br}}\in H^\infty.
\end{equation}
We consider both the orbit of a single wave and the family of all
nontrivial traveling wave profiles in $H^1$. We write
\begin{equation}\label{StabBrightFamily}
 \begin{split}
 \mathcal{O}_{\beta,\lambda}^{\mathrm{br}}
 &:=\bigl\{e^{i\alpha}\mathbf{u}_{\beta,\lambda}^{\mathrm{br}}
         (\cdot-\gamma):
         (\alpha,\gamma)\in\mathbb{T}\times\mathbb{R}\bigr\},\\
 \mathcal{S}^{\mathrm{br}}
 &:=\bigcup_{\beta>0,\ \lambda\in\mathbb{R}}
                         \mathcal{O}_{\beta,\lambda}^{\mathrm{br}} .
 \end{split}
\end{equation}
For $f\in L^2$ and $\varnothing\ne S\subset L^2$, we write
$\operatorname{dist}_{L^2}(f,S):=\inf_{g\in S}\|f-g\|_{L^2}$.
Every element of $\mathcal{S}^{\mathrm{br}}$ has squared $L^2$ norm
$2\pi$. A perturbation which slightly decreases this quantity gives
the following result.

\Needspace{12\baselineskip}
\begin{samepage}
\begin{Mainthm}[Orbital Instability of Bright Solitary Waves]
\label{ShortBrightFixedScaleInstability}
Fix $\sigma=1$, $\beta>0$ and $\lambda\in\mathbb{R}$.
For every $\varepsilon\in(0,1)$ there exists a global solution
$u_\varepsilon$ of~\eqref{CMdNLSintro} with initial datum
\[
 u_{0,\varepsilon}=(1-\varepsilon)
                          \mathbf{u}_{\beta,\lambda}^{\mathrm{br}}\in H^\infty,
 \qquad u_\varepsilon\in\bigcap_{m\geq1}
                 \mathcal{C}(\mathbb{R};H^m).
\]
For any integer $m\geq1$, $u_{0,\varepsilon}$ converges to
$\mathbf{u}_{\beta,\lambda}^{\mathrm{br}}$ in $H^m$
as $\varepsilon\to0^+$. For every fixed $\varepsilon\in(0,1)$, we have
\begin{equation}\label{StabBrightLimit}
 \begin{split}
 \lim_{|t|\to+\infty}\operatorname{dist}_{L^2}
            (u_\varepsilon(t),\mathcal{O}_{\beta,\lambda}^{\mathrm{br}})^2
 &=\lim_{|t|\to+\infty}\operatorname{dist}_{L^2}
            (u_\varepsilon(t),\mathcal{S}^{\mathrm{br}})^2\\
 &=2\pi\bigl(1+(1-\varepsilon)^2\bigr).
 \end{split}
\end{equation}
Consequently, the fixed orbit is unstable in $L^2$ and in each
$H^m$ among smooth solutions. For $\lambda\geq0$, the solitary wave
and the perturbed solutions are chiral, so the fixed orbit is also
unstable in $L^2_+$ and $H^m_+$.
\end{Mainthm}
\end{samepage}

In fact, the limiting distance can be computed for every
$q_0\in H^1_+$ of mass less than $2\pi$. By
Proposition~\ref{propStabBrightSeparation}, the global solution $q$ with $q(0)=q_0$
constructed in~\cite{GL} satisfies
\[
 \lim_{|t|\to+\infty}\operatorname{dist}_{L^2}
      (q(t),\mathcal{S}^{\mathrm{br}})^2=\|q_0\|_{L^2}^2+2\pi .
\]
The proof of~\cite[Corollary~4.4]{SunThreshold} compares the solution
with a single solitary-wave trajectory. In~\eqref{StabBrightLimit},
the comparison profile may vary with time over the entire
family~\eqref{StabBrightFamily}. Even allowing the width to tend to
infinity does not lower the limiting distance.

For global solutions with data in $H^{1,1}=\{f\in H^1:xf\in L^2\}$,
Kim and Kwon~\cite[Theorem~1.1]{KK} obtain scattering below mass
$2\pi$ by soliton resolution. For small $L^2$ data, Hadama~\cite[Theorem~1.3]{Hadama}
proved scattering without a spatial weight. For small chiral data,
Killip, Laurens, Murphy and Vi\c{s}an~\cite[Theorem~1.5]{KLMV} obtain
$L^\infty$ decay of order $|t|^{-1/2}$ for almost every $t$ if $q_0\in L^1$
and an $L^2$ scattering rate of order $|t|^{-1}$ if $xq_0\in L^2$.
The data in Theorem~\ref{ShortBrightFixedScaleInstability} decay like
$1/|x|$ and satisfy neither spatial decay condition. Their masses
approach $2\pi$ as $\varepsilon\to0^+$.

Below mass $2\pi$, the distance formula also follows from scattering
in $L^2_+$~\cite[Theorems~1 and~2]{SunThreshold}, as explained after
Proposition~\ref{propStabBrightSeparation}. We use the explicit flow formula to prove
$L^\infty$ decay and the conserved spectral measure to rule out concentration
on short frequency intervals. This yields asymptotic orthogonality
\eqref{StabUniformTestFunctions} uniformly over translations, modulations
and $L^2$-preserving dilations of any fixed $f\in L^2$.

For global $H^2_+$ solutions of arbitrary mass, it suffices
that the $H^1$ norm remain bounded and that the spectral measure of
$\mathbf{L}_{q_0}^{(1)}$ associated with $q_0$ have no atoms.
At mass $2\pi$, we use scattering to prove instability under
mass-preserving perturbations in Remark~\ref{StabBrightFixedMass}.

In their restricted orbital stability theorem, Hogan and Kowalski~\cite[Theorem~2.1]{HK}
compare the rescaled solution with the ground state. Before choosing the
initial neighborhood, they fix a lower bound $\|u(t)\|_{\dot H^1}\geq c_*>0$
that must hold throughout the lifespan.
For $\lambda=0$, Remark~\ref{StabRestrictedStability} shows that
$\lim_{|t|\to+\infty}\|\partial_x u_\varepsilon(t)\|_{L^2}$ tends to zero
as $\varepsilon\to0^+$. Thus no such bound holds uniformly for all small $\varepsilon$.

\subsection{Strategy of the Proof}\label{secStrategy}

The explicit flow formula applies to chiral solutions, whereas our
classification starts without a Fourier support assumption. We therefore
use the non-chiral Lax pair and a commutator formula for the shift group
on $L^2(\mathbb{R};\mathbb{C})$ to classify the profiles in $\mathcal{Z}^1$.
The first integral used to identify the limiting densities in Theorem~\ref{NCMain}
also gives the frequency $\xi$ for which $e^{-i\xi x}\Psi\in\mathcal{Z}^1$
in Theorem~\ref{TWDensityMain}.

On the unit background, the chirality obtained in
Theorem~\ref{NCMain}\textup{(ii)} allows us to use the chiral Lax
operator. For each solitary wave profile $\mathsf{Q}$ in~\eqref{NCProfile},
the difference $\mathsf{Q}-\mathsf{Q}(\infty)$ is an eigenfunction of
$\mathbf{L}_{\mathsf{Q}}^{(\sigma)}$ with eigenvalue $\lambda=c/2$.
At the affine mass $m=\|\mathsf{Q}-\mathsf{Q}(\infty)\|_{L^2}^2$,
the coefficient of the last square in~\eqref{introDeficit} is positive
precisely when $\lambda$ is a discrete eigenvalue of the chiral Lax
operator. This positivity underlies the variational characterization
used in Theorem~\ref{ShortStableBranches}.
For Theorem~\ref{ShortPositiveBranchInstability}, we remove the embedded
eigenvalue while preserving the mass relative to the background.
For Theorem~\ref{ShortBrightFixedScaleInstability}, we lower the mass of
a bright solitary wave below $2\pi$. In both cases we use the explicit
flow formula for global solutions. If $T^+<+\infty$ in
Theorem~\ref{ShortPositiveBranchInstability}, the continuation criterion
gives the orbital separation directly.

\medskip
\noindent\textbf{Theorem~\ref{NCMain} (Classification of Traveling Waves).}
Testing in the moving frame on any open subinterval of $I$ gives
the same elliptic equation~\eqref{eqProfileD}. Thus the length of
the time interval plays no role in the classification. Taking the
imaginary part of the elliptic equation multiplied by
$\overline{\mathbf{u}}$, we find that the current
$\mathrm{Im}(\overline{\mathbf{u}}\,\mathbf{u}')$ is a quadratic
polynomial $P$ in $r=|\mathbf{u}|^2$. Since $\mathbf{u}'\in H^1$ by elliptic
regularity, the current tends to zero at both ends. By continuity, the
bounded function $r$ must approach a root of $P$ at each end.
If the two limits $r_\pm$ are distinct, a second identity gives
\[
 0=\int_{r_-}^{r_+}P(s)\,\mathrm{d}s
   =-\frac{\sigma}{12}(r_+-r_-)^3 ,
\]
which is impossible. This argument gives no information on the
limiting phases. To determine $\mathbf{u}$ itself, we use the
following spectral property.

Let $u\in\mathcal{Z}^1$. We denote by $\mathbf{m}_u$ the multiplication
operator with symbol $u$. In the non-chiral Lax pair formulation of
equation~\eqref{CMdNLSintro}, we consider the two self-adjoint
operators on $L^2(\mathbb{R};\mathbb{C})$ defined by
\begin{equation}\label{introLaxandK}
 \mathscr{L}_{u}^{(\sigma)}=D-\sigma\mathbf{m}_u\Pi\mathbf{m}_{\overline{u}},
 \qquad
 \mathscr{K}_{u,c}^{(\sigma)}
 =D^2-cD-2\sigma\mathbf{m}_u D\Pi\mathbf{m}_{\overline{u}} .
\end{equation}
Their respective domains are $H^1$ and $H^2$. For $f\in H^1_+$,
the chiral Lax operator in~\eqref{introChiralL} satisfies
$\mathbf{L}_{u}^{(\sigma)}f=\Pi\mathscr{L}_{u}^{(\sigma)}f$.
If $u$ is chiral, we can omit the outer projection, as in~\eqref{spL}.
To see why chirality matters here, let $\Pi_{<0}:=\mathrm{id}-\Pi$.
For any $f\in L^2_+$, we have
\[
 \big\langle(\mathbf{T}_{|u|^2}-\mathbf{T}_{\overline{u}}\mathbf{T}_u)f,
               f\big\rangle_{L^2}
 =\|uf\|_{L^2}^2-\|\Pi(uf)\|_{L^2}^2
 =\|\Pi_{<0}(uf)\|_{L^2}^2.
\]
Here we are testing whether multiplication by $u$ preserves $L^2_+$.
This accounts for the order of the factors in
$\mathbf{T}_u^*\mathbf{T}_u=\mathbf{T}_{\overline{u}}\mathbf{T}_u$,
which is the reverse of that in~\eqref{introChiralL}.
For a general $u\in\mathcal{Z}^1$, the product $uf$ may have negative frequencies.

The semigroup method developed in~\cite[Subsection~3.4]{SunCMdNLSfocHZ} involves
commutator estimates between the Lax--Beurling shift semigroup and
Toeplitz operators on $L^2_+$. Here we use the shift group
$(\mathcal{V}_\eta)_{\eta\in\mathbb{R}}$ on the full space,
where $\mathcal{V}_\eta f(x)=e^{-i\eta x}f(x)$. Since this group
commutes with multiplication operators and the function
$\xi\mapsto\max\{\xi,0\}$ is Lipschitz continuous, we have
\begin{equation}\label{introCommutator}
 \lim_{\eta\to0}\frac{1}{\eta}
       [\mathcal{V}_\eta,\mathscr{K}_{u,c}^{(\sigma)}]f
       =(2\mathscr{L}_{u}^{(\sigma)}-c)f
       \quad\text{in } H^1,\qquad \forall f\in H^2 .
\end{equation}
We refer to Lemma~\ref{opModulation} for the general statement.
In particular, neither the elliptic equation nor a boundary condition
is used to establish~\eqref{introCommutator}.

Now let $\mathbf{u}\in\mathcal{Z}^1$ be a solution of the elliptic
equation~\eqref{eqProfileD} associated with~\eqref{eqAnsatz}.
By Proposition~\ref{propGeneralRegularity}, $\mathbf{u}\in\mathcal{Z}^\infty$.
Thus~\eqref{opKLzero} gives
$[\mathscr{K}_{\mathbf{u},c}^{(\sigma)},
  \mathscr{L}_{\mathbf{u}}^{(\sigma)}]=0$ on $H^3$.
Let $f$ and $g$ belong to the eigenspace of
$\mathscr{K}_{\mathbf{u},c}^{(\sigma)}$ associated with an eigenvalue $\nu$.
The eigenvalue equation and
\eqref{eqZhidkovMultiplier} give $f,g\in H^3$. Taking the inner product
of~\eqref{introCommutator} with $g$ gives zero on the left.
By the commutation relation, $2\mathscr{L}_{\mathbf{u}}^{(\sigma)}-c$
preserves this eigenspace. Taking
$g=(2\mathscr{L}_{\mathbf{u}}^{(\sigma)}-c)f$, we obtain
\begin{equation}\label{introKernelInclusion}
 \operatorname{Ker}(\mathscr{K}_{\mathbf{u},c}^{(\sigma)}-\nu)
 \subset\operatorname{Ker}(\mathscr{L}_{\mathbf{u}}^{(\sigma)}-c/2),
 \qquad\forall\nu\in\mathbb{R}.
\end{equation}
The domain questions in this argument are settled in
Proposition~\ref{opEigenspace}. In particular, one does not have to
assume that $xf\in L^2$ for an eigenfunction $f$.

If $\mathbf{u}\in H^1$, we can take $f=\mathbf{u}$ and
$\nu=-\omega$ in~\eqref{introKernelInclusion}. On the unit background
$\omega=0$, and we write $\mathsf{Q}=\mathbf{u}$ and $\lambda=c/2$.
Since $\mathsf{Q}\notin L^2$ but $|\mathsf{Q}|^2-1\in L^4$ by Proposition~\ref{propSameLimits},
we use the $L^4$ extension of $\Pi$ in~\eqref{eqLpProjection} to define
\begin{equation}\label{introVector}
 w=\Pi(|\mathsf{Q}|^2-1)\in L^4\cap\mathcal{Z}^\infty_+,\qquad
 g=D\mathsf{Q}-\sigma\mathsf{Q}w\in L^4\cap\mathcal{Z}^\infty .
\end{equation}
For $\mathsf{Q}\in\mathcal{M}^1$, we prove that
$g\in H^2$ and $\mathscr{K}_{\mathsf{Q},c}^{(\sigma)}g=0$, whence
$\mathscr{L}_{\mathsf{Q}}^{(\sigma)}g=\lambda g\in L^2$.

For $\mathsf{Q}\in\mathcal{Z}^1$, a difficulty arises when
$\lambda=-\sigma$. The first integral then gives only
$|\mathsf{Q}|^2-1\in L^4$. Without assuming that $g\in L^2$, we use
the cutoffs $\chi_\epsilon$ in~\eqref{eqChiralCutoff} to prove that
$(\mathscr{L}_{\mathsf{Q}}^{(\sigma)}-\lambda)(\chi_\epsilon g)$
converges in $L^2$ as $\epsilon\to0^+$. Lemma~\ref{lemExtendedKernel}
then shows that the limit is zero. We can therefore use
$Dg-\sigma\mathsf{Q}\Pi(\overline{\mathsf{Q}}g)=\lambda g\in L^4\cap\mathcal{Z}^\infty$
for every velocity. On the zero background, we also use Lemma~\ref{lemExtendedKernel}
to prove $\mathbf{u}\in L^2$ when $c=\omega=0$.

Combining the equation for $g$ with the first integral~\eqref{NCCurrent},
we obtain
\[
 h:=Dw-\sigma w^2\in H^\infty_+,\qquad
 \mathsf{Q}Dh-hD\mathsf{Q}+2\lambda\mathsf{Q}h=0\quad\text{in }H^\infty.
\]
On a half-line where $|\mathsf{Q}|\geq1/2$, the modulus of
$h/\mathsf{Q}$ is constant. The square integrability of $h$ implies
that this constant is zero. We can now use the uniqueness property
of Hardy functions in Lemma~\ref{lemHardyBoundaryUniqueness}.
This step uses the chirality of $h$. The chirality of
$\mathsf{Q}$ will follow from the Riccati equation $Dw=\sigma w^2\in H^\infty_+$
and the reconstruction of $\mathsf{Q}$ in
Lemma~\ref{lemProfileReconstruction}. This argument applies also to
the black solitary wave, which vanishes at its center.

\medskip
Amick and Toland~\cite{AmiTolActa} used a nonlinear Neumann problem
and a harmonic conjugate to classify Benjamin--Ono profiles.
Here the projection $w=\Pi(|\mathsf{Q}|^2-1)$ combines the density
deviation with its Hilbert transform. Since $2\operatorname{Re}w
=|\mathsf{Q}|^2-1$, solving the Riccati equation determines the density
but leaves the phase to be recovered from the profile equation.

In the zero boundary problem, G\'erard and Lenzmann~\cite[Section~4]{GL}
use a Galilean transformation and a Pohozaev identity to show that the
transformed profile has zero energy. On the unit background, a Galilean
transformation with a nonzero parameter takes a profile in $\mathcal{Z}^1$
out of this space. Moreover, for a nonconstant solitary wave profile
$\mathsf{Q}$, the renormalized energy of its gauge transform equals
$\|g\|_{L^2}^2/2=\pi/(2\beta)$, as we shall verify in
Proposition~\ref{GCRenormalized}. The spectral constraint on $g$
is compatible with this positive energy and retains the velocity in the
first-order equation.

\medskip
\noindent\textbf{Theorem~\ref{TWDensityMain} (Classification under a Condition on the Density).}
In Theorem~\ref{NCMain}, elliptic regularity gives $\mathbf{u}'\in H^1$,
so the current tends to zero. Here $\Psi'$ is initially only a distribution.
Set $r=|\Psi|^2$ and $q_{\Psi}=r-1$. Local Sobolev embedding gives
$\Psi\in L^\infty_{\mathrm{loc}}$, and localization gives
$\mathbb{H}q_{\Psi}\in H^1_{\mathrm{loc}}$. Testing~\eqref{TWWeakForm} in the moving frame gives
\[
 (\Psi'-ic\Psi)'=\omega \Psi+\sigma \Psi\bigl(iq_{\Psi}'-(\mathbb{H}q_{\Psi})'\bigr)
     \in L^2_{\mathrm{loc}}.
\]
Thus $\Psi\in H^2_{\mathrm{loc}}$. The first integral gives
$\mathrm{Im}(\overline{\Psi}\,\Psi')=P(r)$, where
$P(s)=cs/2+\sigma s^2/2+\kappa$ for some $\kappa\in\mathbb R$.

The assumption $q_{\Psi}\in H^1_{\mathrm{loc}}\cap L^2$ alone does not
imply that $q_{\Psi}$ tends to zero at infinity. Multiplying the profile
equation by $\varpi(\cdot-y)^2\overline{\Psi}$ for a suitable cutoff
$\varpi$ and taking real parts after integration by parts, we bound
$\|\Psi'\|_{L^2(y-1,y+1)}$ uniformly in $y$. This gives uniform
continuity of $q_{\Psi}$, hence $r(x)\to1$ as $|x|\to+\infty$.
For $s>0$, we set $B_0(s)=(P(s)/s)^2-cP(s)/s+\omega$.
Choose $R_0>0$ so that $1/2\leq r\leq3/2$ on $\{|x|>R_0\}$.
There the modulus $R=|\Psi|$ satisfies
$R''=R\,B_0(r)-\sigma R(\mathbb H q_{\Psi})'$ by~\eqref{TWAmplitudeTail}.
Translating a test function of integral one to infinity gives $B_0(1)=0$.
The mean value theorem then yields
\[
 |B_0(r)|\leq\left(\max_{1/2\leq s\leq3/2}|B_0'(s)|\right)|q_{\Psi}|
 \qquad\text{on }\{|x|>R_0\}.
\]
By testing the equation for $R$
against a cutoff times $R-1$ and integrating the term involving
$(\mathbb H q_{\Psi})'$ by parts, we obtain $q_{\Psi}'\in L^2$.

The limiting current $\xi=P(1)$ now gives precisely the oscillation
to remove. Indeed, we have
\[
 P(r)-\xi r=(r-1)\left(\tfrac c2-\xi+\tfrac{\sigma}{2}(r+1)\right)\in L^2,\qquad
 |\Psi'-i\xi \Psi|^2
 =\frac{|r'|^2/4+|P(r)-\xi r|^2}{r}\in L^1(\{|x|>R_0\}).
\]
On the remaining compact interval we use local regularity, allowing
zeros of $\Psi$. The inverse Galilean transformation thus gives a
profile in $\mathcal{M}^1$ with velocity $c-2\xi$ and temporal
frequency $\omega+\xi^2-c\xi=B_0(1)=0$.
Theorem~\ref{NCMain}\textup{(ii)} then determines the profile,
including its phase at both ends.

\medskip
\noindent\textbf{Theorem~\ref{ShortStableBranches} (Orbital Stability).}
By Proposition~\ref{NCChiralSpectrum}, we have
\begin{equation}\label{introEigenvector}
 \mathbf{L}_{\mathsf{Q}_\lambda^{(\sigma)}}^{(\sigma)}
        V_\lambda^{(\sigma)}=\lambda V_\lambda^{(\sigma)}\in L^2_+.
\end{equation}
This leads us to consider the spectral measure of
$\mathbf{L}_{u(t)}^{(\sigma)}$ associated with $v(t)=u(t)-1$,
for $u(0)\in1+H^2_+$. Its conservation follows from the Lax equation
applied to the resolvent vector
$(\mathbf{L}_{u(t)}^{(\sigma)}-\nu)^{-1}v(t)$, for any
$\nu\in\mathbb{C}\setminus\mathbb{R}$. This vector belongs to
$H^3_+$ even when $v(t)$ is only in $H^2_+$.

For $v\in H^1_+$ the first moment is
$P_\sigma(v)=\langle\mathbf{L}_{1+v}^{(\sigma)}v,v\rangle_{L^2_+}$.
Formula~\eqref{StabFirstMomentDefinition} extends $P_\sigma$ to
$H^{1/2}_+$, where we study its infimum at fixed mass $m=\|v\|_{L^2}^2>0$.
Let $D^{1/2}$ denote the Fourier multiplier with symbol $\sqrt{\xi}$ on $L^2_+$.
We set $k=m/(2\pi)$ and $a=1-\sigma k$. For $a\ne0$, we have
\begin{equation}\label{introDeficit}
 P_\sigma(v)+\frac{\sigma m}{a}
 =\|D^{1/2}v\|_{L^2}^2-\frac1k\|\Pi(|v|^2)\|_{L^2}^2
  +\frac ak\left\|\Pi(|v|^2)-\frac{\sigma k}{a}v\right\|_{L^2}^2 .
\end{equation}
By the sharp Hardy space inequality~\eqref{StabToeplitzBound} with $f=v$,
the sum of the first two terms on the right is nonnegative for either sign of $a$.
When $a>0$, the last term is also nonnegative, so $P_\sigma(v)\geq-\sigma m/a$.
Equality forces both this sum and the last square to vanish.
Together these conditions give $Dv=-\lambda v^2$ with $\lambda=-\sigma/a$.
This determines the single-pole form of a minimizer, and the mass
constraint fixes its width $\beta=a^2/(2k)$. For
$m=\|V_\lambda^{(\sigma)}\|_{L^2}^2$, we have $a=-\sigma/\lambda$,
so $a>0$ precisely on the two branches in Theorem~\ref{ShortStableBranches}.

On these two branches, we also use the conservation of
$\|(\mathbf{L}_{1+v}^{(\sigma)}-\lambda)^jv\|_{L^2}$ for $j=1,2$.
This quantity vanishes at $V_\lambda^{(\sigma)}$ by~\eqref{introEigenvector}.
Consider a sequence $(v_n)$ in $H^j_+$ for which this quantity tends
to zero and $\|v_n\|_{L^2}^2\to m=\|V_\lambda^{(\sigma)}\|_{L^2}^2$.
Using~\eqref{introDeficit}, we show that, after passing to a subsequence
and translating each $v_n$, we have $v_n\rightharpoonup V$ in $H^1_+$,
where $V\ne0$ satisfies
\[
 DV=-\lambda V^2\in L^2_+,\qquad \Pi(|V|^2)=\frac{\sigma k}{a}V\in H^1_+.
\]
The first equation is again a Riccati equation. The second fixes the
scale of $V$. Thus $\|V\|_{L^2}^2=m$, so no mass is lost at infinity.
We then obtain strong convergence successively in
$L^2$, $H^1$ and, for $j=2$, in $H^2$.

This is a compactness argument in the spirit of Cazenave and
Lions~\cite{CazLions}. For the cubic Szeg\H{o} equation, Pocovnicu
\cite[Theorems~1.2--1.3 and Proposition~1.5]{Poco} classified the
traveling waves and proved their orbital stability. The optimizers
of the sharp interpolation inequality there are of the form
$A/(x-\gamma+i\beta)$. Here the additional square
in~\eqref{introDeficit} determines the residue relative to the
background. Together with the conserved spectral moments, this is
what permits us to recover the whole mass from a single weak limit
without using a profile decomposition.

Badreddine, Killip and Vi\c{s}an~\cite{BKV} proved orbital stability of
Benjamin--Ono multisolitons in $H^s$, $-1/2<s\leq1/2$, by fixing the
negative Lax eigenvalues in a variational problem. In~\eqref{StabMinimum}
we fix only the affine mass $\|u-1\|_{L^2}^2$. For compactness we also
use the second term in~\eqref{StabLyapunov}.
The focusing profiles in~\eqref{introOpposite} share an
eigenline, but $a$ in~\eqref{introDeficit} has opposite signs at their
respective masses. For $m\geq2\pi$, the infimum of $P_1$ at mass $m$ is $-\infty$.

For $a>0$, combining~\eqref{introDeficit} with the conserved higher
moments gives global existence and a uniform bound on $\|u(t)-1\|_{H^2}$
for $u_0\in1+H^2_+$ (Corollary~\ref{StabAffineContinuation}).
This covers all masses in the defocusing case and
masses below $2\pi$ in the focusing case.

It remains to pass from the affine space $1+H^j_+$ to
$\mathcal{M}^j_+$. For $f\in\mathcal{M}^j_+$ sufficiently close
to $\mathsf{Q}_{\lambda}^{(\sigma)}$ in $L^\infty$, we set
$\mathsf{g}=1+f-\mathsf{Q}_{\lambda}^{(\sigma)}\in\mathcal{M}^j_+$. Then $\mathsf{g}$ is bounded away
from zero, $\log|\mathsf{g}|\in L^2$ and $\mathsf{g}'/\mathsf{g}\in L^2_+$. In
Lemma~\ref{StabRecoverPhase}, we use these facts to recover the
unique constant $\mathfrak{b}$ of modulus one such that $\overline{\mathfrak{b}} f\in1+H^j_+$.
In particular, the passage to the affine space does not require
a positive lower bound on $|f|$ at the center of the solitary wave.

\medskip
\noindent\textbf{Theorem~\ref{ShortPositiveBranchInstability}
(Orbital Instability on the Unit Background).}
For $\sigma=1$, it is useful to compare the first moments on the
two backgrounds. At mass $2\pi$ the momentum of G\'erard and Lenzmann
\cite{GL} is nonnegative on $H^1_+$ and vanishes on every rescaling
of the ground state. On the unit background, the first moment
contains two additional terms, $-2\pi$ and
$-2\operatorname{Re}\langle v,\Pi(|v|^2)\rangle_{L^2}$.
Taking $v=i\mathsf{Q}_{\beta^\prime}^{\mathrm{br}}\in H^\infty_+$ and letting $\beta^\prime\to0^+$,
we obtain $\inf_{\|v\|_{L^2}^2=2\pi}P_1(v)=-\infty$
by~\eqref{StabCriticalBubble}. For $m>2\pi$, the corresponding
$V_\lambda^{(1)}$ is a constrained saddle point of $P_1$
by Proposition~\ref{StabConstrainedSaddle}.

The saddle point property alone does not imply orbital instability.
To prove Theorem~\ref{ShortPositiveBranchInstability}, we vary the pole and
residue of $\mathsf{Q}_{\lambda}^{(1)}$ along the curve~\eqref{StabMassPreservingCurve},
keeping $\|u_{0,\vartheta}-1\|_{L^2}^2$ fixed. For $0<\vartheta<1$,
a quadratic form estimate excludes eigenvalues at or below $-1$.
A left shift in the Fourier variable rules out eigenvalues above
$-1$ (Lemma~\ref{StabOnePoleEmpty}). If $T^+=+\infty$, we can thus
apply the following decay result with $a_0=1$.

Let $a_0\in\mathbb{C}$ and $u_0\in a_0+H^2_+$. Suppose that the chiral
solution $u$ with $u(0)=u_0$ exists for all $t>0$ and that $u_0-a_0$ is orthogonal to the pure
point spectral subspace of $\mathbf{L}_{u_0}^{(1)}$. In Lemma~\ref{StabPoissonDecay},
we use the explicit flow formula~\cite[Corollary~1.4, formula~(1.23)]{SunCMdNLSfocHZ}
to prove that for every $y>0$ the Poisson integral $\underline{u}$ satisfies
\begin{equation}\label{introDecay}
 \lim_{t\to+\infty}\sup_{x\in\mathbb{R}}
       |\underline{u}(t,x+iy)-a_0|=0.
\end{equation}
For $a_0=1$, we compare this limit with the Poisson integral of each
profile on the orbit. At height $y$, the closure of the range of the
latter integral is a circle by~\eqref{StabCircleIdentity}.
By the $L^\infty$ contraction property of the Poisson integral, the
distance from $u(t)$ to the profile is at least the maximum distance
from $1$ to a point on this circle minus the error in~\eqref{introDecay}.
The error is independent of phase and translation. We may therefore
take the infimum over the orbit before letting $t\to+\infty$ and then
$y\to0^+$, which gives~\eqref{StabPositiveEscape}. If $T^+<+\infty$,
a continuation argument gives the separation directly.

\medskip
\noindent\textbf{Theorem~\ref{ShortBrightFixedScaleInstability}
(Orbital Instability on the Zero Background).}
For $q_0\in H^2_+$, the spectral measure of $\mathbf{L}_{q_0}^{(1)}$
associated with $q_0$ has total mass $\|q_0\|_{L^2}^2$.
In the representation of Frank and Read~\cite[Lemma~9.3 of the preprint, v2]{FrankRead},
each eigenvalue contributes an atom of mass $2\pi$, as also follows
from the eigenfunction identity of G\'erard and Lenzmann~\cite[Proposition~5.1]{GL}.
Thus $\|q_0\|_{L^2}^2<2\pi$ rules out eigenvalues. In this case,
the uniform $H^1$ bound of~\cite[Theorem~1.1]{GL} allows us to pass
from~\eqref{introDecay} with $a_0=0$ to uniform decay on the real
line by letting $y\to0^+$ after $t\to+\infty$.
In Proposition~\ref{propStabBrightSeparation} we extend the argument
to $H^1_+$ data by approximation at each fixed time.
\par
To see why uniform decay alone does not suffice, we take
$g_n\in\mathcal{O}_{\beta_n,\lambda_n}^{\mathrm{br}}$ with $\beta_n\to+\infty$.
Then $\|g_n\|_{L^\infty}\to0$, but almost all the mass lies in a shrinking
frequency interval. Indeed, setting $\ell_n:=\beta_n^{-1/2}$ and using
\eqref{StabBrightProfile} and~\eqref{eqHardyRiccatiFourier}, we obtain
\[
 \frac{1}{2\pi}\int_{\mathbb{R}\setminus[\lambda_n,\lambda_n+\ell_n]}
        |\widehat{g_n}(\xi)|^2\,\mathrm{d}\xi
 =2\pi e^{-2\beta_n \ell_n}\longrightarrow0 .
\]
As the interval moves with the modulation, we must rule out such
concentration uniformly in its center. For the chiral solution $q$
we prove~\eqref{StabShortFrequencyIntervals} by comparing the spectral measures
of $D$ and $\mathbf{L}_{q(t)}^{(1)}$ associated with $q(t)$, using the
absence of atoms in the latter measure. This gives asymptotic orthogonality
to all translates, modulations and $L^2$-preserving dilations of any fixed
$L^2$ function as in~\eqref{StabUniformTestFunctions}. A Galilean transformation
then gives the result for every modulation parameter $\lambda$.

\Needspace{10\baselineskip}
\subsection{Organization of the Paper}

\textbf{Section~\ref{secPreliminaries}} develops the non-chiral Lax pair
and the two commutator formulas. For weak solutions of the profile equation,
we prove~\eqref{introKernelInclusion} and show that the modulus has the same
limit at both ends. We also recall the Poisson integral and prove two
uniqueness results.

\textbf{Section~\ref{secNonzero}} proves Theorem~\ref{NCMain}\textup{(ii)}
and gives the spectral decomposition of the chiral Lax operator.
In Subsection~\ref{TWGalilean} we recover the carrier frequency and
prove Theorem~\ref{TWDensityMain}. In Subsection~\ref{NCComparisonSigns}
we compare solitary waves with the same initial density and prove
Corollary~\ref{corSameDensity}.
\textbf{Section~\ref{ZBSection}} proves Theorem~\ref{NCMain}\textup{(i)}.

\textbf{Section~\ref{secShortOrbitalStability}} combines conservation of the
spectral measure with a variational argument to prove Theorem~\ref{ShortStableBranches}.
\textbf{Section~\ref{secInstability}} proves Theorems~\ref{ShortPositiveBranchInstability}
and~\ref{ShortBrightFixedScaleInstability} using the explicit flow formula for global solutions.

\textbf{Appendix~\ref{GCSection}} examines the gauge transform and
the Pohozaev identity for both backgrounds.

\setlength{\abovedisplayskip}{7.3pt plus 2pt minus 3pt}
\setlength{\belowdisplayskip}{7.3pt plus 2pt minus 3pt}
\section{Notation and Preliminaries}\label{secPreliminaries}

We first write~\eqref{CMdNLSintro} in terms of the Szeg\H{o} projector
and relate Definition~\ref{defWeak} to the Hardy--Zhidkov flow.
The non-chiral Lax pair and two commutator formulas, one for the shift
group on $L^2$ and one for the profile equation, then yield a spectral
property common to both backgrounds.

Unless otherwise stated, we treat both signs of $\sigma$ together.
Constants may vary from line to line. We denote numerical constants
by $C$ and indicate any dependence on parameters by subscripts,
by explicit arguments or in the text.

\subsection{Sobolev Spaces, Zhidkov Spaces and Hardy Spaces}\label{prelimFunctionSpaces}

We set $\mathbb{N}:=[0,+\infty)\cap\mathbb{Z}$,
$\mathbb{N}_+:=\mathbb{N}\setminus\{0\}$,
$\mathbb{R}_+:=[0,+\infty)$ and $\mathbb{R}_+^*:=(0,+\infty)$.
We denote by $\mathbb{T}:=\mathbb{R}/(2\pi\mathbb{Z})$ the one-dimensional
torus and by $\mathbb{C}_\pm:=\{z\in\mathbb{C}:\pm\operatorname{Im}z>0\}$
the upper and lower half-planes, respectively. Unless otherwise specified,
all the function spaces considered below are defined on $\mathbb{R}$
with values in $\mathbb{C}$. We use the abbreviations
$L^p=L^p(\mathbb{R};\mathbb{C})$ and $H^s=H^s(\mathbb{R};\mathbb{C})$.

We denote by $\mathscr{S}'$ the space of tempered distributions.
Our normalization of
the Fourier transform $\mathscr{F}$ is given by
\begin{equation}\label{eqFourierConvention}
 \widehat{f}(\xi)=\int_{\mathbb{R}}e^{-ix\xi}f(x)\,\mathrm{d}x,
 \qquad
 f(x)=\frac{1}{2\pi}\int_{\mathbb{R}}e^{ix\xi}\widehat{f}(\xi)\,\mathrm{d}\xi,
 \qquad \forall f\in\mathscr{S}.
\end{equation}
We use the same notation for its extensions to $L^2$ and $\mathscr{S}'$.
The inner product is linear in the first variable and conjugate-linear
in the second one. By the Plancherel identity, we have
\begin{equation}\label{eqPlancherel}
 \langle f,g\rangle_{L^2}
 =\int_{\mathbb{R}}f(x)\overline{g(x)}\,\mathrm{d}x
 =\frac{1}{2\pi}\int_{\mathbb{R}}\widehat{f}(\xi)
       \overline{\widehat{g}(\xi)}\,\mathrm{d}\xi,
 \qquad \forall f,g\in L^2.
\end{equation}
We write $\langle\xi\rangle:=(1+\xi^2)^{1/2}$. For $s\in\mathbb{R}$, the Sobolev
space $H^s$ consists of the tempered distributions $f$ such that
$\langle\xi\rangle^s\widehat{f}\in L^2$. We set
\begin{equation}\label{SoboHsintro}
 \|f\|_{H^s}^2:=\frac{1}{2\pi}\int_{\mathbb{R}}\langle\xi\rangle^{2s}
              |\widehat{f}(\xi)|^2\,\mathrm{d}\xi,
 \qquad H^\infty:=\bigcap_{n\in\mathbb{N}_+}H^n.
\end{equation}

For any $p\in[1,+\infty]$, we denote by $L^p_+$ and $L^p_-$ the filtered
$L^p$-spaces
\[
 L^p_+:=\{f\in L^p:\operatorname{supp}\widehat{f}\subset[0,+\infty)\},
 \qquad
 L^p_-:=\{f\in L^p:\operatorname{supp}\widehat{f}\subset(-\infty,0]\}.
\]
The Fourier supports are understood in $\mathscr{S}'$.
For each $s\in\mathbb{R}$, the same support conditions in the Sobolev space
$H^s$ define
the Hardy--Sobolev spaces
\begin{equation}\label{eqHardySobolevSpaces}
 H^s_+:=\{f\in H^s:\operatorname{supp}\widehat{f}\subset[0,+\infty)\},
 \qquad
 H^s_-:=\{f\in H^s:\operatorname{supp}\widehat{f}\subset(-\infty,0]\}.
\end{equation}
We then set $H^\infty_\pm:=\bigcap_{n\in\mathbb{N}_+}H^n_\pm$.
In particular, we have
$H^0_\pm=L^2_\pm$ and $L^2=L^2_+\overset{\perp}{\oplus} L^2_-$. We say that a
function is \emph{chiral} if its Fourier transform is supported in
$[0,+\infty)$.

Recall that $D=-i\partial_x$. The Hilbert transform $\mathbb{H}$ and the
Szeg\H{o} projectors $\Pi_{\geq 0}$ and $\Pi_{<0}$ are given by
\begin{equation}\label{HilbertTrIntro}
 \mathbb{H}=-i\operatorname{sign}(D),\qquad
 \Pi=\Pi_{\geq 0}=\frac{1}{2}(\mathrm{id}+i\mathbb{H}),\qquad
 \Pi_{<0}=\frac{1}{2}(\mathrm{id}-i\mathbb{H}).
\end{equation}
Here $\operatorname{sign}(0):=0$, and the value of a multiplier at zero
is immaterial on $H^s$. Since $2\Pi D=(\mathbb{H}-i)\partial_x$,
for a weak solution on $I$ we may write~\eqref{CMdNLSintro} as
\begin{equation}\label{eqCMdNLS}
 i\partial_tu+\partial_x^2u+2\sigma u\Pi D(|u|^2)=0
 \qquad\text{in }\mathscr{D}'(I^\circ\times\mathbb{R};\mathbb{C}).
\end{equation}
For $u\in\mathcal{Z}^1$, the projector acts on $D(|u|^2)\in L^2$
even when $|u|^2\notin L^2$.

For any $f\in L^2$, we have
$\Pi_{<0}f=\overline{\Pi(\overline{f})}\in L^2_-$. In particular, it follows that
\begin{equation}\label{eqRealHardySplitting}
 \rho=\Pi\rho+\overline{\Pi\rho}\in L^2,\qquad
 \|\rho\|_{L^2}^2=2\|\Pi\rho\|_{L^2}^2,
 \qquad \forall\rho\in L^2(\mathbb{R};\mathbb{R}).
\end{equation}

We recall the Zhidkov and Hardy--Zhidkov spaces $\mathcal{Z}^n$ and
$\mathcal{Z}^n_+$ from~\eqref{eqZhidkov}, together with their intersections
$\mathcal{Z}^\infty$ and $\mathcal{Z}^\infty_+$ over $n\in\mathbb N_+$.
According to Lemmas~2.12--2.15 of \cite{SunCMdNLSfocHZ}, the Banach
space $\mathcal{Z}^n$ is continuously embedded in
$\mathcal{C}^{n-1,1/2}(\mathbb{R};\mathbb{C})$, multiplication is
continuous from $\mathcal{Z}^n\times\mathcal{Z}^n$ to $\mathcal{Z}^n$,
and $\mathcal{Z}^n\cap L^2=H^n$. Moreover, for any integer
$j\in[0,n]$, there exists $C_j>0$, depending only on $j$, such that
\begin{equation}\label{eqZhidkovMultiplier}
 \|uf\|_{H^j}\leq C_j\|u\|_{\mathcal{Z}^n}\|f\|_{H^j},
 \qquad \forall u\in\mathcal{Z}^n,\quad \forall f\in H^j.
\end{equation}
For the corresponding chiral multiplication properties, we refer
to Lemma~2.54, formula~(2.174), of \cite{SunCMdNLSfocHZ}.

We return to the spaces defined in~\eqref{eqDensityspace}. By Lemma~2.21 and Remark~2.22 of \cite{SunCMdNLSfocHZ},
$\mathcal{M}^n$ is a complete metric space, and
$|u|^2-1\in H^n$ for any $u\in\mathcal{M}^n$. Hence
$\lim_{|x|\to+\infty}|u(x)|=1$. The subset $\mathcal{M}^n_+$ is
closed, since convergence in $L^\infty$ implies convergence in
$\mathscr{S}'$ and the Fourier support condition passes to the limit in $\mathscr{S}'$.

\subsection{Distributional Solutions and the Hardy--Zhidkov Flow}\label{secWeak}

Throughout this subsection, $I$ is a nonempty open interval of
$\mathbb{R}$. We first justify the integrals in~\eqref{eqWeak}.

Fix $v\in\mathcal{Z}^1\subset H^1_{\mathrm{loc}}(\mathbb{R};\mathbb{C})$.
Theorem~8.2 and Corollary~8.10 of Brezis~\cite{BrezisFA} yield
\begin{align}
 |v(x)-v(y)|&\leq |x-y|^{1/2}\|\partial_xv\|_{L^2},
                 \qquad\forall x,y\in\mathbb{R},\label{eqHolder}\\
 \partial_x(|v|^2)&=2\operatorname{Re}(\overline{v}\partial_xv)
 \in L^2(\mathbb{R};\mathbb{R}).\label{eqDensityderivative}
\end{align}
We set $\mathcal{N}(v):=v\Pi D(|v|^2)\in L^2$. By~\eqref{HilbertTrIntro},
the nonlinear term in~\eqref{eqWeak} is
$-\sigma v(i-\mathbb{H})\partial_x(|v|^2)=2\sigma\mathcal{N}(v)$.
The map $\mathcal{N}$ is continuous from $\mathcal{Z}^1$ to $L^2$ and satisfies
\begin{equation}\label{eqNonlinearitybound}
 \|\mathcal{N}(v)\|_{L^2}\leq2\|v\|_{L^\infty}^2\|\partial_xv\|_{L^2}.
\end{equation}
Consequently, for $u\in\mathcal{C}(I;\mathcal{Z}^1)$ all the integrals
in~\eqref{eqWeak} are absolutely convergent. Definition~\ref{defWeak}
applies in particular to $u\in\mathcal{C}(I;H^1)$ and
$u\in\mathcal{C}(I;\mathcal{M}^1)$, where $\mathcal{M}^1$ is equipped
with the metric~\eqref{prelimMetric}. In these two cases we may also
write the projected derivative in terms of the density relative to
the background. Indeed, for any $a\in\mathbb{C}$ and $v\in\mathcal{Z}^1$, we have
\begin{equation}\label{eqRenormalizedPDE}
 \Pi D(|v|^2)=D\Pi(|v|^2-|a|^2)\in L^2_+
 \quad\text{whenever}\quad |v|^2-|a|^2\in L^2 .
\end{equation}
By~\eqref{eqDensityderivative}, $|v|^2-|a|^2$ then belongs to $H^1$,
on which $\Pi$ commutes with $D$. In particular, taking $a=1$ in
\eqref{eqRenormalizedPDE} avoids applying $\Pi$ to a nonzero constant.

For $u\in\mathcal{Z}^n$, $n=1,2$, we set
\begin{equation}\label{prelimVectorField}
 \mathtt{p}_{u}^{(\sigma)}
 :=i\partial_x^2u+2\sigma u\Pi\partial_x(|u|^2)\in H^{n-2}.
\end{equation}
We use the Schr\"odinger group on the Zhidkov spaces as in
\cite[Lemmas~2.18 and~2.56]{SunCMdNLSfocHZ}. The following equivalence
holds for both signs of the nonlinearity.

\begin{prop}[Distributional solutions and the Duhamel formula]\label{lemWeakDuhamel}
Let $n\in\{1,2\}$, $u\in\mathcal{C}(I;\mathcal{Z}^n)$,
$t_0\in I$, $u_0=u(t_0)$ and
$u_{\mathrm{L}}(t):=e^{i(t-t_0)\partial_x^2}u_0$. The following
assertions are equivalent.
\begin{enumerate}
\item $u$ is a distributional solution of~\eqref{eqCMdNLS} on $I$
in the sense of Definition~\ref{defWeak}.
\item For every $t\in I$, we have
\begin{equation}\label{prelimTimeIncrement}
 u(t)-u_0=\int_{t_0}^t\mathtt{p}_{u(s)}^{(\sigma)}\,\mathrm{d}s
                     \qquad\text{in }H^{n-2}.
\end{equation}
\item For every $t\in I$, we have the Duhamel formula
\begin{equation}\label{eqWeakDuhamel}
 u(t)-u_{\mathrm{L}}(t)
 =2\sigma\int_{t_0}^t e^{i(t-s)\partial_x^2}
    \bigl(u(s)\Pi\partial_x(|u(s)|^2)\bigr)\,\mathrm{d}s
                      \qquad\text{in }H^{n-1}.
\end{equation}
\end{enumerate}
In each case, we have
\begin{equation}\label{eqWeakDuhamelRegularity}
 u-u_0,\quad u-u_{\mathrm{L}}\in
 \mathcal{C}(I;H^n)\cap\mathcal{C}^1(I;H^{n-2}).
\end{equation}
If $u\in\mathcal{C}(I;\mathcal{Z}^n_+)$, all the Sobolev spaces in
the statement can be replaced by their Hardy counterparts.
\end{prop}

\begin{proof}
We set $\mathsf{F}(t):=2\sigma u(t)\Pi\partial_x(|u(t)|^2)$.
By~\eqref{eqDensityderivative} and~\eqref{eqZhidkovMultiplier}, we have
$\mathsf{F}\in\mathcal{C}(I;H^{n-1})$ and
$\mathtt{p}_{u(\cdot)}^{(\sigma)}\in\mathcal{C}(I;H^{n-2})$.
Thus both integrals in the statement are Bochner integrals.

\smallskip
\noindent\textit{Equivalence of \textup{(1)} and \textup{(2)}.}
For fixed $\psi\in\mathcal{C}_c^\infty(\mathbb{R};\mathbb{C})$,
we take $\varphi(t,x)=\eta_{\mathrm{t}}(t)\psi(x)$ in~\eqref{eqWeak} for every
$\eta_{\mathrm{t}}\in\mathcal{C}_c^\infty(I;\mathbb{C})$. We obtain
\[
 \frac{\mathrm{d}}{\mathrm{d}t}
   \int_{\mathbb{R}}u(t,x)\overline{\psi(x)}\,\mathrm{d}x
 =\langle\mathtt{p}_{u(t)}^{(\sigma)},\psi\rangle_{H^{n-2},H^{2-n}}
 \qquad\text{in }\mathscr{D}'(I).
\]
Here the duality is linear in the first variable. The scalar
function on the left before differentiation and its distributional
derivative are continuous. Integrating from $t_0$ to $t$ gives
\eqref{prelimTimeIncrement} first in $\mathscr{D}'(\mathbb{R};\mathbb{C})$
and hence in $H^{n-2}$, since the right-hand side belongs to that
space. Conversely, under \textup{(2)} the difference $u-u_0$ is
continuously differentiable into $H^{n-2}$. Pairing its derivative
with $\varphi(t,\cdot)$ for an arbitrary test function of the two
variables and integrating by parts in $t$ and $x$ yields~\eqref{eqWeak}.
The term involving $u_0$ integrates to zero in time.

\smallskip
\noindent\textit{Equivalence of \textup{(2)} and \textup{(3)}.}
By~\cite[Lemma~2.18]{SunCMdNLSfocHZ}, we have
$u_{\mathrm{L}}\in\mathcal{C}(I;\mathcal{Z}^n)$. The Fourier multiplier formula gives
$\partial_tu_{\mathrm{L}}=i\partial_x^2u_{\mathrm{L}}$ in $\mathscr{S}'$. The preceding
integration argument gives $u_{\mathrm{L}}-u_0\in
\mathcal{C}^1(I;H^{n-2})$. To recover the two additional spatial
derivatives, we observe that
\begin{equation}\label{eqLowHigh}
 \|f\|_{H^n}^2\leq 2\bigl(\|f\|_{H^{n-2}}^2+
                                  \|\partial_xf\|_{H^{n-1}}^2\bigr).
\end{equation}
Indeed, $(1+\xi^2)^2\leq2(1+\xi^2(1+\xi^2))$. Applying
\eqref{eqLowHigh} to $u_{\mathrm{L}}(t)-u_{\mathrm{L}}(s)$, we obtain
$u_{\mathrm{L}}-u_0\in\mathcal{C}(I;H^n)$.

Write $\mathsf{v}=u-u_{\mathrm{L}}$. Either \textup{(2)} or \textup{(3)}
gives $\mathsf{v}\in\mathcal{C}(I;H^{n-2})$. Since
$\partial_x\mathsf{v}\in\mathcal{C}(I;H^{n-1})$, formula~\eqref{eqLowHigh}
gives $\mathsf{v}\in\mathcal{C}(I;H^n)$.

Assume \textup{(2)}. Then $\mathsf{v}\in\mathcal{C}^1(I;H^{n-2})$ and satisfies
\[
 \partial_t \mathsf{v}=i\partial_x^2\mathsf{v}+\mathsf{F},\qquad \mathsf{v}(t_0)=0
 \quad\text{in }H^{n-2}.
\]
Since $i\partial_x^2$ has domain $H^n$ on $H^{n-2}$, the product
rule followed by integration gives
\[
 \mathsf{w}(t):=e^{-i(t-t_0)\partial_x^2}\mathsf{v}(t)
   =\int_{t_0}^t e^{-i(s-t_0)\partial_x^2}\mathsf{F}(s)\,\mathrm{d}s
   \in H^{n-1},
\]
which yields~\eqref{eqWeakDuhamel}.

Conversely, \eqref{eqWeakDuhamel} gives the same integral formula
for $\mathsf{w}$. Its integrand is continuous in $H^{n-1}$, so
$\mathsf{w}\in\mathcal{C}^1(I;H^{n-2})$. Moreover, $\mathsf{w}\in\mathcal{C}(I;H^n)$
since $\mathsf{v}\in\mathcal{C}(I;H^n)$. Applying the product rule to
$\mathsf{v}(t)=e^{i(t-t_0)\partial_x^2}\mathsf{w}(t)$ in $H^{n-2}$, we recover the
equation for $\mathsf{v}$. Adding the equation for $u_{\mathrm{L}}$ and
integrating in time gives~\eqref{prelimTimeIncrement}. This also
proves~\eqref{eqWeakDuhamelRegularity}.

Finally, if $u$ is chiral, then so is $\mathsf{F}$
by~\cite[Lemma~2.54, formula~(2.174)]{SunCMdNLSfocHZ}. The Schr\"odinger group
$(e^{it\partial_x^2})_{t\in\mathbb{R}}$ preserves Fourier supports,
so both integrals in the statement take values in the corresponding
Hardy spaces. The time derivatives in~\eqref{eqWeakDuhamelRegularity}
are then chiral by closedness of $H^{n-2}_+$.
\end{proof}

\begin{rem}\label{remTwoSolutionClasses}
For $u\in\mathcal{C}(I;\mathcal{Z}^2_+)$ and $t_0\in I$,
the Duhamel formula~\eqref{eqWeakDuhamel} is equivalent to the weak
formulation in Definition~\ref{defWeak}. In either case we have
\begin{equation}\label{eqChiralIncrements}
 u-u(t_0),\quad u-e^{i(t-t_0)\partial_x^2}u(t_0)
     \in\mathcal{C}(I;H^2_+)\cap\mathcal{C}^1(I;L^2_+).
\end{equation}
The individual functions $u(t)$ need not belong to $L^2_+$.
At regularity one the corresponding time derivative is understood
in $H^{-1}$. Proposition~\ref{lemWeakDuhamel} makes no assertion
of uniqueness or gain of regularity for a general weak solution in
$\mathcal{C}(I;\mathcal{Z}^1)$. For a traveling wave we shall obtain
the additional regularity from the elliptic equation.
\end{rem}

\subsection{The Non-Chiral Lax Pair Formulation}\label{secOperators}

For any two complex Banach spaces $\mathscr{X}$ and $\mathscr{Y}$,
let $\mathcal{B}_{\mathbb{C}}(\mathscr{X};\mathscr{Y})$ denote the
space of bounded $\mathbb{C}$-linear mappings from $\mathscr{X}$ to
$\mathscr{Y}$, equipped with the operator norm. We use the abbreviation
$\mathcal{B}_{\mathbb{C}}(\mathscr{X})
:=\mathcal{B}_{\mathbb{C}}(\mathscr{X};\mathscr{X})$.
For any $\mathfrak{a}\in L^2+L^\infty$, we define the multiplication
operator and the filtered multiplication operator by
\[
 \mathbf{m}_{\mathfrak{a}}:h\in H^1\longmapsto\mathfrak{a}h\in L^2,
 \qquad \mathscr{T}_{\mathfrak{a}}:=\Pi \mathbf{m}_{\mathfrak{a}}
 \in\mathcal{B}_{\mathbb{C}}(H^1;L^2_+).
\]
If $\mathfrak{a}\in L^\infty$, then $\mathbf{m}_{\mathfrak{a}}$ extends to a
bounded operator on $L^2$, with $(\mathbf{m}_{\mathfrak{a}})^*=\mathbf{m}_{\overline{\mathfrak{a}}}$.
Hence $\mathscr{T}_{\mathfrak{a}}=\Pi\mathbf{m}_{\mathfrak{a}}$ extends
to a bounded operator from $L^2$ to $L^2_+$, whose restriction to
$L^2_+$ is the Toeplitz operator $\mathbf{T}_{\mathfrak{a}}$.
We shall use the following consequence of Lemma~2.3 and Corollary~2.4
of \cite{SunCMdNLSfocHZ}.

\begin{lem}\label{lemHardyProducts}
Multiplication by a function in $L^\infty_\pm$ preserves $L^2_\pm$. In particular,
for any $a\in L^\infty_+$, we have
\begin{equation}\label{eqHardyproduct}
 \Pi \mathbf{m}_a\Pi=\mathbf{m}_a\Pi,\qquad
 \Pi \mathbf{m}_{\overline{a}}\Pi=\Pi \mathbf{m}_{\overline{a}}
 \quad\text{on } L^2.
\end{equation}
Moreover, we have $\Pi(\overline{a}^{\,2})=0$ if $a\in H^1_+$.
\end{lem}

For any $u\in\mathcal{Z}^1$, $c\in\mathbb{R}$ and $\sigma\in\{1,-1\}$,
we consider the three unbounded operators on
$L^2(\mathbb{R};\mathbb{C})$ defined by
\begin{align}
 \mathscr{L}_{u}^{(\sigma)}
 &:=D-\sigma \mathbf{m}_u\Pi \mathbf{m}_{\overline{u}},
 &\mathrm{Dom}(\mathscr{L}_{u}^{(\sigma)})&=H^1,\label{opL}\\
 \mathscr{K}_{u,c}^{(\sigma)}
 &:=D^2-cD-2\sigma \mathbf{m}_uD\Pi \mathbf{m}_{\overline{u}},
 &\mathrm{Dom}(\mathscr{K}_{u,c}^{(\sigma)})&=H^2,\label{opK}\\
 \widetilde{\mathscr{B}}_{u}^{(\sigma)}
 &:=i\partial_x^2+2\sigma \mathbf{m}_u\partial_x\Pi \mathbf{m}_{\overline{u}},
 &\mathrm{Dom}(\widetilde{\mathscr{B}}_{u}^{(\sigma)})&=H^2.\label{optilB}
\end{align}
In particular, we have
\begin{equation}\label{prelimKBidentity}
 \mathscr{K}_{u,c}^{(\sigma)}
 =i\bigl(\widetilde{\mathscr{B}}_{u}^{(\sigma)}+c\partial_x\bigr)
 :H^2\longrightarrow L^2.
\end{equation}
The term \emph{non-chiral} refers to the fact that neither $u$ nor the
elements in the domains of these operators are assumed to be chiral.

\begin{lem}\label{opSA}
For any $u\in\mathcal{Z}^1$, $c\in\mathbb{R}$ and $\sigma\in\{1,-1\}$,
the operators $\mathscr{L}_{u}^{(\sigma)}$ and
$\mathscr{K}_{u,c}^{(\sigma)}$ are self-adjoint, and
$\widetilde{\mathscr{B}}_{u}^{(\sigma)}$ is skew-adjoint.
Moreover, $\mathscr{K}_{u,c}^{(\sigma)}-D^2$ has relative $D^2$-bound zero.
\end{lem}
\begin{proof}
For both signs, we take $\boldsymbol{\psi}=(u,\sigma u)$ in Lemmas~3.2 and~3.3 of
\cite{SunCMdNLSfocHZ}. Formulas~(3.12) and~(3.13) therein yield
$\mathscr{L}_{\boldsymbol{\psi}}=\mathscr{L}_{u}^{(\sigma)}$ on $H^1$ and
$\widetilde{\mathscr{B}}_{\boldsymbol{\psi}}=\widetilde{\mathscr{B}}_{u}^{(\sigma)}$ on $H^2$.
Here we use the domain $H^2$ specified immediately after
formula~(3.13) of~\cite{SunCMdNLSfocHZ}.
It remains to consider the term $-cD$ in~\eqref{opK}.
By formulas~(3.15) and~(3.17) of \cite{SunCMdNLSfocHZ},
$\mathscr{K}_{u,c}^{(\sigma)}-D^2$ is symmetric on $H^2$ and satisfies
\begin{equation}\label{opFirstOrderBound}
 \|(\mathscr{K}_{u,c}^{(\sigma)}-D^2)f\|_{L^2}
 \leq\bigl(|c|+2\|u\|_{\mathcal{Z}^1}^2\bigr)\|f\|_{H^1},
 \qquad\forall f\in H^2.
\end{equation}
Set $\mathtt{a}:=|c|+2\|u\|_{\mathcal{Z}^1}^2$. Since
$\|Df\|_{L^2}^2\leq\|D^2f\|_{L^2}\|f\|_{L^2}$, we have
\begin{equation}\label{opRelativeBound}
 \|(\mathscr{K}_{u,c}^{(\sigma)}-D^2)f\|_{L^2}
 \leq\epsilon\|D^2f\|_{L^2}
 +\left(\mathtt{a}+\frac{\mathtt{a}^2}{4\epsilon}\right)\|f\|_{L^2},
 \qquad\forall\epsilon>0.
\end{equation}
The result follows from the Kato--Rellich theorem
\cite[Theorem~X.12]{Reed2SimFouSAop}.
\end{proof}

Let $u\in\mathcal{Z}^2$ and $\sigma\in\{1,-1\}$. Recall from~\eqref{prelimVectorField}
that $\mathtt{p}_{u}^{(\sigma)}=i\partial_x^2u+2\sigma u\Pi\partial_x(|u|^2)\in L^2$.
For $\boldsymbol{\psi}=(u,\sigma u)$, the vector field in~\cite[formula~(3.18)]{SunCMdNLSfocHZ}
is $(\mathtt{p}_{u}^{(\sigma)},\sigma\mathtt{p}_{u}^{(\sigma)})$.
Consequently, formula~(3.19) in Proposition~3.4 of~\cite{SunCMdNLSfocHZ} gives
\begin{equation}\label{prelimLaxAlgebra}
 \bigl[\widetilde{\mathscr{B}}_{u}^{(\sigma)},\mathscr{L}_{u}^{(\sigma)}\bigr]
 =-\sigma\bigl(\mathbf{m}_{\mathtt{p}_{u}^{(\sigma)}}\Pi \mathbf{m}_{\overline{u}}
        +\mathbf{m}_u\Pi \mathbf{m}_{\overline{\mathtt{p}_{u}^{(\sigma)}}}\bigr)
 :H^3\longrightarrow L^2.
\end{equation}
Indeed, replacing the operator $\mathscr{B}_{\boldsymbol{\psi}}$ of~\cite[Section~3]{SunCMdNLSfocHZ} by
$\widetilde{\mathscr{B}}_{\boldsymbol{\psi}}=\mathscr{B}_{\boldsymbol{\psi}}-i\mathscr{L}_{\boldsymbol{\psi}}^2$
does not change the commutator on $H^3$, since
$\mathscr{L}_{u}^{(\sigma)}$ maps $H^j$ into $H^{j-1}$ for $1\leq j\leq3$
by~\eqref{eqZhidkovMultiplier}. The right-hand side
of~\eqref{prelimLaxAlgebra} belongs to
$\mathcal{B}_{\mathbb{C}}(H^1;L^2)$.

The algebraic identity~\eqref{prelimLaxAlgebra} allows us to state the
Lax equation at the regularity $\mathcal{Z}^2$ used in the study of
orbital stability.

\begin{lem}\label{prelimTimeLax}
Let $I$ be a nonempty open interval of $\mathbb{R}$ and let
$u\in\mathcal{C}(I;\mathcal{Z}^2)$ solve~\eqref{eqCMdNLS} in the
sense of distributions on $I\times\mathbb{R}$. Then we have
\begin{equation}\label{LaxTimeDerivative}
 \bigl(t\mapsto\mathscr{L}_{u(t)}^{(\sigma)}\bigr)
 \in\mathcal{C}^1\bigl(I;\mathcal{B}_{\mathbb{C}}(H^1;L^2)\bigr),
\end{equation}
and for every $t\in I$ the Lax equation reads
\begin{equation}\label{LaxEq}
 \partial_t\mathscr{L}_{u(t)}^{(\sigma)}
 =\bigl[\widetilde{\mathscr{B}}_{u(t)}^{(\sigma)},
               \mathscr{L}_{u(t)}^{(\sigma)}\bigr]
 :H^3\longrightarrow L^2.
\end{equation}
The commutator in~\eqref{LaxEq} has a unique continuous extension
to a bounded operator from $H^1$ to $L^2$.
\end{lem}
\begin{proof}
By Proposition~\ref{lemWeakDuhamel}, we may use~\eqref{prelimTimeIncrement}.

Fix $t\in I$ and set $\Delta_h u(t):=h^{-1}(u(t+h)-u(t))$ for $h\neq0$ with
$t+h\in I$. By~\eqref{prelimTimeIncrement}, we have
$\Delta_h u(t)\to\mathtt{p}_{u(t)}^{(\sigma)}$ in $L^2$ as $h\to0$.
Using~\eqref{opL}, we obtain
\[
 \frac{\mathscr{L}_{u(t+h)}^{(\sigma)}-\mathscr{L}_{u(t)}^{(\sigma)}}{h}
 =-\sigma\bigl(\mathbf{m}_{\Delta_h u(t)}\Pi \mathbf{m}_{\overline{u(t+h)}}
                  +\mathbf{m}_{u(t)}\Pi \mathbf{m}_{\overline{\Delta_h u(t)}}\bigr)
 \in\mathcal{B}_{\mathbb{C}}(H^1;L^2).
\]
For any $a\in L^2$ and $b\in\mathcal{Z}^1$, the Sobolev embedding
$H^1\hookrightarrow L^\infty$ and~\eqref{eqZhidkovMultiplier} yield
\[
 \|\mathbf{m}_a\Pi \mathbf{m}_{\overline{b}}\|_{\mathcal{B}_{\mathbb{C}}(H^1;L^2)}
 +\|\mathbf{m}_b\Pi \mathbf{m}_{\overline{a}}\|_{\mathcal{B}_{\mathbb{C}}(H^1;L^2)}
 \leq C\|a\|_{L^2}\|b\|_{\mathcal{Z}^1},
\]
where $C>0$ is a universal constant. The difference quotient therefore
converges in the operator norm to the right-hand side
of~\eqref{prelimLaxAlgebra} evaluated at $u=u(t)$. This limit depends
continuously on $t$ in the same norm. This proves~\eqref{LaxTimeDerivative}
and~\eqref{LaxEq}. The uniqueness of the extension follows from the
density of $H^3$ in $H^1$.
\end{proof}

\subsection{Commutator Formulas}\label{secCommutatorFormulas}

For $\eta\in\mathbb{R}$, we set $\mathbf{e}_\eta(x):=e^{i\eta x}$ and
$\mathcal{V}_\eta:=\mathbf{m}_{\mathbf{e}_{-\eta}}$. For any $f\in L^2$, we have
\begin{equation}\label{opShiftGroup}
 \mathcal{V}_\eta f=\mathbf{e}_{-\eta} f\in L^2,\qquad
 \widehat{\mathcal{V}_\eta f}=\widehat{f}(\cdot+\eta)\in L^2.
\end{equation}
Then $(\mathcal{V}_{\eta})_{\eta\in\mathbb{R}}$ is a strongly continuous
unitary group on $L^2$. More generally, for any $s\in\mathbb{R}$, it
is a strongly continuous group on $H^s$ by Lemma~2.7 of
\cite{SunCMdNLSfocHZ}, applied to $\widehat{f}$ with $p=2$.
Its relation to the shift semigroup of \cite[formula~(2.181)]{SunCMdNLSfocHZ}
is given by $\mathbf{S}(\eta)^*f=\Pi\mathcal{V}_\eta f$ for any
$\eta\geq0$ and $f\in L^2_+$. Working on the whole space $L^2$
allows us to use the identity
\begin{equation}\label{opMulShift}
 [\mathcal{V}_\eta,\mathbf{m}_{\mathfrak{a}}]=0,\qquad
 \forall\eta\in\mathbb{R},\quad\forall\mathfrak{a}\in L^\infty,
\end{equation}
without any Fourier support condition on $\mathfrak{a}$.

\begin{lem}\label{opModulation}
Let $j\in\mathbb{N}_+$, $u\in\mathcal{Z}^j$, $c\in\mathbb{R}$ and
$\sigma\in\{1,-1\}$. Then, for any $f\in H^{j+1}$, we have
\begin{equation}\label{opLimit}
 \lim_{\eta\to0}
 \left\|\frac{1}{\eta}[\mathcal{V}_\eta,\mathscr{K}_{u,c}^{(\sigma)}]f
       -(2\mathscr{L}_{u}^{(\sigma)}-c)f\right\|_{H^j}=0.
\end{equation}
\end{lem}
\begin{proof}
For any $\xi\in\mathbb{R}$ and $\eta\in\mathbb{R}\setminus\{0\}$, we set
\begin{equation}\label{opSymbolquotient}
 \xi_+:=\max\{\xi,0\},\qquad
 a_\eta(\xi):=\frac{(\xi+\eta)_+-\xi_+}{\eta}.
\end{equation}
Since $a_\eta\in L^\infty$ with $0\leq a_\eta\leq1$ and
$\lim_{\eta\to0}a_\eta(\xi)=\mathbf{1}_{(0,+\infty)}(\xi)$
for any $\xi\neq0$, the dominated convergence theorem and
\eqref{SoboHsintro} imply that
$\lim_{\eta\to0}\|(a_\eta(D)-\Pi)q\|_{H^j}=0$ for any $q\in H^j$.
By the strong continuity of the shift group on $H^j$, we obtain
\begin{equation}\label{opMultiplierLimit}
 \|a_\eta(D)\mathcal{V}_\eta q-\Pi q\|_{H^j}
 \leq\|\mathcal{V}_\eta q-q\|_{H^j}
      +\|(a_\eta(D)-\Pi)q\|_{H^j}\longrightarrow0
 \qquad\text{as }\eta\to0.
\end{equation}
On the other hand, $D\Pi$ has symbol $\xi_+$. Thus
$[\mathcal{V}_\eta,D\Pi]q=\eta a_\eta(D)\mathcal{V}_\eta q\in H^1$
for any $q\in H^1$. Using this identity,
$[\mathcal{V}_\eta,D]=\eta\mathcal{V}_\eta$
and~\eqref{opMulShift}, we have
\begin{equation}\label{opExactModulation}
 \frac{1}{\eta}[\mathcal{V}_\eta,\mathscr{K}_{u,c}^{(\sigma)}]f
 =(2D+\eta-c)\mathcal{V}_\eta f
   -2\sigma \mathbf{m}_u a_\eta(D)\mathcal{V}_\eta \mathbf{m}_{\overline{u}}f
 \in H^j.
\end{equation}
Both terms defining the commutator belong to $L^2$ since $f\in H^2$.
The right-hand side of~\eqref{opExactModulation} belongs to $H^j$
by~\eqref{eqZhidkovMultiplier}. Taking $q=\overline{u}f$ in
\eqref{opMultiplierLimit} and using the convergence of
$\mathcal{V}_\eta f$ to $f$ in $H^{j+1}$, we obtain~\eqref{opLimit}.
\end{proof}

We now turn to the commutator between $\mathscr{K}_{u,c}^{(\sigma)}$
and $\mathscr{L}_{u}^{(\sigma)}$. For any $u\in\mathcal{Z}^2$ and
$c,\omega\in\mathbb{R}$, we define
\begin{equation}\label{opEllipticResidual}
 \mathfrak{E}_{c,\omega}^{(\sigma)}(u)
 :=\partial_x^2u-ic\partial_xu-\omega u+2\sigma u\Pi D(|u|^2)
       \in L^2+L^\infty.
\end{equation}
The term $-\omega u$ need not belong to $L^2$.

\begin{lem}\label{opCommutation}
For any $u\in\mathcal{Z}^2$, $c,\omega\in\mathbb{R}$ and
$\sigma\in\{1,-1\}$, we have
\begin{equation}\label{opResidualCommutator}
 [\mathscr{K}_{u,c}^{(\sigma)},\mathscr{L}_{u}^{(\sigma)}]
 =\sigma \mathbf{m}_{\mathfrak{E}_{c,\omega}^{(\sigma)}(u)}\Pi \mathbf{m}_{\overline{u}}
 -\sigma \mathbf{m}_u\Pi \mathbf{m}_{\overline{\mathfrak{E}_{c,\omega}^{(\sigma)}(u)}}
 :H^3\longrightarrow L^2 .
\end{equation}
In particular, if $\mathfrak{E}_{c,\omega}^{(\sigma)}(\mathbf{u})=0$
for some $\mathbf{u}\in\mathcal{Z}^2$, then we have
\begin{equation}\label{opKLzero}
 [\mathscr{K}_{\mathbf{u},c}^{(\sigma)},
   \mathscr{L}_{\mathbf{u}}^{(\sigma)}]=0:H^3\longrightarrow L^2.
\end{equation}
\end{lem}
\begin{proof}
By~\eqref{eqZhidkovMultiplier}, we have
$\mathscr{L}_{u}^{(\sigma)}(H^3)\subset H^2$ and
$\mathscr{K}_{u,c}^{(\sigma)}(H^3)\subset H^1$, so that both
compositions in~\eqref{opResidualCommutator} are well defined.
Since $\partial_x$ commutes with $\Pi$, we have
\[
 [\partial_x,\mathscr{L}_{u}^{(\sigma)}]
 =-\sigma\bigl(\mathbf{m}_{\partial_xu}\Pi \mathbf{m}_{\overline{u}}
               +\mathbf{m}_u\Pi \mathbf{m}_{\partial_x\overline{u}}\bigr)
 \quad\text{on } H^2.
\]
Combining this identity with~\eqref{prelimKBidentity}
and~\eqref{prelimLaxAlgebra} yields
\begin{equation}\label{opExpanded}
 [\mathscr{K}_{u,c}^{(\sigma)},\mathscr{L}_{u}^{(\sigma)}]
 =-i\sigma\bigl(\mathbf{m}_{\mathtt{p}_{u}^{(\sigma)}+c\partial_xu}
                  \Pi \mathbf{m}_{\overline{u}}
      +\mathbf{m}_u\Pi \mathbf{m}_{\overline{\mathtt{p}_{u}^{(\sigma)}+c\partial_xu}}\bigr).
\end{equation}
It follows from~\eqref{prelimVectorField} and~\eqref{opEllipticResidual}
that
\[
 \mathtt{p}_{u}^{(\sigma)}+c\partial_xu
     =i\mathfrak{E}_{c,\omega}^{(\sigma)}(u)+i\omega u\in L^2.
\]
Substituting this expression into~\eqref{opExpanded}, we see that the
terms containing $\omega$ cancel, since $\omega\in\mathbb{R}$.
This proves~\eqref{opResidualCommutator}.
\end{proof}

\subsection{The Elliptic Equation of Traveling Waves}\label{secProfile}

For a traveling wave, passing to the moving frame reduces the weak
formulation in Definition~\ref{defWeak} to an elliptic equation in one
space variable. We then use this equation to prove smoothness of the profile.

\begin{prop}[Reduction to the profile equation]\label{propProfile}
Let $c,\omega\in\mathbb{R}$ and $\mathbf{u}\in\mathcal{Z}^1$.
Let $I\subseteq\mathbb{R}$ be an interval with nonempty interior.
Then $u(t,x)=e^{i\omega t}\mathbf{u}(x-ct)$ belongs to
$\mathcal{C}(\mathbb{R};\mathcal{Z}^1)$. Its restriction to $I$
is a weak solution of~\eqref{eqCMdNLS} if and only if
\begin{equation}\label{eqProfODE}
 \partial_x^2\mathbf{u}-ic\partial_x\mathbf{u}-\omega\mathbf{u}
       +2\sigma\mathbf{u}\Pi D(|\mathbf{u}|^2)=0
 \qquad\text{in }\mathscr{D}'(\mathbb{R};\mathbb{C}).
\end{equation}
Equivalently, for every $\psi\in\mathcal{C}_c^\infty(\mathbb{R};\mathbb{C})$, we have
\begin{equation}\label{eqprofileQweak}
 \int_{\mathbb{R}}
 \left(-\partial_x\mathbf{u}\overline{\partial_x\psi}
       -ic\partial_x\mathbf{u}\overline{\psi}
       -\omega\mathbf{u}\overline{\psi}
       +2\sigma\mathbf{u}\Pi D(|\mathbf{u}|^2)\overline{\psi}\right)
 \,\mathrm{d}x=0.
\end{equation}
In terms of $D=-i\partial_x$, this equation reads
\begin{equation}\label{eqProfileD}
 D^2\mathbf{u}-cD\mathbf{u}
       -2\sigma\mathbf{u}\Pi D(|\mathbf{u}|^2)
 =-\omega\mathbf{u}\qquad\text{in }\mathscr{D}'(\mathbb{R};\mathbb{C}).
\end{equation}
If $\mathbf{u}\in H^1$ or $\mathbf{u}\in\mathcal{M}^1$, the traveling
wave is also continuous in the corresponding space.
\end{prop}

\begin{proof}
We write $(\tau_hf)(x):=f(x-h)$. Translations are strongly continuous on
$L^2$, commute with $\Pi$, and satisfy
\[
 \|\tau_h\mathbf{u}-\mathbf{u}\|_{L^\infty}
 \leq |h|^{1/2}\|\partial_x\mathbf{u}\|_{L^2}
\]
by~\eqref{eqHolder}. Together with the strong continuity of translations
in $L^2$ applied to $\partial_x\mathbf{u}$, this estimate gives continuity
in $\mathcal{Z}^1$. For $H^1$ and $\mathcal{M}^1$ we also use the
strong continuity of translations in $L^2$ applied to $\mathbf{u}$
and $|\mathbf{u}|^2-1$, respectively. The translation invariance of $\Pi$ gives
\[
 \mathcal{N}(u(t))
 =e^{i\omega t}\tau_{ct}\bigl(\mathbf{u}\Pi D(|\mathbf{u}|^2)\bigr)\in L^2.
\]

We set $\mathfrak{r}:=\partial_x^2\mathbf{u}-ic\partial_x\mathbf{u}-\omega\mathbf{u}
+2\sigma\mathcal{N}(\mathbf{u})\in H^{-1}+L^\infty$ and take the distributional
pairing to be conjugate-linear in the test function.
For $\varphi\in\mathcal{C}_c^\infty(I^\circ\times\mathbb{R};\mathbb{C})$, we set
$\Phi(t,y)=e^{-i\omega t}\varphi(t,y+ct)$. This change of variables
maps the test function space bijectively onto itself. Since
\[
 e^{-i\omega t}(\partial_t\varphi)(t,y+ct)
     =\partial_t\Phi(t,y)-c\partial_y\Phi(t,y)+i\omega\Phi(t,y)
     \quad\text{in }\mathcal C_c^\infty(I^\circ\times\mathbb R;\mathbb C),
\]
the change of variables $x=y+ct$ transforms the left-hand side
of~\eqref{eqWeak} into
\begin{equation}\label{eqMaster}
 \begin{aligned}
 &\int_{I^\circ}\int_{\mathbb{R}}\bigl(-i\mathbf{u}\overline{\partial_t\Phi}
 +ic\mathbf{u}\overline{\partial_y\Phi}
 -\omega\mathbf{u}\overline{\Phi}
 -\partial_y\mathbf{u}\overline{\partial_y\Phi}
 +2\sigma\mathcal{N}(\mathbf{u})\overline{\Phi}\bigr)
 \,\mathrm{d}y\,\mathrm{d}t\\
 &\hspace{35mm}=\int_{I^\circ}\langle \mathfrak{r},\Phi(t,\cdot)\rangle\,\mathrm{d}t.
 \end{aligned}
\end{equation}
In the double integral in~\eqref{eqMaster}, the first term integrates to zero in time.
Integration by parts in $y$ replaces the second integrand by $-ic(\partial_y\mathbf{u})\overline{\Phi}$.
These steps are justified by compact support and~\eqref{eqNonlinearitybound}.
If $\mathfrak{r}=0$, \eqref{eqMaster} proves the
weak equation. Conversely, if $u$ is a weak solution on $I$, we take $\Phi(t,y)=\eta_{\mathrm{t}}(t)\psi(y)$ with
$\eta_{\mathrm{t}}\in \mathcal{C}_c^\infty(I^\circ;\mathbb{R})$ and $\int_{I^\circ}\eta_{\mathrm{t}}=1$.
Then \eqref{eqMaster} gives $\langle \mathfrak{r},\psi\rangle=0$ for every
$\psi$. Since $\mathfrak{r}$ is independent of time, the same traveling
wave solves~\eqref{eqCMdNLS} for all $t\in\mathbb{R}$. The argument
also applies when $0$ is an endpoint of $I$.
Formula~\eqref{eqprofileQweak} expresses precisely
$\langle \mathfrak{r},\psi\rangle=0$, while~\eqref{eqProfileD} follows by
multiplying~\eqref{eqProfODE} by $-1$.
\end{proof}

\begin{prop}[Regularity of elliptic profiles]\label{propGeneralRegularity}\label{lemEllipticRegularity}
Let $c,\omega\in\mathbb{R}$ and let $\mathbf{u}\in\mathcal{Z}^1$
satisfy \eqref{eqProfileD} in distributions. Then $\mathbf{u}\in\mathcal{Z}^\infty$ and \eqref{eqProfileD} holds pointwise on $\mathbb{R}$.
If $\omega\ne0$, we have the stronger conclusion
$\mathbf{u}\in H^\infty$.
\end{prop}

\begin{proof}
We put
$F_{\mathrm{ell}}=cD\mathbf{u}+2\sigma\mathbf{u}\Pi D(|\mathbf{u}|^2)\in L^2$.
Equation \eqref{eqProfileD} becomes
\begin{equation}\label{eqEllipticF}
 (D^2+\omega)\mathbf{u}=F_{\mathrm{ell}}\in L^2.
\end{equation}
If $\omega=0$, it immediately follows that
$\partial_x^2\mathbf{u}\in L^2$, hence
$\mathbf{u}\in\mathcal{Z}^2$.
If $\omega\ne0$, then
$\omega\mathbf{u}=F_{\mathrm{ell}}-D^2\mathbf{u}\in H^{-1}$.
Since $D\mathbf{u}\in L^2$, \eqref{eqLowHigh} with $n=1$ gives
$\mathbf{u}\in H^1$. Equation~\eqref{eqEllipticF} now yields
$\mathbf{u}\in H^2$.

We now proceed by induction. Assume that $n\geq2$ and
$\mathbf{u}\in\mathcal{Z}^n$. When $\omega\ne0$, we also assume that
$\mathbf{u}\in H^n$. By~\eqref{eqDensityderivative} and~\eqref{eqZhidkovMultiplier}, we have
\[
 \partial_x(|\mathbf{u}|^2)\in H^{n-1},
 \qquad
 \mathbf{u}\Pi D(|\mathbf{u}|^2)\in H^{n-1}.
\]
Equation \eqref{eqProfileD} consequently gives
$\partial_x^2\mathbf{u}\in H^{n-1}$, proving
$\mathbf{u}\in\mathcal{Z}^{n+1}$, and also
$\mathbf{u}\in H^{n+1}$ when $\omega\ne0$.
Induction proves the assertions. Sobolev embedding then gives
smooth representatives for all terms in \eqref{eqProfileD}, so
the distributional identity is pointwise.
\end{proof}

\subsection{A Spectral Property of Elliptic Profiles}
\label{secStationaryCommutation}

We are now in a position to combine the two commutator formulas of
Subsection~\ref{secCommutatorFormulas}. We first state a consequence of
the shift group formula which holds for arbitrary potentials in
$\mathcal{Z}^1$.

\begin{lem}\label{prelimPolarization}
Let $u\in\mathcal{Z}^1$, $c,\nu\in\mathbb{R}$ and $\sigma\in\{1,-1\}$.
Then, for any $f,g\in\operatorname{Ker}(\mathscr{K}_{u,c}^{(\sigma)}-\nu)$,
we have
\begin{equation}\label{opPolarized}
 \langle(2\mathscr{L}_{u}^{(\sigma)}-c)f,g\rangle_{L^2}=0.
\end{equation}
\end{lem}
\begin{proof}
For any $\eta\in\mathbb{R}$, we have $\mathcal{V}_\eta f\in H^2$.
The self-adjointness in Lemma~\ref{opSA} yields
\[
 \langle[\mathcal{V}_\eta,\mathscr{K}_{u,c}^{(\sigma)}]f,g\rangle_{L^2}
 =\nu\langle\mathcal{V}_\eta f,g\rangle_{L^2}
   -\langle\mathcal{V}_\eta f,\mathscr{K}_{u,c}^{(\sigma)}g\rangle_{L^2}
 =0 .
\]
Dividing by $\eta\neq0$ and using Lemma~\ref{opModulation} with $j=1$,
we obtain~\eqref{opPolarized}.
\end{proof}

\begin{prop}\label{opEigenspace}
Let $c,\omega\in\mathbb{R}$ and $\sigma\in\{1,-1\}$. Assume that
$\mathbf{u}\in\mathcal{Z}^1$ solves the elliptic equation~\eqref{eqProfileD}
in the sense of distributions. Then, for any $\nu\in\mathbb{R}$, we have
\begin{equation}\label{opEigenconstraint}
 \operatorname{Ker}(\mathscr{K}_{\mathbf{u},c}^{(\sigma)}-\nu)
 \subset\operatorname{Ker}\bigl(\mathscr{L}_{\mathbf{u}}^{(\sigma)}
                                    -\tfrac{c}{2}\bigr).
\end{equation}
\end{prop}
\begin{proof}
By Proposition~\ref{propGeneralRegularity}, we have
$\mathbf{u}\in\mathcal{Z}^\infty$. Fix
$f\in\operatorname{Ker}(\mathscr{K}_{\mathbf{u},c}^{(\sigma)}-\nu)$.
Since $f\in H^2$, we obtain
\[
 D^2f=cDf+2\sigma \mathbf{m}_{\mathbf{u}}D\Pi \mathbf{m}_{\overline{\mathbf{u}}}f
             +\nu f\in H^1
\]
by~\eqref{eqZhidkovMultiplier}. Hence $f\in H^3$ and
$g_f:=(2\mathscr{L}_{\mathbf{u}}^{(\sigma)}-c)f\in H^2$.
The elliptic equation gives $\mathfrak{E}_{c,\omega}^{(\sigma)}(\mathbf{u})=0$.
Applying~\eqref{opKLzero} to $f$, we infer that
\[
 \mathscr{K}_{\mathbf{u},c}^{(\sigma)}g_f
 =(2\mathscr{L}_{\mathbf{u}}^{(\sigma)}-c)
            \mathscr{K}_{\mathbf{u},c}^{(\sigma)}f
 =\nu g_f\in H^2.
\]
Consequently, $g_f$ belongs to the same eigenspace as $f$.
Formula~\eqref{opPolarized} now yields $\|g_f\|_{L^2}^2=0$, which proves
\eqref{opEigenconstraint}.
\end{proof}

The argument only uses the commutation relation on $H^3$.
In particular, no spatial moment condition on $f$ is required, and the
parameter $\omega$ in Proposition~\ref{opEigenspace} is arbitrary.

The extension of Proposition~\ref{opEigenspace} to systems illustrates
how a linear combination of two profiles can cancel their constant
backgrounds. Let $\boldsymbol{\psi}=(\mathsf{X},\mathsf{Y})\in
\mathcal{Z}^2\times\mathcal{Z}^2$ and suppose that
$e^{i\omega t}\boldsymbol{\psi}(x-ct)$ solves the intertwined derivative
Schr\"odinger system~\cite[formula~(3.10)]{SunCMdNLSfocHZ}.
In the notation of~\cite[formulas~(3.12)--(3.13)]{SunCMdNLSfocHZ}, we set
\begin{align*}
 \mathscr{L}_{\boldsymbol{\psi}}&=D-\tfrac12(\mathbf{m}_{\mathsf{X}}\Pi\mathbf{m}_{\overline{\mathsf{Y}}}
                                      +\mathbf{m}_{\mathsf{Y}}\Pi\mathbf{m}_{\overline{\mathsf{X}}}),
 &\mathrm{Dom}(\mathscr{L}_{\boldsymbol{\psi}})&=H^1,\\
 \mathscr{K}_{\boldsymbol{\psi},c}&=D^2-cD-\mathbf{m}_{\mathsf{X}}D\Pi\mathbf{m}_{\overline{\mathsf{Y}}}
                                -\mathbf{m}_{\mathsf{Y}}D\Pi\mathbf{m}_{\overline{\mathsf{X}}},
 &\mathrm{Dom}(\mathscr{K}_{\boldsymbol{\psi},c})&=H^2.
\end{align*}
Neither $\mathsf{X}$ nor $\mathsf{Y}$ is assumed to be square integrable.
Let $d_1,d_2\in\mathbb{C}$ be such that $f:=d_1\mathsf{X}+d_2\mathsf{Y}\in L^2$.
We claim that
\begin{equation}\label{eqIntertwined}
 \mathscr{K}_{\boldsymbol{\psi},c}f=-\omega f\in L^2,\qquad
 \mathscr{L}_{\boldsymbol{\psi}} f=\tfrac{c}{2}f\in L^2.
\end{equation}
We first combine the two profile equations in
$\mathscr{D}'(\mathbb{R};\mathbb{C})$ with coefficients $d_1$ and $d_2$.
The projected derivatives are then $\Pi D(\overline{\mathsf{Y}} f)$ and
$\Pi D(\overline{\mathsf{X}} f)$. Since $f\in\mathcal{Z}^2\cap L^2=H^2$,
both products $\overline{\mathsf{Y}} f$ and $\overline{\mathsf{X}} f$ belong to $H^2$
by~\eqref{eqZhidkovMultiplier}. Commuting $\Pi$ with $D$ gives
the first identity in $L^2$. Applying~\eqref{eqZhidkovMultiplier}
once more, we obtain
$D^2f\in H^1$, hence $f\in H^3$.

To prove the second identity, we argue as in Proposition~\ref{opEigenspace}.
Since $\mathsf{X},\mathsf{Y}\in\mathcal{Z}^2$, both components of the
vector field in~\cite[formula~(3.18)]{SunCMdNLSfocHZ} belong to $L^2$.
As $\mathsf{X}',\mathsf{Y}'\in L^2$, the profile equations give
$\omega\mathsf{X},\omega\mathsf{Y}\in L^2$. Thus $\omega=0$ if either
$\mathsf{X}$ or $\mathsf{Y}$ fails to be square integrable.
Substituting $i\omega\mathsf{X}-c\mathsf{X}'$ and
$i\omega\mathsf{Y}-c\mathsf{Y}'$ for the two components of the vector field
in~\cite[formula~(3.19)]{SunCMdNLSfocHZ}, we see that the terms containing
$\omega$ cancel. We obtain
$[\mathscr{K}_{\boldsymbol{\psi},c},\mathscr{L}_{\boldsymbol{\psi}}]=0$ on $H^3$.
Applying the calculation of Lemma~\ref{opModulation} to each term containing
$D\Pi$ gives the limit~\eqref{introCommutator} with
$\mathscr{K}_{\boldsymbol{\psi},c}$ and $\mathscr{L}_{\boldsymbol{\psi}}$
in place of the scalar operators. Self-adjointness follows as in
Lemma~\ref{opSA} by~\cite[Lemmas~3.2--3.3]{SunCMdNLSfocHZ}.
The argument of Proposition~\ref{opEigenspace} with $\nu=-\omega$ now gives
the second identity in~\eqref{eqIntertwined}.

In particular, if $\mathsf{X},\mathsf{Y}\in L^2$, then $\mathsf{X},\mathsf{Y}\in H^2$ and
\eqref{eqIntertwined} applies to each component. If
$\mathsf{X}-a_1,\mathsf{Y}-a_2\in H^2$ for constants $a_1,a_2$ with $(a_1,a_2)\ne(0,0)$,
it applies to $a_2\mathsf{X}-a_1\mathsf{Y}$. This combination is nonzero when $\mathsf{X}$ and $\mathsf{Y}$
are linearly independent. For the scalar reductions $\mathsf{Y}=\sigma \mathsf{X}$,
we have $a_2=\sigma a_1$, so this combination vanishes identically.

In Subsection~\ref{NCClassification} we therefore construct a different auxiliary
function. Since we do not know a priori whether it is square integrable,
we adapt Proposition~\ref{opEigenspace} using the cutoffs
\begin{equation}\label{eqChiralCutoff}
 \chi_\epsilon(x):=\frac{1}{1-i\epsilon x},\qquad
 x\in\mathbb{R},\quad\epsilon>0,\qquad \chi_\epsilon\in H^\infty_+,
\end{equation}
introduced in~\cite[formula~(2.95)]{SunCMdNLSfocHZ}. In particular, we have
$\|\chi_\epsilon\|_{L^\infty}=1$
and $\chi_\epsilon f\to f$ in $L^p$ for every $f\in L^p$,
$1\leq p<+\infty$, by~\cite[Lemma~2.28, formula~(2.96)]{SunCMdNLSfocHZ}.

\begin{lem}\label{lemExtendedKernel}
Under the assumptions of Proposition~\ref{opEigenspace}, let
$\mathfrak{q}\in\mathcal{Z}^2$ be a solution of
\begin{equation}\label{eqKernelExpression}
 D^2\mathfrak{q}-cD\mathfrak{q}-2\sigma\mathbf{u}\Pi D(\overline{\mathbf{u}}\mathfrak{q})=0
 \qquad\text{in }L^2.
\end{equation}
If $(\mathscr{L}_{\mathbf{u}}^{(\sigma)}-c/2)(\chi_\epsilon \mathfrak{q})$
converges strongly in $L^2$ as $\epsilon\to0^+$, then we have
\begin{equation}\label{eqExtendedKernel}
 \lim_{\epsilon\to0^+}
 \bigl(\mathscr{L}_{\mathbf{u}}^{(\sigma)}-c/2\bigr)(\chi_\epsilon \mathfrak{q})=0
 \qquad\text{in }L^2.
\end{equation}
\end{lem}

\begin{proof}
For $\epsilon>0$, we set $f_\epsilon:=\chi_\epsilon \mathfrak{q}$. Then $f_\epsilon\in H^2$.
Applying~\cite[formula~(2.105)]{SunCMdNLSfocHZ} to $\mathfrak{q}$ and
$\overline{\mathbf{u}}\mathfrak{q}$, we obtain
\[
 Df_\epsilon\longrightarrow D\mathfrak{q}\ \text{in }H^1,\qquad
 D(\overline{\mathbf{u}}f_\epsilon)\longrightarrow
 D(\overline{\mathbf{u}}\mathfrak{q})\ \text{in }L^2 .
\]
Thus $\mathscr{K}_{\mathbf{u},c}^{(\sigma)}f_\epsilon\to0$ in $L^2$
by~\eqref{eqKernelExpression}. By hypothesis, the following strong $L^2$ limit exists.
\begin{equation}\label{eqCutoffLimit}
 \mathscr{R}_{\mathfrak{q}}:=\lim_{\epsilon\to0^+}
 \bigl(\mathscr{L}_{\mathbf{u}}^{(\sigma)}-c/2\bigr)(\chi_\epsilon\mathfrak{q})
 \in L^2.
\end{equation}
By Lemma~\ref{opSA}, both $\mathscr{L}_{\mathbf{u}}^{(\sigma)}$ and
$\mathscr{K}_{\mathbf{u},c}^{(\sigma)}$ are self-adjoint operators on $L^2$.
For any $\psi\in H^3$, it follows from~\eqref{opKLzero} that
\begin{align*}
 \langle \mathscr{R}_{\mathfrak{q}},\mathscr{K}_{\mathbf{u},c}^{(\sigma)}\psi\rangle_{L^2}
 &=\lim_{\epsilon\to0^+}
 \langle f_\epsilon,
 (\mathscr{L}_{\mathbf{u}}^{(\sigma)}-c/2)
 \mathscr{K}_{\mathbf{u},c}^{(\sigma)}\psi\rangle_{L^2}\\
 &=\lim_{\epsilon\to0^+}
 \langle\mathscr{K}_{\mathbf{u},c}^{(\sigma)}f_\epsilon,
      (\mathscr{L}_{\mathbf{u}}^{(\sigma)}-c/2)\psi\rangle_{L^2}=0 .
\end{align*}
Since $H^3$ is dense in $H^2$ and
$\mathscr{K}_{\mathbf{u},c}^{(\sigma)}:H^2\to L^2$ is continuous,
we have $\langle \mathscr{R}_{\mathfrak{q}},\mathscr{K}_{\mathbf{u},c}^{(\sigma)}\psi\rangle_{L^2}=0$
for every $\psi\in H^2$. Since $H^2$ is the domain of
$\mathscr{K}_{\mathbf{u},c}^{(\sigma)}$, this means that $\mathscr{R}_{\mathfrak{q}}$ is orthogonal to its range.
By self-adjointness, $\mathscr{R}_{\mathfrak{q}}$ belongs to its kernel, so $\mathscr{R}_{\mathfrak{q}}\in H^2$ and
$\mathscr{K}_{\mathbf{u},c}^{(\sigma)}\mathscr{R}_{\mathfrak{q}}=0$.
Taking $\nu=0$ in~\eqref{opEigenconstraint}, we obtain
$(\mathscr{L}_{\mathbf{u}}^{(\sigma)}-c/2)\mathscr{R}_{\mathfrak{q}}=0$. By~\eqref{eqCutoffLimit}
and the self-adjointness of $\mathscr{L}_{\mathbf{u}}^{(\sigma)}$, we have
\[
 \|\mathscr{R}_{\mathfrak{q}}\|_{L^2}^2=\lim_{\epsilon\to0^+}
 \langle f_\epsilon,(\mathscr{L}_{\mathbf{u}}^{(\sigma)}-c/2)\mathscr{R}_{\mathfrak{q}}\rangle_{L^2}=0 .
\]
\end{proof}

\subsection{The Boundary Values of an Elliptic Profile}\label{secLimits}

The modulus of a function in $\mathcal{Z}^1$ need not have a limit
at either end of the real line. For solutions of
\eqref{eqProfileD}, we first deduce the existence of both limits
from a first integral and the following elementary lemma.
To prove that they coincide, we shall use a second identity and
the skew-adjointness of the Hilbert transform.

\begin{lem}\label{lemFiniteZeroSet}
Let $f:\mathbb{R}\to\mathbb{R}$ be bounded and continuous and let
$P:\mathbb{R}\to\mathbb{R}$ be continuous with a finite zero set.
If $P(f(x))\to0$ as $x\to+\infty$, then $f(x)\to\ell_P$ as
$x\to+\infty$ for some $\ell_P\in P^{-1}(\{0\})$.
\end{lem}
\begin{proof}
We set $m_-=\liminf_{x\to+\infty}f(x)$ and $m_+=\limsup_{x\to+\infty}f(x)$.
If $m_-<m_+$, then for any $s\in(m_-,m_+)$ and any $n\geq1$, the intermediate
value theorem gives $x_n\geq n$ such that $f(x_n)=s$. Hence
$P(s)=\lim_{n\to+\infty}P(f(x_n))=0$, a contradiction.
Thus $m_-=m_+=:\ell_P$ and $P(\ell_P)=0$ by continuity.
\end{proof}

\begin{prop}\label{propSameLimits}
Let $\mathbf{u}\in\mathcal{Z}^1$ solve~\eqref{eqProfileD}. There
exists $b\geq0$ such that $|\mathbf{u}(x)|\to b$ as $|x|\to+\infty$.
Moreover, $\omega b=0$. Setting $r:=|\mathbf{u}|^2$ and $\lambda:=c/2$,
we have
\begin{equation}\label{eqGeneralCurrent}
 \mathrm{Im}(\overline{\mathbf{u}}\,\partial_x\mathbf{u})
 =(\lambda+\sigma b^2)(r-b^2)+\frac{\sigma}{2}(r-b^2)^2
 \in H^\infty.
\end{equation}
In particular, we have $r-b^2\in L^4$, and $r-b^2\in L^2$ if
$\lambda+\sigma b^2\ne0$.
\end{prop}

\begin{proof}
By Proposition~\ref{propGeneralRegularity}, we have
$\mathbf{u}\in\mathcal{Z}^\infty$ and $\omega\mathbf{u}\in H^\infty$.
Thus~\eqref{eqProfODE} holds pointwise on $\mathbb{R}$ and reads
\begin{equation}\label{eqRealFormProfile}
 \mathbf{u}''-ic\mathbf{u}'-\omega\mathbf{u}
 -i\sigma r'\mathbf{u}+\sigma\mathbb{H}(r')\mathbf{u}=0
 \qquad\text{in }H^\infty.
\end{equation}
Set $J:=\mathrm{Im}(\overline{\mathbf{u}}\,\mathbf{u}')$.
Multiplying~\eqref{eqRealFormProfile} by $\overline{\mathbf{u}}$
and taking imaginary parts yields $J'=(\lambda+\sigma r)r'$. Integrating, we obtain
\[
 P(s):=\lambda s+\tfrac{\sigma}{2}s^2
       +J(0)-\lambda r(0)-\tfrac{\sigma}{2}r(0)^2,\qquad J=P(r)\in H^\infty.
\]
Since $\mathbf{u}'\in H^1$ and $\mathbf{u}$ is bounded, $J(x)\to0$
as $|x|\to+\infty$. Since $r$ is bounded and continuous and $P$
has degree two, Lemma~\ref{lemFiniteZeroSet} applied to $r$ and
$r(-\cdot)$ yields the existence of the limits
$r_\pm:=\lim_{x\to\pm\infty}r(x)$, with $P(r_-)=P(r_+)=0$.

If $\omega\ne0$, then $\mathbf{u}\in H^1$ by
Proposition~\ref{propGeneralRegularity}, whence $r_-=r_+=0$.
Suppose that $\omega=0$. Multiplying~\eqref{eqRealFormProfile} by
$2\overline{\mathbf{u}'}$ and taking real parts gives
\begin{equation}\label{eqSecondIdentity}
 (|\mathbf{u}'|^2)'-2\sigma Jr'+\sigma r'\mathbb{H}(r')=0
 \qquad\text{in }L^1(\mathbb{R};\mathbb{R}).
\end{equation}
Indeed, we have $\operatorname{Re}(-i\mathbf{u}\overline{\mathbf{u}'})=-J$.
Since $J,r'\in L^2(\mathbb{R};\mathbb{R})$ and
$\int_{\mathbb{R}}r'\mathbb{H}(r')\,\mathrm{d}x=0$, integration
of~\eqref{eqSecondIdentity} yields
\[
 0=\int_{\mathbb{R}}Jr'\,\mathrm{d}x=\int_{r_-}^{r_+}P(s)\,\mathrm{d}s.
\]
If $r_-\ne r_+$, then $P(s)=\frac{\sigma}{2}(s-r_-)(s-r_+)$,
so the last integral equals $-\sigma(r_+-r_-)^3/12$, a contradiction.

Writing $r_-=r_+=b^2$, $b\geq0$, we obtain~\eqref{eqGeneralCurrent}
from $P(b^2)=0$. When $\lambda+\sigma b^2=0$, we have
$|r-b^2|^4=4|J|^2$. Otherwise, for $|x|$ large enough that
$|r(x)-b^2|\leq|\lambda+\sigma b^2|$, we get
\[
 |r(x)-b^2|\leq\frac{2|J(x)|}{|\lambda+\sigma b^2|}.
\]
The last two assertions now follow from $J\in L^2$ and $r\in L^\infty$.
\end{proof}

When $\lambda+\sigma b^2=0$, Proposition~\ref{propSameLimits} gives only
$r-b^2\in L^4$. To project this difference, we use the $L^p$ boundedness
of $\Pi$. By the theorem of M.~Riesz on the Hilbert transform~\cite{Stein},
we have $\|\Pi f\|_{L^p}\leq C_p\|f\|_{L^p}$
for $1<p<+\infty$,
where $C_p$ depends only on $p$. The extensions agree on the
intersections of these spaces. For $f\in\mathcal{Z}^\infty\cap L^p$,
we claim that
\begin{equation}\label{eqLpProjection}
 \Pi f\in\mathcal{Z}^\infty_+\cap L^p,\qquad D\Pi f=\Pi Df\in H^\infty_+ .
\end{equation}
Indeed, we have $\chi_\epsilon f\to f$ in $L^p$ and
$D(\chi_\epsilon f)\to Df$ in $L^2$ as above. By boundedness of $\Pi$,
we have $\Pi(\chi_\epsilon f)\to\Pi f$ in $L^p$ and
$D\Pi(\chi_\epsilon f)=\Pi D(\chi_\epsilon f)\to\Pi Df$ in $L^2$.
Passing to the limit in $\mathscr{S}'$ gives
$\operatorname{supp}\widehat{\Pi f}\subset[0,+\infty)$ and
$D\Pi f=\Pi Df\in H^\infty_+$, since $Df\in H^\infty$.
The locally absolutely continuous representative satisfies
\[
 |\Pi f(x)|\leq \int_x^{x+1}|\Pi f(y)|\,\mathrm{d}y
                    +\|D\Pi f\|_{L^2}\leq C_p\|f\|_{L^p}+\|Df\|_{L^2}.
\]
For real-valued $f\in L^p$ the identity $f=\Pi f+\overline{\Pi f}$
follows by density from~\eqref{eqRealHardySplitting}.

\subsection{Poisson Integrals and Uniqueness of Hardy Functions}\label{secPoisson}

A uniqueness property of Hardy functions will be used to determine the
density of a traveling wave. The Poisson integral also plays a role in
the proof of orbital instability in Section~\ref{secInstability}.

For $f\in L^2+L^\infty$ and $\mathsf{z}=x+iy\in\mathbb{C}_+$, let
$\underline{f}(\mathsf{z})=\mathbf{P}_{\mathsf{z}}(f)$ denote the Poisson
integral of $f$ as in~\cite[formulas~(2.92)--(2.94)]{SunCMdNLSfocHZ}.
Since the Poisson kernel belongs to $L^1\cap L^2$ for each $y>0$,
$\underline{f}(\cdot+iy)\in L^\infty$. For $f\in L^2_+$, the function
$\underline{f}$ is holomorphic in $\mathbb{C}_+$ and, by~\cite[formula~(2.135)]{SunCMdNLSfocHZ}, we have
\begin{align}
\underline{f}(\mathsf{z})=\mathbf{P}_{\mathsf{z}}(f)
&:=\frac{y}{\pi}\int_{\mathbb{R}}
                 \frac{f(t)}{(t-x)^2+y^2}\,\mathrm{d}t
 =\frac{1}{2\pi i}\int_{\mathbb{R}}
                 \frac{f(t)}{t-\mathsf{z}}\,\mathrm{d}t
\label{PIPoissonDefinition}\\
&=\frac{1}{2\pi}\int_0^{+\infty}
                 e^{i\mathsf{z}\xi}\widehat f(\xi)\,\mathrm{d}\xi
 =\frac{1}{2\pi}\int_0^{+\infty}
                 e^{ix\xi-y\xi}\widehat f(\xi)\,\mathrm{d}\xi.
\label{PIFourierFormula}
\end{align}

\begin{lem}\label{lemHardyBoundaryUniqueness}
Let $f\in L^2_+$ with $\widehat f\in L^1$. If its continuous
representative vanishes on a nonempty open interval, then $f=0$.
The condition $\widehat f\in L^1$ is automatic for $f\in H^s_+$ with $s>1/2$.
\end{lem}

\begin{proof}
By Fourier inversion~\cite[Chapter~9]{Rudin87}, we take
\[
 f(x)=\frac{1}{2\pi}\int_0^{+\infty} e^{ix\xi}\widehat f(\xi)\,\mathrm{d}\xi
\]
as the continuous representative of $f$. For $\mathsf{z}\in\mathbb{C}_+$
and $\xi\geq0$, we have $|e^{i\mathsf{z}\xi}|\leq1$. Thus dominated
convergence in~\eqref{PIFourierFormula} gives
$\underline{f}(\mathsf{z})\to f(x)$ as $\mathsf{z}\to x$ from
$\mathbb{C}_+$, for every $x\in\mathbb{R}$.

If $f$ vanishes on a nonempty open interval, the Schwarz reflection
principle~\cite[Theorem~11.14]{Rudin87} extends $\underline{f}$
holomorphically across that interval. The extension vanishes there,
so the identity theorem gives $\underline{f}=0$ in $\mathbb{C}_+$.
Taking boundary values again yields $f=0$ on $\mathbb{R}$.
Finally, for $f\in H^s_+$ with $s>1/2$, the required integrability
follows from
\[
 \|\widehat f\|_{L^1}\leq
 \|\langle\xi\rangle^{-s}\|_{L^2}\,
 \|\langle\xi\rangle^s\widehat f\|_{L^2}<+\infty .
 \qedhere
\]
\end{proof}

\subsection{Two Ordinary Differential Equations}\label{secODEUniqueness}

In the reconstruction of a traveling wave, we shall first determine
a Hardy function $w$ and then solve a linear equation whose coefficients
depend on $Dw$. We record a uniqueness property of this equation for
arbitrary fixed $w$.

\begin{lem}\label{lemLinearODEUniqueness}
Fix $w\in\mathcal{C}^1(\mathbb{R};\mathbb{C})$,
$c,\omega\in\mathbb{R}$, and
$\sigma\in\{1,-1\}$. Let $q_1,q_2\in\mathcal{C}^2(\mathbb{R};\mathbb{C})$
satisfy
\begin{equation}\label{eqFixedWODE}
 D^2q_j-cDq_j-2\sigma(Dw)q_j=-\omega q_j
 \quad\text{in }\mathcal{C}(\mathbb{R};\mathbb{C}),\qquad j\in\{1,2\}.
\end{equation}
If $q_1(x_0)=q_2(x_0)$ and $q_1'(x_0)=q_2'(x_0)$ at some
$x_0\in\mathbb{R}$, then $q_1=q_2$ on $\mathbb{R}$.
In particular, equality on a nonempty open interval implies equality
on the whole real line.
\end{lem}

\begin{proof}
We set $v=q_1-q_2$ and $Y=(v,v')^{\mathsf{T}}\in
\mathcal{C}^1(\mathbb{R};\mathbb{C}^2)$. Since $Dw$ is
continuous, formula~\eqref{eqFixedWODE} gives
\[
 Y'=\mathsf{A}Y\in\mathcal{C}(\mathbb{R};\mathbb{C}^2),\qquad
 \mathsf{A}(x)=\begin{pmatrix}0&1\\ \omega-2\sigma Dw(x)&ic\end{pmatrix},
 \qquad Y(x_0)=0.
\]
Fix any finite interval $[a,b]$ containing $x_0$, and put
$M_{\mathsf{A}}=\sup_{x\in[a,b]}\|\mathsf{A}(x)\|<+\infty$.
Integrating the system and taking Euclidean norms yields
\[
 |Y(x)|\leq M_{\mathsf{A}}\int_{x_0}^x|Y(s)|\,\mathrm{d}s
 \quad(x_0\leq x\leq b),
 \qquad
 |Y(x)|\leq M_{\mathsf{A}}\int_x^{x_0}|Y(s)|\,\mathrm{d}s
 \quad(a\leq x\leq x_0).
\]
Applying Gr\"onwall's inequality in both directions from $x_0$, we
obtain $Y=0$ on $[a,b]$. Indeed, for $0\leq t\leq b-x_0$, the function
$F_Y(t):=\int_0^t|Y(x_0+s)|\,\mathrm{d}s$ satisfies
$F_Y'\leq M_{\mathsf{A}}F_Y$ and $F_Y(0)=0$. Hence
$(e^{-M_{\mathsf{A}}t}F_Y(t))'\leq0$ and $F_Y=0$. The same argument
applies to $Y(x_0-t)$ for $0\leq t\leq x_0-a$.
The endpoints $a,b$ are arbitrary, so $v=0$ on $\mathbb{R}$.
If the two solutions coincide on an open interval, they have the
same value and derivative at any interior point of that interval.
\end{proof}

\noindent The lemma applies, in particular, to every fixed
$w\in H^\infty_+$. No relation
between $w$ and $|q_j|^2$ is required, and the proof does not divide
by either solution. The statement therefore applies also when a
solution has real zeros.

We shall apply the following lemma to the projected density and, in
Proposition~\ref{StabGroundStates}, to a scalar multiple of each minimizer.

\begin{lem}[A Riccati equation]\label{lemHardyRiccati}
Let $\sigma\in\{1,-1\}$ and let $w\in L^2_{\mathrm{loc}}\cap\mathscr{S}'$
with $\operatorname{supp}(\widehat{w})\subset[0,+\infty)$ satisfy
\begin{equation}\label{eqHardyRiccati}
Dw=\sigma w^2\quad\text{in }\mathscr{D}'(\mathbb{R}),\qquad
w^2\in L^1_{\mathrm{loc}}.
\end{equation}
Then $w$ admits a unique continuous representative, still denoted by $w$.
Either $w=0$, or there exist $\gamma\in\mathbb{R}$ and
$\beta>0$ such that
\begin{equation}\label{eqHardyRiccatiProfile}
w(x)=\frac{i\sigma}{x-\gamma+i\beta},
\qquad x\in\mathbb{R},\qquad w\in H^\infty_+.
\end{equation}
In the latter case, we have
\begin{equation}\label{eqHardyRiccatiFourier}
\widehat w(\xi)=2\pi\sigma e^{-i\gamma\xi-\beta\xi}
                  \mathbf{1}_{(0,+\infty)}(\xi)
\quad\text{for a.e. }\xi\in\mathbb{R},\qquad \widehat w\in L^1\cap L^2.
\end{equation}
Every solution belongs to $H^\infty_+$, and a nonzero solution has no real zero.
Conversely, zero and every function in \eqref{eqHardyRiccatiProfile}
satisfy \eqref{eqHardyRiccati}.
\end{lem}

\begin{proof}
Since $w\in L^2_{\mathrm{loc}}$, we have $w^2\in L^1_{\mathrm{loc}}$. Equation
\eqref{eqHardyRiccati} gives $w'=i\sigma w^2$ in distributions,
so $w\in W^{1,1}_{\mathrm{loc}}$. Its locally absolutely continuous
representative is unique and satisfies
\[
w(x)=w(x_0)+i\sigma\int_{x_0}^x w(y)^2\,\mathrm{d}y,
\qquad x,x_0\in\mathbb{R}.
\]
Since $w^2$ is continuous, the right-hand side is continuously
differentiable. Thus $w\in\mathcal{C}^1$ and
$w'=i\sigma w^2$ everywhere. Uniqueness for this scalar equation
implies that a solution vanishing at one point is identically zero.
Indeed, on any compact interval the polynomial vector field
$\zeta_0\mapsto i\sigma\zeta_0^2$ is Lipschitz on the bounded range of
the solution, so the conclusion follows from Gr\"onwall's inequality.

Assume that $w\ne0$. Then $w$ has no real zero and
$(1/w)'=-i\sigma$. There exists $z\in\mathbb{C}$ such that
$1/w(x)=-i\sigma(x-z)$ for every $x\in\mathbb{R}$.
The number $z$ cannot be real, since $w$ is continuous on
$\mathbb{R}$. Thus $w=i\sigma/(x-z)\in L^2$, whence $w\in L^2_+$. If $z=\gamma+iy$ with $y>0$, the Fourier transform
of $i\sigma/(x-\gamma-iy)$ is
\[
-2\pi\sigma e^{-i\gamma\xi+y\xi}
                 \mathbf{1}_{(-\infty,0)}(\xi).
\]
We verify this formula by Fourier inversion, since the displayed function
belongs to $L^1\cap L^2$. Its nonzero values on $(-\infty,0)$ contradict $w\in L^2_+$.
Hence $z=\gamma-i\beta$ with $\beta>0$, and
\eqref{eqHardyRiccatiProfile} follows. Similarly, we obtain
\[
\frac1{2\pi}\int_0^{+\infty}
       2\pi\sigma e^{-i\gamma\xi-\beta\xi}e^{ix\xi}
                       \,\mathrm{d}\xi
=\frac{\sigma}{\beta-i(x-\gamma)}
=\frac{i\sigma}{x-\gamma+i\beta},
\]
which proves \eqref{eqHardyRiccatiFourier} and the asserted
Sobolev regularity. The converse follows by differentiation.
\end{proof}

\setlength{\abovedisplayskip}{7.3pt plus 2pt minus 3pt}
\setlength{\belowdisplayskip}{7.3pt plus 2pt minus 3pt}
\section{Traveling Waves under the Nonzero Boundary Condition}\label{secNonzero}

In view of Propositions~\ref{propProfile} and~\ref{propSameLimits},
we first consider the case where $b=\lim_{|x|\to+\infty}|\mathbf{u}(x)|$
is positive. Then $\omega=0$, and Proposition~\ref{propGeneralRegularity}
gives $\mathbf{u}\in\mathcal{Z}^\infty$. The change of variables
$\mathbf{u}(x)=b\mathsf{Q}(b^2x)$ in~\eqref{eqProfileD} gives
\[
 b^5\bigl(D^2\mathsf{Q}-(c/b^2)D\mathsf{Q}
           -2\sigma\mathsf{Q}\Pi D(|\mathsf{Q}|^2)\bigr)(b^2x)=0\quad\text{in }H^\infty,
\]
since $\Pi$ commutes with positive dilations. The transformation
is invertible and preserves $\mathcal{Z}^1$. Thus we take $b=1$
and denote the normalized velocity again by $c$.

We first determine the density by means of Lemma~\ref{lemExtendedKernel}
and the uniqueness property of Hardy functions established in
Lemma~\ref{lemHardyBoundaryUniqueness}. We then reconstruct the
complex profile. Its chirality allows us to restrict the Lax
operator to $L^2_+$ and to determine its spectral subspaces.

\subsection{Classification of Traveling Waves}\label{NCClassification}

\begin{lem}\label{NCRegularity}
Let $\sigma\in\{1,-1\}$, $c,\omega\in\mathbb{R}$ and $\mathbf{u}\in\mathcal{Z}^1$
satisfy \eqref{eqProfileD} with $|\mathbf{u}(x)|\to1$ as
$|x|\to+\infty$. Then $\omega=0$ and $\mathbf{u}\in\mathcal{Z}^\infty$.
Writing $\mathsf{Q}:=\mathbf{u}$, we set
\begin{equation}\label{NCRhoW}
 \rho:=|\mathsf{Q}|^2-1\in L^4\cap\mathcal{Z}^\infty,\qquad
 w:=\Pi\rho\in L^4\cap\mathcal{Z}^\infty_+,\qquad \lambda:=\frac c2.
\end{equation}
The following identities hold on the whole real line.
\begin{align}
 D^2\mathsf{Q}-cD\mathsf{Q}-2\sigma\mathsf{Q}Dw&=0\quad\text{in }H^\infty,
     \label{NCProfileODE}\\
 \mathrm{Im}(\overline{\mathsf{Q}}\,\partial_x\mathsf{Q})
     &=(\lambda+\sigma)\rho+\frac{\sigma}{2}\rho^2\in H^\infty.
     \label{NCCurrent}
\end{align}
\end{lem}

\begin{proof}
Propositions~\ref{propGeneralRegularity} and~\ref{propSameLimits}
give $\omega=0$, the assertions about $\mathsf{Q}$ and $\rho$,
and~\eqref{NCCurrent}. By~\eqref{eqLpProjection} with $p=4$, we have
$w\in L^4\cap\mathcal{Z}^\infty_+$ and $Dw=\Pi D\rho\in H^\infty_+$.
This proves~\eqref{NCProfileODE}.
\end{proof}

By Proposition~\ref{propProfile}, it suffices to classify the profiles
$\mathsf{Q}$ of Lemma~\ref{NCRegularity}. Since $\rho\in L^4$, we may
write~\eqref{NCProfileODE} as
\begin{equation}\label{NCEllipticClassification}
 D^2\mathsf{Q}-cD\mathsf{Q}
 -2\sigma\mathsf{Q}D\Pi(|\mathsf{Q}|^2-1)=0
 \quad\text{in }H^\infty.
\end{equation}

\subsubsection{From the Spectral Constraint to a Riccati Equation}

Let $\mathsf{Q}$ be as in Lemma~\ref{NCRegularity}. Since $\mathsf{Q}\notin L^2$,
we cannot take $f=\mathsf{Q}$ in Proposition~\ref{opEigenspace}.
By~\eqref{NCRhoW} and~\cite[Lemma~2.54, formula~(2.174)]{SunCMdNLSfocHZ},
we have $w^2\in L^2\cap\mathcal{Z}^\infty_+=H^\infty_+$. We set
\begin{equation}\label{NCGHK}
\begin{aligned}
 g&:=D\mathsf{Q}-\sigma\mathsf{Q}w\in L^4\cap\mathcal{Z}^\infty,\\
 h&:=Dw-\sigma w^2\in H^\infty_+,\qquad
 \mathfrak{k}:=\lambda w+\tfrac12 h\in L^4\cap\mathcal{Z}^\infty_+.
\end{aligned}
\end{equation}
We use $\Pi$ on $L^4$ and $L^2$ as in~\eqref{eqLpProjection}.
In particular, $\Pi w=w$ by density.

To see how $g$ arises, take $\chi_\epsilon$ as in~\eqref{eqChiralCutoff}.
Since $\chi_\epsilon\mathsf{Q}\in H^2$ and $\Pi\chi_\epsilon=\chi_\epsilon$, we have
\[
 (\mathscr{L}_{\mathsf{Q}}^{(\sigma)}+\sigma)(\chi_\epsilon\mathsf{Q})
 =D(\chi_\epsilon\mathsf{Q})-\sigma\mathsf{Q}\Pi(\chi_\epsilon\rho)
 \longrightarrow D\mathsf{Q}-\sigma\mathsf{Q}w=g
 \quad\text{in }L^4\quad\text{as }\epsilon\to0^+.
\]
Indeed, $D\mathsf{Q},\rho\in L^4$, $\Pi$ is bounded on $L^4$ and
$\|D\chi_\epsilon\|_{L^4}=\epsilon^{3/4}\|D\chi_1\|_{L^4}$.
The chirality of $g$ is still unknown.

At the critical velocity $c=-2\sigma$, we have $\lambda=-\sigma$,
so~\eqref{NCCurrent} yields $\rho\in L^4$ but does not give $\rho\in L^2$.
We do not yet know whether $g\in L^2$, whereas Proposition~\ref{opEigenspace}
requires $g\in H^2$. We therefore use the cutoff argument of
Lemma~\ref{lemExtendedKernel} for all velocities.

\begin{lem}\label{NCRenormalized}
The functions in~\eqref{NCGHK} satisfy
\begin{align}
\Pi(\overline{\mathsf{Q}}g)&=\mathfrak{k}\in L^4\cap\mathcal{Z}^\infty_+,
\label{NCProjectedG}\\
Dg&=(2\lambda-\sigma w)g+2\sigma\mathsf{Q}\mathfrak{k}\in H^\infty,
\label{NCDg}\\
D^2g-cDg-2\sigma\mathsf{Q}D\mathfrak{k}&=0\quad\text{in }H^\infty,\qquad
Dg-\sigma\mathsf{Q}\mathfrak{k}=\lambda g\in L^4\cap\mathcal{Z}^\infty.
\label{NCGeigen}
\end{align}
\end{lem}

\begin{proof}
Using $D=-i\partial_x$ and formula~\eqref{NCCurrent}, we obtain
\begin{equation}\label{NCCurrentD}
\overline{\mathsf{Q}}D\mathsf{Q}
=\mathrm{Im}(\overline{\mathsf{Q}}\,\partial_x\mathsf{Q})
  +\frac12D\rho
=(\lambda+\sigma)\rho+\frac{\sigma}{2}\rho^2+\frac12D\rho
\in H^\infty.
\end{equation}
The $H^\infty$ regularity in~\eqref{NCCurrentD} follows from the left-hand
side and~\eqref{eqZhidkovMultiplier}, without assuming $\rho\in L^2$.
By~\eqref{NCRhoW}, we have $D\rho\in H^\infty$ and
$\rho^2,\rho w,|w|^2\in L^2\cap\mathcal{Z}^\infty=H^\infty$.
Since $\rho=w+\overline{w}$ and $w^2\in H^\infty_+$, it follows that
\[
 \Pi(\rho^2)=w^2+2\Pi(|w|^2)\in H^\infty_+,\qquad
 \Pi(\rho w)=w^2+\Pi(|w|^2)\in H^\infty_+.
\]
Combining these identities with~\eqref{NCGHK} and~\eqref{NCCurrentD}, we obtain
\begin{align*}
\Pi(\overline{\mathsf{Q}}g)
&=\underbrace{\Pi(\overline{\mathsf{Q}}D\mathsf{Q})}_{\in H^\infty_+}
 -\sigma\underbrace{\Pi((1+\rho)w)}_{\in L^4\cap\mathcal{Z}^\infty_+}\\
&=\lambda w+\tfrac12Dw
  +\tfrac{\sigma}{2}\Pi(\rho^2)-\sigma\Pi(\rho w)
 =\lambda w+\tfrac12(Dw-\sigma w^2)=\mathfrak{k}\in L^4\cap\mathcal{Z}^\infty_+.
\end{align*}
Moreover, \eqref{NCProfileODE} implies
\begin{align*}
Dg
&=(2\lambda-\sigma w)D\mathsf{Q}+\sigma\mathsf{Q}Dw\\
&=(2\lambda-\sigma w)g+\sigma\mathsf{Q}(2\lambda w+h)\in H^\infty.
\end{align*}
The first line gives $Dg\in H^\infty$ by~\eqref{eqZhidkovMultiplier}.
In the second line each summand belongs a priori to $L^4\cap\mathcal{Z}^\infty$.
Since $2\lambda w+h=2\mathfrak{k}$, this proves~\eqref{NCDg}.
Differentiating~\eqref{NCDg} and using
$D\mathsf{Q}=g+\sigma\mathsf{Q}w\in H^\infty$, we obtain
\begin{align*}
D^2g-2\lambda Dg-2\sigma\mathsf{Q}D\mathfrak{k}
&=-\sigma(Dw)g-\sigma wDg+2\sigma(D\mathsf{Q})\mathfrak{k}\\
&=\sigma(-Dw-2\lambda w+\sigma w^2+2\mathfrak{k})g=0\quad\text{in }H^\infty.
\end{align*}
Here each product in the first line belongs to $H^\infty$ by~\eqref{eqZhidkovMultiplier},
and the last equality follows from $2\mathfrak{k}=2\lambda w+Dw-\sigma w^2$.
To prove the second identity in~\eqref{NCGeigen}, we first write
\[
 \overline{\mathsf{Q}}g=-\sigma w+
 \underbrace{\overline{\mathsf{Q}}D\mathsf{Q}-\sigma\rho w}_{=:F_g\in H^\infty}
 \in L^4\cap\mathcal{Z}^\infty.
\]
For every $\epsilon>0$, we have $\chi_\epsilon g\in H^\infty$ and
$\chi_\epsilon w,\chi_\epsilon \mathfrak{k}\in H^\infty_+$ by~\eqref{eqZhidkovMultiplier}
and Lemma~\ref{lemHardyProducts}.
By~\eqref{NCProjectedG}, we have $\mathfrak{k}=-\sigma w+\Pi F_g$
in $L^4$. Since $\Pi(\chi_\epsilon w)=\chi_\epsilon w\in L^2_+$,
the terms $-\sigma\chi_\epsilon w$ cancel, and we obtain
\begin{align*}
 \Pi(\overline{\mathsf{Q}}\chi_\epsilon g)-\chi_\epsilon \mathfrak{k}
 &=\Pi(\chi_\epsilon F_g)-\chi_\epsilon\Pi F_g\\
 &=\Pi((\chi_\epsilon-1)F_g)-(\chi_\epsilon-1)\Pi F_g
 \longrightarrow0\quad\text{in }L^2_+.
\end{align*}
By~\eqref{NCDg} and~\eqref{NCGHK}, the two terms proportional to
$\mathsf{Q}w$ cancel, and we obtain
\begin{align*}
 Dg-\lambda g-\sigma\mathsf{Q}\mathfrak{k}
 &=(\lambda-\sigma w)g+\sigma\mathsf{Q}\mathfrak{k}\\
 &=(\lambda-\sigma w)D\mathsf{Q}
                +\mathsf{Q}(w^2+\tfrac{\sigma}{2}h)\in H^\infty.
\end{align*}
Thus the entire difference $Dg-\lambda g-\sigma\mathsf{Q}\mathfrak{k}$
belongs to $L^2$. Applying dominated convergence to its product with
$\chi_\epsilon$ and using $\|(D\chi_\epsilon)g\|_{L^2}\leq
\sqrt{\epsilon}\|D\chi_1\|_{L^2}\|g\|_{L^\infty}$, we obtain
\begin{align*}
 (\mathscr{L}_{\mathsf{Q}}^{(\sigma)}-\lambda)(\chi_\epsilon g)
 &=\chi_\epsilon(Dg-\lambda g-\sigma\mathsf{Q}\mathfrak{k})
    +(D\chi_\epsilon)g\\
 &\quad-\sigma\mathsf{Q}\bigl(\Pi(\overline{\mathsf{Q}}\chi_\epsilon g)
                  -\chi_\epsilon\mathfrak{k}\bigr)\\
 &\longrightarrow Dg-\lambda g-\sigma\mathsf{Q}\mathfrak{k}
    \qquad\text{in }L^2.
\end{align*}
Since $\overline{\mathsf{Q}}g\in\mathcal{Z}^\infty\cap L^4$,
\eqref{eqLpProjection} with $p=4$ and~\eqref{NCProjectedG} give
$D\mathfrak{k}=\Pi D(\overline{\mathsf{Q}}g)\in H^\infty_+$. Thus the first identity
in~\eqref{NCGeigen} is precisely~\eqref{eqKernelExpression} with
$\mathbf{u}=\mathsf{Q}$ and $\mathfrak{q}=g$. In the notation of~\eqref{eqCutoffLimit},
Lemma~\ref{lemExtendedKernel} therefore gives
$\mathscr{R}_g=Dg-\lambda g-\sigma\mathsf{Q}\mathfrak{k}=0$ in $L^2$.
\end{proof}

We next apply Lemma~\ref{lemHardyBoundaryUniqueness} on a half-line where the profile is bounded away from zero.

\begin{lem}\label{lemNCDefect}
Let $\lambda\in\mathbb{R}$, $p_*\in H^1_{\mathrm{loc}}(\mathbb{R};\mathbb{C})$
and $h\in H^1_+$. Assume that $\liminf_{x\to+\infty}|p_*(x)|>0$
and that for some $R_{h,0}\in\mathbb{R}$ we have
\[
 p_*Dh-hDp_*+2\lambda p_*h=0\quad\text{in }\mathscr{D}'((R_{h,0},+\infty)).
\]
Then $h=0$ on $\mathbb{R}$.
\end{lem}

\begin{proof}
By local Sobolev embedding, each term lies in $L^2_{\mathrm{loc}}((R_{h,0},+\infty))$.
Choose $R_h>R_{h,0}$ with $|p_*|\geq\delta>0$ on $(R_h,+\infty)$. Then
$h/p_*\in H^1_{\mathrm{loc}}((R_h,+\infty))\cap L^2((R_h,+\infty))$ and we have
\[
 D\left(\frac{h}{p_*}\right)=\frac{p_*Dh-hDp_*}{p_*^2}
 =-2\lambda\frac{h}{p_*}\in L^2((R_h,+\infty)).
\]
Hence $h(x)=c_h e^{-2i\lambda x}p_*(x)$ for every $x>R_h$, where
$c_h=e^{2i\lambda(R_h+1)}h(R_h+1)/p_*(R_h+1)$. Since $\lambda$ is real,
$|h(x)|\geq\delta|c_h|$ on this half-line. The square integrability
of $h$ gives $c_h=0$. Lemma~\ref{lemHardyBoundaryUniqueness} applies
to $h\in H^1_+$ and yields the desired conclusion.
\end{proof}

\begin{prop}\label{NCRiccati}
Under the assumptions of Lemma~\ref{NCRegularity}, $w=\Pi\rho$ in~\eqref{NCRhoW} satisfies the Riccati equation
\begin{equation}\label{NCRiccatiEquation}
Dw=\sigma w^2\in H^\infty_+,\qquad\text{i.e.}\quad
\partial_xw=i\sigma w^2\in H^\infty_+.
\end{equation}
\end{prop}

\begin{proof}
By~\eqref{NCProjectedG} and~\eqref{NCGeigen} we have
$Dg=\lambda g+\sigma\mathsf{Q}\mathfrak{k}\in H^\infty$. Comparing this identity
with~\eqref{NCDg}, we find
\begin{equation}\label{NCE}
\mathscr{R}_g=(\lambda-\sigma w)g+\sigma\mathsf{Q}\mathfrak{k}=0\quad\text{in }L^4\cap\mathcal{Z}^\infty.
\end{equation}
Here $\mathscr{R}_g$ denotes the limit in~\eqref{eqCutoffLimit} with
$\mathbf{u}=\mathsf{Q}$, $c=2\lambda$ and $\mathfrak{q}=g$.
We shall derive a linear equation for $h$ by eliminating $g$ and
$\mathfrak{k}$ from $(D-2\lambda)\mathscr{R}_g=0$. Using
$D\mathsf{Q}=g+\sigma\mathsf{Q}w$ and~\eqref{NCDg}, we first obtain
\begin{align*}
(D-2\lambda)\mathscr{R}_g
&=-\sigma(Dw)g+(\lambda-\sigma w)(Dg-2\lambda g)
       +\sigma(D\mathsf{Q})\mathfrak{k}+\sigma\mathsf{Q}(D\mathfrak{k}-2\lambda \mathfrak{k})\\
&=\sigma(-Dw-\lambda w+\sigma w^2+\mathfrak{k})g
       +\mathsf{Q}(\sigma D\mathfrak{k}-w\mathfrak{k})\in H^\infty.
\end{align*}
Since $w,\mathfrak{k}\in L^4\cap\mathcal{Z}^\infty_+$, we have $w\mathfrak{k}\in H^\infty_+$. By~\eqref{NCGHK}, we obtain
\begin{align*}
-Dw-\lambda w+\sigma w^2+\mathfrak{k}&=-\tfrac12 h\in H^\infty_+,\\
\sigma D\mathfrak{k}-w\mathfrak{k}&=\sigma\lambda(Dw-\sigma w^2)
                 +\tfrac{\sigma}{2}Dh-\tfrac12 wh\in H^\infty_+.
\end{align*}
Substituting $g=D\mathsf{Q}-\sigma\mathsf{Q}w$ in the preceding
expression for $(D-2\lambda)\mathscr{R}_g$, we see that the two terms involving
$\mathsf{Q}wh$ cancel. We have thus proved that
\begin{equation}\label{NCDefectEquation}
 0=(D-2\lambda)\mathscr{R}_g
 =\tfrac{\sigma}{2}\bigl(\mathsf{Q}Dh-hD\mathsf{Q}
                                      +2\lambda\mathsf{Q}h\bigr)\in H^\infty.
\end{equation}
Since $h\in H^\infty_+$ and
$\lim_{x\to+\infty}|\mathsf{Q}(x)|=1$,
Lemma~\ref{lemNCDefect} gives $h=0$. This proves~\eqref{NCRiccatiEquation}.
\end{proof}

\subsubsection{Reconstruction of the Traveling Wave Profile}

By Proposition~\ref{NCRiccati} and Lemma~\ref{lemHardyRiccati}, the
projected function $w$ is now known up to the choice of its pole
when $w\ne0$. We first consider the reconstruction of $\mathsf{Q}$
for a given $w$. The relation $w=\Pi(|\mathsf{Q}|^2-1)$ will only
be used afterwards to determine the imaginary part of the pole.

\begin{lem}[Reconstruction from the first-order constraint]
\label{lemProfileReconstruction}
Let $\sigma\in\{1,-1\}$, $\lambda\in\mathbb{R}$, and let
$0\ne w\in L^2_+$ satisfy $Dw=\sigma w^2$ in distributions.
By Lemma~\ref{lemHardyRiccati}, we have $w\in H^\infty_+$.
Suppose that $\mathsf{Q}\in\mathcal{C}^2(\mathbb{R};\mathbb{C})$ satisfies
\begin{align}
D^2\mathsf{Q}-2\lambda D\mathsf{Q}
                     -2\sigma\mathsf{Q}Dw&=0\quad\text{in }\mathcal{C}(\mathbb{R};\mathbb{C}),
\label{NCReconstructionODE}\\
(\lambda-\sigma w)D\mathsf{Q}+\mathsf{Q}w^2&=0\quad\text{in }\mathcal{C}^1(\mathbb{R};\mathbb{C}),
\label{NCFirstOrderU}
\end{align}
and that $|\mathsf{Q}(x)|\to1$ as $x\to+\infty$.
Then $\lambda\ne0$, and there exists $a_\infty\in\mathbb{C}$, $|a_\infty|=1$,
such that
\begin{equation}\label{NCReconstruction}
\mathsf{Q}=a_\infty\left(1-\frac{\sigma}{\lambda}w\right)\in a_\infty+H^\infty_+.
\end{equation}
\end{lem}

\begin{proof}
Lemma~\ref{lemHardyRiccati} gives $w(x)\ne0$
for every $x\in\mathbb{R}$ and $w(x)\to0$ at infinity.
If $\lambda=0$, \eqref{NCFirstOrderU} gives
$D\mathsf{Q}=\sigma\mathsf{Q}w$. Since $Dw=\sigma w^2$,
we obtain $D(\mathsf{Q}/w)=0$, hence $\mathsf{Q}=(\mathsf{Q}(0)/w(0))w$ on
$\mathbb{R}$. This contradicts $|\mathsf{Q}(x)|\to1$.
Thus $\lambda\ne0$.

Since $w(x)\to0$ as $x\to+\infty$, we may choose $R_w>0$ so that
$|w(x)|\leq|\lambda|/2$ for $x>R_w$. There, by~\eqref{NCFirstOrderU}, we have
\[
D\left(\frac{\mathsf{Q}}{\lambda-\sigma w}\right)
=\frac{(\lambda-\sigma w)D\mathsf{Q}+\sigma\mathsf{Q}Dw}
       {(\lambda-\sigma w)^2}
=\frac{(\lambda-\sigma w)D\mathsf{Q}+\mathsf{Q}w^2}
       {(\lambda-\sigma w)^2}=0\quad\text{in }\mathcal C^1((R_w,+\infty)).
\]
Thus $\mathsf{Q}=a_\infty(1-\sigma w/\lambda)$ on $(R_w,+\infty)$ for
some $a_\infty\in\mathbb{C}$ with $|a_\infty|=1$, since $|\mathsf{Q}(x)|\to1$.
Set $\widetilde{\mathsf{Q}}:=a_\infty(1-\sigma w/\lambda)\in a_\infty+H^\infty_+$ on $\mathbb{R}$.
Using $Dw=\sigma w^2$ and $D^2w=2w^3$ in $H^\infty_+$, we obtain
\begin{equation}\label{NCConverseDerivatives}
\begin{aligned}
D\widetilde{\mathsf{Q}}&=-\frac{a_\infty}\lambda w^2\in H^\infty_+,\qquad
D^2\widetilde{\mathsf{Q}}=-\frac{2a_\infty\sigma}{\lambda}w^3\in H^\infty_+,\\
D^2\widetilde{\mathsf{Q}}-2\lambda D\widetilde{\mathsf{Q}}-2\sigma \widetilde{\mathsf{Q}}Dw
&=-\frac{2a_\infty\sigma}{\lambda}w^3+2a_\infty w^2
    -2a_\infty\left(1-\frac{\sigma}{\lambda}w\right)w^2=0\quad\text{in }H^\infty_+.
\end{aligned}
\end{equation}
Thus $\widetilde{\mathsf{Q}}$ and $\mathsf{Q}$ solve the same linear equation with the
fixed smooth coefficient $Dw$ on $\mathbb{R}$. Their values and first
derivatives agree at any $x_0>R_w$. Lemma~\ref{lemLinearODEUniqueness}
therefore gives $\widetilde{\mathsf{Q}}=\mathsf{Q}$ on $\mathbb{R}$.
In particular, the possible zeros of $\lambda-\sigma w$ on
$(-\infty,R_w]$ do not affect the conclusion.
\end{proof}

\begin{proof}[\normalfont\bfseries Proof of Theorem~\ref{NCMain}(ii)]
By Proposition~\ref{propProfile}, the solution~\eqref{eqAnsatz} extends to all times.
Proposition~\ref{propSameLimits} gives $|\mathbf{u}(x)|\to b$ as $|x|\to+\infty$
and $\omega=0$ when $b>0$. Rescaling as at the beginning of
Section~\ref{secNonzero}, we may assume $b=1$. By Lemma~\ref{NCRegularity},
$\mathsf{Q}=\mathbf{u}$ and its density are smooth. We set
$\rho=|\mathsf{Q}|^2-1$, $w=\Pi\rho$ and $\lambda=c/2$.
Proposition~\ref{NCRiccati} gives $Dw=\sigma w^2$.
If $w=0$, then $\rho=0$ and
$\mathsf{Q}''-ic\mathsf{Q}'=0$. Hence
$\mathsf{Q}'(x)=\mathsf{Q}'(0)e^{icx}$. Since $\mathsf{Q}'\in L^2$,
$\mathsf{Q}$ is a constant of modulus one.

If $w\ne0$, then for $x\in\mathbb{R}$ and almost every $\xi\in\mathbb{R}$,
Lemma~\ref{lemHardyRiccati} gives
\begin{align}
w(x)&=\frac{i\sigma}{x-\gamma+i\beta},\qquad \beta>0,\quad w\in H^\infty_+,
\label{NCWExplicit}\\
\widehat w(\xi)&=2\pi\sigma e^{-i\gamma\xi-\beta\xi}
                         \mathbf{1}_{(0,+\infty)}(\xi),
  \qquad \widehat w\in L^1\cap L^2.
\label{NCWFourier}
\end{align}
In particular, $\rho=w+\overline{w}\in H^\infty$, so that
$\mathsf{Q}\in\mathcal{M}^n$ for every $n\in\mathbb{N}_+$.
Since $h=0$, we have $\mathfrak{k}=\lambda w\in H^\infty_+$.
Substituting this identity into~\eqref{NCE}, we obtain
\[
 0=(\lambda-\sigma w)(D\mathsf{Q}-\sigma\mathsf{Q}w)
       +\sigma\lambda\mathsf{Q}w
   =(\lambda-\sigma w)D\mathsf{Q}+\mathsf{Q}w^2\in H^\infty.
\]
Hence the assumptions~\eqref{NCReconstructionODE}
and~\eqref{NCFirstOrderU} of Lemma~\ref{lemProfileReconstruction}
are fulfilled. We deduce that $\lambda\ne0$ and
$\mathsf{Q}=e^{i\alpha}(1-\sigma w/\lambda)$.
Since $\rho=w+\overline w$, we have
\begin{equation}\label{NCRhoExplicit}
|\mathsf{Q}(x)|^2-1
=\frac{\lambda^{-2}-2\beta\lambda^{-1}}{(x-\gamma)^2+\beta^2}
=\frac{2\sigma\beta}{(x-\gamma)^2+\beta^2},
 \qquad \rho\in L^1\cap H^\infty.
\end{equation}
Thus $1=2\beta\lambda(1+\sigma\lambda)$, proving~\eqref{NCParameters}--\eqref{NCRanges}.
By~\eqref{NCWFourier}, $\mathsf{Q}-e^{i\alpha}\in H^\infty_+$, so $\mathsf{Q}$ is chiral.
Integrating~\eqref{NCRhoExplicit} gives~\eqref{NCDensity}.

Conversely, constants of modulus one solve~\eqref{NCEllipticClassification}.
For parameters satisfying~\eqref{NCParameters}--\eqref{NCRanges},
we define $w$ by~\eqref{NCWExplicit} and set
$\widetilde{\mathsf{Q}}=e^{i\alpha}(1-\sigma w/\lambda)\in e^{i\alpha}+H^\infty_+$.
The modulus calculation \eqref{NCRhoExplicit} gives
$|\widetilde{\mathsf{Q}}|^2-1=w+\overline w\in H^\infty$, so $w=\Pi(|\widetilde{\mathsf{Q}}|^2-1)\in H^\infty_+$.
Equation \eqref{NCConverseDerivatives} verifies the profile equation.
These profiles belong to $\mathcal{M}^1$ and their translates
$\widetilde{\mathsf{Q}}(x-2\lambda t)$ solve \eqref{eqCMdNLS}. Finally,
$\mathbf{u}(x)-be^{i\alpha}=b(\mathsf{Q}(b^2x)-e^{i\alpha})$
belongs to $H^\infty_+$, proving~\eqref{eqCommonLimit} for $b>0$.
\end{proof}

We point out a consequence concerning the notion of solution.
A priori, Definition~\ref{defWeak} was used with a profile in the
full space $\mathcal{Z}^1$. We have just proved that the resulting
traveling wave belongs to $\mathcal{C}(\mathbb{R};\mathcal{Z}^2_+)$
whenever $b>0$. Proposition~\ref{lemWeakDuhamel} gives the integral
formula~\eqref{eqWeakDuhamel}. On the unit background, let
$e^{i\alpha}$ be the common limit of $\mathsf{Q}$ at both ends.
By uniqueness in $e^{i\alpha}+H^2_+$ (Subsection~\ref{StabAffineConservationSection}),
the solution with datum $\mathsf{Q}$ used in the stability analysis
is precisely $\mathsf{Q}(\cdot-ct)$.

\begin{cor}\label{NCConsequences}
The nonconstant traveling wave profiles on the unit background are the
same in $\mathcal{Z}^1$, $\mathcal{M}^1$ and $\mathcal{M}^1_+$. The corresponding
waves are anti-dark solitary waves with velocities in $(-\infty,-2)\cup(0,+\infty)$
for the focusing equation and dark solitary waves with velocities in
$(0,2)$ for the defocusing equation.
In particular, neither equation admits a nonconstant standing wave
in $\mathcal{M}^1$. For any nonconstant profile in~\eqref{NCProfile}, we have
\begin{equation}\label{NCAffineMass}
 \|\mathsf{Q}-\mathsf{Q}(\infty)\|_{L^2_+}^2
 =\frac{\pi}{\beta\lambda^2}
 =2\pi\left(\sigma+\frac1\lambda\right).
\end{equation}
\end{cor}

\begin{proof}
The first assertions follow from~\eqref{NCParameters}
and~\eqref{NCRanges}--\eqref{NCDensity}.
By~\eqref{NCProfile}, we have
$|\mathsf{Q}(x)-\mathsf{Q}(\infty)|^2
=\lambda^{-2}((x-\gamma)^2+\beta^2)^{-1}$.
Integration on $\mathbb{R}$ and formula~\eqref{NCParameters}
give~\eqref{NCAffineMass}.
\end{proof}

\noindent Up to a phase rotation, the profiles in~\eqref{NCProfile}
coincide with the long-wave limits obtained by Chen and Pelinovsky
\cite[formulas~(4.11)--(4.12)]{ChenPelinovsky}. We use $s$, $\tau$ and $c_1$
for their sign parameter, time variable and wave velocity, respectively.
Their Hilbert transform is $-\mathbb{H}$. Taking
$s=-\sigma$, $\tau=-t$, $c_1=-2\lambda$, $x_1=\gamma$ and writing
$y=x-2\lambda t-\gamma$, we obtain
\[
 u_{\mathrm{CP}}(x,-t)
 =1-\frac{2s(c_1+2s)}{2+is c_1(c_1+2s)y}
 =1-\frac{2(1+\sigma\lambda)}{1-iy/\beta}
 =1-\frac{i}{\lambda(y+i\beta)},
 \qquad u_{\mathrm{CP}}(\cdot,-t)\in 1+H^\infty_+.
\]
For the focusing equation, formula~\eqref{NCProfile} also agrees
with the inverse spectral formula for an anti-dark $1$-soliton in
\cite[Lemma~5.17, formula~(5.72)]{SunCMdNLSfocHZ}.
In that reference, the term \emph{dark} is used for the focusing
solitary waves which we call \emph{anti-dark} in the present paper.
Theorem~\ref{NCMain} shows that these families exhaust all the
nonconstant traveling waves on the unit background in $\mathcal{Z}^1$,
without any a priori restriction on their Fourier supports.

\subsection{Spectral Decomposition of the Chiral Lax Operator}
\label{secSpectrum}

For a constant profile $a_\infty$ of modulus one, the chiral Lax
operator~\eqref{introChiralL} is $D-\sigma$ on $H^1_+$ and has no eigenvalues.
Now let $\mathsf{Q}$ be a nonconstant profile given by~\eqref{NCProfile}.
By~\eqref{NCChirality}, multiplication by $\mathsf{Q}$ preserves $L^2_+$
and multiplication by $\overline{\mathsf{Q}}$ preserves $L^2_-$.
Thus both subspaces reduce $\mathscr{L}_{\mathsf{Q}}^{(\sigma)}$.
In the notation of Subsection~\ref{secOperators}, its restriction
\begin{equation}\label{spL}
\mathbf{L}_{\mathsf{Q}}^{(\sigma)}
:=\left.\mathscr{L}_{\mathsf{Q}}^{(\sigma)}\right|_{L^2_+}
=D-\sigma\mathbf{T}_{\mathsf{Q}}
                  \mathbf{T}_{\overline{\mathsf{Q}}}
:\mathrm{Dom}(\mathbf{L}_{\mathsf{Q}}^{(\sigma)})=H^1_+
  \longrightarrow L^2_+
\end{equation}
is self-adjoint on $L^2_+$. As in
\cite[subsection~5.1]{SunCMdNLSfocHZ}, we denote its absolutely
continuous, singular continuous and pure point spectral subspaces by
$\mathscr{H}_{\mathrm{ac}}(\mathbf{L}_{\mathsf{Q}}^{(\sigma)})$,
$\mathscr{H}_{\mathrm{sc}}(\mathbf{L}_{\mathsf{Q}}^{(\sigma)})$ and
$\mathscr{H}_{\mathrm{pp}}(\mathbf{L}_{\mathsf{Q}}^{(\sigma)})$,
respectively.

We set $z=\gamma-i\beta\in\mathbb{C}_-$, $\zeta=\overline{z}$
and $a_\infty=\mathsf{Q}(\infty)=e^{i\alpha}$. The denominator
polynomial $p_z(X)=X-z$ of $\mathsf{Q}$ determines the inner
function $\theta=\theta_z$ and the unit vector $k_z$ given by
\begin{equation}\label{spThetaKernel}
\theta:=\frac{\cdot-\overline{z}}{\cdot-z}\in 1+H^\infty_+,\qquad
k_z:=\sqrt{\frac{\beta}{\pi}}\frac{1}{\cdot-z}\in H^\infty_+ .
\end{equation}
Chen and Pelinovsky~\cite[Remark~7]{ChenPelinovsky} located the eigenvalue
relative to the continuous spectral band. We now identify the spectral
subspaces of the chiral Lax operator and relate them to $g$ in~\eqref{NCGHK}.

\begin{prop}\label{NCChiralSpectrum}
For every nonconstant profile $\mathsf{Q}$ given by~\eqref{NCProfile},
the chiral Lax operator has the spectral decomposition
\begin{equation}\label{spSpectralSubspaces}
\begin{split}
\mathscr{H}_{\mathrm{ac}}(\mathbf{L}_{\mathsf{Q}}^{(\sigma)})
&=\theta L^2_+,\qquad
\mathscr{H}_{\mathrm{sc}}(\mathbf{L}_{\mathsf{Q}}^{(\sigma)})=\{0\},\\
\mathscr{H}_{\mathrm{pp}}(\mathbf{L}_{\mathsf{Q}}^{(\sigma)})
&=\operatorname{span}_{\mathbb{C}}\{k_z\}
=\operatorname{span}_{\mathbb{C}}\{\mathsf{Q}-a_\infty\}.
\end{split}
\end{equation}
The restriction to the absolutely continuous subspace is self-adjoint on
$\theta L^2_+$ with domain $\theta H^1_+=\theta L^2_+\cap H^1_+$.
It is unitarily equivalent to $D-\sigma$ on $L^2_+$ with domain $H^1_+$,
through multiplication by $\theta$. We thus have the unitary
equivalence
\begin{equation}\label{spDecomposition}
\mathbf{L}_{\mathsf{Q}}^{(\sigma)}
\simeq\lambda\,\mathrm{id}_{\mathbb{C}}
          \oplus(D-\sigma)\big|_{L^2_+}.
\end{equation}
In particular, we have
\begin{equation}\label{spSpectra}
\begin{split}
\sigma_{\mathrm{pp}}(\mathbf{L}_{\mathsf{Q}}^{(\sigma)})
&=\{\lambda\},\qquad
\sigma_{\mathrm{sc}}(\mathbf{L}_{\mathsf{Q}}^{(\sigma)})=\emptyset,\\
\sigma_{\mathrm{ac}}(\mathbf{L}_{\mathsf{Q}}^{(\sigma)})
&=\sigma_{\mathrm{ess}}(\mathbf{L}_{\mathsf{Q}}^{(\sigma)})
=[-\sigma,+\infty).
\end{split}
\end{equation}
The function $g$ in~\eqref{NCGHK} is given by
$g=\lambda(\mathsf{Q}-a_\infty)$, and the eigenvalue $\lambda$ is simple. In the focusing case it is discrete
when $\lambda<-1$ and embedded in the absolutely continuous spectral
interval when $\lambda>0$. In the defocusing case it is discrete and
belongs to $(0,1)$.
\end{prop}

\begin{proof}
Let us first relate the vector $g$ to the profile
$\mathsf{Q}$ for either sign. Using~\eqref{NCReconstruction}
and~\eqref{NCConverseDerivatives}, we obtain
\begin{equation}\label{spEigenvector}
 g=D\mathsf{Q}-\sigma\mathsf{Q}w
 =-\frac{a_\infty}{\lambda}w^2-\sigma a_\infty
       \left(1-\frac{\sigma}{\lambda}w\right)w
 =-a_\infty\sigma w=\lambda(\mathsf{Q}-a_\infty)\in H^\infty_+ .
\end{equation}
Thus $g$ is a nonzero multiple of $k_z$, and~\eqref{NCGeigen} implies
$\mathbf{L}_{\mathsf{Q}}^{(\sigma)}k_z=\lambda k_z\in H^\infty_+$.

For the focusing equation, $\mathsf{Q}$ belongs to the anti-dark
$1$-soliton manifold $\mathcal{U}_1$ by
\cite[Lemma~5.17, formulas~(5.72)--(5.73)]{SunCMdNLSfocHZ}.
The spectral decomposition then follows from
\cite[Proposition~5.2 and formulas~(5.14)--(5.15)]{SunCMdNLSfocHZ}.
We give a direct proof for both signs of the nonlinearity, since
we shall also use~\eqref{spIntertwining} in the proof of
Corollary~\ref{corSameDensity}.

By \cite[Proposition~2.70, formula~(2.221)]{SunCMdNLSfocHZ}
applied to $p_z(X)=X-z$, we have the orthogonal decomposition in $L^2_+$
\begin{equation}\label{spHardydecomposition}
K_\theta:=(\theta L^2_+)^\perp
=\operatorname{span}_{\mathbb{C}}\{k_z\},\qquad
L^2_+=K_\theta\overset{\perp}{\oplus}\theta L^2_+.
\end{equation}
In particular, multiplication by $\theta$ defines the unitary map
\begin{equation}\label{spMtheta}
\mathbf{m}_{\theta}:L^2_+\longrightarrow\theta L^2_+,
\qquad\mathbf{m}_{\theta}f:=\theta f.
\end{equation}
Since $\theta,\overline{\theta}\in W^{1,\infty}(\mathbb{R};\mathbb{C})$,
we have $\theta H^1_+=\theta L^2_+\cap H^1_+$. Indeed, the inverse
of $\mathbf{m}_\theta$ on $\theta L^2_+$ is multiplication by
$\overline{\theta}$.

In view of~\eqref{NCProfile} and~\eqref{NCDensity}, we obtain
\[
 \overline{\mathsf{Q}}\theta
 =\overline{a_\infty}\left(1+\frac{i(\lambda^{-1}-2\beta)}{x-z}\right)
 \in\overline{a_\infty}+H^\infty_+,\qquad
 D\theta=\frac{2\beta}{(x-z)^2}
 =\sigma(|\mathsf{Q}|^2-1)\theta\in H^\infty_+ .
\]
For any $f\in H^1_+$ we have
$\Pi(\overline{\mathsf{Q}}\theta f)=\overline{\mathsf{Q}}\theta f\in H^1_+$.
It follows that
\begin{align}
\mathbf{L}_{\mathsf{Q}}^{(\sigma)}(\theta f)
&=\theta Df+(D\theta)f
       -\sigma\mathsf{Q}\Pi(\overline{\mathsf{Q}}\theta f)
\notag\\
&=\theta Df+\sigma(|\mathsf{Q}|^2-1)\theta f
       -\sigma|\mathsf{Q}|^2\theta f
=\theta(D-\sigma)f\in\theta L^2_+ .
\label{spIntertwining}
\end{align}
Consequently, we have
\begin{equation}\label{spAcUnitaryEquivalence}
\begin{aligned}
\mathrm{Dom}\left(
\left.\mathbf{L}_{\mathsf{Q}}^{(\sigma)}\right|_{\theta L^2_+}\right)
&=\theta H^1_+
=\mathbf{m}_{\theta}\Bigl(\mathrm{Dom}\bigl((D-\sigma)\big|_{L^2_+}\bigr)\Bigr),\\
\left.\mathbf{L}_{\mathsf{Q}}^{(\sigma)}\right|_{\theta L^2_+}
\circ\mathbf{m}_{\theta}
&=\mathbf{m}_{\theta}\circ\bigl((D-\sigma)\big|_{L^2_+}\bigr):H^1_+\longrightarrow\theta L^2_+.
\end{aligned}
\end{equation}
The restriction on the left-hand side is therefore self-adjoint
on $\theta L^2_+$. Since $k_z\in H^1_+$, formula~\eqref{spHardydecomposition}
also gives $H^1_+=K_\theta\oplus\theta H^1_+$. The unitary mapping
$(c_z,f)\in\mathbb{C}\oplus L^2_+\mapsto c_z k_z+\theta f\in L^2_+$
yields~\eqref{spDecomposition}.

Under the Fourier transform, $D-\sigma$ on $L^2_+$ is multiplication
by $\xi-\sigma$ on $L^2((0,+\infty);\mathrm{d}\xi/(2\pi))$.
Hence the spectral measure of $\mathbf{L}_{\mathsf{Q}}^{(\sigma)}$
associated with $c_z k_z+\theta f$ is given by
\begin{equation}\label{spAcSpectralMeasure}
\mathrm{d}\mu_{c_z k_z+\theta f}^{\mathbf{L}_{\mathsf{Q}}^{(\sigma)}}(s)
=|c_z|^2\,\mathrm{d}\delta_\lambda(s)
+\frac{\mathbf{1}_{(-\sigma,+\infty)}(s)}{2\pi}
       |\widehat{f}(s+\sigma)|^2\,\mathrm{d}s.
\end{equation}
Here $\delta_\lambda$ denotes the Dirac measure at $\lambda$.
This proves~\eqref{spSpectralSubspaces} and~\eqref{spSpectra}.
The position of the eigenvalue follows from~\eqref{NCRanges}.
\end{proof}

\begin{rem}\label{spEigenprojection}
For any $f\in L^2_+$, the orthogonal projection of $f$ onto the
eigenline in~\eqref{spSpectralSubspaces} is
\[
 f-\theta\Pi(\overline{\theta}f)
 =(1-\theta)\underline{f}(\zeta)\in K_\theta\subset H^\infty_+ .
\]
Indeed, $\overline{\theta}=1+2i\beta/(x-\zeta)$, and
\cite[formula~(2.220)]{SunCMdNLSfocHZ} gives
\begin{equation}\label{spNegativepart}
 (\mathrm{id}-\Pi)\left(\frac{f}{x-\zeta}\right)
 =\frac{\underline{f}(\zeta)}{x-\zeta}\in H^\infty_- .
\end{equation}
In particular, $\theta L^2_+$ consists of those functions in
$L^2_+$ whose Poisson integrals vanish at $\zeta$.
\end{rem}

\begin{rem}\label{spForbidden}\label{spFullSpace}
The distinction between the two Lax operators is important for
the focusing equation. By the invariance of $L^2_-$ under
multiplication by $\overline{\mathsf{Q}}$, we have
\[
 \mathscr{L}_{\mathsf{Q}}^{(\sigma)}
 =\mathbf{L}_{\mathsf{Q}}^{(\sigma)}\oplus D\big|_{L^2_-}
 \quad\text{on }H^1_+\oplus H^1_-.
\]
Since the second summand has purely absolutely continuous spectrum
$(-\infty,0]$, an eigenvalue $\lambda<-1$ is isolated for
$\mathbf{L}_{\mathsf{Q}}^{(1)}$ but embedded in the absolutely continuous
spectrum of $\mathscr{L}_{\mathsf{Q}}^{(1)}$.
Moreover, the interval $[-1,0]$ lies in the essential spectrum of
$\mathbf{L}_{\mathsf{Q}}^{(1)}$ but contains no eigenvalues of this operator.
\end{rem}

\subsection{Galilean Transformations and Oscillatory Backgrounds}
\label{TWGalilean}\label{secGalilean}

For fixed $\sigma$, Theorem~\ref{NCMain} shows that each admissible $\lambda=c/2$
determines a nonconstant traveling wave profile in $\mathcal{M}^1$
up to translation and phase rotation. We now explain why the Galilean
invariance of~\eqref{eqCMdNLS} cannot be used to vary the velocity
within this family. For a function $u$
on $I\times\mathbb{R}$ and $\xi\in\mathbb{R}$, we define its
Galilean transform on the same time interval by
\[
 (\mathsf{G}_\xi u)(t,x):=
 e^{i\xi x-i\xi^2t}u(t,x-2\xi t),\qquad
 \forall(t,x)\in I\times\mathbb{R}.
\]
We have $\mathsf{G}_{\xi_1}\mathsf{G}_{\xi_2}=
\mathsf{G}_{\xi_1+\xi_2}$ for all $\xi_1,\xi_2\in\mathbb{R}$.

\begin{prop}\label{TWGalileanprop}
Let $\mathsf{Q}$ be a nonconstant profile of the form
\eqref{NCProfile}, with parameters $\alpha,\gamma,\lambda,\beta$ as in
\eqref{NCParameters}--\eqref{NCRanges}. For every $\xi\in\mathbb{R}$,
the function
\begin{equation}\label{TWBoost}
\begin{split}
 W_\xi(t,x)
 &:=e^{i\xi x-i\xi^2t}\mathsf{Q}\bigl(x-2(\lambda+\xi)t\bigr)\\
 &=e^{i\alpha}e^{i\xi x-i\xi^2t}
 \left(1-\frac{i}
 {\lambda\bigl(x-2(\lambda+\xi)t-\gamma+i\beta\bigr)}\right)
\end{split}
\end{equation}
is a classical solution of \eqref{eqCMdNLS} with
$W_\xi(t,\cdot)\in e^{i\xi x}\mathcal{Z}^\infty_+$ for each $t\in\mathbb{R}$.
It can be written as
\begin{equation}\label{TWBoostparameters}
 \begin{gathered}
 W_\xi(t,x)=e^{i\omega_\xi t}\mathbf{u}_\xi(x-c_\xi t),\qquad
 \mathbf{u}_\xi=e^{i\xi x}\mathsf{Q}\in e^{i\xi x}\mathcal{Z}^\infty_+,\\
 c_\xi=2(\lambda+\xi),\qquad\omega_\xi=\xi(\xi+2\lambda).
 \end{gathered}
\end{equation}
Moreover, the density satisfies
\begin{equation}\label{TWBoostdensity}
 |W_\xi(t,\cdot)|^2-1
 =\frac{2\sigma\beta}
        {(\cdot-c_\xi t-\gamma)^2+\beta^2}\in L^1\cap H^\infty,
 \qquad t\in\mathbb{R}.
\end{equation}
If $\xi\ne0$, then $\mathbf{u}_\xi\notin\mathcal{Z}^1$ and
$W_\xi(t,\cdot)\notin\mathcal{Z}^1$ for every $t\in\mathbb{R}$.
Nevertheless, we have
\begin{equation}\label{TWBoostspace}
 \mathbf{u}_\xi-e^{i\alpha}e^{i\xi x}
       \in\bigcap_{s\geq0}H^s,
 \qquad
 (\partial_x-i\xi)\mathbf{u}_\xi
       \in\bigcap_{s\geq0}H^s.
\end{equation}
\end{prop}

\begin{proof}
We set $y=x-2\xi t$. For any smooth solution $u$ with
$D(|u(t)|^2)\in L^2$ for every $t\in\mathbb{R}$, we have
\[
 (i\partial_t+\partial_x^2)
       \bigl(e^{i\xi x-i\xi^2t}u(t,y)\bigr)
 =e^{i\xi x-i\xi^2t}
       (i\partial_t+\partial_y^2)u(t,y)
       \quad\text{in }\mathcal{C}^\infty(\mathbb{R}^2).
\]
Since $|(\mathsf{G}_\xi u)(t,x)|^2=|u(t,y)|^2$ and $\Pi$
commutes with translations on $L^2$, the nonlinear term transforms
by the same factor. Applying these identities to $u(t,x)=\mathsf{Q}(x-2\lambda t)$,
we find that $W_\xi$ in~\eqref{TWBoost} solves~\eqref{eqCMdNLS}. The equality
$\omega_\xi-\xi c_\xi=-\xi^2$ gives
\eqref{TWBoostparameters}, while \eqref{TWBoostdensity} follows
from \eqref{NCDensity}.

Suppose that $\xi\ne0$ and $\mathbf{u}_\xi'\in L^2$. Since
\[
 \mathbf{u}_\xi'
 =e^{i\xi x}\bigl(\mathsf{Q}'+i\xi\mathsf{Q}\bigr)
 \in e^{i\xi x}\mathcal{Z}^\infty_+,
 \qquad \mathsf{Q}'\in H^\infty_+,
\]
we would have $\mathsf{Q}\in L^2$, in contradiction with
$|\mathsf{Q}(x)|\to1$ as $|x|\to+\infty$.
The assertion for each time slice follows by translation and
multiplication by a constant phase. Finally, for any $s\geq0$
and $f\in H^s$, we have
\[
 \|e^{i\xi x}f\|_{H^s}\leq(1+|\xi|)^s\|f\|_{H^s}
\]
since $\langle\eta+\xi\rangle\leq\langle\eta\rangle+|\xi|$
for every $\eta\in\mathbb{R}$. Applying this estimate to
$\mathsf{Q}-e^{i\alpha}$ and $\mathsf{Q}'$, we obtain
\eqref{TWBoostspace} in view of~\eqref{NCChirality} and the identity
$(\partial_x-i\xi)\mathbf{u}_\xi=e^{i\xi x}\mathsf{Q}'\in H^\infty$.
\end{proof}

We call a traveling-wave representation of the form~\eqref{eqAnsatz}
\emph{pure} if $\omega=0$. Each profile~\eqref{NCProfile} gives rise to a second
pure traveling wave in addition to the one in
Theorem~\ref{NCMain}\textup{(ii)}.

\begin{cor}[Pure traveling waves of the second type]
\label{TWSecondtype}
With the parameters of Proposition~\ref{TWGalileanprop}, we~define
\begin{equation}\label{TWQsecond}
 \mathsf{Q}^{\mathrm{II}}_{\lambda,\gamma,\alpha}
 :=e^{i\alpha}e^{-2i\lambda x}
       \left(1-\frac{i}{\lambda(x-\gamma+i\beta)}\right)
 \in e^{-2i\lambda x}\mathcal{Z}^\infty_+,\qquad
 \beta=\frac1{2\lambda(1+\sigma\lambda)}.
\end{equation}
For $\xi=-2\lambda$, the solution $W_\xi$ in~\eqref{TWBoost} is a pure
traveling wave with velocity $-2\lambda$.
For every~$t\in\mathbb{R}$, we~have
\begin{equation}\label{TWSecondwave}
 W_{-2\lambda}(t,\cdot)
 =\mathsf{Q}^{\mathrm{II}}_{\lambda,\gamma,\alpha}(\cdot+2\lambda t)
 \in e^{-2i\lambda x}\mathcal{Z}^\infty_+.
\end{equation}
Its profile satisfies
$|\mathsf{Q}^{\mathrm{II}}_{\lambda,\gamma,\alpha}(x)|\to1$ as
$|x|\to+\infty$, but does not belong to $\mathcal{Z}^1$.
Among the transforms of a fixed nonconstant profile in
Proposition~\ref{TWGalileanprop}, the temporal frequency in the
traveling representation vanishes precisely when $\xi=0$ or
$\xi=-2\lambda$.
\end{cor}

\begin{proof}
It follows from~\eqref{TWBoostparameters} that $\omega_\xi=0$ if and only if
$\xi(\xi+2\lambda)=0$. For $\xi=-2\lambda$, we have
$c_\xi=-2\lambda$ and
$e^{-2i\lambda x-4i\lambda^2t}=e^{-2i\lambda(x+2\lambda t)}$,
which proves \eqref{TWSecondwave}. The remaining assertions follow
from Proposition~\ref{TWGalileanprop}, since $\lambda\ne0$.
The center of the density in~\eqref{TWBoostdensity} moves with
velocity $c_\xi$. Thus changing the velocity in the ansatz cannot
remove a nonzero temporal frequency.
\end{proof}

\begin{rem}\label{TWBoostchirality}
For the nonconstant profile $\mathbf{u}_\xi$ in~\eqref{TWBoostparameters},
the Fourier support is exactly $[\xi,+\infty)$. Indeed, modulation
shifts the Dirac mass at zero to $\xi$, and the Fourier transform of
the rational part is nonzero on $(\xi,+\infty)$ after modulation.
Hence $\mathbf{u}_\xi$ is chiral if and only if $\xi\geq0$.
In the focusing case, the second-type profiles are chiral for
$\lambda<-1$ and non-chiral for $\lambda>0$. In the defocusing case,
all second-type profiles are non-chiral. For either sign, no profile of
the second type belongs to $\mathcal{Z}^1$.

The second-type velocities range over $(-\infty,0)\cup(2,+\infty)$
for $\sigma=1$ and $(-2,0)$ for $\sigma=-1$. The velocity restrictions
in Theorem~\ref{NCMain}\textup{(ii)} apply only to profiles in $\mathcal{Z}^1$.
Taking $\xi=-\lambda$ instead gives a standing wave with
$\omega_\xi=-\lambda^2$ whose profile also lies outside $\mathcal{Z}^1$.
\end{rem}

In Proposition~\ref{TWGalileanprop} we prescribed the carrier frequency $\xi$.
To prove Theorem~\ref{TWDensityMain}, we must recover it from the equation.
We first derive the profile equation for a merely measurable $\Psi$.
We then establish the global estimate on the density needed to
remove the oscillation.

\begin{lem}[Local regularity and the current]\label{TWLocalCurrent}
Under the assumptions of Theorem~\ref{TWDensityMain}, we set
\begin{equation}\label{eqDensityOnly}
 r:=|\Psi|^2\in H^1_{\mathrm{loc}},\qquad q_{\Psi}:=r-1\in H^1_{\mathrm{loc}}\cap L^2,\qquad
 \mathcal{W}:=\mathbb{H}q_{\Psi}\in L^2 .
\end{equation}
Then $\mathcal{W}\in H^1_{\mathrm{loc}}\cap L^2$, $\Psi\in H^2_{\mathrm{loc}}$ and $\Psi$ satisfies
\begin{equation}\label{TWDensityEquation}
 \Psi''-ic\Psi'-\omega \Psi-i\sigma r'\Psi+\sigma \Psi \mathcal{W}'=0
 \quad\text{in }L^2_{\mathrm{loc}} .
\end{equation}
Moreover, there exists $\kappa\in\mathbb{R}$ such that
\begin{equation}\label{TWCurrentPolynomial}
 P(s):=\tfrac c2s+\tfrac{\sigma}{2}s^2+\kappa,\qquad
 J:=\mathrm{Im}(\overline{\Psi}\,\Psi')=P(r)\in H^1_{\mathrm{loc}}.
\end{equation}
\end{lem}

\begin{proof}
By the local Sobolev embedding, we have $q_{\Psi}\in L^\infty_{\mathrm{loc}}$,
hence $\Psi\in L^\infty_{\mathrm{loc}}$. Let $K$ be a compact interval
and choose $\varpi_K\in\mathcal{C}_c^\infty(\mathbb{R})$ equal to one
on a neighborhood of $K$. Since $\varpi_K q_{\Psi}\in H^1$, its Hilbert transform
also belongs to $H^1$. For $x\in K$, the remaining term satisfies
\[
 \mathbb{H}((1-\varpi_K)q_{\Psi})(x)
 =\frac1\pi\int_{\mathbb{R}}\frac{(1-\varpi_K(y))q_{\Psi}(y)}{x-y}\,\mathrm{d}y,
 \quad
 \partial_x\mathbb{H}((1-\varpi_K)q_{\Psi})(x)
 =-\frac1\pi\int_{\mathbb{R}}\frac{(1-\varpi_K(y))q_{\Psi}(y)}{(x-y)^2}\,\mathrm{d}y .
\]
Indeed, the kernels $(1-\varpi_K(y))/(x-y)^j$, $j=1,2$, are dominated
by a fixed $L^2$ function of $y$ for $x$ in a neighborhood of $K$.
The formulas follow by $L^2$ approximation and differentiation
under the integral sign. Thus $\mathcal{W}\in H^1_{\mathrm{loc}}\cap L^2$.
By~\eqref{HilbertTrIntro}, we have
\[
 D\Pi q_{\Psi}=\tfrac12(\mathcal{W}'-iq_{\Psi}')\in L^2_{\mathrm{loc}},\qquad
 \Psi D\Pi q_{\Psi}\in L^2_{\mathrm{loc}} .
\]
Thus the nonlinear term is well defined without any regularity
assumption on $\Psi'$. Since $\Pi$
commutes with translations on $L^2$, we have
\[
 u(t,x)D\Pi(|u(t,\cdot)|^2-1)(x)
 =e^{i\omega t}(\Psi D\Pi q_{\Psi})(x-ct)
 \quad\text{in }L^2_{\mathrm{loc}}(I^\circ\times\mathbb{R}).
\]

Take $\eta_{\mathrm{t}}\in\mathcal{C}_c^\infty(I^\circ;\mathbb{R})$ with
$\int_{I^\circ}\eta_{\mathrm{t}}(t)\,\mathrm{d}t=1$ and
$\psi\in\mathcal{C}_c^\infty(\mathbb{R};\mathbb{C})$.
In the weak formulation~\eqref{TWWeakForm}, we take
$\varphi(t,x)=e^{i\omega t}\eta_{\mathrm{t}}(t)\psi(x-ct)$.
After the change of variables $y=x-ct$, the term involving
$\eta_{\mathrm{t}}'$ integrates to zero. We obtain
\[
 \int_{\mathbb{R}}\left[
 \Psi\bigl(\overline{\psi''}+ic\overline{\psi'}-\omega\overline{\psi}\bigr)
       +2\sigma \Psi D\Pi q_{\Psi}\,\overline{\psi}\right]\mathrm{d}y=0 .
\]
It follows in the sense of distributions that
\[
 (\Psi'-ic\Psi)'=\omega \Psi-2\sigma \Psi D\Pi q_{\Psi}\in L^2_{\mathrm{loc}} .
\]
On each bounded open interval, $\Psi'-ic\Psi$ differs from a primitive
of the right-hand side by a constant distribution. Hence
$\Psi'-ic\Psi\in H^1_{\mathrm{loc}}$. Since $\Psi\in L^2_{\mathrm{loc}}$, we
first get $\Psi'\in L^2_{\mathrm{loc}}$ and then $\Psi'\in H^1_{\mathrm{loc}}$.
This proves $\Psi\in H^2_{\mathrm{loc}}$ and~\eqref{TWDensityEquation}.
We henceforth take the $\mathcal{C}^1$ representative of $\Psi$.
Multiplying~\eqref{TWDensityEquation} by $\overline{\Psi}$ and taking
imaginary parts, we obtain $J'=(c/2+\sigma r)r'$ almost everywhere.
Integration yields~\eqref{TWCurrentPolynomial} on the whole line.
\end{proof}

The density condition in~\eqref{eqDensityOnly} alone does not imply
that $q_{\Psi}(x)\to0$ at infinity. For instance, let $0\leq\phi\in
\mathcal{C}_c^\infty((-1/4,1/4))$ with $\phi(0)=1$. The function
$q_*(x)=\sum_{n\geq1}\phi(2^n(x-n))$ is smooth and satisfies
$\|q_*\|_{L^2}^2=\|\phi\|_{L^2}^2\sum_{n\geq1}2^{-n}$, yet
$q_*(n)=1$ for every $n\geq1$. We now use the profile equation
to exclude this behavior.

\begin{prop}[Global regularity of the density]\label{TWDensityImprovement}
Under the assumptions of Theorem~\ref{TWDensityMain}, we have
$\Psi\in L^\infty$, $|\Psi(x)|\to1$ as $|x|\to+\infty$ and
$|\Psi|^2-1\in H^1$.
\end{prop}

\begin{proof}
We use the notation of Lemma~\ref{TWLocalCurrent}.

\smallskip
\noindent\textbf{Step 1. Convergence of the modulus.}
Fix a real cutoff function $\varpi\in\mathcal{C}_c^\infty((-2,2))$
equal to one on $[-1,1]$ with $0\leq\varpi\leq1$. For any $y\in\mathbb{R}$,
we set $\varpi_y(x)=\varpi(x-y)$ and
\[
 \mathfrak{N}_y=\|\varpi_y \Psi'\|_{L^2},\qquad
 \mathfrak{A}_y=\|\varpi_y \Psi\|_{L^2},\qquad \mathfrak{B}_y=\|\varpi_y' \Psi\|_{L^2}.
\]
Both $\mathfrak{A}_y$ and $\mathfrak{B}_y$ are bounded independently of $y$, since
$\int_{y-2}^{y+2}r\leq 4+2\|q_{\Psi}\|_{L^2}$.
Multiplying~\eqref{TWDensityEquation} by $\varpi_y^2\overline{\Psi}$,
integrating by parts and taking real parts, we find
\[
 \mathfrak{N}_y^2\leq (2\mathfrak{B}_y+|c|\mathfrak{A}_y)\mathfrak{N}_y+|\omega|\mathfrak{A}_y^2
       +2\|q_{\Psi}\|_{L^2}\|\varpi_y\Psi\|_{L^\infty}(\mathfrak{N}_y+\mathfrak{B}_y).
\]
Here the term with $ir'$ has zero real part, and we used
$\|\mathcal{W}\|_{L^2}=\|q_{\Psi}\|_{L^2}$ and
$\|(\varpi_y^2r)'\|_{L^2}\leq2\|\varpi_y \Psi\|_{L^\infty}(\mathfrak{N}_y+\mathfrak{B}_y)$.
As $\|\varpi_y\Psi\|_{L^\infty}^2\leq2\mathfrak{A}_y(\mathfrak{N}_y+\mathfrak{B}_y)$, we obtain
$\mathfrak{N}_y^2\leq C(1+\mathfrak{N}_y)^{3/2}$, with $C$ depending only on
$\varpi,|c|,|\omega|,\|q_{\Psi}\|_{L^2}$. Consequently $\Psi$ is bounded and
uniformly $1/2$-H\"older continuous on intervals of length one,
by~\eqref{eqHolder} applied locally. The same holds for $q_{\Psi}$.
Since $q_{\Psi}\in L^2$, this yields $q_{\Psi}(x)\to0$ as $|x|\to+\infty$.
Indeed, otherwise there would be disjoint intervals of a fixed
positive length on which $|q_{\Psi}|$ is bounded away from zero.

\smallskip
\noindent\textbf{Step 2. Square integrability of the derivative of the density.}
Choose $L>1$ such that $1/2\leq r\leq3/2$ on $\{|x|>L\}$ and
put $R=|\Psi|$ there. On these tails, the chain rule gives
$R=\sqrt r\in H^2_{\mathrm{loc}}(\{|x|>L\})$.
Differentiating $R^2=|\Psi|^2$ twice and using~\eqref{TWCurrentPolynomial},
we find that almost everywhere on the tails
\[
 \operatorname{Re}\left(\Psi''\frac{\overline{\Psi}}{R}\right)
 =R''-\frac{|\Psi'|^2-(R')^2}{R}
 =R''-\frac{P(r)^2}{R^3}.
\]
Multiplying~\eqref{TWDensityEquation} by $\overline{\Psi}/R$
and taking real parts, we obtain
\begin{equation}\label{TWAmplitudeTail}
 B_0(s):=\left(\frac{P(s)}s\right)^2-c\frac{P(s)}s+\omega,\qquad
 R''=R\,B_0(r)-\sigma R\mathcal{W}'\in L^2_{\mathrm{loc}}(\{|x|>L\}).
\end{equation}
We claim that $B_0(1)=0$. We test~\eqref{TWAmplitudeTail} against
$\psi_0(\cdot-y)$ with $\psi_0\in\mathcal{C}_c^\infty((-1,1))$ of
integral one and let $y\to+\infty$. The pairings of $R''$ and $R B_0(r)$
with this test function tend to $0$ and $B_0(1)$, respectively, since
$R(\cdot+y)\to1$ locally uniformly. Integrating by parts, we bound
the pairing of $R\mathcal{W}'$ with the same test function in absolute value by
\[
 \|\mathcal{W}\|_{L^2(y-1,y+1)}
 \left(\|\psi_0\|_{L^\infty}\|\Psi'\|_{L^2(y-1,y+1)}
        +\sqrt{3/2}\|\psi_0'\|_{L^2}\right).
\]
The expression in parentheses is uniformly bounded by Step~1, while
$\|\mathcal{W}\|_{L^2(y-1,y+1)}\to0$ since $\mathcal{W}\in L^2(\mathbb{R})$.
This proves the claim.

For each integer $n>L+2$, we choose $\varpi_{L,n}\in\mathcal{C}_c^\infty(\{|x|>L\})$
with $0\leq\varpi_{L,n}\leq1$, $\varpi_{L,n}=1$ on $\{L+2\leq |x|\leq n\}$
and $\|\varpi_{L,n}'\|_{L^\infty}\leq2$. Set $Y_n=\|\varpi_{L,n}R'\|_{L^2}$.
Testing~\eqref{TWAmplitudeTail} against $\varpi_{L,n}^2(R-1)$ gives
\begin{align*}
 Y_n^2\leq{}&4Y_n\|q_{\Psi}\|_{L^2}
  +\sqrt{3/2}\max_{[1/2,3/2]}|B_0'|\,\|q_{\Psi}\|_{L^2}^2
  +\|\mathcal{W}\|_{L^2}\|(\varpi_{L,n}^2 R(R-1))'\|_{L^2}.
\end{align*}
Indeed $|R-1|\leq|q_{\Psi}|$ and $|B_0(r)|\leq\max_{[1/2,3/2]}|B_0'|\,|q_{\Psi}|$.
By the product rule the last derivative has $L^2$ norm at most
$5\|q_{\Psi}\|_{L^2}+2Y_n$. We thus obtain a bound for $Y_n$ independent
of $n$, depending only on $\|q_{\Psi}\|_{L^2}$ and
$\max_{[1/2,3/2]}|B_0'|$. Letting $n\to+\infty$ gives
$R'\in L^2(\{|x|>L+2\})$. Since $q_{\Psi}'=2RR'$ there and $q_{\Psi}\in H^1_{\mathrm{loc}}$,
we conclude that $q_{\Psi}'\in L^2(\mathbb{R})$.
\end{proof}

\begin{proof}[\normalfont\bfseries Proof of Theorem~\ref{TWDensityMain}]
By Lemma~\ref{TWLocalCurrent} and Proposition~\ref{TWDensityImprovement}, we have
$r(x)\to1$ as $|x|\to+\infty$ and $J=P(r)$. We can therefore define
\begin{equation}\label{TWRecoveredFrequency}
 \xi:=P(1)=\lim_{x\to-\infty}\mathrm{Im}(\overline{\Psi(x)}\,\Psi'(x))
    =\lim_{x\to+\infty}\mathrm{Im}(\overline{\Psi(x)}\,\Psi'(x)).
\end{equation}
Since $\xi=P(1)$, the identity $B_0(1)=0$ from the proof of
Proposition~\ref{TWDensityImprovement} reads $\omega+\xi^2-c\xi=0$
by~\eqref{TWAmplitudeTail}. We now show that this $\xi$ removes the
oscillation at both ends.
On the two tails where $1/2\leq r\leq 3/2$, the identity
$\overline{\Psi}(\Psi'-i\xi \Psi)=r'/2+i(P(r)-\xi r)$ gives
\begin{align*}
 |\Psi'-i\xi \Psi|^2
 &=\frac{|r'|^2/4+|P(r)-\xi r|^2}{r}\\
 &\leq \tfrac12|r'|^2+
 2\left(\tfrac{|c|}{2}+|\xi|+\tfrac54\right)^2|r-1|^2,
\end{align*}
since $P(r)-\xi r=(r-1)(c/2-\xi+\sigma(r+1)/2)\in L^2$.
The right-hand side is integrable by Proposition~\ref{TWDensityImprovement}.
On the intervening compact interval $\Psi'-i\xi \Psi$ is square integrable
by Lemma~\ref{TWLocalCurrent}, even if $\Psi$ vanishes there. Combining these estimates, we obtain
\[
 \Psi'-i\xi \Psi\in L^2,\qquad f:=e^{-i\xi x}\Psi\in\mathcal{M}^1 .
\]
If two distinct frequencies had this property, subtraction would give
$\Psi\in L^2$, contrary to $|\Psi(x)|\to1$.

Applying the inverse Galilean transformation on $I$, we obtain
\[
 (\mathsf{G}_{-\xi}u)(t,\cdot)
 =e^{i(\omega+\xi^2-c\xi)t}f\bigl(\cdot-(c-2\xi)t\bigr)
 =f\bigl(\cdot-(c-2\xi)t\bigr)\in\mathcal{M}^1 .
\]
In Lemma~\ref{TWLocalCurrent} we derived the profile equation~\eqref{TWDensityEquation}
from the weak formulation~\eqref{TWWeakForm}. Since $q_{\Psi}=|f|^2-1\in H^1$,
we now have $D\Pi q_{\Psi}=\Pi D(|f|^2)\in L^2_+$.
Substituting $\Psi=e^{i\xi x}f$ into~\eqref{TWDensityEquation} and using
$\omega+\xi^2-c\xi=0$, we obtain
\[
 f''-i(c-2\xi)f'+2\sigma f\Pi D(|f|^2)=0
 \quad\text{in }\mathscr{D}'(\mathbb{R};\mathbb{C}).
\]
By Proposition~\ref{propProfile}, $\mathsf{G}_{-\xi}u$ is therefore a weak solution
on $I$ in the sense of Definition~\ref{defWeak}. Since $|f(x)|\to1$ as $|x|\to+\infty$,
Theorem~\ref{NCMain}\textup{(ii)} gives $f-e^{i\alpha}\in H^\infty_+$
for some $\alpha\in\mathbb{T}$. In particular, $f$ has the same
limit $e^{i\alpha}$ at both ends. If $f$ is constant, we recover
\textup{(i)}. Otherwise $f=\mathsf{Q}$ as in~\eqref{NCProfile} and
$c-2\xi=2\lambda$, whence $\omega=\xi(\xi+2\lambda)$.
This proves \textup{(ii)}.

Conversely, in \textup{(i)} the solution is the plane wave
$e^{i\alpha}e^{i\xi x-i\xi^2t}$, and in \textup{(ii)} it is
$W_\xi$ from Proposition~\ref{TWGalileanprop}. Both formulas give
classical solutions for all real times. In \textup{(i)} the density is
identically one. In \textup{(ii)} it satisfies the stated hypotheses
by~\eqref{TWBoostdensity}.
\end{proof}

\begin{rem}\label{TWNumber}
For fixed $\sigma,c,\omega$, we can now count the traveling waves
up to translations and phase rotations. For a plane wave,
$\xi$ is any real root of $\xi^2-c\xi+\omega=0$. For a wave with
nonconstant modulus, we have
\begin{equation}\label{TWAllowedCarriers}
 \lambda^2=\tfrac{c^2}{4}-\omega,\qquad
 \xi=\tfrac c2-\lambda,\qquad \lambda(1+\sigma\lambda)>0 .
\end{equation}
Each admissible $\lambda$ gives exactly one such wave modulo these
two symmetries. Hence, in the class of Theorem~\ref{TWDensityMain},
no wave of nonconstant modulus exists for $\omega\geq c^2/4$. Otherwise, set $d=\sqrt{c^2/4-\omega}$.
For $\sigma=1$, the root $\lambda=d$ is always admissible and
$\lambda=-d$ is admissible if and only if $d>1$. For $\sigma=-1$,
only $\lambda=d$ is admissible when $0<d<1$, and neither root
is admissible when $d\geq1$.

In particular, for $\omega=0$ the only possibilities for $\xi$ are
$0$ and $c$. This proves that the waves of Theorem~\ref{NCMain}\textup{(ii)}
and Corollary~\ref{TWSecondtype} exhaust the pure traveling waves of
nonconstant modulus in Theorem~\ref{TWDensityMain}.
\end{rem}

\setlength{\abovedisplayskip}{6.3pt plus 2pt minus 2pt}
\setlength{\belowdisplayskip}{6.3pt plus 2pt minus 2pt}
\Needspace{9\baselineskip}
\subsection{Comparison of the Focusing and Defocusing Equations}
\label{NCComparisonSigns}

In Subsection~\ref{TWGalilean}, we obtained traveling waves with
the same initial density by varying the carrier frequency $\xi$.
We now fix $\xi=0$ and ask which solitary waves in~\eqref{NCProfile}
have the same initial density. By~\eqref{NCDensity}, the density
determines the sign $\sigma$, the center $\gamma$ and the width
$\beta$. To recover the profile up to a constant phase, we need only
determine $\lambda$.
By~\eqref{NCParameters}, we have
\[
 2\beta\lambda(1+\sigma\lambda)=1,\qquad c=2\lambda .
\]

For the focusing equation, every $\beta>0$ gives the two
roots $\lambda_-<-1$ and $\lambda_+>0$ in~\eqref{introOpposite}.
The corresponding anti-dark solitary waves travel in opposite
directions. For the defocusing equation, we have $\beta\geq2$ and
\[
 \lambda=\frac{1\pm\sqrt{1-2/\beta}}{2}.
\]
If $\beta>2$, both roots belong to $(0,1)$, so both dark solitary
waves travel to the right. At $\beta=2$ the roots coincide at
$\lambda=1/2$ and we recover the black solitary wave in
Figure~\ref{figDarkDensity}. In this case the profiles differ at most
by a constant phase, so their chiral Lax operators coincide.

Assume now that the two roots $\lambda_1$ and $\lambda_2$ are
distinct. In the defocusing case this amounts to $\beta>2$.
To compare the two profiles, we
write~\eqref{NCProfile} in the form
\[
 \mathsf{Q}=e^{i\alpha}\frac{\cdot-z_\lambda^{(0)}}{\cdot-z}\in e^{i\alpha}+H^\infty_+,\qquad
 z=\gamma-i\beta,\qquad
 z_\lambda^{(0)}=\gamma+i(1/\lambda-\beta)
           =\gamma+i\beta(1+2\sigma\lambda).
\]
Since $\lambda_1+\lambda_2=-\sigma$ for either sign of the
nonlinearity, we have $z^{(0)}_{\lambda_2}=\overline{z^{(0)}_{\lambda_1}}$.
Thus exchanging the roots reflects the zero across the real axis
and leaves the pole fixed. The zero lies in the upper half-plane
precisely when $\sigma=1$ and $\lambda>0$, or when $\sigma=-1$
and $0<\lambda<1/2$.

The common pole determines both the eigenline and the absolutely
continuous spectral subspace of the two chiral Lax operators.
We now show that their restrictions to the latter subspace coincide.

\Needspace{9\baselineskip}
\begin{proof}[\normalfont\bfseries Proof of Corollary~\ref{corSameDensity}]
We set $\theta(x)=(x-\overline z)/(x-z)$. By
Proposition~\ref{NCChiralSpectrum}, we have
$H^1_+=\mathbb{C}k_z\oplus\theta H^1_+$, with orthogonality in $L^2_+$.
For $f\in H^1_+$, we set $f_\theta:=\Pi(\overline{\theta}f)\in H^1_+$.
As $k_z$ and $\theta$ depend only on $z$, the decomposition
$f=\langle f,k_z\rangle_{L^2_+}k_z+\theta f_\theta$ is the same for both profiles.
Since $k_z$ is an eigenfunction of
$\mathbf{L}_{\mathsf{Q}_j}^{(\sigma)}$ with eigenvalue $\lambda_j$,
formula~\eqref{spIntertwining} gives
\[
 \mathbf{L}_{\mathsf{Q}_j}^{(\sigma)}f
 =\lambda_j\langle f,k_z\rangle_{L^2_+}k_z+\theta(D-\sigma)f_\theta\in L^2_+,
 \qquad j=1,2 .
\]
Subtracting gives~\eqref{spSameDensityDifference}. The last assertion
follows from $\|k_z\|_{L^2_+}=1$ and the density of $H^1_+$ in $L^2_+$.
\end{proof}

The rank-one identity~\eqref{spSameDensityDifference} holds for both
signs. The difference lies in the location of the eigenvalues relative
to the essential spectrum of the chiral Lax operator. For the focusing
equation, $\lambda_-<-1$ is discrete, whereas $\lambda_+>0$ is embedded
in $[-1,+\infty)$. For the
defocusing equation, both roots lie below the threshold $1$.
By Theorems~\ref{ShortStableBranches} and~\ref{ShortPositiveBranchInstability},
among the solitary waves in Table~\ref{tabSigns}, precisely those
with a discrete eigenvalue are orbitally stable for initial data
in $\mathcal{M}^2_+$.

\section{Traveling Waves under the Zero Boundary Condition}\label{ZBSection}

We return to Theorem~\ref{NCMain}\textup{(i)}. To take
$f=\mathbf{u}$ in Proposition~\ref{opEigenspace}, we must first show
that a profile tending to zero at infinity is square integrable.
Proposition~\ref{propGeneralRegularity} settles the case $\omega\ne0$.
When $\omega=0$, the first integral~\eqref{eqGeneralCurrent} suffices
if $c\ne0$. In the remaining case $c=\omega=0$, we apply
Lemma~\ref{lemExtendedKernel} with $\mathfrak{q}=\mathbf{u}$.

\subsection{Classification of Traveling Waves}\label{ZBClassificationSubsection}

\begin{lem}\label{lemZeroSquare}
Suppose that $\mathbf{u}\in\mathcal{Z}^1$ solves~\eqref{eqProfileD}
and that $\mathbf{u}(x)\to0$ as $|x|\to+\infty$. Then
$\mathbf{u}\in H^\infty$.
\end{lem}

\begin{proof}
We need only prove that $\mathbf{u}\in L^2$, by
Proposition~\ref{propGeneralRegularity}, which already gives the
result when $\omega\ne0$. Assume $\omega=0$ and put $\lambda=c/2$.
By~\eqref{eqGeneralCurrent} with $b=0$, we obtain
\[
 |\mathbf{u}|\,\bigl|\lambda+\tfrac{\sigma}{2}|\mathbf{u}|^2\bigr|
 \leq|\mathbf{u}'|.
\]
This inequality also holds at the zeros of $\mathbf{u}$. If
$\lambda\ne0$, we have $|\mathbf{u}|\leq 2|\mathbf{u}'|/|\lambda|$
as soon as $|\mathbf{u}|^2\leq|\lambda|$, whence $\mathbf{u}\in L^2$.

Suppose now that $\lambda=0$. We obtain
$\|\mathbf{u}\|_{L^6}^6\leq4\|\mathbf{u}'\|_{L^2}^2$.
Set $r:=|\mathbf{u}|^2\in L^3$ and $w_0:=\Pi r$. Then
$w_0\in\mathcal{Z}^\infty_+\cap L^3$ by~\eqref{eqLpProjection}.
Since $\chi_\epsilon r\to r$ in $L^3$, H\"older's inequality gives
\[
 \|\mathbf{u}(\Pi(\chi_\epsilon r)-w_0)\|_{L^2}
 \leq C_3\|\mathbf{u}\|_{L^6}\|(\chi_\epsilon-1)r\|_{L^3}
 \longrightarrow0.
\]
For the derivative term we use only $\mathbf{u}\in\mathcal{Z}^1$.
Indeed, $\chi_\epsilon D\mathbf{u}\to D\mathbf{u}$ in $L^2$ by
dominated convergence, and since $\chi_\epsilon(x)=\chi_1(\epsilon x)$,
we have
\[
 \|(D\chi_\epsilon)\mathbf{u}\|_{L^2}
 \leq\sqrt{\epsilon}\,\|D\chi_1\|_{L^2}\|\mathbf{u}\|_{L^\infty}
 \longrightarrow0.
\]
Thus $D(\chi_\epsilon\mathbf{u})=\chi_\epsilon D\mathbf{u}
+(D\chi_\epsilon)\mathbf{u}\to D\mathbf{u}$ in $L^2$.
Combining the two limits, we obtain
$\mathscr{L}_{\mathbf{u}}^{(\sigma)}(\chi_\epsilon\mathbf{u})
\to D\mathbf{u}-\sigma\mathbf{u}w_0$ in $L^2$. Equation~\eqref{eqProfileD}
is precisely~\eqref{eqKernelExpression} for $\mathfrak{q}=\mathbf{u}$.
By Lemma~\ref{lemExtendedKernel}, we have
\[
 D\mathbf{u}=\sigma\mathbf{u}w_0\in L^2,\qquad
 0=D^2\mathbf{u}-2\sigma\mathbf{u}Dw_0
   =\mathbf{u}(w_0^2-\sigma Dw_0)\quad\text{in }L^2 .
\]
If $\mathbf{u}\ne0$, the first equation implies that
$\mathbf{u}$ never vanishes, by uniqueness for a linear equation.
The second gives $Dw_0=\sigma w_0^2$, and $w_0\ne0$ since $r=w_0+\overline{w_0}$.
Since $w_0\in L^3\cap\mathcal{Z}^\infty_+$, Lemma~\ref{lemHardyRiccati}
applies without any prior global $L^2$ bound on $w_0$. It gives
$w_0\in H^\infty_+$ and $w_0(x)\ne0$ for all $x\in\mathbb{R}$.
Finally, $D(\mathbf{u}/w_0)=0$, so
$\mathbf{u}=(\mathbf{u}(0)/w_0(0))w_0\in L^2$.
\end{proof}

\begin{lem}\label{lemZeroFirstOrder}
Let $\sigma\in\{1,-1\}$, $c,\omega\in\mathbb{R}$ and let
$\mathbf{u}\in H^1(\mathbb{R};\mathbb{C})$ be a solution of
\eqref{eqProfileD}. We set
\begin{equation}\label{ZBRhoW}
 r:=|\mathbf{u}|^2\in H^1,\qquad w_0:=\Pi r\in H^1_+,\qquad \lambda:=\frac{c}{2}.
\end{equation}
Then $\mathbf{u}\in H^\infty$, $w_0\in H^\infty_+$ and
\begin{equation}\label{ZBFirstOrder}
 \mathscr{L}_{\mathbf{u}}^{(\sigma)}\mathbf{u}=\lambda\mathbf{u}\in H^\infty,
 \qquad D\mathbf{u}=(\lambda+\sigma w_0)\mathbf{u}\in H^\infty,
 \qquad Dw_0=\sigma w_0^2\in H^\infty_+ .
\end{equation}
Moreover, we have $(\omega-\lambda^2)\mathbf{u}=0$.
\end{lem}

\begin{proof}
By Proposition~\ref{propGeneralRegularity} and the identity
$\mathcal{Z}^n\cap L^2=H^n$, $n\in\mathbb{N}_+$, we have
$\mathbf{u}\in H^\infty$. Consequently $r\in H^\infty$ and
$w_0\in H^\infty_+$. In view of \eqref{opK} and \eqref{eqProfileD}, we have
\begin{equation}\label{ZBProfileEquation}
 \mathscr{K}_{\mathbf{u},c}^{(\sigma)}\mathbf{u}
 =D^2\mathbf{u}-cD\mathbf{u}-2\sigma\mathbf{u}Dw_0
 =-\omega\mathbf{u}\in H^\infty .
\end{equation}
Applying Proposition~\ref{opEigenspace} with $\nu=-\omega$ and
$f=\mathbf{u}$ yields the first identity in~\eqref{ZBFirstOrder}.
The second one follows from the definition~\eqref{opL} of
$\mathscr{L}_{\mathbf{u}}^{(\sigma)}$.

Since $\lambda\in\mathbb{R}$ and $r=w_0+\overline{w_0}$, we obtain
\begin{equation}\label{ZBDensityDerivative}
 \partial_x r
 =(\partial_x\mathbf{u})\overline{\mathbf{u}}
      +\mathbf{u}\overline{\partial_x\mathbf{u}}
 =i\sigma(w_0-\overline{w_0})r
 =i\sigma(w_0^2-\overline{w_0}^{\,2})\in H^\infty .
\end{equation}
By Lemma~\ref{lemHardyProducts}, we have $\Pi(w_0^2)=w_0^2$ and
$\Pi(\overline{w_0}^{\,2})=0$. This gives $Dw_0=\sigma w_0^2$.
Finally, applying $D$ to the second identity in~\eqref{ZBFirstOrder},
we obtain
\[
 D^2\mathbf{u}=\bigl((\lambda+\sigma w_0)^2+\sigma Dw_0\bigr)\mathbf{u}
 =(\lambda^2+2\sigma\lambda w_0+2w_0^2)\mathbf{u}\in H^\infty .
\]
It follows that
\begin{equation}\label{ZBFrequencyCheck}
 D^2\mathbf{u}-cD\mathbf{u}-2\sigma\mathbf{u}Dw_0
 =-\lambda^2\mathbf{u}\in H^\infty .
\end{equation}
Comparing \eqref{ZBProfileEquation} with \eqref{ZBFrequencyCheck}
completes the proof.
\end{proof}

Combining Lemmas~\ref{lemZeroFirstOrder} and~\ref{lemHardyRiccati},
we recover the bright solitary wave profiles of G\'erard and
Lenzmann~\cite[Proposition~4.1]{GL} in $H^1(\mathbb{R};\mathbb{C})$
(see Remark~\ref{ZBSignNote} for the sign of the frequency).
The same argument excludes nontrivial traveling waves in this space
for the defocusing equation.

\begin{thm}[Classification under the zero boundary condition]\label{ZBMain}
Let $\sigma\in\{1,-1\}$, $c,\omega\in\mathbb{R}$ and
$\mathbf{u}\in\mathcal{Z}^1$ with $\lim_{|x|\to+\infty}\mathbf{u}(x)=0$.
The function $u$ given by~\eqref{eqAnsatz} is a weak solution
of~\eqref{eqCMdNLS} on some \textup{(}equivalently, every\textup{)}
nonempty open time interval if and only if either $\mathbf{u}=0$, or $\sigma=1$ and there exist
$\alpha\in\mathbb{T}$, $\gamma\in\mathbb{R}$ and $\beta>0$ such that
\begin{equation}\label{ZBClassification}
 \omega=\frac{c^2}{4},\qquad
 \mathbf{u}(x)=e^{i\alpha}e^{icx/2}
               \frac{\sqrt{2\beta}}{x-\gamma+i\beta},\quad x\in\mathbb{R},
 \qquad \mathbf{u}\in H^\infty .
\end{equation}
In the latter case $\|\mathbf{u}\|_{L^2}^2=2\pi$ and
$\operatorname{supp}(\widehat{\mathbf{u}})=[c/2,+\infty)$.
In particular, a nonzero profile belongs to $H^1_+$ if and only if $c\geq0$.
\end{thm}

\begin{proof}[\normalfont\bfseries Proof of Theorem~\ref{NCMain}(i) and Theorem~\ref{ZBMain}]
Suppose first that $u$ in~\eqref{eqAnsatz} is a weak solution.
By Proposition~\ref{propProfile}, its profile satisfies~\eqref{eqProfileD}.
For Theorem~\ref{NCMain}(i), it remains to treat the case $b=0$ of
Proposition~\ref{propSameLimits}, in which $|\mathbf{u}(x)|\to0$ and hence
$\mathbf{u}(x)\to0$ as $|x|\to+\infty$. This limit is assumed in
Theorem~\ref{ZBMain}. In both cases, Lemma~\ref{lemZeroSquare} gives
$\mathbf{u}\in H^\infty$. Assume that $\mathbf{u}\ne0$. With the
notation of \eqref{ZBRhoW}, we have $w_0\neq0$, since
$|\mathbf{u}|^2=w_0+\overline{w_0}$. Using \eqref{ZBFirstOrder}
and Lemma~\ref{lemHardyRiccati}, we obtain $\gamma\in\mathbb{R}$
and $\beta>0$ such that
\begin{equation}\label{ZBWRational}
 w_0=\frac{i\sigma}{\cdot-\gamma+i\beta}\in H^\infty_+,\qquad
 |\mathbf{u}|^2=\frac{2\sigma\beta}{(\cdot-\gamma)^2+\beta^2}\in L^1\cap H^\infty .
\end{equation}
The second equality implies $\sigma=1$. Inserting the first equality
into \eqref{ZBFirstOrder} gives
\[
 \partial_x\mathbf{u}=i\lambda\mathbf{u}
                 -\frac{\mathbf{u}}{x-\gamma+i\beta}\in H^\infty,
 \qquad
 \partial_x\bigl((x-\gamma+i\beta)e^{-i\lambda x}\mathbf{u}\bigr)=0
 \quad\text{on }\mathbb{R}.
\]
By \eqref{ZBWRational}, the modulus of this constant is
$\sqrt{2\beta}$. Moreover, $\omega=\lambda^2$ by
Lemma~\ref{lemZeroFirstOrder}. This proves~\eqref{ZBClassification}.

Conversely, the zero profile solves~\eqref{eqProfileD} for either sign.
For $\sigma=1$ and $\mathbf{u}$ as in~\eqref{ZBClassification}, we set
$\lambda=c/2$ and $w_0(x)=i/(x-\gamma+i\beta)$. Since $w_0\in H^\infty_+$
and $|\mathbf{u}|^2=w_0+\overline{w_0}$, we have $\Pi(|\mathbf{u}|^2)=w_0$.
Direct differentiation gives $D\mathbf{u}=(\lambda+w_0)\mathbf{u}$ and $Dw_0=w_0^2$.
Applying $D$ once more gives
$D^2\mathbf{u}=((\lambda+w_0)^2+w_0^2)\mathbf{u}\in H^\infty$.
Since $c=2\lambda$ and $\omega=\lambda^2$, we obtain
\[
 D^2\mathbf{u}-cD\mathbf{u}-2\mathbf{u}Dw_0
 =-\lambda^2\mathbf{u}=-\omega\mathbf{u}\in H^\infty,
\]
which proves~\eqref{eqProfileD} for $\sigma=1$. The corresponding solution reads
\begin{equation}\label{ZBPhysicalSolution}
 u(t,x)=e^{i\alpha}e^{icx/2-ic^2t/4}
               \frac{\sqrt{2\beta}}{x-ct-\gamma+i\beta},\quad (t,x)\in\mathbb{R}^2,
 \qquad u(t,\cdot)\in H^\infty .
\end{equation}
Finally, integration of \eqref{ZBWRational} yields
$\|\mathbf{u}\|_{L^2}^2=2\pi$. By \eqref{eqHardyRiccatiFourier}
and $\lambda=c/2$, we obtain for almost every $\xi\in\mathbb{R}$
\begin{equation}\label{ZBFourier}
 \widehat{\mathbf{u}}(\xi)
 =-2\pi i e^{i\alpha}\sqrt{2\beta}\,
   e^{-i\gamma(\xi-\lambda)-\beta(\xi-\lambda)}
   \mathbf{1}_{(\lambda,+\infty)}(\xi),\qquad
 \widehat{\mathbf{u}}\in L^1\cap L^2 .
\end{equation}
This proves the assertion concerning the Fourier support.
\end{proof}

\begin{rem}\label{ZBSignNote}
With the factor $e^{i\omega t}$ in~\eqref{eqAnsatz} and~\cite[(4.5)]{GL},
we have $i\partial_t(e^{i\omega t})=-\omega e^{i\omega t}$. Thus the
right-hand side of~\cite[(4.6)]{GL} should read $-\omega\mathcal{R}_{v,\omega}$
and the frequency in Proposition~4.1 of~\cite{GL} should be $\omega=v^2/4$.
Indeed, for $v=c$ and $\omega=c^2/4$, we have
$e^{i\omega t}e^{ic(x-ct)/2}=e^{icx/2-ic^2t/4}$.
In Theorem~1.2 of~\cite{GL}, chirality implies $\eta=c/2\geq0$.
For $c<0$ the same Galilean transformation applies in $H^1$,
as noted in~\cite[Remarks~1.2(1)]{GL}.
\end{rem}

\subsection{Comparison of the Two Boundary Conditions}\label{ZBComparison}

Table~\ref{tabBackgrounds} summarizes Theorems~\ref{NCMain} and~\ref{ZBMain} for nonconstant
profiles. The zero profile allows any $c,\omega\in\mathbb R$, while a constant
of modulus one requires $\omega=0$ and allows any $c$.

\begin{table}[htbp]
\centering
\renewcommand{\arraystretch}{1.25}
\begin{tabularx}{\linewidth}{@{}>{\raggedright\arraybackslash}p{.24\linewidth}
  >{\raggedright\arraybackslash}X >{\raggedright\arraybackslash}X@{}}
\hline
 & Zero boundary condition & Nonzero boundary condition\\
\hline
Regularity implied by the equation & $H^\infty$ & $\bigcap_{n\geq1}\mathcal{M}^n_+$\\
Frequency & $\omega=c^2/4$ & $\omega=0$\\
Eigenvector of the full Lax operator & $\mathbf{u}$
 & $g=D\mathsf{Q}-\sigma\mathsf{Q}\Pi(|\mathsf{Q}|^2-1)$\\
Focusing equation & Bright waves for $c\in\mathbb{R}$
 & Anti-dark waves for $c<-2$ or $c>0$\\
Defocusing equation & No nontrivial wave & Dark waves for $0<c<2$\\
Width parameter $\beta$ & Arbitrary $\beta>0$ & $\beta=[c(1+\sigma c/2)]^{-1}$\\
Chirality & Equivalent to $c\geq0$ & Automatic\\
Galilean transforms with a nonzero parameter
 & Preserve $H^1$ & Give profiles outside $\mathcal{Z}^1$\\
\hline
\end{tabularx}
\caption{Nonconstant profiles in $\mathcal{Z}^1$ on the zero and unit backgrounds.
In both cases the corresponding eigenvalue on $L^2$ is $c/2$
by~\eqref{ZBFirstOrder}, \eqref{NCGeigen} and~\eqref{spEigenvector}.}
\label{tabBackgrounds}
\end{table}

For $f\in H^1$ and $\xi\in\mathbb{R}$, we have $e^{i\xi x}f\in H^1$ since
$\partial_x(e^{i\xi x}f)=e^{i\xi x}(\partial_x f+i\xi f)\in L^2$.
Thus~\eqref{ZBPhysicalSolution} allows any velocity at fixed width.
On the unit background, a nontrivial modulation introduces oscillations at infinity
(Subsection~\ref{secGalilean}), and for fixed $\sigma$ the velocity in $\mathcal{M}^1$
determines the width by~\eqref{NCParameters}. Both parameters are fixed along each
orbit in Theorems~\ref{ShortStableBranches} and~\ref{ShortPositiveBranchInstability}.
Theorem~\ref{ShortBrightFixedScaleInstability} also gives the limiting distance to the entire family of bright solitary waves.

\Needspace{10\baselineskip}
\setlength{\abovedisplayskip}{7.3pt plus 2pt minus 3pt}
\setlength{\belowdisplayskip}{7.3pt plus 2pt minus 3pt}
\section{Orbital Stability under the Nonzero Boundary Condition}
\label{secShortOrbitalStability}

\noindent We now study the orbital stability of the solitary waves
on the unit background classified in Theorem~\ref{NCMain}\textup{(ii)}.
Their chirality allows us to work with the flow on $\mathcal{M}^2_+$.
We first treat perturbations in $1+H^2_+$ and then recover the limiting
phase of nearby data in $\mathcal{M}^2_+$.

Proposition~\ref{NCChiralSpectrum} shows that
$V_{\lambda}^{(\sigma)}$ is an eigenfunction of
$\mathbf{L}_{\mathsf{Q}_{\lambda}^{(\sigma)}}^{(\sigma)}$
associated with the eigenvalue $\lambda$. We shall show how
the conservation of the spectral measure associated with the
perturbation of a constant background leads to orbital stability
when this eigenvalue is discrete. The embedded eigenvalue will be
treated in Section~\ref{secInstability} by means of the explicit flow
formula.

\subsection{Conservation Laws on a Constant Background}
\label{StabAffineConservationSection}

\noindent Let $u_0\in\mathcal{Z}^2$ and $\sigma\in\{1,-1\}$.
Our space $\mathcal{Z}^2$ coincides with $X^2$ in~\cite{ABIK}.
Since $\mathbb{H}$ commutes with complex conjugation and anticommutes
with spatial reflection, each of the transformations
$u(t,x)\mapsto\overline{u(t,x)}$ and $u(t,x)\mapsto u(-t,-x)$
takes~\eqref{CMdNLSintro} to equation~\textup{(gCM)} of~\cite{ABIK}
with $(\alpha,\beta)=(\sigma,-\sigma)$. Applying~\cite[Corollary~1.2]{ABIK}
to $\overline{u_0}$ and $u_0(-\cdot)$ therefore gives local well-posedness
forward and backward in time, respectively. For $M_0>0$ and $\|u_0\|_{\mathcal{Z}^2}\leq M_0$, the
existence time in each direction is at least $c_{\sigma,-\sigma}(1+M_0^4)^{-1}$.
By uniqueness and time translation we obtain a unique maximal solution
$u\in\mathcal{C}(I;\mathcal{Z}^2)$ with $u(0)=u_0$, where
$I=(T^-,T^+)$ contains zero.

Suppose now that $u_0\in\mathcal{Z}^2_+$. By Proposition~\ref{lemWeakDuhamel}
with $n=2$, we may set
$h_-:=\Pi_{<0}(u-u_0)\in\mathcal{C}(I;H^2_-)\cap\mathcal{C}^1(I;L^2_-)$.
Since $u-h_-=u_0+\Pi(u-u_0)\in\mathcal{C}(I;\mathcal{Z}^2_+)$ and
$\mathcal{P}_u:=\Pi\partial_x(|u|^2)\in\mathcal{C}(I;H^1_+)$,
Lemma~\ref{lemHardyProducts} gives $(u-h_-)\mathcal{P}_u\in\mathcal{C}(I;L^2_+)$.
Taking the negative frequency part of
$\partial_t(u-u_0)=\mathtt{p}_{u}^{(\sigma)}$ in $L^2$, we obtain
\[
 \partial_t h_-=i\partial_x^2h_-+2\sigma\Pi_{<0}(h_-\mathcal{P}_u)\in L^2_-,
 \qquad
 \left|\frac{\mathrm{d}}{\mathrm{d}t}\|h_-\|_{L^2}^2\right|
 \leq 4\|\mathcal{P}_u\|_{L^\infty}\|h_-\|_{L^2}^2.
\]
Since $h_-(0)=0$, Gr\"onwall's inequality gives $h_-=0$ on $I$.
Thus $u\in\mathcal{C}(I;\mathcal{Z}^2_+)$. Since $\mathcal{M}^2$
with the metric~\eqref{prelimMetric} coincides with the space
$\mathcal{Z}^2_1$ of~\cite{ABIK}, the last assertion of
\cite[Corollary~1.2]{ABIK} also gives local well-posedness in
$\mathcal{M}^2_+$.

Fix $a_0\in\mathbb{C}$ and let $u_0=a_0+v_0$ with $v_0\in H^2_+$.
Taking $t_0=0$ in~\eqref{eqChiralIncrements}, we obtain
\begin{equation}\label{StabAffineRegularity}
 v:=u-a_0=(u-u_0)+v_0\in\mathcal{C}(I;H^2_+)\cap\mathcal{C}^1(I;L^2_+).
\end{equation}

By Lemma~\ref{lemHardyProducts}, the restriction in~\eqref{spL}
is well defined for every $u\in a_0+H^1_+$. More precisely,
$\mathbf{L}_{u}^{(\sigma)}
=D-\sigma\mathbf{T}_u\mathbf{T}_{\overline{u}}$ is self-adjoint on
$L^2_+$ with domain $H^1_+$. For each
$\mathfrak{z}\in\mathbb{C}\setminus\mathbb{R}$, we introduce the
generating functional
\begin{equation}\label{StabGeneratingFunctional}
 \mathcal{H}_{\mathfrak{z}}^{a_0,(\sigma)}(u)
 :=\big\langle(\mathbf{L}_{u}^{(\sigma)}-\mathfrak{z})^{-1}(u-a_0),
                                      u-a_0\big\rangle_{L^2_+},
 \qquad u\in a_0+H^1_+ .
\end{equation}
For $\sigma=1$, this is the Cauchy transform defined in~\cite[formulas~(3.61)--(3.62)]{SunCMdNLSfocHZ},
which is conserved for $u_0\in a_0+H^3_+$ by~\cite[Lemma~4.21]{SunCMdNLSfocHZ}.
For both signs, we need conservation for $u_0\in a_0+H^2_+$.
The gain of one derivative provided by the resolvent allows us to
apply the Lax equation~\eqref{LaxEq} on its original domain $H^3$.

\begin{lem}\label{StabAffineDynamics}
Fix $a_0\in\mathbb{C}$ and $\sigma\in\{1,-1\}$. Let $I$ be any open
interval containing zero on which $u=a_0+v$ solves~\eqref{eqCMdNLS}
and satisfies~\eqref{StabAffineRegularity}. Write $u_0=u(0)$ and $v_0=v(0)$.
We denote by $\mu^{\mathbf{L}_{u}^{(\sigma)}}_v$ the spectral measure of
$\mathbf{L}_{u}^{(\sigma)}$ associated with $v$. Then we have
\begin{equation}\label{StabSpectralInvariance}
 \mu^{\mathbf{L}_{u(t)}^{(\sigma)}}_{v(t)}
 =\mu^{\mathbf{L}_{u_0}^{(\sigma)}}_{v_0},
 \qquad \forall t\in I .
\end{equation}
In particular, for any $\lambda\in\mathbb{R}$ and $j\in\{1,2\}$, the quantities
\begin{equation}\label{StabMoments}
 \|v(t)\|_{L^2}^2,\qquad
 \langle\mathbf{L}_{u(t)}^{(\sigma)}v(t),v(t)\rangle_{L^2_+},
 \qquad
 \|(\mathbf{L}_{u(t)}^{(\sigma)}-\lambda)^jv(t)\|_{L^2}
\end{equation}
are independent of $t$. Moreover, if $\|v(t_n)\|_{H^1}$ is bounded
along a sequence tending to a finite endpoint of $I$, then the
solution can be continued beyond this endpoint.
\end{lem}

\begin{proof}
Since $\Pi(\overline{v})=0$, we obtain
\[
 \Pi(\overline{u}v)=\overline{a_0} v+\Pi(|v|^2)
                   =\Pi(|u|^2-|a_0|^2)\in H^2_+.
\]
It follows from~\eqref{eqCMdNLS} and~\eqref{optilB} that
$\partial_t v=\widetilde{\mathscr{B}}_{u(t)}^{(\sigma)}v$
in $L^2_+$. Fix $\mathfrak{z}\in\mathbb{C}\setminus\mathbb{R}$ and set
\[
 \varphi_{\mathfrak{z}}(t):=(\mathbf{L}_{u(t)}^{(\sigma)}-\mathfrak{z})^{-1}v(t)\in H^1_+.
\]
The restriction of $\mathscr{L}_{u(t)}^{(\sigma)}-\mathfrak{z}$ to $H^1_+$
is an isomorphism from $H^1_+$ onto $L^2_+$. In view of
\eqref{LaxTimeDerivative} and the differentiability of the
inversion mapping on the set of isomorphisms, we have
$\varphi_{\mathfrak{z}}\in\mathcal{C}^1(I;H^1_+)$. The resolvent equation gives
\[
 D\varphi_{\mathfrak{z}}
 =v+\mathfrak{z}\varphi_{\mathfrak{z}}+\sigma u\Pi(\overline{u}\varphi_{\mathfrak{z}})\in H^1_+.
\]
Applying~\eqref{eqZhidkovMultiplier} successively at orders one
and two gives $\varphi_{\mathfrak{z}}\in\mathcal{C}(I;H^3_+)$. In particular,
$\widetilde{\mathscr{B}}_{u(t)}^{(\sigma)}\varphi_{\mathfrak{z}}(t)\in H^1_+$.

Differentiating
$(\mathscr{L}_{u(t)}^{(\sigma)}-\mathfrak{z})\varphi_{\mathfrak{z}}(t)=v(t)$
in $L^2$ and using~\eqref{LaxEq}, we obtain
\begin{align*}
 (\mathscr{L}_{u(t)}^{(\sigma)}-\mathfrak{z})\partial_t\varphi_{\mathfrak{z}}
 &=\widetilde{\mathscr{B}}_{u(t)}^{(\sigma)}v
   -[\widetilde{\mathscr{B}}_{u(t)}^{(\sigma)},
                    \mathscr{L}_{u(t)}^{(\sigma)}]\varphi_{\mathfrak{z}}\\
 &=(\mathscr{L}_{u(t)}^{(\sigma)}-\mathfrak{z})
                \widetilde{\mathscr{B}}_{u(t)}^{(\sigma)}\varphi_{\mathfrak{z}}\in L^2_+.
\end{align*}
Consequently, we have
\begin{equation}\label{StabTransport}
 \partial_t\varphi_{\mathfrak{z}}
 =\widetilde{\mathscr{B}}_{u(t)}^{(\sigma)}\varphi_{\mathfrak{z}}\in H^1_+,\qquad
 \partial_t v=\widetilde{\mathscr{B}}_{u(t)}^{(\sigma)}v\in L^2_+ .
\end{equation}
By~\eqref{prelimKBidentity} and Lemma~\ref{opSA}, the operator
$\widetilde{\mathscr{B}}_{u(t)}^{(\sigma)}
=-i\mathscr{K}_{u(t),0}^{(\sigma)}$ is skew-adjoint.
Since $\varphi_{\mathfrak{z}}(t),v(t)\in H^2$, it follows from
\eqref{StabTransport} that
\[
 \frac{\mathrm{d}}{\mathrm{d}t}\mathcal{H}_{\mathfrak{z}}^{a_0,(\sigma)}(u(t))
 =\frac{\mathrm{d}}{\mathrm{d}t}
              \langle\varphi_{\mathfrak{z}}(t),v(t)\rangle_{L^2_+}=0 .
\]
By the spectral theorem, the left-hand side of
\eqref{StabGeneratingFunctional} is the integral of
$\xi\mapsto(\xi-\mathfrak{z})^{-1}$ against the finite positive measure
$\mu^{\mathbf{L}_{u}^{(\sigma)}}_v$. The Stieltjes--Perron inversion
formula yields~\eqref{StabSpectralInvariance}.

For $u\in a_0+H^1_+$, \eqref{eqZhidkovMultiplier} shows that
$\mathbf{L}_{u}^{(\sigma)}-D$ maps $H^1_+$ into itself. Thus, for
$f\in H^1_+$, we have $\mathbf{L}_{u}^{(\sigma)}f\in H^1_+$ if and only if
$Df\in H^1_+$, or equivalently $f\in H^2_+$. Hence
$\mathrm{Dom}((\mathbf{L}_{u}^{(\sigma)})^2)=H^2_+$.
Since $v(t)\in H^2_+$, the fourth moment of the spectral measure
in~\eqref{StabSpectralInvariance} is finite. Integrating $1$, $\xi$ and
$(\xi-\lambda)^{2j}$ proves~\eqref{StabMoments}.

It remains to establish the continuation property. For any
$v\in H^2_+$, with $u=a_0+v$, we have
\begin{align}
 (\mathbf{L}_{u}^{(\sigma)})^2v-D^2v
  ={}&-\sigma D\big(u\Pi(\overline{u}v)\big)
        -\sigma u\Pi(\overline{u}Dv)
        +u\Pi\big(|u|^2\Pi(\overline{u}v)\big)\in H^1_+.
 \label{StabSecondOrderTerms}
\end{align}
The right-hand side extends to a continuous mapping from $H^1_+$
to $L^2_+$. Indeed, the algebra property of $H^1$, the Sobolev
embedding and the boundedness of $\Pi$ on $H^1$ and $L^2$ bound
its $L^2$ norm by
$C(1+|a_0|+\|v\|_{H^1})^4\|v\|_{H^1}$, with a numerical constant $C$.
It follows from~\eqref{StabMoments} at $j=2$, $\lambda=0$ that
\begin{equation}\label{StabSecondBound}
 \|D^2v(t)\|_{L^2}
 \leq\|(\mathbf{L}_{u_0}^{(\sigma)})^2v_0\|_{L^2}
       +C(1+|a_0|+A)^4 A
 \quad\text{whenever}\quad \|v(t)\|_{H^1}\leq A .
\end{equation}
Thus, if $\|v(t_n)\|_{H^1}$ is bounded, so are $\|v(t_n)\|_{H^2}$
and $\|u(t_n)\|_{\mathcal{Z}^2}$. By the local theory above, we may
restart the solution at each $t_n$ for a time independent of $n$ in
both directions. Uniqueness gives the asserted continuation.
\end{proof}

\subsection{A Variational Characterization of the Solitary Waves}
\label{StabAVariational}

\noindent We first take $a_0=1$. For any $v\in H^{1/2}_+$, we set
\begin{equation}\label{StabFirstMomentDefinition}
 m(v):=\|v\|_{L^2}^2,\quad S(v):=\|D^{1/2}v\|_{L^2}^2,\quad
 h_v:=\Pi(|v|^2)\in L^2_+,\quad P_\sigma(v):=S(v)-\sigma\|v+h_v\|_{L^2}^2 ,
\end{equation}
where $D^{1/2}$ is the Fourier multiplier with symbol $\sqrt{\xi}$
on the positive half-line. These quantities are well defined by the
embedding $H^{1/2}\hookrightarrow L^4$. For $v\in H^1_+$, we have
\begin{equation}\label{StabMomentFormula}
 P_\sigma(v)=\langle\mathbf{L}_{1+v}^{(\sigma)}v,v\rangle_{L^2_+},
 \qquad
 \mathbf{T}_{1+\overline v}v=\Pi(|1+v|^2-1)=v+h_v\in H^1_+ .
\end{equation}
Let us compare~\eqref{StabMomentFormula} with the conservation laws
of G\'erard--Lenzmann~\cite[p.~4011, formula~(1.3) and the conservation laws
for $M$, $P$ and $E$]{GL}. On the zero background their momentum and energy,
restricted to $v\in H^1_+$, are respectively
\begin{equation}\label{StabGLMoments}
 P_{\mathrm{GL}}(v)=S(v)-\tfrac12\|v\|_{L^4}^4
                  =S(v)-\|h_v\|_{L^2}^2,\qquad
 E_{\mathrm{GL}}(v)=\tfrac12\|Dv-vh_v\|_{L^2}^2 .
\end{equation}
The second expression for the momentum follows from~\eqref{eqRealHardySplitting}
and extends $P_{\mathrm{GL}}$ to $H^{1/2}_+$. The formula for $E_{\mathrm{GL}}$,
with $h_v=\Pi(|v|^2)$, also holds for every $v\in H^1$.
By~\cite[Lemma~4.1]{GL}, the nonzero minimizers of $E_{\mathrm{GL}}$ in $H^1$ are
$e^{i\alpha}\mathsf{Q}_{\beta}^{\mathrm{br}}(\cdot-\gamma)$ with
$\beta>0$, $\alpha\in\mathbb{T}$ and $\gamma\in\mathbb{R}$.
They have the same mass $2\pi$, and the energy vanishes independently
of the scale and the phase.

For the focusing equation on the unit background, we have
\begin{equation}\label{StabMixedTerm}
 P_1(v)=P_{\mathrm{GL}}(v)-m(v)
       -2\operatorname{Re}\langle v,h_v\rangle_{L^2}.
\end{equation}
By~\eqref{NCDensity}, the integral of $|\mathsf{Q}|^2-1$ does not
distinguish any two anti-dark solitary waves. We shall prescribe
instead the \emph{affine mass} $m=m(v)=\|u-1\|_{L^2}^2$, where $u=1+v$.
For $0<m<2\pi$, the mixed term in~\eqref{StabMixedTerm} fixes the
phase of the minimizer relative to the background and, together with
$P_{\mathrm{GL}}$, determines its scale.
To see this, we use the following identity, valid for both signs
of the nonlinearity.

\begin{lem}\label{StabASquare}
For any $v\in H^{1/2}_+\setminus\{0\}$, we set $m=m(v)$,
$k=m/(2\pi)$ and $a=1-\sigma k$. If $a>0$, then we have
\begin{equation}\label{StabASquareFormula}
 P_\sigma(v)+\frac{\sigma m}{a}
 = S(v)-\frac{\|h_v\|_{L^2}^2}{k}
    +\frac{a}{k}\left\|h_v-\frac{\sigma k}{a}v\right\|_{L^2}^2
 \geq0 .
\end{equation}
\end{lem}
\begin{proof}
By Lemma~A.1 of G\'erard--Lenzmann~\cite{GL}, we have
\begin{equation}\label{StabToeplitzBound}
 \|\Pi(\overline v f)\|_{L^2}^2
       \leq k\|D^{1/2}f\|_{L^2}^2,\qquad
       \forall f\in H^{1/2}_+ .
\end{equation}
Here $k=m(v)/(2\pi)$, and the estimate holds without any restriction on $a$.
Applying~\eqref{StabToeplitzBound} to $f=v$ gives
$\|h_v\|_{L^2}^2\leq k S(v)$. Expanding the square in~\eqref{StabASquareFormula}
and using $a/k=1/k-\sigma$ and $mk/a=\sigma m/a-\sigma m$, we obtain
the identity for all $a\ne0$, as in~\eqref{introDeficit}. The inequality follows for $a>0$.
\end{proof}

\begin{prop}\label{StabGroundStates}
Let $m>0$, $k=m/(2\pi)$ and $a=1-\sigma k$.
Suppose first that $a>0$ and set $\lambda=-\sigma/a$. Then we have
\begin{equation}\label{StabMinimum}
 \min\big\{P_\sigma(v):v\in H^{1/2}_+,\ m(v)=m\big\}
   =\lambda m.
\end{equation}
The set of minimizers is precisely
$\{V_\lambda^{(\sigma)}(\cdot-\gamma):\gamma\in\mathbb{R}\}$.
As $m$ varies under these conditions, we recover all the dark solitary
waves for $\sigma=-1$ and all the anti-dark solitary waves with
$\lambda<-1$ for $\sigma=1$ by restoring the constant background
and allowing a phase rotation.

To compare the focusing first moment on different constant backgrounds
$b\geq0$, we also fix $S(v)=s$. For every $m>0$ and $s>0$, we have
\begin{equation}\label{StabSharpJoint}
 \min_{\substack{v\in H^{1/2}_+\\m(v)=m,\ S(v)=s}}
 \bigl(S(v)-\|bv+h_v\|_{L^2}^2\bigr)
 =(1-k)s-b^2m-2b\sqrt{mks}.
\end{equation}
In particular, for $\sigma=1$ and $m\geq 2\pi$, we have
\begin{equation}\label{eqUnboundedFirstMoment}
 \inf\{P_1(v):v\in H^{1/2}_+,\ m(v)=m\}=-\infty .
\end{equation}
\end{prop}
\begin{proof}
Suppose first that $a>0$. Since $k=\sigma+1/\lambda$ and
$\beta=a^2/(2k)>0$, formula~\eqref{NCAffineMass} gives
$m(V_\lambda^{(\sigma)})=m$. By Proposition~\ref{NCChiralSpectrum}
and~\eqref{StabMomentFormula}, we obtain
$P_\sigma(V_\lambda^{(\sigma)})=\lambda m$. In view of
Lemma~\ref{StabASquare}, this proves~\eqref{StabMinimum}.

Conversely, let $v$ be any minimizer. By~\eqref{StabToeplitzBound},
the sum of the first two terms on the right of~\eqref{StabASquareFormula}
is nonnegative. Hence both this sum and the last square vanish, so
\[
 h_v=\frac{\sigma k}{a}v\in H^{1/2}_+,\qquad
 \|\Pi(\overline v v)\|_{L^2}^2=kS(v).
\]
For any $f\in H^{1/2}_+$, we apply~\eqref{StabToeplitzBound} with
$v+\mathfrak{t} f$ in place of $f$, keeping the symbol $\overline v$ fixed.
The difference between the right- and left-hand sides is a nonnegative
polynomial of degree at most two in $\mathfrak{t}\in\mathbb{R}$.
It vanishes at $\mathfrak{t}=0$, so its derivative there is zero.
Taking $f$ and $if$ in turn, we obtain
\begin{equation}\label{StabPolarizedEquality}
 k\langle D^{1/2}v,D^{1/2}f\rangle_{L^2_+}
   =\langle h_v,\Pi(\overline v f)\rangle_{L^2_+}
   =\langle vh_v,f\rangle_{L^2}.
\end{equation}
Indeed $vh_v=(\sigma k/a)v^2\in L^2_+$, as follows by approximating
$v$ in $H^{1/2}_+$ by functions in $H^1_+$ and using the embedding
into $L^4$. For any $\psi\in\mathscr{S}$, we take $f=\Pi\psi$
in~\eqref{StabPolarizedEquality}. The left-hand side is then the duality pairing of
$kDv\in H^{-1/2}_+$ with $\psi$, while the right-hand side equals
$\langle vh_v,\psi\rangle_{L^2}$. Hence $kDv=vh_v$ in
$\mathscr{S}'$, and we obtain
\[
 Dv=-\lambda v^2\in L^2_+,\qquad D(-\lambda v)=(-\lambda v)^2\in L^2_+.
\]
Applying Lemma~\ref{lemHardyRiccati} with sign $+1$ to $-\lambda v$, we obtain
$v(x)=-i/(\lambda(x-\gamma+i\beta^\prime))$ for some $\gamma\in\mathbb{R}$
and $\beta^\prime>0$. The mass constraint $m=\pi/(\lambda^2\beta^\prime)$ implies
$\beta^\prime=a^2/(2k)=\beta$.

We now prove~\eqref{StabSharpJoint}. For $v\in H^1_+$ and $b\geq0$,
the functional to be minimized is the first moment
$\langle\mathbf{L}_{b+v}^{(1)}v,v\rangle_{L^2_+}$. For every
$v\in H^{1/2}_+$ satisfying the two constraints in~\eqref{StabSharpJoint},
the triangle inequality and~\eqref{StabToeplitzBound} give
\[
 \|bv+h_v\|_{L^2}\leq b\sqrt{m}+\|h_v\|_{L^2}\leq b\sqrt{m}+\sqrt{ks}.
\]
In order to have equality simultaneously in the triangle inequality
and in~\eqref{StabToeplitzBound}, we take
\[
 v_{\beta^\prime}:=\frac{i\sqrt{2k\beta^\prime}}{\cdot+i\beta^\prime}\in H^\infty_+,\qquad \beta^\prime>0.
\]
Indeed, by~\eqref{eqHardyRiccatiFourier} and partial fractions,
we have $\widehat{v_{\beta^\prime}}\in L^1\cap L^2$ and $|v_{\beta^\prime}|^2\in H^\infty$ with
\begin{align*}
 \widehat{v_{\beta^\prime}}(\xi)&=2\pi\sqrt{2k\beta^\prime}\,e^{-\beta^\prime\xi}
                   \mathbf{1}_{(0,+\infty)}(\xi),&
 |v_{\beta^\prime}(x)|^2&=ik\left(\frac1{x+i\beta^\prime}-\frac1{x-i\beta^\prime}\right),\\
 m(v_{\beta^\prime})&=2\pi k=m,&
 S(v_{\beta^\prime})&=4\pi k\beta^\prime\int_0^\infty \xi e^{-2\beta^\prime\xi}\,\mathrm{d}\xi
        =\frac{m}{2\beta^\prime}.
\end{align*}
Thus $h_{v_{\beta^\prime}}=\sqrt{k/(2\beta^\prime)}\,v_{\beta^\prime}\in H^\infty_+$. Choosing $\beta^\prime=m/(2s)$ gives
$\|bv_{\beta^\prime}+h_{v_{\beta^\prime}}\|_{L^2}=b\sqrt m+\sqrt{ks}$, which
proves~\eqref{StabSharpJoint}.

For $b=1$ and $k>1$, the right-hand side of~\eqref{StabSharpJoint}
tends to $-\infty$ linearly in $s$ as $s\to+\infty$.
At $k=1$ this linear term disappears. In this case
$v_{\beta^\prime}=i\mathsf{Q}_{\beta^\prime}^{\mathrm{br}}$ is precisely a ground state of
G\'erard--Lenzmann. Since $Dv_{\beta^\prime}=v_{\beta^\prime}h_{v_{\beta^\prime}}\in H^\infty_+$, we obtain
\begin{equation}\label{StabCriticalBubble}
 E_{\mathrm{GL}}(v_{\beta^\prime})=P_{\mathrm{GL}}(v_{\beta^\prime})=0,\qquad
 P_1(v_{\beta^\prime})=-2\pi\left(1+\sqrt{\frac{2}{\beta^\prime}}\right)
        \longrightarrow-\infty\quad\text{as }\beta^\prime\to0^+ .
\end{equation}
This proves~\eqref{eqUnboundedFirstMoment} also at the endpoint.
\end{proof}

\begin{rem}\label{StabTwoBackgrounds}
At mass $2\pi$, formula~\eqref{StabSharpJoint} gives zero for
$b=0$ and $-2\pi b^2-2b\sqrt{2\pi s}$ for every $b>0$. In particular,
an arbitrarily small nonzero constant background changes the infimum
at fixed mass. The phase relative to the background also matters.
With $b=1$, replacing $v_{\beta^\prime}$ by $-v_{\beta^\prime}$ in~\eqref{StabCriticalBubble}
leaves $E_{\mathrm{GL}}$ and $P_{\mathrm{GL}}$ unchanged but gives
$P_1(-v_{\beta^\prime})=2\pi(\sqrt{2/\beta^\prime}-1)$.

For $0<m<2\pi$ and $b=1$, the unique minimum of the right-hand side
of~\eqref{StabSharpJoint} as a function of $\sqrt{s}$ occurs at
$\sqrt{s}=\sqrt{mk}/(1-k)$. This gives the width
$\beta^\prime=(1-k)^2/(2k)$ and the eigenvalue $\lambda=-1/(1-k)$ in
\eqref{StabMinimum}. Conversely,~\eqref{NCAffineMass} shows that
the value $m=2\pi$ is never attained by an anti-dark solitary wave.
It separates exactly the two focusing families in Theorem~\ref{NCMain}\textup{(ii)}.
The threshold in~\eqref{eqUnboundedFirstMoment} concerns the
minimization of the first moment. It gives no conclusion about
finite-time blow-up at this mass.
\end{rem}

In the defocusing case, \cite[Theorem~1.4]{ABIK} with
$(\alpha,\beta)=(-1,1)$ gives global well-posedness and uniform bounds
in $\mathcal{M}^2$. For $u_0\in 1+H^2_+$, \eqref{StabMoments} also gives
conservation of $\|u(t)-1\|_{L^2}$. The following argument treats both signs.

\begin{cor}\label{StabAffineContinuation}
Let $u_0=1+v_0$ with $v_0\in H^2_+$. Assume that $\sigma=-1$,
or that $\sigma=1$ and $m(v_0)<2\pi$. Then the solution of
\eqref{eqCMdNLS} with initial datum $u_0$ satisfies
\[
 u-1\in\mathcal{C}(\mathbb{R};H^2_+),\qquad
 \sup_{t\in\mathbb{R}}\|u(t)-1\|_{H^2}<+\infty .
\]
\end{cor}
\begin{proof}
Let $I$ be the maximal interval of existence of the solution in the
class~\eqref{StabAffineRegularity} and set $v=u-1$. If $m(v_0)=0$,
the solution is identically equal to one. Otherwise,
$m=m(v_0)>0$, $k=m/(2\pi)$ and $a=1-\sigma k>0$.
By Lemmas~\ref{StabAffineDynamics} and~\ref{StabASquare}, we have
\begin{equation}\label{StabBoundProjectedDensity}
 \|v(t)+h_{v(t)}\|_{L^2}
 \leq\frac{\sqrt{m}}{a}
   +\sqrt{\frac{k}{a}\left(P_\sigma(v_0)+\frac{\sigma m}{a}\right)}
 =:B_{\mathrm{en}},\qquad \forall t\in I .
\end{equation}
Here we used $1+\sigma k/a=1/a$. We put
$A_0=\|\mathbf{L}_{u_0}^{(\sigma)}v_0\|_{L^2}$.
By~\eqref{StabMoments} and~\eqref{StabMomentFormula}, we have
\[
 X_v:=\|Dv(t)\|_{L^2}
 \leq A_0+B_{\mathrm{en}}(1+\|v(t)\|_{L^\infty})
 \leq A_0+B_{\mathrm{en}}+\sqrt{2}B_{\mathrm{en}} m^{1/4}\sqrt{X_v}.
\]
The last inequality follows by integrating $\partial_x|v(t)|^2$
from $-\infty$ and applying the Cauchy--Schwarz inequality.
Since $\sqrt{2}B_{\mathrm{en}} m^{1/4}\sqrt{X_v}\leq\tfrac12 X_v+B_{\mathrm{en}}^2\sqrt{m}$, we obtain
\begin{equation}\label{StabUniformDerivative}
 \|Dv(t)\|_{L^2}\leq 2(A_0+B_{\mathrm{en}})+2B_{\mathrm{en}}^2\sqrt{m},\qquad \forall t\in I .
\end{equation}
Thus Lemma~\ref{StabAffineDynamics} gives $I=\mathbb{R}$.
Formula~\eqref{StabSecondBound} gives the uniform $H^2$ bound in
terms of $m$, $a$, $P_\sigma(v_0)$, $A_0$ and
$\|(\mathbf{L}_{u_0}^{(\sigma)})^2 v_0\|_{L^2}$.
\end{proof}

\subsection{Compactness and Orbital Stability on the Affine Space}
\label{StabCompactnessSection}

\noindent In the zero boundary problem, the minimal mass bubble lemma
of G\'erard--Lenzmann~\cite[Lemma~B.1]{GL} applies to a sequence
bounded in $L^2$ with fixed positive $\dot H^1$ norm and with energy
tending to zero. At the minimal mass, it gives strong $L^2$ convergence
up to translations and extraction of a subsequence. In our case
the mass varies with the solitary wave. By
Proposition~\ref{StabGroundStates}, prescribing this mass on either
of the two stable branches determines the minimizer up to translations alone. In order to obtain compactness in
$H^1_+$ and $H^2_+$, we shall also use the higher moments of the spectral
measure in~\eqref{StabSpectralInvariance}. Throughout this subsection
we assume that
\begin{equation}\label{StabIsolatedRanges}
 \sigma=-1,\quad 0<\lambda<1,\qquad\text{or}\qquad
 \sigma=1,\quad \lambda<-1,
\end{equation}
and set
\begin{equation}\label{StabParameters}
 m_*:=m(V_\lambda^{(\sigma)}),\qquad
 k_*:=\frac{m_*}{2\pi}=\sigma+\frac1\lambda,\qquad
 a_*:=1-\sigma k_*=-\frac{\sigma}{\lambda}>0 .
\end{equation}
For $j\in\{1,2\}$, we define
\begin{equation}\label{StabLyapunov}
 \mathcal{F}_{\lambda,j}^{(\sigma)}(v)
 :=|m(v)-m_*|+
       \|(\mathbf{L}_{1+v}^{(\sigma)}-\lambda)^jv\|_{L^2},
 \qquad \forall v\in H^j_+ .
\end{equation}
The functional $\mathcal{F}_{\lambda,j}^{(\sigma)}$ is continuous on
$H^j_+$ by~\eqref{StabMomentFormula} and~\eqref{StabSecondOrderTerms}.
It is translation invariant, since $D$ and $\Pi$ commute with
translations. By Proposition~\ref{NCChiralSpectrum}, it vanishes at
$V_\lambda^{(\sigma)}$.

\begin{lem}\label{StabACompactness}
Let $j\in\{1,2\}$ and let $(v_n)_{n\in\mathbb{N}}$ be a sequence in $H^j_+$.
Then we have the equivalence
\begin{equation}\label{StabCompactnessEquivalence}
 \lim_{n\to+\infty}\mathcal{F}_{\lambda,j}^{(\sigma)}(v_n)=0
 \quad\Longleftrightarrow\quad
 \lim_{n\to+\infty}\inf_{\gamma\in\mathbb{R}}
       \|v_n-V_\lambda^{(\sigma)}(\cdot-\gamma)\|_{H^j}=0 .
\end{equation}
\end{lem}

\begin{proof}
The implication from right to left follows from the preceding
observations. Conversely, suppose that
$\mathcal{F}_{\lambda,j}^{(\sigma)}(v_n)\to0$. We have
$m_n:=m(v_n)\to m_*$. In the case $j=2$, self-adjointness yields
\[
 \|(\mathbf{L}_{1+v_n}^{(\sigma)}-\lambda)v_n\|_{L^2}^2
 \leq\sqrt{m_n}\,
          \|(\mathbf{L}_{1+v_n}^{(\sigma)}-\lambda)^2v_n\|_{L^2}.
\]
In both cases, we obtain
\begin{equation}\label{StabFirstResidual}
 \|(\mathbf{L}_{1+v_n}^{(\sigma)}-\lambda)v_n\|_{L^2}\to0,\qquad
 P_\sigma(v_n)\to\lambda m_*,
\end{equation}
where the second assertion follows by taking the scalar product
with $v_n$. We divide the proof into three steps.

\smallskip
\noindent\textbf{Step 1. Reduction to the Riccati equation.}
We set $k_n=m_n/(2\pi)$ and $a_n=1-\sigma k_n$. Since $a_*,k_*>0$,
both $a_n$ and $k_n$ are positive for $n$ sufficiently large.
By~\eqref{StabFirstResidual},
$P_\sigma(v_n)+\sigma m_n/a_n\to0$. Formula~\eqref{StabASquareFormula}
then gives
\begin{equation}\label{StabAAlignment}
 \left\|h_{v_n}-\frac{\sigma k_*}{a_*}v_n\right\|_{L^2}\to0.
\end{equation}
Indeed $a_n/k_n\to a_*/k_*>0$ and $(v_n)_{n\in\mathbb{N}}$ is
bounded in $L^2$. In particular, the sequence
$B_n:=\|v_n+h_{v_n}\|_{L^2}$ is bounded. By~\eqref{StabFirstResidual},
the sequence $A_n:=\|\mathbf{L}_{1+v_n}^{(\sigma)}v_n\|_{L^2}$
is also bounded.
The argument giving~\eqref{StabUniformDerivative} yields
\[
 \|Dv_n\|_{L^2}\leq 2(A_n+B_n)+2B_n^2\sqrt{m_n}.
\]
This proves boundedness in $H^1$ and hence in $L^\infty$. Since
$1+\sigma k_*/a_*=1/a_*$ and $\sigma/a_*=-\lambda$, we obtain
\begin{align*}
 Dv_n+\lambda v_n^2
 &= (\mathbf{L}_{1+v_n}^{(\sigma)}-\lambda)v_n
       +\sigma(1+v_n)\left(h_{v_n}-\frac{\sigma k_*}{a_*}v_n\right)
       \in H^{j-1}_+ .
\end{align*}
It follows from~\eqref{StabFirstResidual} and~\eqref{StabAAlignment}
that
\begin{equation}\label{StabARiccatiDefect}
 \lim_{n\to+\infty}\|Dv_n+\lambda v_n^2\|_{L^2}=0 .
\end{equation}

\smallskip
\noindent\textbf{Step 2. Identification of a nonzero weak limit.}
Applying~\eqref{eqRealHardySplitting} to $|v_n|^2$ gives
\[
 m_n\|v_n\|_{L^\infty}^2\geq\|v_n\|_{L^4}^4
 =2\|h_{v_n}\|_{L^2}^2
 \longrightarrow 2m_*\left(\frac{k_*}{a_*}\right)^2>0 .
\]
For all sufficiently large $n$, we can therefore choose
$y_n\in\mathbb{R}$ such that $|v_n(y_n)|\geq k_*/(2a_*)$.
From any subsequence we may extract a further subsequence for which
$z_n:=v_n(\cdot+y_n)$ converges weakly in $H^1_+$ to some $V\in H^1_+$.
Since
$|z_n(x)-z_n(y)|\leq\|\partial_x z_n\|_{L^2}|x-y|^{1/2}$,
the Arzel\`a--Ascoli theorem and a diagonal extraction yield uniform
convergence on every compact interval. In particular,
$|V(0)|\geq k_*/(2a_*)$.

Both $(|z_n|^2)_{n\in\mathbb{N}}$ and $(z_n^2)_{n\in\mathbb{N}}$
are bounded in $L^2$. By the local uniform convergence and the density
of compactly supported test functions in $L^2$, they converge weakly
in $L^2$ to $|V|^2$ and $V^2$, respectively. As $\Pi$ is weakly
continuous on $L^2$, formulas~\eqref{StabAAlignment}
and~\eqref{StabARiccatiDefect} yield
\begin{equation}\label{StabLimitSystem}
 \Pi(|V|^2)=\frac{\sigma k_*}{a_*}V\in H^1_+,\qquad DV=-\lambda V^2\in H^1_+.
\end{equation}
Applying Lemma~\ref{lemHardyRiccati} with sign $+1$ to $-\lambda V$, we find
$V(x)=-i/(\lambda(x-\gamma+i\beta^\prime))$ for some $\gamma\in\mathbb{R}$
and $\beta^\prime>0$. The first identity in~\eqref{StabLimitSystem} determines
$\beta^\prime$ without any assumption on the mass of the weak limit. Indeed,
by partial fractions we have
\[
 \Pi(|V|^2)
 =\frac{i}{2\beta^\prime\lambda^2(\cdot-\gamma+i\beta^\prime)}
 =-\frac{1}{2\beta^\prime\lambda}V\in H^\infty_+,
\]
whence $\beta^\prime=-a_*/(2\sigma\lambda k_*)=a_*^2/(2k_*)=\beta$.
Thus $V=V_\lambda^{(\sigma)}(\cdot-\gamma)$ and $m(V)=m_*$.

\smallskip
\noindent\textbf{Step 3. Strong convergence.}
Since $\|z_n\|_{L^2}^2\to m_*=\|V\|_{L^2}^2$, the weak convergence
is strong in $L^2$. Moreover, we have
\[
 \|z_n^2-V^2\|_{L^2}
 \leq(\|z_n\|_{L^\infty}+\|V\|_{L^\infty})\|z_n-V\|_{L^2}\to0 .
\]
Combining~\eqref{StabARiccatiDefect} after translation with the second
equation of~\eqref{StabLimitSystem}, we obtain
$Dz_n\to DV$ in $L^2$. This proves convergence in $H^1$.

If $j=2$, the mapping
\[
 v\longmapsto
       (\mathbf{L}_{1+v}^{(\sigma)}-\lambda)^2v-D^2v\in H^1_+,\qquad v\in H^2_+,
\]
has a continuous extension $H^1_+\to L^2_+$ by
\eqref{StabSecondOrderTerms} and the continuity of
$v\mapsto\mathbf{L}_{1+v}^{(\sigma)}v$ from $H^1_+$ to $L^2_+$.
Its value at $z_n$ thus converges to its value at $V$, which is
$-D^2V$ by Proposition~\ref{NCChiralSpectrum}. Using
$\|(\mathbf{L}_{1+z_n}^{(\sigma)}-\lambda)^2z_n\|_{L^2}\to0$ gives
$D^2z_n\to D^2V$ in $L^2$. Hence the convergence holds in $H^2$.
Since every subsequence admits such a further subsequence after
translation, we obtain~\eqref{StabCompactnessEquivalence}.
\end{proof}

\begin{prop}\label{StabAffineStable}
Let $\sigma,\lambda$ satisfy~\eqref{StabIsolatedRanges}. For every
$j\in\{1,2\}$ and $\varepsilon>0$, there exists
$\delta=\delta(\varepsilon,j,\sigma,\lambda)>0$ such that if
$v_0\in H^2_+$ satisfies
\[
 \inf_{\gamma\in\mathbb{R}}
 \|v_0-V_\lambda^{(\sigma)}(\cdot-\gamma)\|_{H^j}<\delta ,
\]
then the solution to~\eqref{eqCMdNLS} with $u(0)=1+v_0$ is global,
$u-1\in\mathcal{C}(\mathbb{R};H^2_+)$, and we have
\[
 \sup_{t\in\mathbb{R}}\inf_{\gamma\in\mathbb{R}}
 \|u(t)-1-V_\lambda^{(\sigma)}(\cdot-\gamma)\|_{H^j}<\varepsilon .
\]
\end{prop}
\begin{proof}
For $\sigma=1$ we have $m_*<2\pi$. In this case we impose
$\delta\leq(\sqrt{2\pi}-\sqrt{m_*})/2$, so that
$\|v_0\|_{L^2}<\sqrt{2\pi}$. Global existence for both signs now
follows from Corollary~\ref{StabAffineContinuation}.

Assume by contradiction that the asserted bound fails for some
$\varepsilon>0$. Then there exist initial data $1+v_{0,n}$
satisfying the above hypothesis with $\delta_n\downarrow0$
and times $t_n\in\mathbb{R}$ such that the corresponding solutions
$1+v_n$ satisfy
\[
 \inf_{\gamma\in\mathbb{R}}
 \|v_n(t_n)-V_\lambda^{(\sigma)}(\cdot-\gamma)\|_{H^j}
 \geq\varepsilon/2 .
\]
On the other hand, the implication from right to left in
\eqref{StabCompactnessEquivalence} and Lemma~\ref{StabAffineDynamics}
give
$\mathcal{F}_{\lambda,j}^{(\sigma)}(v_n(t_n))
 =\mathcal{F}_{\lambda,j}^{(\sigma)}(v_{0,n})\to0$.
The converse implication in~\eqref{StabCompactnessEquivalence}
yields a contradiction.
\end{proof}

\setlength{\abovedisplayskip}{5pt plus 2pt minus 2pt}
\setlength{\belowdisplayskip}{5pt plus 2pt minus 2pt}
\subsection{Orbital Stability in Two Metrics for
\texorpdfstring{$\mathcal{M}^2_+$}{\unichar{8499}\unichar{178}\unichar{8330}} Data}
\label{StabMetricSection}

\noindent A function in $\mathcal{M}^j_+$ has modulus tending to
one at infinity, whereas a limiting phase is not prescribed. To apply
Proposition~\ref{StabAffineStable}, we need to recover a constant
phase from an initial datum close to a solitary wave. The following
lemma holds for every positive integer $j$ and does not require
that the reference function be a solitary wave.

\begin{lem}\label{StabRecoverPhase}
Let $j\in\mathbb{N}_+$, $V\in H^j_+$, $\mathsf{Q}_{\mathrm{ref}}=1+V$ and
$f\in\mathcal{M}^j_+$. If $d:=\|f-\mathsf{Q}_{\mathrm{ref}}\|_{L^\infty}\leq1/4$, then
there exists a unique $\mathfrak{b}\in\mathbb{C}$ such that $|\mathfrak{b}|=1$ and
$f-\mathfrak{b}\in H^j_+$. Moreover, we have the estimates
\begin{equation}\label{StabRecoverEstimate}
 |\mathfrak{b}-1|\leq\frac{d}{1-d},\qquad
 \|\overline{\mathfrak{b}} f-\mathsf{Q}_{\mathrm{ref}}\|_{H^j}
 \leq C_j(1+\|V\|_{H^j})\mathsf{d}_{\mathcal{M}^j}(f,\mathsf{Q}_{\mathrm{ref}}),
\end{equation}
where $C_j\geq1$ depends only on $j$.
\end{lem}

\begin{proof}
We set $z_f=f-\mathsf{Q}_{\mathrm{ref}}\in\mathcal{Z}^j_+$ and $\mathsf{g}=1+z_f=f-V\in\mathcal{Z}^j_+$. We have
$1-d\leq|\mathsf{g}|\leq1+d$, even at a zero of $\mathsf{Q}_{\mathrm{ref}}$
such as the center of the black solitary wave. We can therefore define
$\ell_f=\log\mathsf{g}$ by the power series for $\log(1+z_f)$ at $z_f=0$.
We obtain
\[
 \|\ell_f\|_{L^\infty}\leq-\log(1-d)\leq\frac{d}{1-d},
 \qquad
 \partial_x\ell_f=\frac{\partial_x z_f}{1+z_f}
               =\sum_{n=0}^{+\infty}(-z_f)^n\partial_x z_f \in L^2_+ .
\]
Indeed, the chain rule applies on every compact interval.
By Lemma~\ref{lemHardyProducts}, multiplication by $z_f$ preserves
$L^2_+$. The series of derivatives converges in $L^2$ since its
$n$-th term has norm at most $d^n\|\partial_x z_f\|_{L^2}$.

Set $\rho_f=\operatorname{Re}\ell_f=\tfrac12\log|\mathsf{g}|^2$. Since
$|\mathsf{g}|^2-1=|f|^2-|\mathsf{Q}_{\mathrm{ref}}|^2-2\operatorname{Re}(z_f\overline V)\in L^2$,
the mean value theorem gives
\[
 \|\rho_f\|_{L^2}\leq
 \frac{\||f|^2-|\mathsf{Q}_{\mathrm{ref}}|^2\|_{L^2}+2d\|V\|_{L^2}}{2(1-d)^2}.
\]
It follows that $\rho_f\in H^1$. We define $H_f=2\Pi\rho_f\in H^1_+$.
By~\eqref{eqRealHardySplitting}, we have $\operatorname{Re}H_f=\rho_f$ and
$\|H_f\|_{L^2}=\sqrt2\|\rho_f\|_{L^2}$. Differentiating $H_f=2\Pi\rho_f$, we obtain
\[
 \partial_x H_f=\Pi(\partial_x\ell_f+\overline{\partial_x\ell_f})
              =\partial_x\ell_f\in L^2_+ .
\]
Thus $\ell_f=H_f+i\alpha_f$ for some $\alpha_f\in\mathbb{R}$. Since $H_f$
tends to zero at both ends of the real line, we have
$|\alpha_f|\leq\|\ell_f\|_{L^\infty}$.

Set $\mathfrak{b}=e^{i\alpha_f}$. Then $|\mathfrak{b}-1|\leq|\alpha_f|$, $\mathsf{g}=\mathfrak{b}e^{H_f}$ and
$\operatorname{Re} H_f\leq\log(1+d)$. Consequently, we have
\[
 \|\mathsf{g}-\mathfrak{b}\|_{L^2}
 =\left\|H_f\int_0^1 e^{sH_f}\,\mathrm{d}s\right\|_{L^2}
 \leq (1+d)\|H_f\|_{L^2}.
\]
The identity $f-\mathfrak{b}=\mathsf{g}-\mathfrak{b}+V$ gives $f-\mathfrak{b}\in L^2$.
Since $f-\mathfrak{b}\in\mathcal{Z}^j_+$, we obtain $f-\mathfrak{b}\in H^j_+$. A constant in $L^2$
must vanish, which proves uniqueness of $\mathfrak{b}$. Finally, the triangle inequality gives
\begin{align*}
 \|\overline{\mathfrak{b}} f-\mathsf{Q}_{\mathrm{ref}}\|_{L^2}
 &\leq (1+d)\|H_f\|_{L^2}+|\mathfrak{b}-1|\|V\|_{L^2},\\
 \|\partial_x(\overline{\mathfrak{b}} f-\mathsf{Q}_{\mathrm{ref}})\|_{H^{j-1}}
 &\leq \|\partial_x(f-\mathsf{Q}_{\mathrm{ref}})\|_{H^{j-1}}+|\mathfrak{b}-1|\|\partial_x V\|_{H^{j-1}} .
\end{align*}
These estimates and
$(1+\xi^2)^j\leq 2^j(1+\xi^2(1+\xi^2)^{j-1})$
give~\eqref{StabRecoverEstimate}.
\end{proof}

To see why chirality matters in Lemma~\ref{StabRecoverPhase}, we take $j=2$
and set $f_\tau(x):=e^{i\tau\tanh x}\mathsf{Q}_{\mathrm{ref}}(x)$
for sufficiently small $\tau>0$. Then $|f_\tau|=|\mathsf{Q}_{\mathrm{ref}}|$ and
$\|f_\tau-\mathsf{Q}_{\mathrm{ref}}\|_{L^\infty}
\leq\tau\|\mathsf{Q}_{\mathrm{ref}}\|_{L^\infty}\leq1/4$.
Since $(\tanh)'\in H^1$, the product rule gives
$f_\tau\in\mathcal{M}^2$ and
$\mathsf{d}_{\mathcal{M}^2}(f_\tau,\mathsf{Q}_{\mathrm{ref}})\leq C_V\tau$.
As $V$ vanishes at infinity, $f_\tau$ tends to $e^{-i\tau}$ at $-\infty$
and to $e^{i\tau}$ at $+\infty$. Thus $f_\tau-b\notin L^2$ for every
$b\in\mathbb{C}$. This failure of phase recovery does not imply
orbital instability under non-chiral perturbations.

\begin{proof}[\normalfont\bfseries Proof of Theorem~\ref{ShortStableBranches}]
We write $V=V_\lambda^{(\sigma)}$ and
$\mathsf{Q}=\mathsf{Q}_\lambda^{(\sigma)}=1+V$. We first note that
if $w\in H^j_+$ and $\|w-V\|_{H^j}\leq1$, then we have
\begin{align}
 \mathsf{d}_{\mathcal{M}^j}(1+w,1+V)
 &\leq \|w-V\|_{L^\infty}+\|\partial_x(w-V)\|_{H^{j-1}}\notag\\
 &\quad +(\|1+w\|_{L^\infty}+\|1+V\|_{L^\infty})\|w-V\|_{L^2}\notag\\
 &\leq C'_j(1+\|V\|_{H^j})\|w-V\|_{H^j},
 \label{StabDirectDistance}
\end{align}
where $C'_j\geq1$ depends only on $j$, by the Sobolev embedding
and $\|w\|_{H^j}\leq 1+\|V\|_{H^j}$. The estimate holds for every
$V\in H^j_+$, in particular for every translate of $V_\lambda^{(\sigma)}$.

Choose $\eta_j=\min\{1,\varepsilon/(2C'_j(1+\|V\|_{H^j}))\}$.
Let $\delta_0=\delta_0(\eta_j,j,\sigma,\lambda)$ be given by
Proposition~\ref{StabAffineStable} with $\eta_j$ in place of
$\varepsilon$. Taking $C_j$ as in~\eqref{StabRecoverEstimate}, we set
\[
 \delta=\min\left\{\frac14,\frac{\delta_0}{C_j(1+\|V\|_{H^j})}\right\}.
\]
By~\eqref{StabSmallInitialData}, there exist $\alpha_0\in\mathbb{T}$
and $\gamma_0\in\mathbb{R}$ such that
$f_0=e^{-i\alpha_0}u_0(\cdot+\gamma_0)\in\mathcal{M}^2_+$ satisfies
$\mathsf{d}_{\mathcal{M}^j}(f_0,\mathsf{Q})<\delta$.
Lemma~\ref{StabRecoverPhase} yields $|\mathfrak{b}|=1$ and
$v_0=\overline{\mathfrak{b}} f_0-1\in H^j_+$ with $\|v_0-V\|_{H^j}<\delta_0$.
Moreover $v_0\in H^2_+$, even for $j=1$, since $v_0\in L^2$
and $\partial_x f_0\in H^1_+$.

Let $1+v$ be the global solution with initial datum $1+v_0$
given by Proposition~\ref{StabAffineStable}. For each
$t\in\mathbb{R}$ we can choose a translate of $V$ at $H^j$
distance less than $\eta_j$ from $v(t)$. By~\eqref{StabDirectDistance}
the corresponding $\mathcal{M}^j$ distance is at most $\varepsilon/2$.
Since phase rotations and translations preserve both
\eqref{eqCMdNLS} and~\eqref{prelimMetric}, the solution
\[
 u(t,\cdot)=e^{i\alpha_0}\mathfrak{b}\bigl(1+v(t,\cdot-\gamma_0)\bigr)
 \in\mathcal{M}^2_+
\]
satisfies~\eqref{StabUniformOrbit}. The continuity in
$\mathcal{M}^2_+$ follows from $v\in\mathcal{C}(\mathbb{R};H^2_+)$
and~\eqref{StabDirectDistance} applied locally with $j=2$, $V=v(t)$
and $w=v(s)$ as $s\to t$.
\end{proof}

\begin{rem}
The index $j$ is the same in~\eqref{StabSmallInitialData}
and~\eqref{StabUniformOrbit}. In particular, for $j=1$, the
smallness condition does not involve $\|\partial_x^2u_0\|_{L^2}$.
With the notation of the proof, we set $a_0:=e^{i\alpha_0}\mathfrak{b}$.
Then $u_0-a_0=a_0v_0(\cdot-\gamma_0)\in H^2_+$. The smallness condition
allows the initial affine mass $m(v_0)=\|u_0-a_0\|_{L^2}^2$ to differ from $m(V)$.
\end{rem}

\setlength{\abovedisplayskip}{6.3pt plus 2pt minus 2pt}
\setlength{\belowdisplayskip}{6.3pt plus 2pt minus 2pt}
\section{Orbital Instability for the Focusing Equation}\label{secInstability}

\subsection{The Explicit Flow Formula and the Decay of Poisson Integrals}
\label{StabMovingCenters}

We use the explicit flow formula on the unit background for anti-dark
waves and on the zero background for bright waves, after removing the
modulation of the latter by a Galilean transformation. In both cases
we must compare the solution with all translates of a profile.
For the Benjamin--Ono hierarchy, G\'erard and He~\cite[Theorem~2 and Propositions~6--7]{GerHe}
study the explicit formula along rays $x=ct$ to classify traveling waves.
Here the center can vary freely with time. As $|t_n|\to+\infty$, we need
decay for arbitrary centers $x_n$, even when $|x_n/t_n|\to+\infty$.

\begin{lem}\label{StabPoissonDecay}
Let $T^-<0<T^+$ and let $u\in
\mathcal{C}((T^-,T^+);\mathcal{Z}^2_+)$ be a solution
of~\eqref{eqCMdNLS} with $\sigma=1$ and $u(0)=u_0$. Suppose that for some $a_0\in\mathbb{C}$ we have
\[
 u_0-a_0\in L^2_+,\qquad
 u_0-a_0\perp\mathscr{H}_{\mathrm{pp}}
                    (\mathbf{L}_{u_0}^{(1)}).
\]
We set $\underline{u}(t,\mathsf{z}):=\mathbf{P}_{\mathsf{z}}(u(t))$ for $\mathsf{z}\in\mathbb{C}_+$.
Then, for any $y>0$ and any sequence $(t_n)_{n\geq1}$ in $(T^-,T^+)$
such that $|t_n|\to+\infty$, we have
\begin{equation}\label{StabPoissonMovingLimit}
 \lim_{n\to+\infty}\sup_{x\in\mathbb{R}}
       \bigl|\underline{u}(t_n,x+iy)-a_0\bigr|=0.
\end{equation}
\end{lem}

\begin{proof}
We apply the explicit flow formula~\cite[Corollary~1.4, formula~(1.23)]{SunCMdNLSfocHZ}
only to $\mathcal{Z}^3_+$ solutions. In Step~1 we pass to
$\mathcal{Z}^2_+$ solutions by continuous dependence and the resolvent
identity. We first recall the operators in the formula. By
\cite[formulas~(1.16)--(1.19) and Proposition~2.61]{SunCMdNLSfocHZ},
the infinitesimal generator of the Lax--Beurling left shift semigroup
$\bigl(\mathbf{S}(\eta)^*\bigr)_{\eta\geq0}
=\bigl(\mathbf{T}_{e^{-i\eta x}}\bigr)_{\eta\geq0}$ on $L^2_+$
is $-i\mathbf{G}$, where
\[
 \mathrm{Dom}(\mathbf{G})
 =\bigl\{\varphi\in L^2_+:
             \widehat{\varphi}|_{(0,+\infty)}\in H^1(0,+\infty)\bigr\},
 \qquad
 \widehat{\mathbf{G}\varphi}\big|_{(0,+\infty)}
 =i\partial_\xi\bigl(\widehat{\varphi}|_{(0,+\infty)}\bigr)
 \in L^2(0,+\infty).
\]
For any $t\in\mathbb{R}$, we set
\[
 \mathbb{G}_t:=e^{-it\partial_x^2}\mathbf{G}e^{it\partial_x^2},
 \qquad
 \mathrm{Dom}(\mathbb{G}_t):=
 e^{-it\partial_x^2}\bigl(\mathrm{Dom}(\mathbf{G})\bigr).
\]
For every $\varphi\in\mathrm{Dom}(\mathbb{G}_t)$, the right limit
$\mathbf{I}_+(\varphi):=\widehat{\varphi}(0^+)$ exists and equals
$\mathbf{I}_+(e^{it\partial_x^2}\varphi)$
by~\cite[Lemma~3.31, formula~(3.116)]{SunCMdNLSfocHZ}.
With this notation, the explicit flow formula reads
\begin{align}
 \Omega_{t,u_0}^{\mathsf{z}}(f)
 &:=\frac{1}{2\pi i}\mathbf{I}_+
 \Bigl(\bigl(\mathbb{G}_t
        -2t\mathbf{T}_{u_0}\mathbf{T}_{\overline{u_0}}-\mathsf{z}\bigr)^{-1}
        f\Bigr),
 \qquad f\in L^2_+,\quad \mathsf{z}\in\mathbb{C}_+,
 \label{StabResolventFunctional}\\
 \underline{u}(t,\mathsf{z})&=a_0+\Omega_{t,u_0}^{\mathsf{z}}(u_0-a_0),
 \qquad T^-<t<T^+.
 \label{StabFocusingExplicit}
\end{align}
By~\cite[Lemma~3.25, formulas~(3.97)--(3.98)]{SunCMdNLSfocHZ},
the functional in~\eqref{StabResolventFunctional} is defined for all
$t\in\mathbb{R}$.

\smallskip
\noindent\textbf{Step 1. Uniform estimate on a horizontal line.}
Fix $y>0$, $t,x\in\mathbb{R}$ and $f\in L^2_+$. We set
\[
 \Phi_f:=\bigl(\mathbb{G}_t
       -2t\mathbf{T}_{u_0}\mathbf{T}_{\overline{u_0}}
       -x-iy\bigr)^{-1}f\in\mathrm{Dom}(\mathbb{G}_t).
\]
Applying~\cite[Lemma~2.64, formula~(2.202)]{SunCMdNLSfocHZ} with $s=0$ to
$e^{it\partial_x^2}\Phi_f$ yields
$\operatorname{Im}\langle\mathbb{G}_t\Phi_f,\Phi_f\rangle_{L^2_+}
=-|\mathbf{I}_+(\Phi_f)|^2/(4\pi)$.
Since $\mathbf{T}_{u_0}\mathbf{T}_{\overline{u_0}}$ is self-adjoint, we obtain
\begin{align*}
 \frac{|\mathbf{I}_+(\Phi_f)|^2}{4\pi}
 &=-\operatorname{Im}\langle f,\Phi_f\rangle_{L^2_+}
                          -y\|\Phi_f\|_{L^2_+}^2\\
 &\leq\|f\|_{L^2_+}\|\Phi_f\|_{L^2_+}-y\|\Phi_f\|_{L^2_+}^2
 \leq\frac{\|f\|_{L^2_+}^2}{4y}.
\end{align*}
Since this bound is independent of $t$ and $x$,
it follows from~\eqref{StabResolventFunctional} that
\begin{equation}\label{StabUniformEvaluation}
 \sup_{t,x\in\mathbb{R}}|\Omega_{t,u_0}^{x+iy}(f)|
       \leq\frac{1}{2\sqrt{\pi y}}\,\|f\|_{L^2_+}.
\end{equation}

This argument applies to every $u_0\in L^\infty_+$, since the
perturbation of $\mathbb{G}_t$ is bounded and self-adjoint.
Fix $t\in\mathbb{R}$ and $\mathsf{z}=x+iy$. To compare $u_0$ with
another symbol $p\in L^\infty_+$, we apply the resolvent identity
before taking the trace $\mathbf{I}_+$, which is not continuous
in the $L^2_+$ norm. We obtain
\[
 \Omega_{t,p}^{\mathsf{z}}(f)-\Omega_{t,u_0}^{\mathsf{z}}(f)
 =2t\,\Omega_{t,p}^{\mathsf{z}}\bigl(
  (\mathbf{T}_p\mathbf{T}_{\overline p}
  -\mathbf{T}_{u_0}\mathbf{T}_{\overline{u_0}})\Phi_f\bigr).
\]
Since $\|\Phi_f\|_{L^2}\leq y^{-1}\|f\|_{L^2}$ and
$\|\mathbf{T}_p-\mathbf{T}_{u_0}\|_{\mathcal{B}_{\mathbb{C}}(L^2_+)}
\leq\|p-u_0\|_{L^\infty}$, it follows from~\eqref{StabUniformEvaluation}
that $p\mapsto\Omega_{t,p}^{\mathsf{z}}$ is continuous from $L^\infty_+$
into the dual of $L^2_+$.

To prove~\eqref{StabFocusingExplicit} at $t\in(T^-,T^+)$, we choose a
compact interval $J\subset(T^-,T^+)$ with $0,t\in J^\circ$. We approximate
$u_0-a_0\in H^2_+$ in $H^2$ by elements of $H^3_+$, keeping $a_0$ fixed.
The corresponding solutions are eventually defined on $J$, belong to
$\mathcal{C}(J;\mathcal{Z}^3_+)$ and converge to $u$ in
$\mathcal{C}(J;\mathcal{Z}^2)$. Indeed, on either side of zero, we divide $J$
into intervals shorter than the common existence time in
Subsection~\ref{StabAffineConservationSection} for
$M_0=1+\sup_{s\in J}\|u(s)\|_{\mathcal{Z}^2}$. Starting at zero, we apply
continuous dependence and persistence of regularity
in~\cite[Corollary~1.2]{ABIK} successively in both directions.
By the equation, the approximating solutions have time derivatives in
$\mathcal{C}(J;H^1_+)$. Since $H^1_+\hookrightarrow\mathcal{Z}^1_+$,
these solutions belong to
$\mathcal{C}(J^\circ;\mathcal{Z}^3_+)\cap\mathcal{C}^1(J^\circ;\mathcal{Z}^1_+)$,
as required in Step~i of the proof of Theorem~1 in~\cite{SunCMdNLSfocHZ}.
Hence~\cite[Corollary~1.4]{SunCMdNLSfocHZ} gives
\eqref{StabFocusingExplicit} for each of them.
Passing to the limit in the Poisson integral on the left and using
the continuity of the functional on the right, we obtain~\eqref{StabFocusingExplicit}.

\smallskip
\noindent\textbf{Step 2. The choice of the translation parameters.}
Let $(x_n)_{n\geq1}$ be an arbitrary sequence in $\mathbb{R}$. Set
$\mathsf{z}_n:=x_n+iy$ and $\Omega_n:=\Omega_{t_n,u_0}^{\mathsf{z}_n}$.
Passing to a subsequence, we may assume that $t_n\ne0$ for all $n$
and that $x_n/(2t_n)$ converges in $[-\infty,+\infty]$. We set
\[
 \mathcal{D}:=\{h\in L^2_+:
           \widehat{h}|_{(0,+\infty)}\in\mathcal{C}_c^\infty(0,+\infty)\}.
\]
The space $\mathcal{D}$ is dense in both $L^2_+$ and $H^1_+$.
Indeed, for $s=0,1$, the map
$h\mapsto (2\pi)^{-1/2}\langle\xi\rangle^s\widehat{h}(\xi)$, $\xi>0$,
is unitary from $H^s_+$ onto $L^2(0,+\infty)$ by
\eqref{SoboHsintro}--\eqref{eqHardySobolevSpaces} and maps
$\mathcal{D}$ onto $\mathcal{C}_c^\infty(0,+\infty)$.

Let $h\in\mathcal{D}$. Since $\widehat{h}$ vanishes near zero, we have
$\mathbf{I}_+(h)=0$. Moreover, $e^{it_n\partial_x^2}h\in\mathcal{D}
\subset\mathrm{Dom}(\mathbf{G})$, so $h\in\mathrm{Dom}(\mathbb{G}_{t_n})$.
Thus~\eqref{StabResolventFunctional} gives
\[
 \Omega_n\bigl((\mathbb{G}_{t_n}-2t_n\mathbf{T}_{u_0}
           \mathbf{T}_{\overline{u_0}}-\mathsf{z}_n)h\bigr)
 =\frac{\mathbf{I}_+(h)}{2\pi i}=0.
\]
By~\cite[Lemma~3.30, formula~(3.115)]{SunCMdNLSfocHZ}, we have
$\mathbb{G}_{t_n}h=\mathbf{G}h+2t_nDh\in\mathcal{D}$. Recalling that $\mathsf{z}_n=x_n+iy$,
we obtain
\begin{equation}\label{StabMovingCenterIdentity}
 \Omega_n\bigl((\mathbf{G}-iy)h\bigr)
 +2t_n\Omega_n\bigl(\mathbf{L}_{u_0}^{(1)}h\bigr)
 -x_n\Omega_n(h)=0 .
\end{equation}
If $x_n/(2t_n)\to s_\infty\in\mathbb{R}$, then we have
\[
 \Omega_n\bigl((\mathbf{L}_{u_0}^{(1)}-s_\infty)h\bigr)
 =\left(\frac{x_n}{2t_n}-s_\infty\right)\Omega_n(h)
   -\frac{1}{2t_n}\Omega_n\bigl((\mathbf{G}-iy)h\bigr)
 \longrightarrow0
\]
by~\eqref{StabUniformEvaluation}. Since $\mathbf{L}_{u_0}^{(1)}-D$ is
bounded on $L^2_+$, the graph norm of $\mathbf{L}_{u_0}^{(1)}$ is
equivalent to the $H^1_+$ norm. Thus $\mathcal{D}$ is a core for
$\mathbf{L}_{u_0}^{(1)}$, and self-adjointness gives
\[
 \overline{(\mathbf{L}_{u_0}^{(1)}-s_\infty)\mathcal{D}}^{\,L^2_+}
 =\overline{\operatorname{Ran}(\mathbf{L}_{u_0}^{(1)}-s_\infty)}^{\,L^2_+}
 =\bigl[\operatorname{Ker}(\mathbf{L}_{u_0}^{(1)}-s_\infty)\bigr]^\perp.
\]
By hypothesis $u_0-a_0$ belongs to this closed subspace. Using
\eqref{StabUniformEvaluation} once again, we obtain
$\Omega_n(u_0-a_0)\to0$.

If $|x_n/(2t_n)|\to+\infty$, division of
\eqref{StabMovingCenterIdentity} by $x_n$ gives
\[
 \Omega_n(h)=\frac{\Omega_n((\mathbf{G}-iy)h)}{x_n}
       +\frac{2t_n}{x_n}\Omega_n(\mathbf{L}_{u_0}^{(1)}h)
 \longrightarrow0,\qquad \forall h\in\mathcal{D}.
\]
This time we use the density of $\mathcal{D}$ in $L^2_+$ and
\eqref{StabUniformEvaluation} to conclude that $\Omega_n(u_0-a_0)\to0$.
If~\eqref{StabPoissonMovingLimit} were false, we could choose a
subsequence and centers $x_n$ for which
$|\underline{u}(t_n,\mathsf{z}_n)-a_0|$ is bounded from below by a strictly
positive constant. In view of~\eqref{StabFocusingExplicit}, both cases
considered above lead to a contradiction.
\end{proof}

\subsection{Orbital Instability of Right-Moving Anti-Dark Solitary Waves}
\label{StabPositiveSubsection}

We first take the carrier frequency to be zero. By
Theorem~\ref{NCMain} and~\eqref{NCAffineMass}, each affine mass
$m>2\pi$ determines, up to translation, a unique right-moving anti-dark
profile with limit one. By~\eqref{eqUnboundedFirstMoment}, the
first moment has no minimum at this mass. We show that the difference
between the profile and its limit is a constrained saddle point.

\begin{prop}\label{StabConstrainedSaddle}
Let $\lambda>0$, $V=V_\lambda^{(1)}\in H^\infty_+$, $m=m(V)$ and $k=m/(2\pi)$.
Then $V$ is a critical point of $P_1$ on the mass constraint
$m(v)=m$ in $H^{1/2}_+$. For every $j\in\mathbb{N}_+$, any $H^j_+$
neighborhood of $V$ contains $\widetilde{v}_+,\widetilde{v}_-\in H^\infty_+$ such that
\[
 m(\widetilde{v}_\pm)=m,\qquad S(\widetilde{v}_\pm)=S(V),\qquad
 P_1(\widetilde{v}_-)<P_1(V)<P_1(\widetilde{v}_+).
\]
\end{prop}
\begin{proof}
We have $k=1+1/\lambda$, $DV=-\lambda V^2\in H^\infty_+$ and
$h_V=-kV/(k-1)\in H^\infty_+$ by partial fractions.
In particular, $V+h_V=-\lambda V\in H^\infty_+$.
For each $f\in H^{1/2}_+$, we differentiate $P_1(V+tf)$ at $t=0$
with respect to the real parameter $t$. Since
$\mathrm{d}h_V[f]=\Pi(\overline{V}f+V\overline{f})\in L^2_+$ and $\Pi V=V$, we have
\[
 \operatorname{Re}\langle V,\mathrm{d}h_V[f]\rangle_{L^2}
 =\operatorname{Re}\langle h_V+V^2,f\rangle_{L^2}.
\]
Using~\eqref{StabFirstMomentDefinition} and $V+h_V=-\lambda V$, we obtain
\[
 \tfrac12\mathrm{d}P_1(V)[f]
 =\operatorname{Re}\langle DV+\lambda(V+h_V+V^2),f\rangle_{L^2}
 =-\lambda^2\operatorname{Re}\langle V,f\rangle_{L^2}.
\]
Thus $\mathrm{d}P_1(V)=-\lambda^2\mathrm{d}m(V)$.

We first vary the phase of $V$ while keeping the background fixed.
This gives the profile $1+e^{it}V$, whereas a phase rotation of the
entire wave gives $e^{it}(1+V)$. Both $m$ and $S$ are constant
along the curve $e^{it}V$. Since $h_{e^{it}V}=h_V=-kV/(k-1)$,
formula~\eqref{StabMixedTerm} gives
\[
 P_1(e^{it}V)-P_1(V)=-\frac{2km}{k-1}(1-\cos t)<0,
 \qquad 0<|t|<\pi .
\]

To obtain the opposite inequality, let $N>0$ and set
$f_t=(\cos t+i e^{iNx}\sin t)V\in H^\infty_+$. The antilinear isometry
$f(x)\mapsto\overline{f(-x)}$ fixes $V$, maps $f_t$ to $f_{-t}$
and commutes with $D$ and $\Pi$. The mixed terms in $m(f_t)$
and $S(f_t)$ therefore vanish. Since modulation by $e^{iNx}$ shifts
the Fourier support to the right by $N$, we obtain
\[
 m(f_t)=m,\qquad S(f_t)=S(V)+mN\sin^2t.
\]
To bound the second derivative of $t\mapsto\|f_t+h_{f_t}\|_{L^2}^2$
independently of $N$, we observe that
\[
 |f_t(x)|^2=(1-\sin(2t)\sin(Nx))|V(x)|^2,\qquad
 \partial_t^2 h_{f_t}=4\sin(2t)\Pi\bigl(\sin(Nx)|V|^2\bigr).
\]
Thus, for $j\in\{0,1,2\}$, we have
$\|\partial_t^j f_t\|_{L^2}\leq\sqrt{2m}$ and
$\|\partial_t^j h_{f_t}\|_{L^2}\leq4\|V\|_{L^4}^2$ by the $L^2$
contraction property of $\Pi$. It follows that
\[
 \left|\frac{\mathrm{d}^2}{\mathrm{d}t^2}\|f_t+h_{f_t}\|_{L^2}^2\right|
 \leq4\bigl(\sqrt{2m}+4\|V\|_{L^4}^2\bigr)^2.
\]
Fix $N$ so that $2mN$ exceeds this bound.
Since $P_1(f_t)=S(f_t)-\|f_t+h_{f_t}\|_{L^2}^2$, we obtain
$\frac{\mathrm{d}^2}{\mathrm{d}t^2}P_1(f_t)|_{t=0}>0$.
Moreover, the antilinear isometry above shows that $t\mapsto P_1(f_t)$ is even.

It remains to impose the constraint on $S$. Set $\varrho_t:=S(V)/S(f_t)$ and
$g_t:=\sqrt{\varrho_t}f_t(\varrho_t\,\cdot)\in H^\infty_+$. Then $m(g_t)=m$ and $S(g_t)=S(V)$.
For $\varrho>0$ and $f\in H^{1/2}_+$, we have by~\eqref{StabMixedTerm}
\[
 \Xi(\varrho,f):=P_1(\sqrt{\varrho}f(\varrho\,\cdot))
 =\varrho P_{\mathrm{GL}}(f)-m(f)
   -2\sqrt{\varrho}\operatorname{Re}\langle f,h_f\rangle_{L^2}.
\]
For each $t$, the mean value theorem applied to $\varrho\mapsto\Xi(\varrho,f_t)$ gives
\[
 P_1(g_t)-P_1(f_t)=(\varrho_t-1)\partial_\varrho\Xi(\widetilde{\varrho}_t,f_t),
 \qquad \varrho_t\leq\widetilde{\varrho}_t\leq1 .
\]
Since $0\leq1-\varrho_t\leq mNt^2/S(V)$, we have $\widetilde{\varrho}_t\to1$ as
$t\to0$. Since $N$ is fixed, $f_t\to V$ in every $H^j_+$,
$j\in\mathbb{N}_+$. In particular, $h_{f_t}\to h_V$ in $L^2$ by the
embedding $H^{1/2}\hookrightarrow L^4$. It follows that
\[
 \partial_\varrho\Xi(\widetilde{\varrho}_t,f_t)
 =P_{\mathrm{GL}}(f_t)-\widetilde{\varrho}_t^{-1/2}
     \operatorname{Re}\langle f_t,h_{f_t}\rangle_{L^2}
 \longrightarrow \partial_\varrho\Xi(1,V)=0 .
\]
Indeed, $S(V)=mk/(k-1)^2$ gives
$P_{\mathrm{GL}}(V)=(1-k)S(V)=\operatorname{Re}\langle V,h_V\rangle_{L^2}$.
Thus $P_1(g_t)-P_1(f_t)=o(t^2)$. Since $t\mapsto P_1(f_t)$ is even
and its second derivative at zero is positive, Taylor's formula gives
$P_1(g_t)>P_1(V)$ for all sufficiently small $t\ne0$.
The strong continuity of dilations gives $g_t\to V$ in every $H^j_+$.
Taking $\widetilde{v}_+=g_t$ and $\widetilde{v}_-=e^{it}V$ proves the proposition.
\end{proof}

The saddle point property alone does not imply orbital instability.
By Proposition~\ref{NCChiralSpectrum}, $\mathsf{Q}_{\lambda}^{(1)}-1$ spans
the eigenspace of $\mathbf{L}_{\mathsf{Q}_{\lambda}^{(1)}}^{(1)}$ associated with
the embedded eigenvalue $\lambda>0$. To apply Lemma~\ref{StabPoissonDecay},
we remove this eigenvalue by varying the residue and the pole at fixed affine
mass. The following criterion ensures that no other eigenvalues arise.

\begin{lem}\label{StabOnePoleEmpty}
Let $b\geq0$, $A>0$ and $\beta>0$. We set
\begin{equation}\label{StabPoleParameters}
 u_{b,A,\beta}:=b-\frac{iA}{\cdot+i\beta}\in b+H^\infty_+,\qquad
 \mathfrak{m}:=\frac{A^2}{2\beta}
     =\frac{\|u_{b,A,\beta}-b\|_{L^2}^2}{2\pi},\qquad \Delta:=bA-\mathfrak{m}.
\end{equation}
Thus $\mathfrak{m}$ is the parameter $k$ of Subsection~\ref{StabAVariational}
with $v=u_{b,A,\beta}-b$. If $\Delta>-1$, then
$\sigma_{\mathrm{pp}}(\mathbf{L}_{u_{b,A,\beta}}^{(1)})=\varnothing$.
\end{lem}

\begin{proof}
\noindent\textbf{Step 1. Fourier representation.}
We use the unitary mapping
$\varphi\mapsto (2\pi)^{-1/2}\widehat{\varphi}|_{(0,+\infty)}$
from $L^2_+$ onto $L^2(0,+\infty)$. We denote by $\mathbf{M}_\xi$
multiplication by $\xi$ on its maximal domain in the latter space.
In view of~\eqref{eqHardyRiccatiFourier},
$\mathbf{T}_{u_{b,A,\beta}}$ is unitarily equivalent to
$b\,\mathrm{id}-A\mathbf{C}_\beta$. For $f\in L^2(0,+\infty)$, we have
\[
 (\mathbf{C}_\beta f)(\xi):=\int_0^\xi
            e^{-\beta(\xi-r)}f(r)\,\mathrm{d}r,\qquad
 (\mathbf{C}_\beta^* f)(\xi)=\int_\xi^{+\infty}
            e^{-\beta(r-\xi)}f(r)\,\mathrm{d}r.
\]
Extending $f$ by zero to $\mathbb{R}$ and applying Young's convolution
inequality with kernel $e^{-\beta s}\mathbf{1}_{(0,+\infty)}(s)$, we obtain
$\|\mathbf{C}_\beta\|\leq1/\beta$. In particular,
$\mathbf{C}_\beta f,\mathbf{C}_\beta^*f\in L^2(0,+\infty)$.
Let $\mathbf{K}_\beta$, $\mathbf{P}_\beta^{\,0}$ and
$\mathbf{J}_\beta$ denote the integral operators with respective kernels
\[
 K_\beta(\xi,r):=e^{-\beta|\xi-r|},\qquad
 P_\beta^{\,0}(\xi,r):=e^{-\beta(\xi+r)},\qquad
 J_\beta(\xi,r):=K_\beta(\xi,r)-P_\beta^{\,0}(\xi,r).
\]
For each $r>0$, the three kernels belong to $L^1(0,+\infty)\cap L^2(0,+\infty)$ as functions of $\xi$.
The kernels give $\mathbf{C}_\beta+\mathbf{C}_\beta^*=\mathbf{K}_\beta$.
Integrating $e^{-\beta(\xi-s)}e^{-\beta(r-s)}$ over
$0<s<\min(\xi,r)$ gives
$2\beta\mathbf{C}_\beta\mathbf{C}_\beta^*=\mathbf{J}_\beta$.
Consequently, under the above unitary mapping, we have
\begin{equation}\label{StabFourierOnePole}
 \begin{split}
 \mathbf{L}_{u_{b,A,\beta}}^{(1)}+b^2
 &\simeq \mathbf{M}_\xi+\Delta\mathbf{K}_\beta
                             +\mathfrak{m}\mathbf{P}_\beta^{\,0}\\
 &=\mathbf{M}_\xi+\Delta\mathbf{J}_\beta
                             +bA\mathbf{P}_\beta^{\,0}.
 \end{split}
\end{equation}

\noindent\textbf{Step 2. A quadratic form estimate.}
We claim that
\begin{equation}\label{StabPoleForm}
 0\leq\langle\mathbf{J}_\beta f,f\rangle
      \leq\int_0^{+\infty}\xi|f(\xi)|^2\,\mathrm{d}\xi,
 \qquad \forall f\in\mathrm{Dom}(\mathbf{M}_\xi).
\end{equation}
Here the scalar product is taken in $L^2(0,+\infty)$.
By Step~1, $\mathbf{J}_\beta=2\beta\mathbf{C}_\beta\mathbf{C}_\beta^*$,
which gives the lower bound. For the upper bound, the Cauchy--Schwarz
inequality gives
\[
 2\beta|(\mathbf{C}_\beta^*f)(\xi)|^2
 \leq 2\beta\int_\xi^{+\infty}e^{-2\beta(r-\xi)}\,\mathrm{d}r
             \int_\xi^{+\infty}|f(r)|^2\,\mathrm{d}r
 =\int_\xi^{+\infty}|f(r)|^2\,\mathrm{d}r .
\]
Integrating in $\xi$ and applying Tonelli's theorem, we obtain
\[
 \langle\mathbf{J}_\beta f,f\rangle
 =2\beta\|\mathbf{C}_\beta^*f\|_{L^2(0,+\infty)}^2
 \leq\int_0^{+\infty}\int_\xi^{+\infty}|f(r)|^2\,\mathrm{d}r\,\mathrm{d}\xi
 =\int_0^{+\infty}r|f(r)|^2\,\mathrm{d}r .
\]
Hence, for all $\Delta>-1$, we have
\begin{equation}\label{StabShiftedPositive}
 \big\langle(\mathbf{M}_\xi+\Delta\mathbf{J}_\beta)f,f\big\rangle
 \geq\min(1,1+\Delta)
       \int_0^{+\infty}\xi|f(\xi)|^2\,\mathrm{d}\xi.
\end{equation}
As $\mathbf{P}_\beta^{\,0}$ is positive and $bA\geq0$,
\eqref{StabFourierOnePole} excludes all eigenvalues $\mu_*\leq-b^2$.

\smallskip
\noindent\textbf{Step 3. The left shift at a possible embedded
eigenvalue.}
Assume that $\mu_*>-b^2$ is an eigenvalue and let
$f\in\mathrm{Dom}(\mathbf{M}_\xi)\setminus\{0\}$ denote the Fourier
representative of an eigenvector. We set $\xi_*:=\mu_*+b^2>0$.
By~\eqref{StabFourierOnePole}, we have
\begin{equation}\label{StabPoleODE}
 \mathcal{J}:=\Delta\mathbf{K}_\beta f+\mathfrak{m}\mathbf{P}_\beta^{\,0}f
 \in L^2(0,+\infty),\qquad
 (\mathbf{M}_\xi-\xi_*)f=-\mathcal{J}.
\end{equation}
The mapping $\xi\mapsto K_\beta(\xi,\cdot)$ is continuous in
$L^2(0,+\infty)$ by continuity of translations in $L^2(\mathbb{R})$.
It follows that $\mathcal{J}$ is continuous. We must have $\mathcal{J}(\xi_*)=0$, since
otherwise \eqref{StabPoleODE} would contradict the local square
integrability of $f$ near $\xi_*$.

The Fourier representative of the left shift $\mathbf{S}(\xi_*)^*$
applied to the eigenvector is $f_+(s):=f(\xi_*+s)$ for $s>0$.
We have $f_+\in\mathrm{Dom}(\mathbf{M}_\xi)$. Subtracting
$e^{-\beta s}\mathcal{J}(\xi_*)$ from $\mathcal{J}(\xi_*+s)$ cancels the rank-one term and the
integral over $0<r<\xi_*$. Making the substitution $r=\xi_*+y$ in the
remaining integral, we obtain
\[
 \mathcal{J}(\xi_*+s)=\Delta\int_0^{+\infty}
       \bigl(e^{-\beta|s-y|}-e^{-\beta(s+y)}\bigr)
                       f_+(y)\,\mathrm{d}y
       =\Delta(\mathbf{J}_\beta f_+)(s),\qquad
 \mathcal{J}(\xi_*+\cdot)\in L^2(0,+\infty).
\]
Thus $(\mathbf{M}_\xi+\Delta\mathbf{J}_\beta)f_+=0$ in $L^2(0,+\infty)$.
It follows from~\eqref{StabShiftedPositive} that $f_+=0$.

It remains to treat the interval $(0,\xi_*)$. We put $f_-:=f(\xi_*-\cdot)\in L^2(0,\xi_*)$.
Subtracting $e^{\beta s}\mathcal{J}(\xi_*)$ from $\mathcal{J}(\xi_*-s)$ now cancels the integral
over $r<\xi_*-s$ and the rank-one term. Using $f=0$ on $(\xi_*,+\infty)$,
we obtain the following identity for almost every $s\in(0,\xi_*)$
\[
 s f_-(s)=\mathcal{J}(\xi_*-s)
  =-2\Delta\int_0^s\sinh\bigl(\beta(s-y)\bigr)f_-(y)\,\mathrm{d}y,\qquad \mathcal{J}(\xi_*-\cdot)\in L^2(0,\xi_*).
\]
Set $Y_-(s):=\int_0^s|f_-(y)|\,\mathrm{d}y$ for $0\leq s\leq\xi_*$.
Since $f_-\in L^1(0,\xi_*)$, the function $Y_-$ is absolutely continuous
and $Y_-(0)=0$. Using $\sinh(\beta(s-y))\leq\beta s\cosh(\beta\xi_*)$
for $0\leq y\leq s\leq\xi_*$, we obtain
\[
 Y_-'(s)=|f_-(s)|\leq 2|\Delta|\beta\cosh(\beta\xi_*)Y_-(s)
 \qquad\text{for a.e. }s\in(0,\xi_*).
\]
Gr\"onwall's inequality gives $Y_-=0$, hence $f_-=0$ a.e. on
$(0,\xi_*)$, contradicting $f\ne0$.
\end{proof}

For the solitary wave profile $\mathsf{Q}_{\lambda}^{(1)}$ with $\lambda>0$,
the parameters in~\eqref{StabPoleParameters} satisfy $b=1$, $A=1/\lambda$
and $\Delta=-1$. Thus the strict inequality in
Lemma~\ref{StabOnePoleEmpty} is optimal. To prove
Theorem~\ref{ShortPositiveBranchInstability}, we vary $\Delta$ at fixed $\mathfrak{m}$.

\setlength{\abovedisplayskip}{7.0pt plus 2pt minus 3pt}
\setlength{\belowdisplayskip}{7.0pt plus 2pt minus 3pt}
\begin{proof}[\normalfont\bfseries Proof of Theorem~\ref{ShortPositiveBranchInstability}]
\noindent\textbf{Step 1. Construction of the initial datum.}
We set $\mathcal{A}_0:=1/\lambda$ and $\mathfrak{m}_0:=1+\mathcal{A}_0$. For any $\vartheta\in[0,1)$,
we define
\begin{equation}\label{StabMassPreservingCurve}
 \mathcal{A}_\vartheta:=\mathcal{A}_0+\vartheta,\qquad \beta_\vartheta:=\frac{\mathcal{A}_\vartheta^2}{2\mathfrak{m}_0},\qquad
 v_{0,\vartheta}:=-\frac{i\mathcal{A}_\vartheta}{\cdot+i\beta_\vartheta}\in H^\infty_+,\qquad
 u_{0,\vartheta}:=1+v_{0,\vartheta}\in 1+H^\infty_+ .
\end{equation}
Then $\beta_0=1/(2\lambda(1+\lambda))$ and
$u_{0,0}=\mathsf{Q}_{\lambda}^{(1)}$. For $0<\vartheta<1$,
\eqref{StabPoleParameters} gives $\mathfrak{m}=\mathfrak{m}_0$ and we have
\[
 \|u_{0,\vartheta}-1\|_{L^2}^2=\frac{\pi \mathcal{A}_\vartheta^2}{\beta_\vartheta}=2\pi\mathfrak{m}_0,
 \qquad
 \int_{\mathbb{R}}(|u_{0,\vartheta}|^2-1)\,\mathrm{d}x
 =2\pi(\mathfrak{m}_0-\mathcal{A}_\vartheta)=2\pi(1-\vartheta).
\]
Indeed, $|u_{0,\vartheta}(x)|^2-1=2\beta_\vartheta(\mathfrak{m}_0-\mathcal{A}_\vartheta)/(x^2+\beta_\vartheta^2)$,
so $|u_{0,\vartheta}|^2-1\in L^1\cap H^\infty$.
Thus the affine mass in~\eqref{StabEqualInitialMass} stays fixed, while the
total density excess decreases from $2\pi$ to $2\pi(1-\vartheta)$.
Along this curve $P_1$ decreases to second order at the saddle point
of Proposition~\ref{StabConstrainedSaddle}, now with $S$ allowed to vary.
Indeed,
$h_{v_{0,\vartheta}}=-(\mathfrak{m}_0/\mathcal{A}_\vartheta)v_{0,\vartheta}\in H^\infty_+$ and
$S(v_{0,\vartheta})=2\pi\mathfrak{m}_0^2/\mathcal{A}_\vartheta^2$. Substituting these expressions, we obtain
\[
 \frac{P_1(v_{0,\vartheta})}{2\pi\mathfrak{m}_0}
 =\frac{\mathfrak{m}_0}{\mathcal{A}_\vartheta^2}-\left(1-\frac{\mathfrak{m}_0}{\mathcal{A}_\vartheta}\right)^2
 =\lambda-\frac{\mathfrak{m}_0\vartheta^2}{\mathcal{A}_0 \mathcal{A}_\vartheta^2}.
\]
The key point for the evolution is that
$\mathcal{A}_\vartheta-\mathfrak{m}_0=-1+\vartheta>-1$. Hence Lemma~\ref{StabOnePoleEmpty} gives
\begin{equation}\label{StabNoEigenvaluePerturbed}
 \sigma_{\mathrm{pp}}(\mathbf{L}_{u_{0,\vartheta}}^{(1)})=\varnothing,
 \qquad \forall \vartheta\in(0,1).
\end{equation}
By~\eqref{eqHardyRiccatiFourier}, we have $\widehat{v}_{0,\vartheta}\in L^1\cap L^2$
and $\widehat{v}_{0,\vartheta}(\xi)=-2\pi \mathcal{A}_\vartheta e^{-\beta_\vartheta\xi}$ for $\xi>0$.
Since $\mathcal{A}_\vartheta\leq\mathfrak{m}_0$ and $\partial_\vartheta\beta_\vartheta=\mathcal{A}_\vartheta/\mathfrak{m}_0$, we have
\[
 |\partial_\vartheta\widehat{v}_{0,\vartheta}(\xi)|
 \leq2\pi(1+\mathfrak{m}_0\xi)e^{-\beta_0\xi},\qquad
 \forall \xi>0,\quad 0\leq \vartheta<1.
\]
Integrating from $0$ to $\vartheta$ and using~\eqref{SoboHsintro}, we obtain
\[
 \|u_{0,\vartheta}-\mathsf{Q}_{\lambda}^{(1)}\|_{H^m}
 \leq\vartheta\left(2\pi\int_0^{+\infty}
       (1+\xi^2)^m(1+\mathfrak{m}_0\xi)^2e^{-2\beta_0\xi}\,\mathrm{d}\xi\right)^{1/2}.
\]
Moreover, $\|u_{0,\vartheta}\|_{L^\infty}\leq1+\mathfrak{m}_0/\beta_0$,
uniformly for $0\leq \vartheta<1$. By the Sobolev embedding and the inequality
$\bigl||z_1|^2-|z_2|^2\bigr|
 \leq(|z_1|+|z_2|)|z_1-z_2|$ for $z_1,z_2\in\mathbb{C}$,
the left-hand side of~\eqref{StabSmallInitialPerturbation}
is bounded by $C_{m,\lambda}\vartheta$, where $C_{m,\lambda}$ depends
only on $m$ and $\lambda$. Fix $\vartheta\in(0,1)$ such that
$C_{m,\lambda}\vartheta<\min(1,\delta)$ and take $u_0=u_{0,\vartheta}$.

\smallskip
\noindent\textbf{Step 2. The case of a finite maximal time.}
Let $v(t):=u(t)-1\in H^2_+$, as in~\eqref{StabAffineRegularity}. The definition of $\mathbf{L}_{u(t)}^{(1)}$
and~\eqref{StabMoments} imply
\begin{equation}\label{StabDerivativeEstimate}
 \|Dv(t)\|_{L^2}\leq
   \|\mathbf{L}_{u_0}^{(1)}v_{0,\vartheta}\|_{L^2}
       +\|u(t)\|_{L^\infty}^2\|v_{0,\vartheta}\|_{L^2}.
\end{equation}
If $T^+<+\infty$ and $\|u(t_n)\|_{L^\infty}$ were bounded along
a sequence $t_n\uparrow T^+$, then~\eqref{StabDerivativeEstimate}
and mass conservation would give a uniform bound on $\|v(t_n)\|_{H^1}$.
By Lemma~\ref{StabAffineDynamics}, $u$ would extend beyond $T^+$,
contradicting maximality. Hence $\|u(t)\|_{L^\infty}\to+\infty$
as $t\uparrow T^+$, which gives~\eqref{StabPositiveEscape}
since the $L^\infty$ norm is constant on the orbit.

\smallskip
\noindent\textbf{Step 3. The case $T^+=+\infty$.}
Fix $y>0$. By~\eqref{StabNoEigenvaluePerturbed} and
Lemma~\ref{StabPoissonDecay}, we have
\begin{equation}\label{StabPositivePoissonLimit}
 \lim_{t\to+\infty}\sup_{x\in\mathbb{R}}
                  |\underline{u}(t,x+iy)-1|=0.
\end{equation}
Since $\mathbf{P}_{x+iy}(1)=1$, we apply~\eqref{PIFourierFormula}
to $v_{0,0}=\mathsf{Q}_{\lambda}^{(1)}-1\in H^\infty_+$ in~\eqref{StabMassPreservingCurve}
and obtain
\begin{equation}\label{StabCircleIdentity}
 R_y:=\frac{1}{2\lambda(\beta_0+y)},\qquad
 \underline{\mathsf{Q}_{\lambda}^{(1)}}(\cdot+iy)
 =1-R_y+R_y\frac{\cdot-i(\beta_0+y)}{\cdot+i(\beta_0+y)}
 \in 1+H^\infty_+.
\end{equation}
The map $x\mapsto(x-i(\beta_0+y))/(x+i(\beta_0+y))$ parametrizes
the unit circle with the point $1$ deleted. Consequently, for every
$\alpha\in\mathbb{T}$ and $\gamma\in\mathbb{R}$, we obtain
\begin{align*}
 \sup_{x\in\mathbb{R}}\bigl|
     e^{i\alpha}\underline{\mathsf{Q}_{\lambda}^{(1)}}(x-\gamma+iy)-1
                           \bigr|
 &= |e^{i\alpha}(1-R_y)-1|+R_y\\
 &\geq\bigl||1-R_y|-1\bigr|+R_y .
\end{align*}
The Poisson kernel is nonnegative and has integral one. Applying its
$L^\infty$ contraction property to the difference of $u(t)$ and any
element of the orbit, we obtain
\[
 \inf_{g\in\mathcal{O}(\mathsf{Q}_{\lambda}^{(1)})}
      \|u(t)-g\|_{L^\infty}
 \geq\bigl||1-R_y|-1\bigr|+R_y
       -\sup_{x\in\mathbb{R}}|\underline{u}(t,x+iy)-1|.
\]
We first let $t\to+\infty$ in view of~\eqref{StabPositivePoissonLimit}.
We then let $y\to0^+$ and use
$R_y\to1+\lambda$. The lower bound tends to
$|\lambda-1|+1+\lambda=2\max(1,\lambda)$, which
proves~\eqref{StabPositiveEscape}.

In either case,~\eqref{StabPositiveEscape} implies
$\mathsf{d}_{\mathcal{M}^1}(u(T),\mathcal{O}(\mathsf{Q}_\lambda^{(1)}))>1$
for some $T\in(0,T^+)$, since $\mathsf{d}_{\mathcal{M}^1}$ dominates the $L^\infty$ distance.

Finally, $u_{0,\vartheta}(x)=\overline{u_{0,\vartheta}(-x)}$ by
\eqref{StabMassPreservingCurve}. The antilinear isometry
$f(x)\mapsto\overline{f(-x)}$ commutes with $D$ and $\Pi$ and
leaves $\mathcal{O}(\mathsf{Q}_{\lambda}^{(1)})$ invariant.
Consequently $\overline{u(-t,-x)}$ is a solution of~\eqref{eqCMdNLS}
with the same initial datum. By uniqueness and maximality, we obtain
$T^-=-T^+$ and $u(t,x)=\overline{u(-t,-x)}$.
The distance in~\eqref{StabPositiveEscape} is therefore even in $t$.
\end{proof}

\begin{rem}\label{StabFullMetricRemark}
For $\lambda>0$, the orbit of $\mathsf{Q}_\lambda^{(1)}$ is unstable
in both metrics $\mathsf{d}_{\mathcal{M}^1}$ and $\mathsf{d}_{\mathcal{M}^2}$,
even for perturbed data in $\mathcal{M}^2_+$.
Indeed, $u_{0,\vartheta}-\mathsf{Q}_\lambda^{(1)}\to0$ in $H^2$ by
\eqref{StabMassPreservingCurve}, so~\eqref{StabDirectDistance} gives
convergence in both metrics. Each dominates the $L^\infty$ distance
in~\eqref{StabPositiveEscape}. The same chiral solutions also violate
the corresponding stability estimates in the full spaces
$\mathcal{M}^1$ and $\mathcal{M}^2$ among
$\mathcal{C}(I;\mathcal{Z}^2)$ solutions. This requires no well-posedness
result for arbitrary non-chiral data. Theorem~\ref{ShortPositiveBranchInstability}
asserts that the solution leaves a fixed neighborhood of the orbit
during its lifespan. Global existence for these particular perturbations is left open.
\end{rem}

\begingroup
\setlength{\abovedisplayskip}{5pt plus 1pt minus 1pt}
\setlength{\belowdisplayskip}{5pt plus 1pt minus 1pt}
\noindent\textbf{Stability and instability at fixed carrier frequency.}
We return to the waves of nonconstant modulus in Theorem~\ref{TWDensityMain}
for both signs of the nonlinearity. Combining Theorems~\ref{ShortStableBranches}
and~\ref{ShortPositiveBranchInstability} with the Galilean transformation, we show
that for fixed $\sigma$ and $\xi$, orbital stability is determined by $\lambda=c/2-\xi$.

Let $I$ be an open interval containing zero and suppose that
$\widetilde{U}:=e^{-i\xi x}U\in\mathcal{C}(I;\mathcal{M}^2_+)$.
For $\xi\ne0$, Definition~\ref{defWeak} does not apply to $U$.
Indeed, for each $t\in I$, we have $\partial_x\widetilde{U}(t)\in L^2$ and
$|\widetilde{U}(t,x)|\to1$ as $|x|\to+\infty$, so that
$\partial_xU(t)=e^{i\xi x}(\partial_x\widetilde{U}(t)+i\xi \widetilde{U}(t))\notin L^2$.
Multiplication by $e^{i\xi x}$ preserves $L^\infty$ distances and pointwise moduli.
Thus~\eqref{prelimMetric} gives $U\in\mathcal{C}(I;L^\infty)$ and
$\rho:=|U|^2-1=|\widetilde{U}|^2-1\in\mathcal{C}(I;L^2)$.
Since $\partial_x\rho=2\operatorname{Re}(\overline{\widetilde{U}}\partial_x\widetilde{U})
\in\mathcal{C}(I;H^1)$ by~\eqref{eqZhidkovMultiplier}, we have
$\rho\in\mathcal{C}(I;H^2)$. Thus
$\Pi D(|U|^2)=D\Pi\rho\in\mathcal{C}(I;H^1_+)$ and
$U D\Pi\rho\in\mathcal{C}(I;L^2)$.
As in~\eqref{TWWeakForm}, we say that $U$ solves~\eqref{eqCMdNLS}
in $\mathscr{D}'(I\times\mathbb{R};\mathbb{C})$
if, for every $\varphi\in\mathcal{C}_c^\infty(I\times\mathbb{R};\mathbb{C})$, we have
\[
 \int_I\int_{\mathbb{R}} U
 \left(-i\overline{\partial_t\varphi}+\overline{\partial_x^2\varphi}
       +2\sigma D\Pi(|U|^2-1)\overline{\varphi}\right)
 \,\mathrm{d}x\,\mathrm{d}t=0.
\]

\begin{cor}\label{StabCarrier}
Fix $\xi\in\mathbb{R}$ and let $\Psi=e^{i\xi x}\mathsf{Q}_\lambda^{(\sigma)}
\in e^{i\xi x}\mathcal{M}^2_+$
be the profile in Theorem~\ref{TWDensityMain}\textup{(ii)} with $\alpha=\gamma=0$.
On $e^{i\xi x}\mathcal{M}^j_+$, $j=1,2$, we consider the metric
\[
 \mathsf{d}_{\mathcal{M}^j}
       (e^{-i\xi x}f,e^{-i\xi x}g),\qquad
 f,g\in e^{i\xi x}\mathcal{M}^j_+ .
\]
For $U_0\in e^{i\xi x}\mathcal{M}^2_+$, let $U$ solve~\eqref{eqCMdNLS}
in $\mathscr{D}'(I\times\mathbb{R};\mathbb{C})$ with $U(0)=U_0$ and
$e^{-i\xi x}U\in\mathcal{C}(I;\mathcal{M}^2_+)$, where $I$ is the
maximal open interval of existence containing zero.
Then the orbit of $\Psi$ under translations and phase rotations
is stable in both metrics
if $\sigma=-1$ or if $\sigma=1$ and $\lambda<-1$. It is unstable
in both metrics if $\sigma=1$ and $\lambda>0$. In the latter case,
we can choose the perturbation so that $\|U_0-e^{i\xi x}\|_{L^2}^2=\|\Psi-e^{i\xi x}\|_{L^2}^2$.
\end{cor}
\begin{proof}
We set $u:=\mathsf{G}_{-\xi}U$, so $u(t,x)=e^{i\xi^2t}\widetilde{U}(t,x+2\xi t)$.
By~\eqref{eqHolder} and strong continuity of translations in $H^1$ and
$L^2$ for the derivative and the density deviation, respectively,
$u\in\mathcal{C}(I;\mathcal{M}^2_+)$ with $u(0)=e^{-i\xi x}U_0$.
The map $\psi\mapsto\varphi=\mathsf{G}_\xi\psi$ is a bijection of
$\mathcal{C}_c^\infty(I\times\mathbb{R};\mathbb{C})$ onto itself, and we have
\[
 \begin{aligned}
 (i\partial_t+\partial_x^2)\varphi
 &=\mathsf{G}_\xi\bigl((i\partial_t+\partial_x^2)\psi\bigr)
 \in\mathcal{C}_c^\infty(I\times\mathbb{R};\mathbb{C}),\\
 |U(t,\cdot)|^2&=|u(t,\cdot-2\xi t)|^2\in 1+H^2.
 \end{aligned}
\]
In the integral identity for $U$, we set $y=x-2\xi t$ and
integrate by parts once in $y$. Since $D\Pi$ commutes with
translations, we obtain~\eqref{eqWeak} for $u$ in view
of~\eqref{HilbertTrIntro}. Conversely, every such solution $u$
gives $U=\mathsf{G}_\xi u$. Thus the two maximal intervals of
existence coincide.
At time $t$ we have
\[
 e^{-i\xi\,\cdot}(\mathsf{G}_\xi u)(t,\cdot)
 =e^{-i\xi^2t}u(t,\cdot-2\xi t)\in\mathcal{M}^2_+,
 \qquad e^{-i\xi\,\cdot}\Psi(\cdot-\gamma)
 =e^{-i\xi\gamma}\mathsf{Q}_\lambda^{(\sigma)}(\cdot-\gamma)
 \in\mathcal{M}^2_+ .
\]
As $\mathsf{d}_{\mathcal{M}^j}$ is invariant under simultaneous
phase rotations and translations, the distance of $\mathsf{G}_\xi u$
to the orbit of $\Psi$ in the stated metric is exactly the distance of
$u$ to $\mathcal{O}(\mathsf{Q}_\lambda^{(\sigma)})$ in
$\mathsf{d}_{\mathcal{M}^j}$. The stability and instability assertions
now follow from Theorems~\ref{ShortStableBranches} and~\ref{ShortPositiveBranchInstability}.
In the latter case, choosing $u(0)$ as in
Theorem~\ref{ShortPositiveBranchInstability}, we obtain
by~\eqref{StabEqualInitialMass}
\[
 \|U_0-e^{i\xi x}\|_{L^2}=\|u(0)-1\|_{L^2}
 =\|\mathsf{Q}_\lambda^{(1)}-1\|_{L^2}
 =\|\Psi-e^{i\xi x}\|_{L^2} .\qedhere
\]
\end{proof}

Taking $\xi=-2\lambda$ gives the stability or instability of the
pure traveling waves of the second type in Corollary~\ref{TWSecondtype}.
The density condition in Theorem~\ref{TWDensityMain} suffices for
classification. For stability and instability we keep the carrier
frequency fixed and take initial data in $e^{i\xi x}\mathcal{M}^2_+$,
with Fourier support in $[\xi,+\infty)$.

\subsection{Orbital Instability of the Bright Solitary Waves}
\label{StabBrightSubsection}

We now turn to the zero boundary condition. In view of
Theorem~\ref{ZBMain}, we can choose the scale $\beta>0$ and
the velocity $c=2\lambda\in\mathbb{R}$ independently. To see what
Lemma~\ref{StabPoissonDecay} gives for the family~\eqref{StabBrightFamily},
first fix $\beta$ and take $\lambda=0$. For $f\in L^2_+$, the Cauchy
integral representation~\eqref{PIPoissonDefinition} gives
\[
 \big\langle f,\mathsf{Q}_{\beta}^{\mathrm{br}}(\cdot-\gamma)
                      \big\rangle_{L^2}
 =2\pi i\sqrt{2\beta}\,\mathbf{P}_{\gamma+i\beta}(f).
\]
For a global solution $q$ as in Lemma~\ref{StabPoissonDecay} with $a_0=0$,
this scalar product with $f=q(t)$ tends to zero as $|t|\to+\infty$,
uniformly in $\gamma$ for fixed $\beta>0$. To estimate the distance to
$\mathcal{S}^{\mathrm{br}}$, we need uniformity in $\beta$ and $\lambda$
as well.

Below mass $2\pi$, this uniformity and the resulting distance
formula~\eqref{StabBrightAllLimit} also follow from scattering in
$L^2_+$~\cite[Theorems~1 and~2]{SunThreshold}, as we explain after the proposition.
For global $H^2_+$ solutions satisfying~\eqref{StabBrightHypotheses}, we derive~\eqref{StabUniformTestFunctions}
directly from the explicit flow formula and the conserved spectral
measure~\eqref{StabSpectralInvariance}, with no upper bound on the mass.
The asymptotic orthogonality is uniform over all translations, modulations
and $L^2$-preserving dilations of any fixed $f\in L^2$.

\begin{prop}[Asymptotic orthogonality and distance to the bright solitary waves]
\label{propStabBrightSeparation}
Let $q\in\mathcal{C}(\mathbb{R};H^2_+)$ be a solution
of~\eqref{eqCMdNLS} with $\sigma=1$ and $q(0)=q_0$. Assume that
\begin{equation}\label{StabBrightHypotheses}
 \sup_{t\in\mathbb{R}}\|q(t)\|_{H^1}<+\infty,\qquad
 q_0\perp\mathscr{H}_{\mathrm{pp}}(\mathbf{L}_{q_0}^{(1)}).
\end{equation}
Then we have
\begin{align}
 \lim_{|t|\to+\infty}\|q(t)\|_{L^\infty}&=0,
 \label{StabBrightUniformDecay}\\
 \lim_{|t|\to+\infty}\operatorname{dist}_{L^2}
                   (q(t),\mathcal{S}^{\mathrm{br}})^2
 &=\|q_0\|_{L^2}^2+2\pi .
 \label{StabBrightAllLimit}
\end{align}
More generally, for every fixed $f\in L^2(\mathbb{R};\mathbb{C})$, we have
\begin{equation}\label{StabUniformTestFunctions}
 \lim_{|t|\to+\infty}
 \sup_{\substack{\beta>0\\\gamma,\lambda\in\mathbb{R}}}
 \left|\left\langle q(t),
  \frac{e^{i\lambda x}}{\sqrt{\beta}}\,
             f\left(\frac{x-\gamma}{\beta}\right)
 \right\rangle_{L^2}\right|=0 .
\end{equation}
For every $q_0\in H^1_+$ with $\|q_0\|_{L^2}^2<2\pi$,
all three conclusions also hold for the global solution $q$ with $q(0)=q_0$ constructed
in~\cite[Theorem~1.1]{GL}.
\end{prop}

\begin{proof}
\noindent\textbf{Step 1. Decay on the real line.}
By Lemma~\ref{StabPoissonDecay} with $a_0=0$, we have
\begin{equation}\label{StabBrightDecay}
 \lim_{|t|\to+\infty}\sup_{x\in\mathbb{R}}
               |\mathbf{P}_{x+iy}(q(t))|=0,\qquad \forall y>0.
\end{equation}
For every $f\in H^1$ the Cauchy--Schwarz inequality gives
$|f(x)-f(s)|\leq\|\partial_x f\|_{L^2}|x-s|^{1/2}$. Integrating
against the Poisson kernel yields
\[
 C_{\mathrm{P}}:=\frac{1}{\pi}
           \int_{\mathbb{R}}\frac{|s|^{1/2}}{1+s^2}\,\mathrm{d}s<+\infty,\qquad
 \sup_{x\in\mathbb{R}}|f(x)-\mathbf{P}_{x+iy}(f)|
 \leq C_{\mathrm{P}}\sqrt{y}\,\|\partial_x f\|_{L^2}.
\]
Taking $f=q(t)$, letting $|t|\to+\infty$ and then $y\to0^+$,
we obtain~\eqref{StabBrightUniformDecay} by
\eqref{StabBrightHypotheses} and~\eqref{StabBrightDecay}.

\smallskip
\noindent\textbf{Step 2. Mass on short frequency intervals.}
We set $M:=\|q_0\|_{L^2}^2$ and
$\mu:=\mu^{\mathbf{L}_{q_0}^{(1)}}_{q_0}$.
By Proposition~\ref{lemWeakDuhamel} with $n=2$, we have
$q\in\mathcal{C}^1(\mathbb{R};L^2_+)$. Thus Lemma~\ref{StabAffineDynamics}
with $a_0=0$ gives $\|q(t)\|_{L^2}^2=M$ and
$\mu^{\mathbf{L}_{q(t)}^{(1)}}_{q(t)}=\mu$ for every $t\in\mathbb{R}$.
The second condition in~\eqref{StabBrightHypotheses} means that
$\mu$ has no atoms. We claim that
\begin{equation}\label{StabShortFrequencyIntervals}
 \lim_{h\to0^+}\limsup_{|t|\to+\infty}\sup_{\Lambda\in\mathbb{R}}
       \frac{1}{2\pi}\int_{\Lambda-h}^{\Lambda+h}
                         |\widehat{q(t)}(\xi)|^2\,\mathrm{d}\xi=0 .
\end{equation}
Indeed, for $\mathsf{z}=\Lambda+ih$ the resolvent identity on $L^2_+$ gives
\[
 \big\|(D-\mathsf{z})^{-1}-(\mathbf{L}_{q(t)}^{(1)}-\mathsf{z})^{-1}\big\|
 \leq h^{-2}
       \|\mathbf{T}_{q(t)}\mathbf{T}_{\overline{q(t)}}\|
 \leq h^{-2}\|q(t)\|_{L^\infty}^2.
\]
Both operator norms are taken on $L^2_+$. Since
$\mathbf{1}_{[\Lambda-h,\Lambda+h]}(\xi)
 \leq 2h\operatorname{Im}\bigl[(\xi-\mathsf{z})^{-1}\bigr]$, we have
\begin{align}
 \frac{1}{2\pi}\int_{\Lambda-h}^{\Lambda+h}
                  |\widehat{q(t)}(\xi)|^2\,\mathrm{d}\xi
 &\leq 2h\operatorname{Im}
           \langle(D-\mathsf{z})^{-1}q(t),q(t)\rangle_{L^2_+}\notag\\
 &\leq2\int_{\mathbb{R}}\frac{h^2}{(\xi-\Lambda)^2+h^2}
                   \,\mathrm{d}\mu(\xi)
       +\frac{2M}{h}\|q(t)\|_{L^\infty}^2 .
 \label{StabShortFrequencyEstimate}
\end{align}
The last term tends to zero as $|t|\to+\infty$ for fixed $h>0$.
The integral tends to zero uniformly in $\Lambda$ as $h\to0^+$.
Otherwise, it would stay bounded away from zero along some sequences
$h_n\to0^+$ and $\Lambda_n\in\mathbb{R}$. Passing to a subsequence,
we may assume that either $|\Lambda_n|\to+\infty$ or
$\Lambda_n\to\Lambda_*\in\mathbb{R}$. The integrand tends to zero
everywhere in the first case and outside $\{\Lambda_*\}$ in the second.
Since $\mu$ is finite and atomless and the integrand is bounded by one,
dominated convergence gives a contradiction. This proves~\eqref{StabShortFrequencyIntervals}.

\smallskip
\noindent\textbf{Step 3. Uniformity with respect to the parameters.}
For $f\in L^2$, we set $\widetilde{f}(x)=\beta^{-1/2}e^{i\lambda x}f((x-\gamma)/\beta)$,
so that $\|\widetilde{f}\|_{L^2}=\|f\|_{L^2}$.
For $0<\beta\leq B$ and $R_f>0$, we use $\|q(t)\|_{L^\infty}$ on
$|x-\gamma|\leq R_f\beta$ and conservation of mass elsewhere.
Applying the Cauchy--Schwarz inequality and setting $y=(x-\gamma)/\beta$, we obtain
\begin{equation}\label{StabBoundedWidths}
 |\langle q(t),\widetilde{f}\rangle_{L^2}|
 \leq \sqrt{2R_f B}\,\|q(t)\|_{L^\infty}\|f\|_{L^2}
       +\sqrt{M}\left(\int_{|y|>R_f}|f(y)|^2\,\mathrm{d}y\right)^{1/2}.
\end{equation}
For fixed $B>0$, letting $|t|\to+\infty$ and then $R_f\to+\infty$
gives the desired convergence uniformly for $\beta\leq B$.

For $\beta>B$, we use
$\widehat{\widetilde{f}}(\xi)=\sqrt{\beta}\,e^{-i\gamma(\xi-\lambda)}
                 \widehat f(\beta(\xi-\lambda))$.
Splitting the Fourier integral at $|\xi-\lambda|=h$ and applying
Plancherel's identity, we obtain
\begin{equation}\label{StabLargeWidths}
\begin{aligned}
 |\langle q(t),\widetilde{f}\rangle_{L^2}|
 &\leq\|f\|_{L^2}\left(\frac{1}{2\pi}
       \int_{\lambda-h}^{\lambda+h}
                 |\widehat{q(t)}(\xi)|^2\,\mathrm{d}\xi\right)^{1/2}\\
 &\quad+\sqrt{M}\left(\frac{1}{2\pi}
           \int_{|\eta|>Bh}|\widehat f(\eta)|^2\,\mathrm{d}\eta\right)^{1/2}.
\end{aligned}
\end{equation}
For each fixed $B>0$, \eqref{StabBoundedWidths} shows that restricting
the supremum in~\eqref{StabUniformTestFunctions} to $\beta>B$ does not
change its limit superior as $|t|\to+\infty$. We therefore take the
supremum over $\beta>B$ and $\gamma,\lambda\in\mathbb{R}$ in~\eqref{StabLargeWidths},
followed by the limit superior as $|t|\to+\infty$. For fixed $h>0$,
the first term on the right is independent of $B$, while the second
tends to zero as $B\to+\infty$. Finally, we let $h\to0^+$ and
use~\eqref{StabShortFrequencyIntervals} to obtain~\eqref{StabUniformTestFunctions}.

Taking $f=\mathsf{Q}^{\mathrm{br}}_1$, we recover all the elements
of $\mathcal{S}^{\mathrm{br}}$ up to a constant phase. Consequently, we have
\[
 \sup_{g\in\mathcal{S}^{\mathrm{br}}}
  \left|\|q(t)-g\|_{L^2}^2-M-2\pi\right|
 \leq 2\sup_{g\in\mathcal{S}^{\mathrm{br}}}|\langle q(t),g\rangle_{L^2}|
 \longrightarrow0 .
\]
This gives~\eqref{StabBrightAllLimit} with $\mathcal{S}^{\mathrm{br}}$
replaced, if desired, by any of its nonempty subsets.

Finally, if $q_0\in H^2_+$ and $M<2\pi$,
Theorem~1.1 of G\'erard and Lenzmann~\cite{GL} gives global existence
and a uniform $H^2$ bound depending on $q_0$.
Proposition~5.1 of~\cite{GL} gives
$\sigma_{\mathrm{pp}}(\mathbf{L}_{q_0}^{(1)})=\varnothing$.
Both hypotheses in~\eqref{StabBrightHypotheses} are therefore
satisfied.

\smallskip
\noindent\textbf{Step 4. Initial data in $H^1_+$ of mass below $2\pi$.}
Now let $q_0\in H^1_+$ with $M<2\pi$. The same two results
of~\cite{GL} give a global $H^1_+$ solution, bounded uniformly
in $H^1$, and an atomless initial spectral measure. It suffices
to justify~\eqref{StabBrightDecay} and the conservation of this
measure. We pass to the limit only at a fixed time.

Choose $q_{0,n}\in H^2_+$ of mass below $2\pi$ converging to $q_0$
in $H^1$, and let $q_n$ be the corresponding global solutions.
The uniform $H^1$ bound on $q$ allows us to apply the local continuous
dependence result of~\cite[Theorem~2.1, p.~4020]{GL} on finitely many successive
intervals. Thus $q_n(t)\to q(t)$ in $H^1$ for each fixed $t\in\mathbb{R}$.
For $p_1,p_2\in H^1_+$, the difference of the Lax operators extends
from $H^1_+$ to a bounded operator on $L^2_+$, and we have
\[
 \|\mathbf{L}_{p_1}^{(1)}-\mathbf{L}_{p_2}^{(1)}\|_{\mathcal{B}_{\mathbb{C}}(L^2_+)}
 \leq(\|p_1\|_{L^\infty}+\|p_2\|_{L^\infty})\|p_1-p_2\|_{L^\infty}.
\]
The resolvent identity at any $\mathfrak{z}\notin\mathbb{R}$ bounds the
difference of the two resolvents by the right-hand side divided
by $|\operatorname{Im}\mathfrak{z}|^2$. We pass to the limit in the
conservation law for~\eqref{StabGeneratingFunctional} with $a_0=0$.
Stieltjes--Perron inversion then gives conservation of the spectral measure.

Fix $t\in\mathbb{R}$ and $\mathsf{z}\in\mathbb{C}_+$.
Since $q_{0,n}\to q_0$ in $L^\infty\cap L^2$, the continuity
established in Step~1 of the proof of Lemma~\ref{StabPoissonDecay} gives
\[
 \Omega_{t,q_{0,n}}^{\mathsf{z}}(q_{0,n})
 \longrightarrow\Omega_{t,q_0}^{\mathsf{z}}(q_0).
\]
On the other hand, $L^2$ convergence gives
$\mathbf{P}_{\mathsf{z}}(q_n(t))\to\mathbf{P}_{\mathsf{z}}(q(t))$.
This proves~\eqref{StabFocusingExplicit} for $q$.
We now apply Step~2 in the proof of Lemma~\ref{StabPoissonDecay}
directly to $q$. The boundedness of $\mathbf{L}_{q_0}^{(1)}-D$ and
the absence of a pure point component suffice for that argument,
which gives~\eqref{StabBrightDecay}. Steps~1--3 above now apply to $q$.
\end{proof}

\Needspace{4\baselineskip}
Scattering in $L^2$ implies~\eqref{StabUniformTestFunctions} in the
same time direction. Indeed, for $\psi\in\mathscr{S}$, we have
$\|e^{it\partial_x^2}\psi\|_{L^\infty}\leq(4\pi|t|)^{-1/2}\|\psi\|_{L^1}$,
and~\eqref{StabShortFrequencyIntervals} follows from the time independence
of the Fourier modulus and the integrability of $|\widehat{\psi}|^2$.
Step~3 thus applies to $e^{it\partial_x^2}\psi$. Density and scattering
give the result since an $L^2$ error of size $\delta$ changes each
scalar product by at most $\delta\|f\|_{L^2}$.

For $q_0\in L^2_+\setminus\mathcal{S}^{\mathrm{br}}$ of mass $2\pi$,
the $L^2_+$ trajectory $q$ of the extended flow in~\cite[Theorem~2]{SunThreshold}
conserves mass and scatters in both time directions. Taking
$f=\mathsf{Q}^{\mathrm{br}}_1$ in~\eqref{StabUniformTestFunctions} as in
Step~3, we obtain $\operatorname{dist}_{L^2}(q(t),\mathcal{S}^{\mathrm{br}})^2
\to4\pi$ as $|t|\to+\infty$.

\begin{proof}[\normalfont\bfseries Proof of Theorem~\ref{ShortBrightFixedScaleInstability}]
We set $q_{0,\varepsilon}:=(1-\varepsilon)\mathsf{Q}_{\beta}^{\mathrm{br}}\in H^\infty_+$.
Lowering the mass to $2\pi(1-\varepsilon)^2<2\pi$ ensures that the
unique global solution $q_\varepsilon\in
\bigcap_{m\geq1}\mathcal{C}(\mathbb{R};H^m_+)$ with this initial datum
satisfies~\eqref{StabBrightHypotheses} by Theorem~1.1 and Proposition~5.1
of~\cite{GL}.
By the Galilean transformation of Subsection~\ref{secGalilean}, the function
\[
 u_\varepsilon(t):=e^{i\lambda\,\cdot-i\lambda^2t}
       q_\varepsilon(t,\cdot-2\lambda t)\in H^\infty,
       \qquad \forall t\in\mathbb{R},
\]
has the required initial datum and solves~\eqref{eqCMdNLS}.
For fixed $t$ this transformation is unitary on $L^2$, preserves
$\mathcal{S}^{\mathrm{br}}$ and maps
$\mathcal{O}_{\beta,0}^{\mathrm{br}}$ onto
$\mathcal{O}_{\beta,\lambda}^{\mathrm{br}}$.
Up to a constant phase, it adds $\lambda$ to the modulation parameter
and $2\lambda t$ to the center.
By~\eqref{StabUniformTestFunctions} with $f=\mathsf{Q}_1^{\mathrm{br}}$,
the scalar products of $q_\varepsilon(t)$ with all profiles in
$\mathcal{S}^{\mathrm{br}}$ tend uniformly to zero as $|t|\to+\infty$.
Since each profile has mass $2\pi$, the squared distance from
$q_\varepsilon(t)$ to either $\mathcal{S}^{\mathrm{br}}$ or
$\mathcal{O}_{\beta,0}^{\mathrm{br}}$ tends to
$\|q_{0,\varepsilon}\|_{L^2}^2+2\pi$. The isometry then gives both
limits in~\eqref{StabBrightLimit}.
If $\lambda\geq0$, then
$\operatorname{supp}(\widehat{u_\varepsilon(t)})\subset
[\lambda,+\infty)$ for all $t$.

Since the initial difference has $H^m$ norm
$\varepsilon\|\mathbf{u}_{\beta,\lambda}^{\mathrm{br}}\|_{H^m}$,
it can be made arbitrarily small. For each fixed $\varepsilon$ the
$L^2$ distance to the entire set $\mathcal{S}^{\mathrm{br}}$ exceeds
$\sqrt{\pi}$ at some positive time by~\eqref{StabBrightLimit}.
This lower bound is independent of $\varepsilon,\beta,\lambda$
and is also a lower bound for the $H^m$ distance to the fixed orbit.
\end{proof}

\begin{rem}\label{StabRestrictedStability}
In their restricted orbital stability theorem, Hogan and
Kowalski~\cite[Theorem~2.1]{HK} fix a positive lower bound for
$\|u(t)\|_{\dot H^1}$ throughout the lifespan and compare the rescaled
solution with the ground state in $H^1$ up to translation and phase rotation. Consider the unmodulated solutions
$q_\varepsilon$ above and write $d_\varepsilon:=1-\varepsilon$.
By~\eqref{ZBFirstOrder} at $\lambda=0$, we have
$\mathbf{L}_{\mathsf{Q}_{\beta}^{\mathrm{br}}}^{(1)}
                       \mathsf{Q}_{\beta}^{\mathrm{br}}=0$ in $H^\infty_+$.
Consequently, we have
\[
 \mathbf{L}_{q_{0,\varepsilon}}^{(1)}q_{0,\varepsilon}
       =d_\varepsilon(1-d_\varepsilon^2)D\mathsf{Q}_{\beta}^{\mathrm{br}}\in H^\infty_+,\qquad
 \|D\mathsf{Q}_{\beta}^{\mathrm{br}}\|_{L^2}^2
       =2\beta\int_{\mathbb{R}}\frac{\mathrm{d}x}{(x^2+\beta^2)^2}
       =\frac{\pi}{\beta^2}.
\]
By~\eqref{StabMoments} and the bound
\[
 \|Dq_\varepsilon(t)
       -\mathbf{L}_{q_\varepsilon(t)}^{(1)}q_\varepsilon(t)\|_{L^2}
 \leq \|q_\varepsilon(t)\|_{L^\infty}^2\|q_{0,\varepsilon}\|_{L^2},
\]
formula~\eqref{StabBrightUniformDecay} yields
\[
 \lim_{|t|\to+\infty}\|\partial_xq_\varepsilon(t)\|_{L^2}
   =\frac{\sqrt{\pi}}{\beta}\,d_\varepsilon(1-d_\varepsilon^2)
   \longrightarrow 0\quad\text{as }\varepsilon\to0^+.
\]
In particular, even at $\beta=1$ there is no strictly positive lower
bound valid simultaneously for all times and all sufficiently small
$\varepsilon$. This accounts for the additional hypothesis in
\cite[Theorem~2.1]{HK}.
\end{rem}

\begin{rem}[Instability at fixed mass]\label{StabBrightFixedMass}
Every bright solitary wave is orbitally unstable even when the
perturbed initial datum has mass $2\pi$. Fix $\beta>0$ and $N>0$.
As in the proof of Proposition~\ref{StabConstrainedSaddle}, we set
\[
 p_\tau(x):=(\cos\tau+i e^{iNx}\sin\tau)\mathsf{Q}_\beta^{\mathrm{br}}(x)
 \in H^\infty_+,\qquad 0<\tau<\pi/2.
\]
Since $|\mathsf{Q}_\beta^{\mathrm{br}}|^2$ is even, the mixed term in
$|p_\tau|^2$ is odd. Thus $\|p_\tau\|_{L^2}^2=2\pi$. For fixed $N$,
$p_\tau\to\mathsf{Q}_\beta^{\mathrm{br}}$ in every $H^m_+$ as $\tau\to0^+$.
By~\eqref{ZBFourier}, $\widehat{p_\tau}$ has support $[0,+\infty)$
and a jump at the interior point $N$. Thus $p_\tau\notin\mathcal{S}^{\mathrm{br}}$,
since the Fourier transform of each profile in this family is continuous
in the interior of its support.

The global smooth chiral solution with initial datum $p_\tau$
given by~\cite[Theorem~1.1]{GL} agrees with the trajectory of the
extended flow and scatters in both time directions by~\cite[Theorem~2]{SunThreshold}.
For each fixed $\tau$, the scattering argument preceding the proof of
Theorem~\ref{ShortBrightFixedScaleInstability} thus gives~\eqref{StabUniformTestFunctions}.
For any $\lambda\in\mathbb{R}$, the Galilean transformation used in that
proof gives a solution with initial datum $e^{i\lambda x}p_\tau$.
Its squared $L^2$ distances to $\mathcal{O}_{\beta,\lambda}^{\mathrm{br}}$
and to $\mathcal{S}^{\mathrm{br}}$ both tend to $4\pi$ as $|t|\to+\infty$.
The initial data converge to $\mathbf{u}_{\beta,\lambda}^{\mathrm{br}}$
in every $H^m$ as $\tau\to0^+$. For $\lambda\geq0$, the solutions remain chiral.
\end{rem}
\endgroup

\appendix
\setlength{\abovedisplayskip}{6.0pt plus 2pt minus 2pt}
\setlength{\belowdisplayskip}{6.0pt plus 2pt minus 2pt}
\section{Comparison with the Gauge Transform and the Pohozaev Identity}
\label{GCSection}

For the focusing CMdNLS equation under the zero boundary condition,
G\'erard and Lenzmann~\cite[Proposition~4.1]{GL} first reduce the
classification of traveling waves to the characterization of the
zeros of a nonnegative energy functional. This reduction relies on
the Galilean transform, the gauge transform and the Pohozaev
identity. We compare this argument with the use of
Proposition~\ref{opEigenspace} in the two boundary regimes.
In particular, we derive the Pohozaev identity under the nonzero
boundary condition and compute the corresponding energy of the
dark and anti-dark solitary waves.

\subsection{A Localization of the Pohozaev Identity}

Once we subtract the limiting density, the nonlocal term has the same
form in both cases. We estimate this term without imposing any weighted
condition on the density or its derivative.

\begin{lem}\label{GCLocalizedHilbert}
Let $\varpi_*\in\mathcal{C}_c^\infty(\mathbb{R};\mathbb{R})$ be equal
to one on a neighborhood of zero. For $\mathcal{R}>0$, we define
$\mathsf{a},\mathsf{a}_{\mathcal{R}}\in\mathcal{C}_c^\infty(\mathbb{R};\mathbb{R})$ by
$\mathsf{a}(x):=x\varpi_*(x)$ and $\mathsf{a}_{\mathcal{R}}(x):=\mathcal{R}\mathsf{a}(x/\mathcal{R})$. Then we have
\begin{equation}\label{GCHilbertEstimate}
 \left|\int_{\mathbb{R}}\mathsf{a}_{\mathcal{R}}(x)\rho'(x)
                          \mathbb{H}(\rho')(x)\,\mathrm{d}x\right|
 \leq \frac{C_{\varpi_*}}{\mathcal{R}}\|\rho\|_{L^2}^2,\qquad
 \forall\rho\in H^1(\mathbb{R};\mathbb{R}),
\end{equation}
where $C_{\varpi_*}>0$ depends only on $\varpi_*$.
\end{lem}

\begin{proof}
We set $\mathsf{K}(x,y):=(\mathsf{a}(x)-\mathsf{a}(y))/(x-y)$ for $x\neq y$ and
$\mathsf{K}(x,x):=\mathsf{a}'(x)$. We have
$\mathsf{K}(x,y)=\int_0^1 \mathsf{a}'(y+s(x-y))\,\mathrm{d}s$, whence $\mathsf{K}$ is smooth.
Moreover $\partial_x\partial_y\mathsf{K}\in L^2(\mathbb{R}^2)$. Indeed,
if $\operatorname{supp}(\mathsf{a})\subset[-L_{\mathsf{a}},L_{\mathsf{a}}]$, $L_{\mathsf{a}}\geq1$, this derivative
vanishes when both $|x|$ and $|y|$ exceed $L_{\mathsf{a}}$. For $|x|\leq L_{\mathsf{a}}$ and
$|y|\geq2L_{\mathsf{a}}$, differentiating $\mathsf{a}(x)/(x-y)$ gives
\[
 |\partial_x\partial_y \mathsf{K}(x,y)|
   \leq 4\|\mathsf{a}'\|_{L^\infty}|y|^{-2}+16\|\mathsf{a}\|_{L^\infty}|y|^{-3}.
\]
The other region is treated by symmetry.

For $\rho\in\mathcal{C}_c^\infty(\mathbb{R};\mathbb{R})$, using the
antisymmetry of the Hilbert kernel and integrating by parts in both
variables, we obtain
\begin{align*}
 \int_{\mathbb{R}}\mathsf{a}_{\mathcal{R}}(x)\rho'(x)\mathbb{H}(\rho')(x)\,\mathrm{d}x
 &=\frac{1}{2\pi}\iint_{\mathbb{R}^2}
   \mathsf{K}\left(\frac{x}{\mathcal{R}},\frac{y}{\mathcal{R}}\right)
     \rho'(x)\rho'(y)\,\mathrm{d}x\,\mathrm{d}y\\
 &=\frac{1}{2\pi\mathcal{R}^2}\iint_{\mathbb{R}^2}
   (\partial_x\partial_y\mathsf{K})\left(\frac{x}{\mathcal{R}},\frac{y}{\mathcal{R}}\right)
     \rho(x)\rho(y)\,\mathrm{d}x\,\mathrm{d}y.
\end{align*}
The first equality follows by interchanging $x$ and $y$ in the
truncated integral over $|x-y|>\epsilon$ and letting
$\epsilon\to0^+$. The difference quotient is bounded by
$\|\mathsf{a}'\|_{L^\infty}$. The Cauchy--Schwarz inequality in
$L^2(\mathbb{R}^2)$ proves \eqref{GCHilbertEstimate} with
$C_{\varpi_*}=(2\pi)^{-1}\|\partial_x\partial_y\mathsf{K}\|_{L^2(\mathbb{R}^2)}$.
For every fixed $\mathcal{R}>0$, the integral on the left-hand side is
continuous on $H^1(\mathbb{R};\mathbb{R})$, since $\mathsf{a}_{\mathcal{R}}\in L^\infty$
and $\mathbb{H}$ is bounded on $L^2$. The result follows by density.
\end{proof}

\subsection{The Zero Boundary Condition}

Let $\sigma=1$ and let $\mathbf{u}\in H^1(\mathbb{R};\mathbb{C})$
satisfy~\eqref{eqProfileD}. Following~\cite[(4.7)--(4.11)]{GL} with the
sign convention of Remark~\ref{ZBSignNote}, we set
$\mathsf{R}(x):=e^{-icx/2}\mathbf{u}(x)$, $r:=|\mathsf{R}|^2$ and
$\mu_{\mathrm{g}}:=c^2/4-\omega$. By Proposition~\ref{propGeneralRegularity}
and $\mathbf{u}\in L^2$, we have $\mathsf{R}\in H^\infty$ and
$r\in L^1\cap H^\infty$. By \eqref{eqProfileD} and
$2\Pi=\mathrm{id}+i\mathbb{H}$, we have
\begin{equation}\label{GCStanding}
 -\mathsf{R}''+(i-\mathbb{H})(r')\mathsf{R}=\mu_{\mathrm{g}} \mathsf{R}\in H^\infty.
\end{equation}
Since $r$ is integrable and all its derivatives are bounded,
the gauge transform
\begin{equation}\label{GCZeroGauge}
 \mathsf{S}:=\exp\left(-\frac{i}{2}\int_{-\infty}^{\,\cdot} r(y)\,\mathrm{d}y\right)
          \mathsf{R}\in H^\infty
\end{equation}
is well defined and satisfies $|\mathsf{S}|^2=r$.
We make explicit the cancellation in passing from~\eqref{GCStanding}
to the equation for $\mathsf{S}$. Differentiating~\eqref{GCZeroGauge} twice
and using $|D|=\mathbb{H}\partial_x$, we obtain
\begin{equation}\label{GCExtra}
 -\mathsf{S}''-(|D|r)\mathsf{S}+\frac14r^2\mathsf{S}-ir\mathsf{S}'+\frac{i}{2}r'\mathsf{S}=\mu_{\mathrm{g}} \mathsf{S}\in H^\infty.
\end{equation}
Multiplying~\eqref{GCStanding} by $\overline{\mathsf{R}}$ and taking
imaginary parts, we obtain
$\partial_x\mathrm{Im}(\overline{\mathsf{R}}\,\mathsf{R}')=rr'\in H^\infty$.
As $\mathsf{R}$ and $\mathsf{R}'$ vanish at infinity, we infer that
\[
 \mathrm{Im}(\overline{\mathsf{S}}\,\mathsf{S}')
 =\mathrm{Im}(\overline{\mathsf{R}}\,\mathsf{R}')-\tfrac12 r^2=0,
 \qquad
 -ir\mathsf{S}'+\tfrac{i}{2}r'\mathsf{S}=\mathrm{Im}(\overline{\mathsf{S}}\,\mathsf{S}')\mathsf{S}=0
 \quad\text{in }H^\infty.
\]
Consequently, \eqref{GCExtra} reduces to
\begin{equation}\label{GCGaugedZero}
 -\mathsf{S}''-(|D|r)\mathsf{S}+\frac14r^2\mathsf{S}=\mu_{\mathrm{g}} \mathsf{S}\in H^\infty .
\end{equation}
This calculation uses the equation for $\mathsf{R}$ and involves no division
by $\mathsf{S}$.

Set $A_{\mathsf{S}}:=\|\mathsf{S}'\|_{L^2}^2$, $B_{\mathsf{S}}:=\||D|^{1/2}r\|_{L^2}^2$,
$C_{\mathsf{S}}:=\int_{\mathbb{R}}r^3$ and $M_{\mathsf{S}}:=\int_{\mathbb{R}}r$.
The two identities of \cite[(4.12)--(4.13)]{GL} read
\begin{align}
 A_{\mathsf{S}}-B_{\mathsf{S}}+\tfrac14 C_{\mathsf{S}}&=\mu_{\mathrm{g}} M_{\mathsf{S}},\label{GCTesting}\\
 \tfrac12 A_{\mathsf{S}}-\tfrac1{24}C_{\mathsf{S}}&=-\tfrac{\mu_{\mathrm{g}}}{2}M_{\mathsf{S}}.\label{GCPohozaev}
\end{align}
The first one follows by taking the scalar product of
\eqref{GCGaugedZero} with $\mathsf{S}$. For the second one we may take the
real part of the scalar product with $\mathsf{a}_{\mathcal{R}} \mathsf{S}'\in L^2$,
where $\mathsf{a}_{\mathcal{R}}$ is defined in Lemma~\ref{GCLocalizedHilbert}.
Indeed, integration by parts gives
\[
 \frac12\int_{\mathbb{R}}\mathsf{a}_{\mathcal{R}}'|\mathsf{S}'|^2
 -\frac12\int_{\mathbb{R}}\mathsf{a}_{\mathcal{R}} r'\mathbb{H}(r')
 -\frac1{24}\int_{\mathbb{R}}\mathsf{a}_{\mathcal{R}}'r^3
 =-\frac{\mu_{\mathrm{g}}}{2}\int_{\mathbb{R}}\mathsf{a}_{\mathcal{R}}'r .
\]
Since $\mathsf{a}_{\mathcal{R}}'(x)\to1$ for every $x\in\mathbb{R}$ as $\mathcal{R}\to+\infty$
and $\|\mathsf{a}_{\mathcal{R}}'\|_{L^\infty}=\|\mathsf{a}'\|_{L^\infty}$, we obtain
\eqref{GCPohozaev} by \eqref{GCHilbertEstimate} and the dominated
convergence theorem.

Adding a quarter of~\eqref{GCTesting} to one half
of~\eqref{GCPohozaev} and using the energy identity
of~\cite[formulas~(C.6)--(C.7)]{GL}, we obtain
\begin{equation}\label{GCZeroEnergy}
 0=\frac12A_{\mathsf{S}}-\frac14B_{\mathsf{S}}+\frac1{24}C_{\mathsf{S}}
 =\frac12\left\|\mathsf{S}'+\frac12\mathbb{H}(r)\mathsf{S}\right\|_{L^2}^2
 =\frac12\|D\mathsf{R}-\mathsf{R}\Pi r\|_{L^2}^2 .
\end{equation}
In the last equality we used
$\mathsf{S}'+\tfrac12\mathbb{H}(r)\mathsf{S}
 =\exp(-\tfrac{i}{2}\int_{-\infty}^{\,\cdot} r)(\mathsf{R}'-i\mathsf{R}\Pi r)\in H^\infty$.
Hence $D\mathsf{R}=\mathsf{R}\Pi r\in H^\infty$. Multiplying this identity by $e^{icx/2}$
gives precisely the second formula in~\eqref{ZBFirstOrder} with
$\sigma=1$. This is the point at which the two proofs meet.

\subsection{The Nonzero Boundary Condition}

Proposition~\ref{GCRenormalized} assumes that $\mathsf{Q}\in\mathcal{M}^1$,
so $\rho=|\mathsf{Q}|^2-1\in L^2$. In the proof of
Theorem~\ref{NCMain}\textup{(ii)}, we start with $\mathsf{Q}\in\mathcal{Z}^1$
after normalization. At $\lambda=-\sigma$, \eqref{NCCurrent} gives only
$\rho\in L^4$. Since the square integrability of $g$ in~\eqref{NCGHK}
is then still unknown, Lemma~\ref{NCRenormalized} uses the cutoff
$\chi_\epsilon$ defined in~\eqref{eqChiralCutoff}.

Let $\mathsf{V}\in\mathcal{M}^1$ and set $\rho:=|\mathsf{V}|^2-1\in H^1$.
Since $\mathsf{V}'\in L^2$ and $|\mathsf{V}(x)|\to1$ as $|x|\to+\infty$,
for $c\ne0$ we have
\[
 (e^{-icx/2}\mathsf{V})'
 =e^{-icx/2}\left(\mathsf{V}'-\tfrac{ic}{2}\mathsf{V}\right)\notin L^2.
\]
Thus the Galilean transform $e^{-icx/2}\mathsf{V}$ lies outside
$\mathcal{Z}^1$. Applying the gauge
in~\eqref{GCZeroGauge} directly to $\mathsf{V}$ also fails, since
$\int_{-\infty}^x|\mathsf{V}(y)|^2\,\mathrm{d}y$ diverges. Even with a finite lower
limit, the derivative of the gauged profile contains the term
$-i|\mathsf{V}|^2\mathsf{V}/2$ up to a phase, and
$|\mathsf{V}|^2\mathsf{V}=\mathsf{V}+\rho\mathsf{V}\notin L^2$.
The integrals of $|\mathsf{V}|^2$ and $|\mathsf{V}|^6$ in~\eqref{GCTesting}
and~\eqref{GCPohozaev} also diverge.

We therefore use the gauge transform of~\cite[formulas~(2.89)--(2.90)]{SunCMdNLSfocHZ}.
For $\sigma\in\{1,-1\}$, we set
\begin{equation}\label{GCRenormalizedGauge}
 \phi_{\mathsf{V}}(x):=\frac{\sigma}{2}\int_0^x\rho(y)\,\mathrm{d}y,\qquad
 \mathsf{U}:=\mathcal{G}^{\sigma}(\mathsf{V})=e^{-i\phi_{\mathsf{V}}}\mathsf{V}\in\mathcal{M}^1.
\end{equation}
The asserted regularity follows from~\cite[Lemma~2.27]{SunCMdNLSfocHZ},
and $|\mathsf{U}|^2-1=\rho\in H^1$. The finite lower limit in
\eqref{GCRenormalizedGauge} is useful since $\rho\in H^1$ does not
imply $\rho\in L^1$. For instance, one can take
$\rho(x)=(1+x^2)^{-1/3}$ and $\mathsf{V}=\sqrt{1+\rho}\in\mathcal{M}^1$.

By \cite[Lemma~2.23]{SunCMdNLSfocHZ}, we have
\begin{equation}\label{GCHilbertCubic}
 \int_{\mathbb{R}}\rho|\mathbb{H}\rho|^2
    =\frac13\int_{\mathbb{R}}\rho^3.
\end{equation}
We next express $\tfrac12\|D\mathsf{V}-\sigma\mathsf{V}\Pi\rho\|_{L^2}^2$
in terms of $\mathsf{U}$. For the role of this quantity in the focusing
and defocusing equations, see~\cite[Remark~4.6, formula~(4.23)]{SunCMdNLSfocHZ}
and~\cite[proof of Lemma~3.5]{Chen}, respectively. Applying
\cite[Lemma~2.24, formulas~(2.85)--(2.86)]{SunCMdNLSfocHZ}
with $\mathsf{U}$ given by~\eqref{GCRenormalizedGauge}, we obtain
\begin{align}
 \mathcal{E}_{\sigma}(\mathsf{U})
 &:=\frac12\|\mathsf{U}'\|_{L^2}^2
     -\frac{\sigma}{4}\||D|^{1/2}\rho\|_{L^2}^2
     +\frac18\int_{\mathbb{R}}\rho^2
     +\frac1{24}\int_{\mathbb{R}}\rho^3
       \label{GCRenormalizedEnergy}\\
 &=\frac12\left\|\mathsf{U}'+\frac{\sigma}{2}\mathbb{H}(\rho)\mathsf{U}\right\|_{L^2}^2
  =\frac12\|D\mathsf{V}-\sigma \mathsf{V}\Pi\rho\|_{L^2}^2 .
       \label{GCRenormalizedSquare}
\end{align}
In the expansion of the first square in~\eqref{GCRenormalizedSquare},
the constant in $|\mathsf{U}|^2=1+\rho$ gives $\tfrac18\int_{\mathbb{R}}\rho^2$,
and~\eqref{GCHilbertCubic} gives $\tfrac1{24}\int_{\mathbb{R}}\rho^3$.
We now derive the counterpart of~\eqref{GCPohozaev} on the unit background.

\begin{prop}\label{GCRenormalized}
Let $\sigma\in\{1,-1\}$, $c\in\mathbb{R}$ and $\mathsf{Q}\in\mathcal{M}^1$ satisfy
\eqref{NCProfileODE} in the sense of distributions, with
$\rho=|\mathsf{Q}|^2-1\in H^1$ and $w=\Pi\rho\in H^1_+$.
Then $\mathsf{U}=\mathcal{G}^{\sigma}(\mathsf{Q})$ satisfies
\begin{equation}\label{GCRenormalizedODE}
 -\mathsf{U}''+i(c+\sigma)\mathsf{U}'-\sigma(|D|\rho)\mathsf{U}
                +\left(\frac12\rho+\frac14\rho^2\right)\mathsf{U}=0
                \quad\text{in }H^\infty
\end{equation}
and the Pohozaev identity
\begin{equation}\label{GCRenormalizedPohozaev}
 \frac12\|\mathsf{U}'\|_{L^2}^2
 =\frac18\int_{\mathbb{R}}\rho^2+\frac1{24}\int_{\mathbb{R}}\rho^3.
\end{equation}
Moreover, if $\mathsf{Q}$ is nonconstant, then we have
\begin{equation}\label{GCPositiveEnergy}
 \mathcal{E}_{\sigma}(\mathsf{U})=\|\mathsf{U}'\|_{L^2}^2
       -\frac{\sigma}{4}\||D|^{1/2}\rho\|_{L^2}^2
       =\frac{\pi}{2\beta}>0,
\end{equation}
where $\beta$ is given by~\eqref{NCParameters}.
\end{prop}

\begin{proof}
Since $Dw=\Pi D\rho$, \eqref{NCProfileODE} is precisely
\eqref{eqProfileD} with $\omega=0$. By Lemma~\ref{NCRegularity} and
\cite[Lemma~2.27]{SunCMdNLSfocHZ}, we have $\mathsf{U}\in\mathcal{M}^n$ for every
$n\in\mathbb{N}_+$. Inserting $\mathsf{Q}=e^{i\phi_{\mathsf{Q}}}\mathsf{U}$ into
\eqref{NCProfileODE} and using $\phi_{\mathsf{Q}}'=\sigma\rho/2\in H^\infty$, we obtain
\begin{equation}\label{GCIntermediateODE}
 -\mathsf{U}''+ic\mathsf{U}'-i\sigma\rho \mathsf{U}'+\frac{i\sigma}{2}\rho'\mathsf{U}
 +\left(\frac14\rho^2-\frac{c\sigma}{2}\rho
                         -\sigma|D|\rho\right)\mathsf{U}=0
 \quad\text{in }H^\infty.
\end{equation}
By \eqref{NCCurrent}, we obtain
\[
 \mathrm{Im}(\overline{\mathsf{U}}\,\mathsf{U}')
 =\mathrm{Im}(\overline{\mathsf{Q}}\,\mathsf{Q}')
     -\frac{\sigma}{2}\rho(1+\rho)
 =\frac{c+\sigma}{2}\rho\in H^\infty .
\]
Using $\rho=|\mathsf{U}|^2-1$, we have
\[
 -i\sigma\rho \mathsf{U}'+\frac{i\sigma}{2}\rho'\mathsf{U}
 =i\sigma \mathsf{U}'+\sigma\mathrm{Im}(\overline{\mathsf{U}}\,\mathsf{U}')\mathsf{U}\in H^\infty.
\]
This proves~\eqref{GCRenormalizedODE} on the whole real line,
including the possible zero of a dark solitary wave.

Taking the real part of the scalar product of~\eqref{GCRenormalizedODE}
with $\mathsf{a}_{\mathcal{R}} \mathsf{U}'\in L^2$ eliminates the term $i(c+\sigma)\mathsf{U}'$. Since
$2\operatorname{Re}(\mathsf{U}\overline{\mathsf{U}'})=\rho'$, integration by parts
yields
\[
 \frac12\int_{\mathbb{R}}\mathsf{a}_{\mathcal{R}}'|\mathsf{U}'|^2
 -\frac{\sigma}{2}\int_{\mathbb{R}}\mathsf{a}_{\mathcal{R}}\rho'\mathbb{H}(\rho')
 =\int_{\mathbb{R}}\mathsf{a}_{\mathcal{R}}'\left(\frac18\rho^2+\frac1{24}\rho^3\right).
\]
Here $|\mathsf{U}'|^2,\rho^2,\rho^3\in L^1$. Letting $\mathcal{R}\to+\infty$ and using
Lemma~\ref{GCLocalizedHilbert}, we obtain~\eqref{GCRenormalizedPohozaev}.
Substitution into~\eqref{GCRenormalizedEnergy} proves the first
equality in~\eqref{GCPositiveEnergy}.

We use Theorem~\ref{NCMain} only for the last equality.
For nonconstant $\mathsf{Q}$, combining~\eqref{GCRenormalizedSquare},
\eqref{spEigenvector} and~\eqref{NCAffineMass} gives
\[
 \mathcal{E}_{\sigma}(\mathsf{U})
 =\frac12\|g\|_{L^2}^2
 =\frac{\lambda^2}{2}\|\mathsf{Q}-\mathsf{Q}(\infty)\|_{L^2}^2
 =\frac{\pi}{2\beta}.
\]
\end{proof}

The identity~\eqref{GCRenormalizedPohozaev} also describes the
variation of the energy under the dilations which preserve the
boundary condition. For $\varkappa>0$, we set $\mathsf{U}_\varkappa:=\mathsf{U}(\varkappa\,\cdot)\in\mathcal{M}^1$.
A change of variables in~\eqref{GCRenormalizedEnergy} gives
\[
 \mathcal{E}_{\sigma}(\mathsf{U}_\varkappa)=\frac{\varkappa}{2}\|\mathsf{U}'\|_{L^2}^2
   -\frac{\sigma}{4}\||D|^{1/2}\rho\|_{L^2}^2
   +\frac{1}{\varkappa}\left(\frac18\int_{\mathbb{R}}\rho^2
                          +\frac1{24}\int_{\mathbb{R}}\rho^3\right).
\]
Hence $\frac{\mathrm{d}}{\mathrm{d}\varkappa}
\mathcal{E}_{\sigma}(\mathsf{U}_\varkappa)|_{\varkappa=1}=0$, whereas
$\varkappa^{1/2}\mathsf{U}_\varkappa\notin\mathcal{M}^1$ if $\varkappa\ne1$.

Thus the spatial localization used in the Pohozaev identity is
valid for both boundary conditions. Under the nonzero boundary
condition, testing the equation against $\mathsf{U}$ as in~\eqref{GCTesting}
is no longer justified by $L^2$ duality. For every nonconstant profile
$\mathsf{Q}$ in Proposition~\ref{GCRenormalized}, the gauged profile
$\mathsf{U}=\mathcal{G}^{\sigma}(\mathsf{Q})$ satisfies
$\mathcal{E}_{\sigma}(\mathsf{U})=\pi/(2\beta)>0$ by~\eqref{GCPositiveEnergy}.
In particular, one cannot deduce the first-order equation by setting
either squared norm in~\eqref{GCRenormalizedSquare} equal to zero.

For $\mathsf{V}=\mathsf{Q}$, the vector in the last square
of~\eqref{GCRenormalizedSquare} is $g=D\mathsf{Q}-\sigma\mathsf{Q}\Pi\rho$
from~\eqref{NCGHK}.
Here $\mathsf{Q}\in\mathcal{M}^1$ ensures that $\Pi\rho\in L^2$
and hence $g\in L^2$. Since $g\in\mathcal{Z}^\infty$, we have
$g\in H^2$. Thus~\eqref{NCProjectedG} and the first identity
in~\eqref{NCGeigen} give $\mathscr{K}_{\mathsf{Q},c}^{(\sigma)}g=0$ in $L^2$,
and Proposition~\ref{opEigenspace} yields
$\mathscr{L}_{\mathsf{Q}}^{(\sigma)}g=(c/2)g\in L^2$.

\section*{Statements and Declarations}

\smallskip
\noindent\textbf{Competing Interests}\par
The author has no relevant financial or non-financial interests to disclose.

\smallskip
\noindent\textbf{Funding}\par
The author received financial support from Beijing Normal University,
the Ministry of Education of China, and the China Postdoctoral Science
Foundation (Grant Nos.~2025M773094 and 2026T190814).

\smallskip
\noindent\textbf{Data Availability}\par
Data sharing is not applicable to this article as no datasets were
generated or analyzed.

\smallskip
\noindent\textbf{Disclosure of generative AI use}\par
The author used ChatGPT to explore proof strategies, to check
intermediate calculations, and to draft and revise parts of the proofs
and the exposition. The author takes full responsibility for the content
of the final manuscript.

\begingroup
\small
\setlength{\baselineskip}{10.5pt}
\urlstyle{same}

\endgroup
\end{document}